\documentclass[reqno,english]{amsart}
\usepackage{amsfonts,amsmath,amssymb,amsthm,latexsym,amscd,mathrsfs,array}
\usepackage{graphicx,color,mathtools,empheq,mleftright,enumitem,cite,tikz}
\usepackage[colorlinks=true]{hyperref}

\mleftright
\allowdisplaybreaks[1]
\numberwithin{equation}{section}
\newtheorem{theorem}{Theorem}[section]
\newtheorem{corollary}{Corollary}[section]
\newtheorem{lemma}{Lemma}[section]
\newtheorem{proposition}{Proposition}[section]
\newtheorem{remark}{Remark}[section]

\newcommand{\numberedformula}[2]{%
  \refstepcounter{equation}\label{#1}%
  \mbox{$\displaystyle #2$\enspace\textup{(\theequation)}}}

\begin{document}

\title[Second-order Caffarelli--Kohn--Nirenberg inequalities]{On the classification and stability of minimizers to the second-order Caffarelli--Kohn--Nirenberg inequalities up to the Felli--Schneider curve}

\author[S. Deng]{Shengbing Deng}
\address{School of Mathematics and Statistics, Southwest University, Chongqing 400715, China}
\email{shbdeng@swu.edu.cn}

\author[X. Tian]{Xingliang Tian}
\address{School of Mathematical Sciences, Chengdu University of Technology, Chengdu 610059, China}
\email{xltian@cdut.edu.cn}

\author[J. Wei]{Juncheng Wei}
\address{Department of Mathematics, Chinese University of Hong Kong, Shatin, Hong Kong, China}
\email{wei@math.cuhk.edu.hk}

\author[Y. Wu]{Yuanze Wu}
\address{School of Mathematics, Yunnan Normal University, Kunming 650500, China}
\address{Yunnan Key Laboratory of Modern Analytical Mathematics and Applications, Kunming 650500, China}
\email{yuanze.wu@ynnu.edu.cn}

\begin{abstract}
Let 
\begin{equation*}
\mathcal{S}_{a,\beta}\left(\int_{\mathbb R^N}\left|x\right|^\beta
    \left|u\right|^p\,\mathrm{d}x\right)^{2/p}\leq
    \int_{\mathbb R^N}\left|x\right|^{-\beta}
    \left|\operatorname{div}\left(\left|x\right|^a\nabla u\right)\right|^2
    \,\mathrm{d}x
    \end{equation*}
be the divergence-form second-order Caffarelli--Kohn--Nirenberg (CKN) inequality in $\mathbb R^N$ for $N\geq5$, where 
\begin{equation*}
 p=\frac{2\left(N+\beta\right)}{N-4+2a-\beta}
\end{equation*} 
and $\mathcal{S}_{a,\beta}>0$ is the optimal constant.  Among others, we mainly design a strategy to prove {\bf the symmetry conjecture} for the above CKN inequality in a uniform method, that is, minimizers are of the form
\begin{equation}\label{eq:abstract-profile}
u_{a,\beta}\left(x\right)=
\left(\frac{1}{1+\left|x\right|^{2+\beta-a}}\right)^{
\frac{N-4+2a-\beta}{2+\beta-a}}
\end{equation}
up to dilations and scalar multiples for 
$$
\beta\leq\left\{\aligned
\beta_{\mathrm{FS}}\left(a\right),\quad a>0,\\
\frac{N}{N-2}a,\quad a\leq0
\endaligned\right.
$$ 
in the attainable region
\begin{eqnarray*}
a>2-N\quad\text{and}\quad 
\left\{\aligned
&a-2<\beta\leq\frac{N}{N-2}a\quad\text{for }a\leq0,\\
&a-2<\beta<\frac{N}{N-2}a\quad\text{for }a>0,
\endaligned\right.
\end{eqnarray*}
where $\beta_{\mathrm{FS}}\left(a\right)=-N+\sqrt{N^2+a^2+2\left(N-2\right)a}$ is the Felli--Schneider curve of the above CKN inequality.  {\bf Our main contribution}, with the help of AI tools, is the introduction of the Jacobi bridge representation to the classification of minimizers for the second-order weighted functional inequalities.  We also classify positive solutions of the corresponding Euler-Lagrange equation of the above CKN inequality under a stronger curvature condition. 
\par\vspace{3mm}\noindent\textbf{Keywords:} Second-order Caffarelli--Kohn--Nirenberg
inequalities; symmetry breaking; positive solutions; minimizers;
quantitative stability.

\vspace{3mm}\noindent\textbf{2020 Mathematics Subject Classification.}
Primary 35J35; Secondary 35B06, 35B32, 46E35, 49J40.
\end{abstract}

\date{}
\maketitle

\tableofcontents
\section{Introduction}\label{sec:introduction}
\subsection{Background}
The Caffarelli--Kohn--Nirenberg inequality \cite{CaffarelliKohnNirenberg}  (CKN for short in
what follows)
\begin{eqnarray}\label{eq0001}
\mathcal{C}_{a,\beta}\left(\int_{\mathbb R^N}\left|x\right|^\beta
    \left|u\right|^q\,\mathrm{d}x\right)^{2/q}\leq  \int_{\mathbb R^N}
    \left|x\right|^a\left|\nabla u\right|^2
    \,\mathrm{d}x
\end{eqnarray}
is a fundamental tool in understanding many partial differential equations, where $N\geq3$, $\mathcal{C}_{a,\beta}>0$ is a constant, $u\in D^{1,2}_{a}\left(\mathbb{R}^N\right)$ (the closure of $C_0^{\infty}\left(\mathbb{R}^N\backslash\left\{0\right\}\right)$ under the norm 
$
\left(\int_{\mathbb R^N}
    \left|x\right|^a\left|\nabla u\right|^2
    \,\mathrm{d}x\right)^{\frac12}$), 
\begin{eqnarray}\label{AD-1}
q=\frac{2\left(N+\beta\right)}{N-2+a}\quad\text{with}\quad a>2-N\quad\text{and}\quad a-2\leq\beta\leq\frac{N}{N-2}a.
\end{eqnarray}
\vskip0.12in
The best constant, attainment, and classification of extremals are fundamental questions for functional inequalities. For the first-order CKN inequality \eqref{eq0001}, classical special cases include \cite{A1976,LiebHLS,T1976}. Attainment and qualitative properties were studied by Chou and Chu \cite{ChouChu1993}, Horiuchi \cite{Horiuchi1997}, and Catrina and Wang \cite{CatrinaWang}. Felli and Schneider \cite{FelliSchneider} identified the instability of the radial extremal. We also refer to the work of Dolbeault, Esteban, Loss and Tarantello \cite{DolbeaultEstebanLossTarantello2009,DolbeaultEstebanLoss2012} and the sharp rigidity theorem of Dolbeault, Esteban and Loss \cite{DolbeaultEstebanLoss}. Lin and Wang \cite{LW04} and Bouchez and Willem \cite{BouchezWillem2009} studied the angular symmetry of extremals. In our parameters, the Felli--Schneider curve is
\begin{eqnarray*}
\beta_{\mathrm{FS}}^1\left(a\right)=\sqrt{\left(N-2+a\right)^2+4\left(N-1\right)}-N
\end{eqnarray*}
for $a>0$. In the attainment range with $a>0$, minimizers are radial and unique up to dilations and scalar multiples when $\beta\leq\beta_{\mathrm{FS}}^1\left(a\right)$, and are nonradial and foliated Schwarz symmetric above the curve. One must also allow translations in the unweighted case.
\vskip0.12in
Once optimal constants are known and the set of extremal functions has been characterised, the next question is to understand stability (Dolbeault and Esteban \cite{DE2022}, Figalli \cite{F2013}, Frank \cite{F2024}): which kind of distance is measured by the deficit, that is, the difference of the two terms in the functional inequality, written with the optimal constant.  These studies were initiated by Brezis and Lieb \cite{BL1985} by raising an open question for the classical Sobolev inequality with $a=\beta=0$, which was answered by Bianchi and Egnell \cite{BE91} by proving
\begin{eqnarray}\label{eqin0002}
0<s_{BE}=\inf_{u\in D^{1,2}\left(\mathbb{R}^N\right)\backslash\mathcal M_{\mathrm{Sob}}}\frac{\left\|\nabla u\right\|^2_{L^2\left(\mathbb{R}^N\right)}-S\left\|u\right\|^2_{L^{\frac{2N}{N-2}}\left(\mathbb{R}^N\right)}}{\left(\operatorname{dist}_{D^{1,2}}\left(u, \mathcal M_{\mathrm{Sob}}\right)\right)^2},
\end{eqnarray}
where $S$ is the sharp Sobolev constant, $\left\|\cdot\right\|_{L^p\left(\mathbb{R}^N\right)}$ is the usual norm in the Lebesgue space $L^p\left(\mathbb{R}^N\right)$ and 
$$
\operatorname{dist}_{D^{1,2}}\left(u, \mathcal M_{\mathrm{Sob}}\right)=\inf_{v\in\mathcal M_{\mathrm{Sob}}}\left\|\nabla u-\nabla v\right\|_{L^2\left(\mathbb{R}^N\right)}
$$ 
with
\begin{eqnarray*}
\mathcal M_{\mathrm{Sob}}=\left\{cU\left[z,\lambda\right]\mid c\in\mathbb{R}, z\in\mathbb{R}^N\text{ and }\lambda>0\right\},
\end{eqnarray*}
$U$ being the standard Aubin--Talenti bubble and $U\left[z,\lambda\right]=\lambda^{\frac{N-2}{2}}U\left(\lambda\left(x-z\right)\right)$.  Very recently, K\"{o}nig \cite{Ko24, Ko25} studied attainment of $s_{BE}$, while Dolbeault, Esteban, Figalli, Frank and Loss \cite{DEFFL2025} constructed a lower bound of $s_{BE}$ which is optimal in its dependence on $N$.  Weighted stability and remainder estimates were studied by R\u{a}dulescu, Smets and Willem \cite{RSW2002}, Wang and Willem \cite{WangWillem2003}, Wei and Wu \cite{WeiWuStability2022,WW24}, and Deng, Tian and Wei \cite{DengTianWeiStab}. Cazacu, Flynn, Lam and Lu \cite{CFLL24} obtained sharp identities and stability estimates for related CKN inequalities. On the Felli--Schneider curve, Frank and Peteranderl \cite{FrankPeteranderl2024} proved a homogeneous remainder which is quartic in the distance near the extremals. Moreover, a lower bound of the sharp constant for the stability in the CKN setting which is optimal in its dependence on $N$ is also constructed by Li and Wei \cite{LiWei2026}, as in \cite{DEFFL2025}.
\vskip0.12in
As pointed out by Caffarelli, Kohn and Nirenberg \cite{CaffarelliKohnNirenberg}, the CKN inequality \eqref{eq0001} is a first-order functional inequality.  Since we have an almost complete understanding of it under the above studies, it is natural to consider the second-order CKN inequality. To generalize the CKN inequality to the second-order, we notice that for $q>2$, the weak form of the normalized Euler--Lagrange equation of \eqref{eq0001} is given by
\begin{eqnarray}\label{EL-1}
\int_{\mathbb R^N}\left|x\right|^a\nabla u\cdot\nabla\varphi\,\mathrm dx=\int_{\mathbb R^N}\left|u\right|^{q-2}u\varphi\,\mathrm d\mu\quad\text{for every }\varphi\in D^{1,2}_a\left(\mathbb{R}^N\right),
\end{eqnarray}
where $L^p\left(\mu\right)=L^p\left(\mathbb{R}^N;\mathrm{d}\mu\right)$ for $p\geq1$ with the volume element $\mathrm{d}\mu=\left|x\right|^{\beta}\mathrm{d}x$.
We denote by $A$ the nonnegative Friedrichs realization of $-\left|x\right|^{-\beta}\mathrm {div}\left(\left|x\right|^{a}\nabla\cdot\right)$ in $L^2\left(\mu\right)$.  Thus, the CKN inequality \eqref{eq0001} can be rewritten as
\begin{eqnarray}\label{eqn0001}
\mathcal{C}_{a,\beta}\left\|u\right\|_{L^q\left(\mu\right)}^2\leq  \left\|A^{\frac12}u\right\|_{L^2\left(\mu\right)}^2\quad\text{for }u\in D^{1,2}_a\left(\mathbb{R}^N\right),
\end{eqnarray}
where the energy norm $\left\|A^{1/2}u\right\|_{L^2\left(\mu\right)}$ extends from the test functions to the homogeneous completion $D^{1,2}_a\left(\mathbb R^N\right)$.  We now assume $N\geq5$. These observations suggest a natural extension of the CKN inequality \eqref{eq0001}, as for the Sobolev case, from first to second order, namely
\begin{eqnarray}\label{eqn0002}
\mathcal{S}_{a,\beta}\left\|u\right\|_{L^p\left(\mu\right)}^2\leq  \left\|Au\right\|_{L^2\left(\mu\right)}^2
\end{eqnarray}
which is equivalent to 
\begin{equation}\label{eqn0003}
\mathcal{S}_{a,\beta}\left(\int_{\mathbb R^N}\left|x\right|^\beta
    \left|u\right|^p\,\mathrm{d}x\right)^{2/p}\leq
    \int_{\mathbb R^N}\left|x\right|^{-\beta}
    \left|\operatorname{div}\left(\left|x\right|^a\nabla u\right)\right|^2
    \,\mathrm{d}x
    \end{equation}
for some exponent $p>0$ and a constant $\mathcal{S}_{a,\beta}>0$ such that \eqref{eqn0002} and \eqref{eqn0003} are invariant under dilations for $u\in C_0^{\infty}\left(\mathbb{R}^N\backslash\left\{0\right\}\right)$.  To determine $p$, we take $\left(a,\beta\right)$ in the parameter range \eqref{AD-1} of the first-order inequality \eqref{eq0001}.
For $u\in C_0^\infty\left(\mathbb R^N\setminus\left\{0\right\}\right)$, we take $v=\left|u\right|^s$ with $s=\left(p+2\right)/4\geq1$ satisfying $sq=p=2\left(2s-1\right)$.  It follows from integration by parts and the Cauchy--Schwarz inequality that
\begin{equation}\label{eq:first-order-interpolation}
\begin{aligned}
\mathcal{C}_{a,\beta}\left\|u\right\|_{L^p\left(\mu\right)}^{2s}&\leq s^2\int_{\mathbb R^N} \left|x\right|^a \left|u\right|^{2s-2}\left|\nabla u\right|^2\,\mathrm dx\\
&=\frac{s^2}{2s-1}\int_{\mathbb R^N} \left(Au\right)\left|u\right|^{2s-2}u\,\mathrm d\mu\\
&\leq\frac{s^2}{2s-1}\left\|Au\right\|_{L^2\left(\mu\right)}\left\|u\right\|_{L^p\left(\mu\right)}^{2s-1},
\end{aligned}
\end{equation}
which implies that $\mathcal Q_{a,\beta}\left(u\right)\geq\left[\left(2s-1\right)\mathcal{C}_{a,\beta}/s^2\right]^2$ for $0\ne u\in C_0^\infty\left(\mathbb R^N\setminus\left\{0\right\}\right)$ where  
\begin{equation}\label{defquotient}
    \mathcal Q_{a,\beta}\left(u\right)
    =
    \frac{\displaystyle
    \int_{\mathbb R^N}\left|x\right|^{-\beta}
    \left|\operatorname{div}\left(\left|x\right|^a\nabla u\right)\right|^2
    \,\mathrm{d}x}
    {\displaystyle
    \left(\int_{\mathbb R^N}\left|x\right|^\beta
    \left|u\right|^p\,\mathrm{d}x\right)^{2/p}}.
\end{equation}
For $N\geq5$ and $\left(a,\beta\right)$ in \eqref{AD-1}, solving $sq=2\left(2s-1\right)$ gives
\begin{equation}\label{eq:euclidean-critical-exponent}
 p=\frac{2\left(N+\beta\right)}{N-4+2a-\beta}.
\end{equation} 
The lower endpoint $\beta=a-2$ gives $p=2$ and $s=1$.

\begin{remark}\label{rmk02}
\begin{enumerate}
\item[$(1)$]\quad More general high-order CKN inequalities, with derivatives of arbitrary order, have already been obtained by Lin \cite{Lin1986}, and the second-order CKN inequality \eqref{eqn0003} can also be established by combining high-order CKN inequalities in \cite{Lin1986} and the weighted Calder\'on--Zygmund estimate in \cite{MSS15}.  Moreover, Guan and Guo \cite{GG22} established a similar second-order CKN inequality on bounded domains for some restricted weights.
\item[$(2)$]\quad For $\left(a,\beta\right)=\left(0,0\right)$, the second-order CKN quotient
\eqref{defquotient} reduces to the second-order
Sobolev quotient.  For $a=0$ and $-2<\beta<0$, \eqref{defquotient} belongs to the weighted biharmonic family of
Caldiroli and Musina \cite{CaldiroliMusinaCKN}, while for $\beta=a-2$, 
\eqref{defquotient} is just a weighted Rellich inequality
\cite{CaldiroliMusinaRellich}.
\item[$(3)$]\quad As observed in \cite{DengTianSingular, DengTianSteinWeiss}, the second-order CKN inequality \eqref{eqn0003} has another form 
\begin{equation}\label{eqn0004}
\mathcal{S}_{a,\beta}\left(\int_{\mathbb R^N}\left|x\right|^\gamma
    \left|v\right|^p\,\mathrm{d}x\right)^{2/p}\leq
    \int_{\mathbb R^N}\left|x\right|^{-b}
    \left|\operatorname{div}\left(\left|x\right|^a\nabla v\right)\right|^2
    \,\mathrm{d}x
    \end{equation}
under the relation $v\left(x\right)=\left|x\right|^{a-2-\beta}u\left(x\right)$ with
\[
p=\frac{2\left(N+2a-b-4\right)}{N+b},\quad b=2a-\beta-4\quad\text{and}\quad
 \gamma=\frac{\left(N+\beta\right)^2}{N+b}-N.
\]
Since the positive linear isometry
$u\mapsto \left|x\right|^{a-2-\beta}u$ satisfies
\[
\int_{\mathbb R^N}\left|x\right|^{-b}
 \left|\operatorname{div}\left(\left|x\right|^a\nabla v\right)\right|^2\,\mathrm{d}x=\int_{\mathbb R^N}\left|x\right|^{-\beta}
\left|\operatorname{div}\left(\left|x\right|^a\nabla u\right)\right|^2\,\mathrm{d}x
\]
and
\[
\int_{\mathbb R^N}\left|x\right|^\gamma\left|v\right|^p\,\mathrm{d}x=\int_{\mathbb R^N}\left|x\right|^\beta\left|u\right|^p\,\mathrm{d}x,
\]
it preserves radial property of optimizers and identifies the
optimizer sets, finite-energy critical points and ground states.  Moreover, for $a=0$, \eqref{eqn0004} is related, by inversion of the Laplacian, to a doubly weighted Stein--Weiss inequality \cite{SteinWeiss1958,DengTianSteinWeiss}.
\end{enumerate}
\end{remark}

\vskip0.12in

We denote by $D_{a,\beta}\left(\mathbb{R}^N\right)$ the natural energy space of the second-order CKN inequality \eqref{eqn0003}, that is, $D_{a,\beta}\left(\mathbb{R}^N\right)$ is the closure of $C_0^\infty\left(\mathbb R^N\setminus\left\{0\right\}\right)$ under the norm $\left(\int_{\mathbb R^N}\left|x\right|^{-\beta}
\left|\operatorname{div}\left(\left|x\right|^a\nabla u\right)\right|^2\,\mathrm{d}x\right)^{\frac12}$.  The lower bound from \eqref{eq:first-order-interpolation} extends by density to this space. Hence, the best constant is
\begin{eqnarray}\label{MN}
0<\mathcal{S}_{a,\beta}=\inf_{u\in D_{a,\beta}\left(\mathbb{R}^N\right)\backslash\left\{0\right\}}\mathcal Q_{a,\beta}\left(u\right),
\end{eqnarray}
where $\mathcal Q_{a,\beta}\left(u\right)$ is given by \eqref{defquotient}.
The second-order CKN inequality \eqref{eqn0003} in $D_{a,\beta}\left(\mathbb{R}^N\right)$ and the variational problem \eqref{MN} have already been partially studied either for special cases of the parameters $a$ and $\beta$ or only for radial functions. We refer to \cite{BhaktaMusina,CaldiroliGroundStates,CaldiroliMusinaCKN,CaldiroliMusinaRellich,DanMaYang2020,DengGrossiTian2023,DengTianSymmetry,DengTianSingular,DengTianSteinWeiss,DengTianStability,DengTianNA,DengTianJFA,FrankKoenigCritical2019,FrankKoenigGeneral2019,HuangWang2020,Lin1998} for results on the best constants, existence, nonexistence, qualitative properties and classifications of extremal functions, and stability.  In particular, minimizers exist if and only if
\begin{eqnarray}\label{EX}
a>2-N\quad\text{and}\quad 
\left\{\aligned
&a-2<\beta\leq\frac{N}{N-2}a\quad\text{for }a\leq0,\\
&a-2<\beta<\frac{N}{N-2}a\quad\text{for }a>0.
\endaligned\right.
\end{eqnarray}
We call \eqref{EX} the {\it attainable} condition of the second-order CKN inequality \eqref{eqn0003}.
The positive entire solutions (including positive minimizers after normalization) of the Euler--Lagrange equation of \eqref{MN} in $D_{a,\beta}\left(\mathbb{R}^N\right)$
have been completely classified by Lin \cite{Lin1998} for $\left(a,\beta\right)=\left(0,0\right)$ and the minimizers of the variational problem \eqref{MN} have been classified by Deng and Tian \cite{DengTianSteinWeiss} for $2-N<a\leq0$ with $\left(a,\beta\right)\not=\left(0,0\right)$. Moreover, Deng and Tian \cite{DengTianSymmetry} found the Felli--Schneider curve for the second-order CKN inequality \eqref{eqn0003}
\begin{align}\label{eq:intro-FS-plus}
 \beta_{\mathrm{FS}}\left(a\right)=-N+\sqrt{N^2+a^2+2\left(N-2\right)a}\quad\text{for }a>0,
\end{align}
and classified positive entire solutions of the Euler-Lagrange equation of \eqref{MN} in the radial class.  Symmetry breaking of \eqref{MN} in $D_{a,\beta}\left(\mathbb{R}^N\right)$ for $\beta>\beta_{\mathrm{FS}}\left(a\right)$ and $a>0$ was also established in \cite{DengTianSymmetry}.  

\vskip0.12in

As for the first-order CKN inequality \eqref{eq0001}, the Felli--Schneider curve \eqref{eq:intro-FS-plus} for the second-order CKN inequality \eqref{eqn0003} is the threshold at which the linearized equation about a radial minimizer acquires nonradial modes.  For $a>0$, it is therefore natural to conjecture that the only minimizers for $a-2<\beta\leq\beta_{\mathrm{FS}}\left(a\right)$ are the radial extremals and their dilations and nonzero scalar multiples.  In this paper, we shall resolve this symmetry conjecture.

\subsection{Main results}
We set $\mathcal L_{a,\beta}=A^2$. After fixing the amplitude, we write the Euler--Lagrange equation for \eqref{MN}, understood weakly in $D_{a,\beta}\left(\mathbb R^N\right)$, in the form
\begin{eqnarray}\label{EL}
\mathcal{L}_{a,\beta}u=\left|u\right|^{p-2}u.
\end{eqnarray}
The positive radial solutions of \eqref{EL} are
\begin{equation}\label{PS}
u_{a,\beta,\lambda}\left(x\right)=C_{a,\beta}
\left(\frac{\sqrt{\lambda}}{\lambda+\left|x\right|^{2+\beta-a}}\right)^{
\frac{N-4+2a-\beta}{2+\beta-a}}\qquad\text{for }\lambda>0,
\end{equation}
with $C_{a,\beta}>0$ determined by the normalization for \eqref{EL},
\[
 C_{a,\beta}^{p-2}=\left(N-4+2a-\beta\right)\left(N-2+a\right)\left(N+\beta\right)\left(N+2+2\beta-a\right).
\]
We can now state our main results.

\begin{theorem}\label{MainThm}
Suppose that $N\geq5$ and that $\left(a,\beta\right)$ satisfies the attainment condition \eqref{EX}.  Then we have the following conclusions:
\begin{enumerate}
\item[$(i)$]\quad $u_{a,\beta,\lambda}$ are the only minimizers of \eqref{MN} up to scalar multiplications (also up to translations for the special case $a=\beta=0$) if and only if 
\begin{equation}\label{SM}
\begin{cases}
 a-2<\beta\leq\beta_{\mathrm{FS}}\left(a\right) & \text{for }a>0,\\
 a-2<\beta\leq\dfrac{N}{N-2}a & \text{for }2-N<a\leq0.
\end{cases}
\end{equation}
\item[$(ii)$]\quad If $u\in D_{a,\beta}\left(\mathbb R^N\right)$ is a positive solution of \eqref{EL}, then there exists a unique $R>0$, which is independent of $\theta\in \mathbb{S}^{N-1}$, such that
\begin{enumerate}
\item[$(ii.1)$]\quad for each $\theta\in\mathbb S^{N-1}$, the function $r\mapsto r^{\left(N-4+2a-\beta\right)/2}u\left(r,\theta\right)$ is strictly increasing on $\left(0,R\right)$ and strictly decreasing on $\left(R,\infty\right)$;
\item[$(ii.2)$]\quad  $u$ is invariant under the weighted Kelvin transformation, that is,
\begin{eqnarray*}
u\left(r,\theta\right)=\left(\frac{R}{r}\right)^{N-4+2a-\beta}u\left(\frac{R^2}{r},\theta\right)\quad\text{for }r>0.
\end{eqnarray*}
\end{enumerate}
Moreover, $u_{a,\beta,\lambda}$ are the only positive finite-energy solutions of \eqref{EL} (up to translations for the special case $a=\beta=0$) for $\beta\leq\beta_{\mathrm{CD}}\left(a\right)$, where
\begin{equation}\label{eq:curvature-threshold-beta}
 \beta_{\mathrm{CD}}\left(a\right)=\min\left\{\frac{N}{N-2}a, a-2+\frac{2\left(N-2\right)}{N-2+a}\right\}.
\end{equation}
\end{enumerate}
\end{theorem}

Some remarks are in order.  
\begin{remark}\label{rmk01}
\begin{enumerate}
\item\quad Part~$(i)$ of Theorem~\ref{MainThm} confirms the symmetry conjecture for the second-order CKN inequality \eqref{eqn0003}.
\begin{figure}[htbp]
\centering
\resizebox{\linewidth}{!}{%
\begin{tikzpicture}[x=1.85cm,y=0.72cm]
\fill[blue!14] (-3,-5) -- (0,0) --
 plot[domain=0:3,samples=120] (\x,{-5+sqrt(25+\x*\x+6*\x)})
 -- (3,1) -- cycle;
\fill[orange!22] (0,0) -- (3,5) --
 plot[domain=3:0,samples=120] (\x,{-5+sqrt(25+\x*\x+6*\x)})
 -- cycle;
\draw[blue!75!black,very thick] (-3,-5) -- (0,0);
\draw[thin,dashed] (0,0) -- (3,5);
%\draw(-3,-5) -- (0,-4);
%\draw(-3,-5) -- (0,0);
%\draw[blue!75!black,very thick]plot[domain=-3:0,samples=120](\x,{5/3*\x});
\draw[thin,dashed] (-3,-5) -- (3,1);
\draw[blue!75!black,very thick]
 plot[domain=0:3,samples=120] (\x,{-5+sqrt(25+\x*\x+6*\x)});
\draw[->] (-3.35,0) -- (3.35,0);
\node[below] at (3.42,0.38) {$a$};
\draw[->] (0,-5.35) -- (0,5.35) node[above] {$\beta$};
\node[font=\scriptsize] at (0.5,-0.7) {radial};
\node[font=\scriptsize] at (2.25,3.1) {nonradial};
\node[anchor=west,font=\scriptsize] at (1.42,0.50)
 {$\beta_{\mathrm{FS}}\left(a\right)$};
\node[anchor=west,font=\scriptsize] at (3.05,5) {$\beta=\frac{N}{N-2}a$};
\node[anchor=west,font=\scriptsize] at (3.05,1) {$\beta=a-2$};
\draw[thin,dashed] (-3,-5) -- (-3,0);
\node[anchor=north east,font=\scriptsize] at (-3,0) {$a=2-N$};
\draw[fill=white] (-3,-5) circle (1.2pt);
\draw[fill=blue!75!black] (0,0) circle (1.2pt);
\end{tikzpicture}%
}
\caption{
Blue and orange indicate radial and nonradial minimizers, respectively.
The solid curve $\beta=\beta_{\mathrm{FS}}\left(a\right)$ given by \eqref{eq:intro-FS-plus} for $a>0$
belongs to the radial region. The negative-$a$ outer edge is attained. At $\left(0,0\right)$, one must also allow translates.}
\label{fig:intro-phase-plane}
\end{figure}
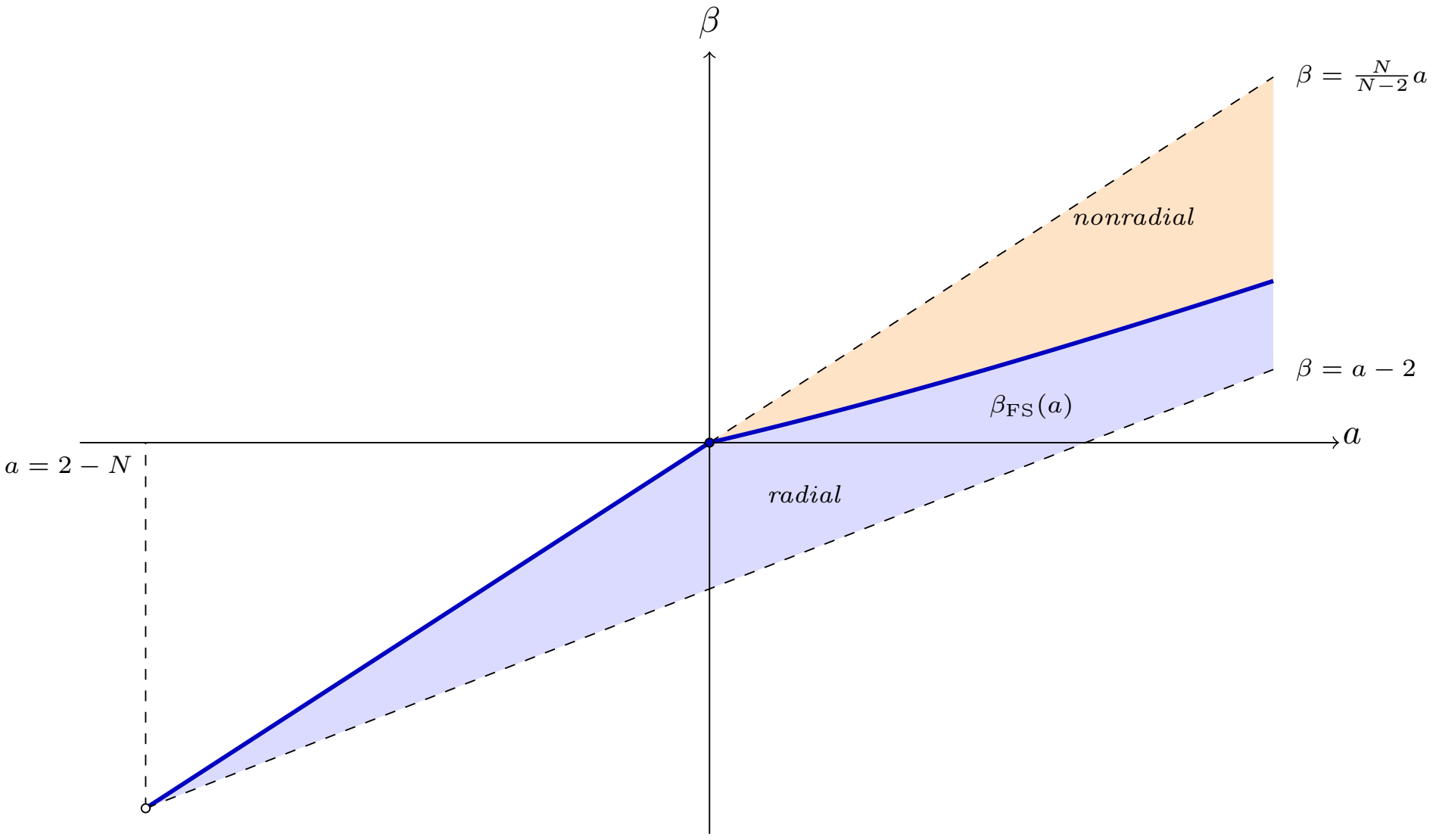

\item\quad By part~$(3)$ of Remark~\ref{rmk02}, for another form of the second-order CKN inequality \eqref{eqn0004}, the Felli–Schneider curve is given by
\begin{equation}\label{eq:singular-fs-curve}
 b_{\mathrm{FS}}\left(a\right)=2a-4-\beta_{\mathrm{FS}}\left(a\right)=N+2a-4-\sqrt{\left(N-2+a\right)^2+4\left(N-1\right)}.
\end{equation}
For $a>0$, minimizers of \eqref{eqn0004} are radial precisely when $b_{\mathrm{FS}}\left(a\right)\leq b<a-2$. For $2-N<a\leq0$, the entire attainable branch is covered by the isometry of Remark~\ref{rmk02}(3), with the translated extremals at $\left(a,\beta\right)=\left(0,0\right)$ transported by the same isometry.
\begin{figure}[!ht]
\centering
\resizebox{\linewidth}{!}{%
\begin{tikzpicture}[x=1.85cm,y=0.72cm]
\fill[blue!14] (-3,-5) -- (3,1) -- (3,-3) -- cycle;
\fill[orange!22] (0,-4) -- (3,-3) --
 plot[domain=3:0,samples=120]
 (\x,{1+2*\x-sqrt(25+\x*\x+6*\x)}) -- cycle;
\draw[thin,dashed] (-3,-5) -- (3,1);
\draw[blue!75!black,very thick] (-3,-5) -- (0,-4);
\draw[thin,dashed] (0,-4) -- (3,-3);
\draw[blue!75!black,very thick]
 plot[domain=0:3,samples=120]
 (\x,{1+2*\x-sqrt(25+\x*\x+6*\x)});
\draw[->] (-3.35,0) -- (3.35,0);
\node[below] at (3.42,0.38) {$a$};
\draw[->] (0,-5.35) -- (0,1.65) node[above] {$b$};
\node[font=\scriptsize] at (0.65,-1.95) {radial};
\node[font=\scriptsize] at (2.25,-2.45) {nonradial};
\node[anchor=west,font=\scriptsize] at (1.65,-0.79)
 {$b_{\mathrm{FS}}\left(a\right)$};
\node[anchor=west,font=\scriptsize] at (3.05,1) {$b=a-2$};
\node[anchor=west,font=\scriptsize] at (3.05,-3) {$b=\frac{N-4}{N-2}a-4$};
\draw[thin,dashed] (-3,-5) -- (-3,0);
\node[anchor=north east,font=\scriptsize] at (-3,0) {$a=2-N$};
\draw[fill=white] (-3,-5) circle (1.2pt);
\draw[fill=blue!75!black] (0,-4) circle (1.2pt);
\node[anchor=north east,font=\scriptsize] at (-0.04,-4.04) {$-4$};
\end{tikzpicture}%
}
\caption{Blue and orange indicate radial and nonradial minimizers, respectively.
The solid curve $b=b_{\mathrm{FS}}\left(a\right)$ given by \eqref{eq:singular-fs-curve} for $a>0$
belongs to the radial region. Dashed boundary lines are excluded. The point $\left(a,b\right)=\left(0,-4\right)$ corresponds to the unweighted problem in the regular variables.}
\label{fig:intro-singular-phase-plane}
\end{figure}
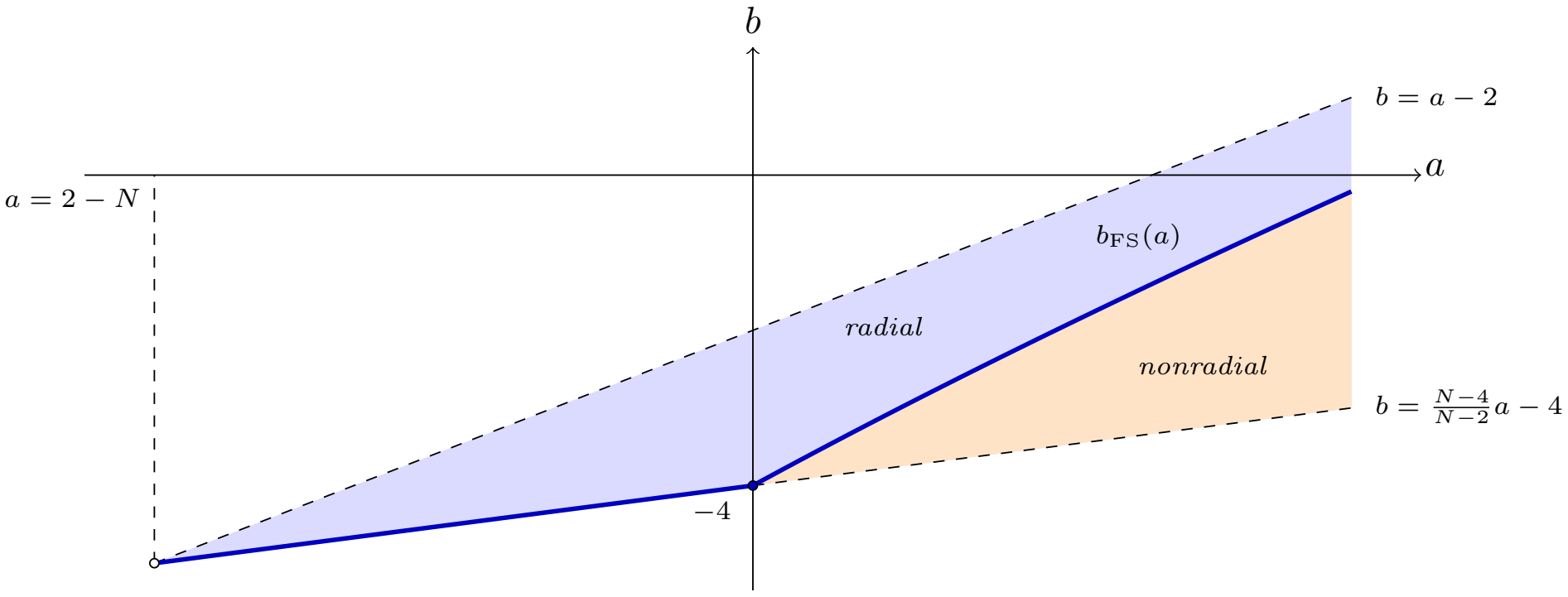

\item\quad By \eqref{eq:curvature-threshold-beta}, we have
\begin{eqnarray*}
\beta_{\mathrm{CD}}\left(a\right)=\left\{\aligned
&a-2+\frac{2\left(N-2\right)}{N-2+a}\quad\text{for }a>0,\\
&\frac{N}{N-2}a\quad\text{for }2-N<a\leq0
\endaligned\right.
\end{eqnarray*}
and $a-2<\beta_{\mathrm{CD}}\left(a\right)<\beta_{\mathrm{FS}}\left(a\right)$ for $a>0$. Thus, unlike \cite[Theorem~1.2]{DolbeaultEstebanLoss} for the first-order CKN inequality \eqref{eqn0001}, classification of all positive finite-energy solutions in the entire interval $\beta_{\mathrm{CD}}\left(a\right)<\beta\leq\beta_{\mathrm{FS}}\left(a\right)$ remains open. The classification in Theorem~\ref{MainThm}(ii) uses a curvature condition $\beta\leq\beta_{\mathrm{CD}}\left(a\right)$.  However, the nondegeneracy of the centered radial solution and compactness of positive solutions give, for each fixed $a>0$, a number $0<\varepsilon\left(N,a\right)<\beta_{\mathrm{FS}}\left(a\right)-\beta_{\mathrm{CD}}\left(a\right)$ such that the classification continues to hold for $\beta\leq\beta_{\mathrm{CD}}\left(a\right)+\varepsilon\left(N,a\right)$ in the attainment range. We give the parameter statement and its proof in Appendix~\ref{sec:rigidity of positive solutions}. Thus, we conjecture that every positive finite-energy solution in the symmetry region \eqref{SM} is radial, up to translations in the unweighted case.

\item\quad For $2-N<a\leq0$, Deng and Tian \cite{DengTianSteinWeiss} classify the minimizers of \eqref{MN} by reducing the problem to the Hardy--Littlewood--Sobolev setting through energy comparisons inspired by Lam and Lu \cite{LL17}.  These energy comparisons and reductions are invalid for $a>0$.  Thus, some new ideas are needed to prove Theorem \ref{MainThm}.
\end{enumerate}
\end{remark}

\subsection{Sketch of the proof}
We factor the fourth-order operator on the cylinder and use the weighted Bochner identities in \cite{DolbeaultEstebanLoss}, the auxiliary functions and continuity arguments of \cite{FazlyWeiXu,MaWuWu2025}, and the constrained second variation as in \cite{FrankLieb2012}.

\medskip
\noindent\textbf{Step 1. Reformulation on the cylinder $\mathbb R\times\mathbb S^{N-1}$.}
For parameters satisfying \eqref{EX}, we set
\begin{equation}\label{eq:cylinder-parameters}
\begin{gathered}
 d=\frac{2+\beta-a}{2}>0,\qquad M=\frac{N+\beta}{d},\qquad
 \\
\rho=d^{-2}\quad\text{and}\quad
 \sigma=\frac{N-4+2a-\beta}{2}=d\frac{M-4}{2}.
\end{gathered}
\end{equation}
By \eqref{eq:euclidean-critical-exponent}, $p=2M/\left(M-4\right)$. As in the first-order case \cite{DolbeaultEstebanLoss}, we use the Emden--Fowler transformation
\begin{equation}\label{eq:phase-common-sigma}
 \tau=d\log r\quad\text{and}\quad w\left(\tau,\theta\right)=r^\sigma u\left(r,\theta\right).
\end{equation}
We have $M>N$ for $\beta<\frac{N}{N-2}a$ and $M=N$ for $\beta=\frac{N}{N-2}a$.  We denote the probability measure on $\mathbb S^{N-1}$ by $\mathrm d\sigma_N$.  Then the cylinder energy is
\begin{equation}\label{eq:cylinder-energy}
 \begin{aligned}
 \mathcal A_{M,\rho}\left(w\right)&=\int_{\mathbb R\times\mathbb S^{N-1}}\!
 \left(\left|w_{\tau\tau}\right|^2+\left(4+2\kappa_M\right)\left|w_\tau\right|^2+\kappa_M^2\left|w\right|^2
 \right.\\
 &\quad\left.{}+2\rho\left|\nabla_\theta w_\tau\right|^2+2\kappa_M\rho\left|\nabla_\theta w\right|^2+\rho^2\left|\Delta_\theta w\right|^2\right)\,\mathrm d\tau\,\mathrm d\sigma_N
 \\
 &\quad\text{with}\quad \kappa_M=\frac{M\left(M-4\right)}4.
 \end{aligned}
\end{equation}
We denote by $\mathcal H_{M,\rho}$ the completion of the smooth compactly supported functions in the norm $\mathcal A_{M,\rho}^{1/2}$. With $\mathfrak Q_{M,\rho}\left(w\right)=\mathcal A_{M,\rho}\left(w\right)/\left\|w\right\|_{L^p\left(\mathbb R\times\mathbb S^{N-1}\right)}^2$, the cylinder problems are
\begin{equation}\label{VP}
 S_M\left(\rho\right)=\inf_{0\ne w\in\mathcal H_{M,\rho}}\mathfrak Q_{M,\rho}\left(w\right)
 \quad\text{and}\quad
 S_M^{\mathrm{rad}}=\inf_{\substack{0\ne w\in\mathcal H_{M,\rho}\\w=w\left(\tau\right)}}\mathfrak Q_{M,\rho}\left(w\right).
\end{equation}
Lemma~\ref{lem:EF-identities} relates the two quotients. Dilations in $\mathbb R^N$ become axial translations on the cylinder, and the Felli--Schneider curve \eqref{eq:intro-FS-plus} becomes
\begin{equation}\label{eq:fs-value}
 \rho_{\mathrm{FS}}\left(M\right)=\frac{M-1}{N-1}.
\end{equation}

\medskip
\noindent\textbf{Step 2. The Felli--Schneider curve in $\mathcal H_{M,\rho}$.}
The radial classification in \cite{BhaktaMusina,DengTianJFA,DengTianSymmetry} gives the centered, $L^p$-normalized radial extremal
{\small\begin{equation}\label{eq:normalized-radial-profile}
\begin{gathered}
V_M\left(\tau\right)=A_M\left(2\cosh\tau\right)^{-\left(M-4\right)/2},\quad
\text{with}\quad A_M>0\quad\text{and}\quad
A_M^p\int_{\mathbb R}\left(2\cosh\tau\right)^{-M}\,\mathrm d\tau=1.
\end{gathered}
\end{equation}}
We denote the eigenvalue of $-\Delta_\theta$ on spherical harmonics of degree $j$ by $\lambda_j=j\left(j+N-2\right)$ for  $j\in\mathbb{N}$.  For $\rho>0$, the corresponding angular exponent is the nonnegative root of the following equation
{\small\begin{equation}\label{eq:phase-physical-angular-degree-identity}
 \gamma_j\left(\rho\right)\left(\gamma_j\left(\rho\right)+M-2\right)=\rho\lambda_j
 \qquad\text{with}\qquad
 \gamma_j\left(\rho\right)=\sqrt{\frac{\left(M-2\right)^2}{4}+\rho\lambda_j}-\frac{M-2}{2}.
\end{equation}}
Thus, the cylinder operator, according to $\mathcal A_{M,\rho}\left(w\right)$, on mode $j$ is given by
\begin{equation}\label{eq:angular-factorization}
 \mathcal P_{M,\rho,j}=\left(-\partial_\tau^2+\left(c_M+\gamma_j\left(\rho\right)\right)^2\right)
 \left(-\partial_\tau^2+\left(c_M+\gamma_j\left(\rho\right)+2\right)^2\right)
\end{equation}
with $c_M=\frac{M-4}{2}$.
As in \cite{WW24,FLW22}, by applying the Jacobi reduction $y=\tanh\tau$, we can obtain a complete system of eigenfunctions in terms of Gegenbauer polynomials, which implies that the eigenvalues of the eigenvalue problem with weight $\operatorname{sech}^4\tau$ are $\Lambda_M\left(n+\gamma_j\right)$ for integers $n\geq0$, with
\begin{equation}\label{eq:phase-spectral-polynomial}
 \Lambda_M\left(x\right)=\prod_{\ell=0}^{3}\left(x+\frac{M-4}{2}+\ell\right).
\end{equation}
Thus, the generalized eigenvalue corresponding to the linearized equation at $V_M$ is $\Lambda_M\left(1\right)$.  As $\rho$ decreases, the first nonradial kernel occurs at $\rho_{\mathrm{FS}}\left(M\right)$ and has dimension $N$. The second variation on the energy-orthogonal complement of the amplitude and translation directions is positive above this threshold. Below it, a variation in the first angular mode decreases the quotient at $V_M$.

\medskip
\noindent\textbf{Step 3. Positivity of minimizers of $S_M\left(\rho\right)$.}
As for the first-order CKN inequality \eqref{eqn0001} in \cite{DolbeaultEstebanLoss}, on the weighted cone with metric $\mathrm ds^2+\left(s^2/\rho\right)g_{\mathbb S^{N-1}}$ and measure $\mathrm d\mu_M=s^{M-1}\mathrm ds\,\mathrm d\sigma_N$ for $s=e^\tau$, the energy becomes
\begin{eqnarray*}
 \mathcal A_{M,\rho}\left(w\right)=\int_{\left(0,\infty\right)\times\mathbb S^{N-1}}\left|\mathcal L_{M,\rho}W\right|^2\,\mathrm d\mu_M
\end{eqnarray*}
with
\begin{equation}\label{eq:phase-anisotropic-operator}
\mathcal L_{M,\rho}=\partial_s^2+\frac{M-1}{s}\partial_s+\frac{\rho}{s^2}\Delta_\theta\quad\text{and}\quad
W\left(s,\theta\right)=s^{-\left(M-4\right)/2}w\left(\log s,\theta\right).
\end{equation}
Thus, on the cylinder, we can rewrite $\mathcal P_{M,\rho}$ as 
\begin{equation}\label{OP}
 \mathcal P_{M,\rho}
 =\left(-\partial_\tau^2-\rho\Delta_\theta+\kappa_M-2\partial_\tau\right)
  \left(-\partial_\tau^2-\rho\Delta_\theta+\kappa_M+2\partial_\tau\right).
\end{equation}
Each second-order operator has a strictly positive inverse kernel, obtained by integrating its heat semigroup, as in \cite{Musina2014}, which implies that the inverse kernel of $\mathcal P_{M,\rho}$ is strictly positive since it is a convolution of these two inverse kernels.  As in \cite{HangYang2016}, we have
\begin{equation}\label{eq:cylinder-dual}
S_M\left(\rho\right)^{-1}=\sup_{g\ne0}\frac{\left\langle g,\mathcal P_{M,\rho}^{-1}g\right\rangle}{\left\|g\right\|^2_{L^{\frac{p}{p-1}}\left(\mathbb R\times\mathbb S^{N-1}\right)}}
\end{equation}
by duality.  Thus, if $w$ changes sign, then $g=\left|w\right|^{p-2}w$ with $g=g_+-g_-$ and $g_{\pm}\not=0$ satisfies
\begin{equation}\label{eq:cylinder-dual-sign}
\left\langle \left|g\right|,\mathcal P_{M,\rho}^{-1}\left|g\right|\right\rangle-\left\langle g,\mathcal P_{M,\rho}^{-1}g\right\rangle
 =4\left\langle g_+,\mathcal P_{M,\rho}^{-1}g_-\right\rangle>0.
\end{equation}
It follows that every real minimizer has one sign. After choosing the sign so that the minimizer is nonnegative, we apply the integral representation once more to obtain strict positivity.

\medskip
\noindent\textbf{Step 4. Classification of positive solutions under a curvature condition.}
The cylinder equation is
\begin{equation}\label{ELCL}
 \mathcal P_{M,\rho}w=\Lambda \left|w\right|^{p-2}w\qquad\text{with}\qquad \Lambda>0.
\end{equation}
On the cone, this becomes
\begin{equation}\label{ELCO}
 \mathcal L_{M,\rho}^2W=\Lambda \left|W\right|^{p-2}W.
\end{equation}
In particular, \eqref{EL} gives $\Lambda=d^{-4}$. For a positive solution $W$,
we follow the pressure formulation of \cite{DolbeaultEstebanLoss} and set
\begin{equation}\label{eq:pressure-quantities}
\begin{aligned}
 &P=W^{-2/\left(M-4\right)},\qquad
 R=P\mathcal L_{M,\rho}P-\frac M2\Gamma\left(P\right)\quad\text{and}\quad G=R+\Gamma\left(P\right)\\
 &\text{with}\quad
 \Gamma\left(f,g\right)=f_sg_s+\frac{\rho}{s^2}\nabla_\theta f\cdot\nabla_\theta g
 \quad\text{and}\quad \Gamma\left(f\right)=\Gamma\left(f,f\right).
\end{aligned}
\end{equation}
With $Z=-\mathcal L_{M,\rho}W>0$, one has $Z=\left(M-4\right)P^{-M/2}G/2$. The pressure and curvature equations read
\begin{empheq}[left=\empheqlbrace]{align}
 &-\mathcal L_{M,\rho}\left(P^{-M/2}G\right)
 =\frac{2\Lambda}{M-4}P^{-\left(M+4\right)/2},\label{P}\\
 &\mathcal L_{M,\rho}R-\frac{M-2}{P}\Gamma\left(P,R\right)
 =-2\mathfrak b\left[P\right]+\frac{M^2-4}{2MP^2}\left(R^2-r_*^2\right),\label{R}
\end{empheq}
with the Bochner density and the constant $r_*$ given by
\begin{empheq}[left=\empheqlbrace]{align}
 &\mathfrak b\left[P\right]=\frac12\mathcal L_{M,\rho}\Gamma\left(P\right)
 -\Gamma\left(P,\mathcal L_{M,\rho}P\right)-\frac1M\left(\mathcal L_{M,\rho}P\right)^2,
 \label{eq:phase-bochner-density}\\
 &r_*=\left(\frac{4M\Lambda}{\left(M-4\right)\left(M-2\right)\left(M+2\right)}\right)^{1/2}>0.
 \label{eq:phase-kappa-rstar}
\end{empheq}
The tangential eigenvalue of the $M$-Bakry--\'Emery Ricci tensor is
\[
\left[\rho\left(N-2\right)-\left(M-2\right)\right]/s^2.
\]
Under the curvature condition
\begin{equation}\label{eq:phase-cd-hypothesis}
 \rho\geq\frac{M-2}{N-2},
\end{equation}
we apply the auxiliary-function and continuity arguments in \cite{FazlyWeiXu,MaWuWu2025} to
{\small\begin{equation}\label{eq:auxiliary-curvature-function}
 H_\eta=-\frac ZW+\eta\Gamma\left(\log W\right)+A_\eta W^{M/\kappa_M}\quad\text{with}\quad
 A_\eta=\left(\frac{\Lambda}{1+M/\kappa_M-2\eta/M}\right)^{1/2}.
\end{equation}}
For $M>N$, or for $M=N$ with $\rho>1$, the weighted Bochner identity and estimates at both ends of the cone give
\begin{eqnarray*}
H_\eta\leq0\quad\text{for}\quad 0\leq\eta\leq\frac{M}{2\kappa_M},
\end{eqnarray*}
which at $\eta=M/\left(2\kappa_M\right)$ yields $R\geq\frac{M}{2\kappa_M}A_{M/\left(2\kappa_M\right)}=r_*$. By testing \eqref{P} with $P^{1-M/2}$ and integrating the defining relation for $R$, we obtain
\begin{equation}\label{eq:phase-scalar-centered-identity}
 \int_{\left(0,\infty\right)\times\mathbb S^{N-1}}
 \left(G+\frac{M+2}{M}r_*\right)\left(R-r_*\right)P^{-M-1}\,\mathrm d\mu_M=0.
\end{equation}
Thus, we must have $R=r_*$. By testing \eqref{R} with $P^{1-M}$, we find that the weighted Bochner integral vanishes.  Radiality in the open branch $M>N$ then follows from its equality conditions, and the radial classification in \cite{BhaktaMusina,DengTianJFA,DengTianSymmetry} determines the solution.  On the attainable outer edge $M=N$, positivity of the tangential Ricci curvature gives radiality when $\rho>1$. The remaining case $\rho=1$ is the unweighted Euclidean equation, for which one must also allow translations.

\medskip
\noindent\textbf{Step 5. Classification of minimizers up to the Felli--Schneider curve.}
To prove radiality up to $\rho_{\mathrm{FS}}\left(M\right)$, we use additional properties of minimizers. In the Jacobi variable introduced in Step 2, we define the compact representative $F$ by $w\left(\tau,\theta\right)=\left(1-y^2\right)^{\left(M-4\right)/4}F\left(y,\theta\right)$. After normalization, the compact measure $\mathrm d\nu_{N,M}$ is proportional to $\left(1-y^2\right)^{\left(M-2\right)/2}\mathrm dy\,\mathrm d\sigma_N$. For every $\rho>0$, the fourth-order operator is
\begin{equation}\label{eq:phase-physical-compact-Paneitz}
 \mathcal P_{M,\rho}^{\mathrm{Jac}} =\left(\mathcal L_{M,\rho}^{\mathrm{Jac}}+\frac{M\left(M-2\right)}4\right)
    \left(\mathcal L_{M,\rho}^{\mathrm{Jac}}+\frac{\left(M+2\right)\left(M-4\right)}4\right)
\end{equation}
with the Jacobi operator
\begin{equation}\label{eq:phase-physical-suspension-generator}
 \mathcal L_{M,\rho}^{\mathrm{Jac}}
  =-\left(1-y^2\right)\partial_y^2+My\partial_y-\frac{\rho}{1-y^2}\Delta_\theta.
\end{equation}
Inspired by the angular symmetry results in \cite{LW04,BouchezWillem2009}, we compare a positive minimizer at $\rho_{\mathrm{FS}}\left(M\right)$ with its polarization across each angular hyperplane. 
The key observation is that a single radial Jacobi bridge can be used to compare the fourth-order Green kernel at two different angular separations.

On a spherical harmonic with eigenvalue $\lambda_j$ for $-\Delta_\theta$, the Jacobi operator $\mathcal L_{M,\rho_{\mathrm{FS}}\left(M\right)}^{\mathrm{Jac}}$ in \eqref{eq:phase-physical-suspension-generator} reduces to
\[
 \mathcal L_y+\frac{\rho_{\mathrm{FS}}\left(M\right)\lambda_j}{1-y^2}
 \qquad\text{with}\qquad
 \mathcal L_y=-\left(1-y^2\right)\partial_y^2+My\partial_y.
\]
Thus, all spherical harmonic modes have the same second-order differential part, and only the zeroth-order potential depends on \(j\), which states that every mode has the same radial diffusion in the viewpoint of probability, with generator $-\mathcal L_y$ and heat kernel $h_t^y$.  Thus, 
a conditioning diffusion from $y$ to $\eta$ in time $t$ gives a Jacobi bridge $Y$ with expectation $\mathbf E_{y,\eta}^{\,t}$, as in \cite[Proposition~1, (2.8)]{FitzsimmonsPitmanYor}, which, together with the Feynman--Kac formula \cite[(33)]{FitzsimmonsPitman1999}, gives the heat kernel of the $j$th mode as
\[
 \left[\exp\!\left(-t\left(\mathcal L_y+
     \frac{\rho_{\mathrm{FS}}\left(M\right)\lambda_j}{1-y^2}\right)\right)\right]\!\left(y,\eta\right)
 =h_t^y\left(y,\eta\right)\,\mathbf E_{y,\eta}^{\,t}\!\left[e^{-\lambda_j A_t}\right]
\]
with the same time $A_t=\rho_{\mathrm{FS}}\left(M\right)\int_0^t\frac{\mathrm ds}{1-Y_s^2}$
on every mode.  Hence, the spherical heat kernel $q_{A_t}$ at time $t$ is just a summation of the factors $e^{-\lambda_j A_t}$ on every mode, which gives the full heat kernel of $\mathcal L_{M,\rho_{\mathrm{FS}}\left(M\right)}^{\mathrm{Jac}}$ as follows
\[
 h_t\left(y,\eta,u\right)
 =h_t^y\left(y,\eta\right)\,\mathbf E_{y,\eta}^{\,t}\!\left[q_{A_t}\left(u\right)\right]
\]
with $u=\theta\cdot\varphi$.
{\bf We remark that the above observation is made by the AI models inspired by Ba{\~n}uelos and Smits \cite[(2.20)]{BS97}}, who, with a Bessel bridge determining the time of the heat flow on its spherical cross-section, obtained an analogous formula for the Dirichlet heat kernel of a cone.

Now, for fixed $y,\eta$ and $t>0$, the bridge law and the time $A_t$ is invariance under the changing on $u$, which keeps pathes unchanged. Thus, expectations of the spherical heat kernel is strictly increasing in the angular inner product at every positive time, since $q_{A_t}\left(u\right)$ is strictly increasing along each path and $A_t$ is strictly positive.  Since by \eqref{eq:phase-physical-compact-Paneitz}, the fourth-order Green kernel $\mathcal G_{N,M}$ is given by
\[
 \mathcal G_{N,M}\left(y,\eta,u\right)
 =\int_0^\infty
   \frac{e^{-c_2t}-e^{-c_1t}}{c_1-c_2}\,
   h_t\left(y,\eta,u\right)\,\mathrm dt\qquad\text{with}\qquad c_1-c_2=2,
\]
it is strictly increasing in $\theta\cdot\varphi$ for every pair of interior radial coordinates $y$ and $\eta$.  Consequently, any nonradial minimizer would have the form $F\left(y,z\right)$ with $z=\theta_N$ and would be strictly increasing in $z$ for each $y$ after a rotation by the equality in the dual polarization inequality for the same reflection order. 

With this additional property in hands, we construct conformal derivatives $D_N^-$ and $D_N^+$, with $D_N^-F$ tangent to the $L^p$ constraint and compute their commutator with $\mathcal P_{M,\rho_{\mathrm{FS}}\left(M\right)}^{\mathrm{Jac}}$ at $\rho=\rho_{FS}(M)$.  With $E_N$ the angular defect of the intertwining relation, the identity is
\begin{equation}\label{eq:phase-full-factorized-commutator}
\begin{aligned}
 \mathcal P_{M,\rho_{\mathrm{FS}}\left(M\right)}^{\mathrm{Jac}}D_N^--D_N^+\mathcal P_{M,\rho_{\mathrm{FS}}\left(M\right)}^{\mathrm{Jac}}
 &=\left(\mathcal L_{M,\rho_{\mathrm{FS}}\left(M\right)}^{\mathrm{Jac}}+\frac{\left(M+2\right)\left(M-4\right)}4\right)E_N\\
 &\quad{}+E_N\left(\mathcal L_{M,\rho_{\mathrm{FS}}\left(M\right)}^{\mathrm{Jac}}+\frac{\left(M+2\right)\left(M-4\right)}4\right).
\end{aligned}
\end{equation}
For a solution $F$ at $\rho_{\mathrm{FS}}\left(M\right)$, we denote
\begin{equation}\label{eq:jacobi-auxiliary-K}
 K=\left(\mathcal L_{M,\rho_{\mathrm{FS}}\left(M\right)}^{\mathrm{Jac}}+\frac{\left(M+2\right)\left(M-4\right)}4\right)F.
\end{equation}
We apply the commutator to $F$ and pair the result with $F$. Using the Euler--Lagrange equation and the tangency of $D_N^-F$, we obtain
\begin{equation}\label{EQ}
 0=\int_{\left(-1,1\right)\times\mathbb S^{N-1}} \left(1-y^2\right)^{-3/2}z\left(1-z^2\right)F_zK_z\,\mathrm d\nu_{N,M}.
\end{equation}
The factor $\rho_{\mathrm{FS}}\left(M\right)-1$ divided out in this identity is strictly positive for $M>N$. To determine the sign of the integral, we separate $\mathcal P_{M,\rho_{\mathrm{FS}}\left(M\right)}^{\mathrm{Jac}} F=\Lambda F^{p-1}$, with the multiplier $\Lambda$ for the chosen compact normalization, by spherical harmonics of degree $k$ on $\mathbb S^{N-2}$ under the change of variable
$\theta=\left(\sqrt{1-z^2}\,\xi,z\right)$.  We write $\mathcal P_{M,\rho_{\mathrm{FS}}\left(M\right),k}^{\mathrm{Jac}}$ for the operator induced in degree $k$.  Differentiating the angular implies
\begin{empheq}[left=\empheqlbrace]{align}
 &\mathcal P_{M,\rho_{\mathrm{FS}}\left(M\right),1}^{\mathrm{Jac}}F_z
    =\Lambda\left(p-1\right)F^{p-2}F_z,\label{eq:phase-endpoint-domain-first-equation}\\
 &\left(\mathcal P_{M,\rho_{\mathrm{FS}}\left(M\right),2}^{\mathrm{Jac}}-\Lambda\left(p-1\right)F^{p-2}\right)F_{zz}
    =\Lambda\left(p-1\right)\left(p-2\right)F^{p-3}F_z^2,\label{eq:phase-endpoint-domain-second-equation}
\end{empheq}
where $\mathcal P_{M,\rho_{\mathrm{FS}}\left(M\right),k}^{\mathrm{Jac}}$ are self-adjoint physical Paneitz operator on $L^2(\mu_{N,M})$ for mode $k$.
Since $F_z$ is nonzero for a nonradial minimizer, polarization and positivity of the inverse kernel of $\mathcal P_{M,\rho_{\mathrm{FS}}\left(M\right),1}^{\mathrm{Jac}}$ implies $F_z>0$.  As in \cite{FrankLieb2012}, the constrained second variation is nonnegative on the degree-two subspace. Thus, the strict positivity of $\Lambda\left(p-1\right)\left(p-2\right)F^{p-3}F_z^2$ in the second equation excludes a zero eigenvalue at the bottom of the degree-two subspace, which, together with  positivity of the shifted inverse, implies $F_{zz}>0$. Similarly, the two second-order factors also implies $K_z>0$ and $K_{zz}>0$.  Oddness of $z\left(1-z^2\right)$ then generates a strictly positive integral in \eqref{EQ}.  This contradiction classify minimizers and proves $S_M\left(\rho_{\mathrm{FS}}\left(M\right)\right)=S_M^{rad}\left(\rho_{\mathrm{FS}}\left(M\right)\right)$ at the Felli–Schneider curve $\rho_{\mathrm{FS}}\left(M\right)$.  Above the FS curve, the positive angular terms in $\mathcal A_{M,\rho}$ strictly increase $S_M\left(\rho\right)$ as $\rho$ increasing if minimizers are nonradial, which contradicts $S_M\left(\rho\right)=S_M^{rad}\left(\rho\right)$ for $\rho\geq\rho_{\mathrm{FS}}\left(M\right)$.

\medskip
\noindent
\textbf{Step 6. Axial reflection and the Kelvin radius of positive solutions.}
Since the heat representation of \eqref{OP} gives an inverse kernel strictly decreasing in the absolute axial separation, the moving-plane method in the integral form could start at infinity with a small $L^p$ mass and stops at a single reflection plane $\tau=\tau_0$ for the entire cylinder. Thus, the axial profile strictly increases before that plane and strictly decreases afterwards for each $\theta$. Under the Emden--Fowler transformation, its center becomes the common radius $R=\exp\left(\tau_0/d\right)$, and reflection in $\tau_0$ becomes the weighted Kelvin inversion in Theorem~\ref{MainThm}(ii).

\subsection{Applications}
As in the first-order case \cite{FrankPeteranderl2024,WeiWuStability2022,WW24}, the classification of minimizers could be used to establish a Bianchi--Egnell stability of \eqref{eqn0003}. By the Emden--Fowler transformation, it suffices to consider \eqref{VP}. For $M>N$ and $\rho\geq\rho_{\mathrm{FS}}\left(M\right)$, we define
{\small\begin{equation}\label{eq:distance-to-extremals}
 d_\rho\left(w\right)=\operatorname{dist}_{\mathcal H_{M,\rho}}\left(w,\mathcal M\right)
 \qquad\text{with}\qquad
 \mathcal M=\left\{cV_M\left(\cdot-\tau_0\right)\mid c\in\mathbb R\text{ and }\tau_0\in\mathbb R\right\}.
\end{equation}}
\begin{corollary}\label{cor:intro-global-quadratic}
Let $M>N\geq5$. For every $\rho\geq\rho_{\mathrm{FS}}\left(M\right)$, there exists
$c_{N,M,\rho}>0$ such that every real $w\in\mathcal H_{M,\rho}\setminus\left\{0\right\}$ satisfies
\[
 \mathcal A_{M,\rho}\left(w\right)-S_M^{\mathrm{rad}}\left\|w\right\|_{L^p\left(\mathbb R\times\mathbb S^{N-1}\right)}^2
 \geq c_{N,M,\rho}\left\{\aligned
 &\,d_\rho\left(w\right)^2,\quad \rho>\rho_{\mathrm{FS}}\left(M\right),\\
 &\frac{d_{\rho}\left(w\right)^4}{\mathcal A_{M,\rho}\left(w\right)},\quad \rho=\rho_{\mathrm{FS}}\left(M\right).
\endaligned\right.
\]
Moreover, the distance exponent is optimal in each case.
\end{corollary}

As the first-order CKN inequality \eqref{eqn0001} in \cite{FrankPeteranderl2024,WeiWuStability2022,WW24}, the degeneracy of minimizers occurs on the mode $1$ at the Felli--Schneider curve.  Thus, the same reflection eliminates the cubic term in each of these directions, and the quartic coefficient must still be minimized over variations in the orthogonal complement and strictly positive for $M>N$.  This is the reason that Corollary~\ref{cor:intro-global-quadratic} gives the same powers of the distance as the first-order estimates.

\subsection{Structure of the paper}
Sections~\ref{sec:cylinder} and~\ref{sec:FS-model} give the
Emden--Fowler transformation and the spectrum of the linearized equation.
Section~\ref{sec:step3} proves the
positivity of minimizers. Section~\ref{sec:step4} classifies positive
finite-energy solutions under the curvature condition.
Section~\ref{sec:effective-dimension-continuation} proves the classification
of minimizers up to the Felli--Schneider curve.
Section~\ref{sec:step6} establishes the common Kelvin radius and completes
the proof of Theorem~\ref{MainThm}. In Section~\ref{sec:corollaries}, we
deduce the quadratic and quartic stability estimates.
Appendix~\ref{sec:pressure-auxiliary} proves the end estimates and the
integration by parts used in Sections~\ref{sec:step4} and~\ref{sec:effective-dimension-continuation}. Appendix~\ref{sec:angular-kernel-construction}
constructs the angular kernels used in Section \ref{sec:effective-dimension-continuation}.
Appendix~\ref{sec:rigidity of positive solutions} extends the classification
of positive solutions beyond the curvature threshold at each fixed $a>0$.

\section{The Emden--Fowler transformation}
\label{sec:cylinder}

Throughout this section we assume \eqref{EX}. By the choice of $d$, $M$ and $\sigma$ in \eqref{eq:cylinder-parameters}, we have $M-N=\frac{Na-\left(N-2\right)\beta}{2+\beta-a}\geq0$ and $\sigma p=N+\beta$.
Thus, $M=N$ if and only if $\beta=Na/\left(N-2\right)$. We denote by $\Delta_\theta$ the Laplace--Beltrami operator on $\mathbb S^{N-1}$, with the convention that $-\Delta_\theta$ is nonnegative.

\begin{lemma}\label{lem:EF-identities}
For $r=\left|x\right|>0$, the change of variables \eqref{eq:phase-common-sigma} gives
\begin{equation}\label{eq:phase-common-T}
 \operatorname{div}\left(\left|x\right|^a\nabla u\right)
 =d^2 r^{a-\sigma-2}\left(\partial_\tau^2+2\partial_\tau+\rho\Delta_\theta-\kappa_M\right)w.
\end{equation}
Here $\kappa_M$ is the constant in \eqref{eq:cylinder-energy}.
The change of variables identifies $D_{a,\beta}\left(\mathbb R^N\right)$
and $\mathcal H_{M,\rho}$, with
\begin{empheq}[left=\empheqlbrace]{align}
 &\int_{\mathbb R^N}\left|x\right|^{-\beta}\left|\operatorname{div}\left(\left|x\right|^a\nabla u\right)\right|^2\,\mathrm dx
 =\left|\mathbb S^{N-1}\right|d^3\mathcal A_{M,\rho}\left(w\right),\label{eq:general-EF-energy}\\
 &\int_{\mathbb R^N}\left|x\right|^\beta\left|u\right|^p\,\mathrm dx
 =\left|\mathbb S^{N-1}\right|d^{-1}\int_{\mathbb R\times\mathbb S^{N-1}}\left|w\right|^p\,\mathrm d\tau\,\mathrm d\sigma_N,\label{eq:general-EF-mass}\\
 &\mathcal Q_{a,\beta}\left(u\right)
 =\left|\mathbb S^{N-1}\right|^{4/M}d^{4-4/M}\mathfrak Q_{M,\rho}\left(w\right).
 \label{eq:general-EF-quotient}
\end{empheq}
In particular, the multiplier in \eqref{ELCL} corresponding to
\eqref{EL} is $\Lambda=d^{-4}$ and the dilation
$u\left(x\right)\mapsto h^\sigma u\left(hx\right)$ corresponds to the translation
$w\left(\tau,\theta\right)\mapsto w\left(\tau+d\log h,\theta\right)$.
\end{lemma}

\begin{proof}
Writing $x=r\theta$ with $r=\left|x\right|$, we have
\[
 \operatorname{div}\left(\left|x\right|^a\nabla u\right)
 =r^a\left(u_{rr}+\frac{N+a-1}{r}u_r+r^{-2}\Delta_\theta u\right).
\]
Since $r\partial_r u=r^{-\sigma}\left(dw_\tau-\sigma w\right)$ for $u=r^{-\sigma}w\left(d\log r,\theta\right)$, we use
\[
 N+a-2-2\sigma=2d\qquad\text{and}\qquad
 \sigma\left(N+a-2-\sigma\right)=d^2\kappa_M
\]
to obtain \eqref{eq:phase-common-T}. We claim that the same measure $\mathrm dr/r=\mathrm d\tau/d$ occurs in both integrals. Indeed, the powers of $r$ in the two integrands, including the Jacobian, are given by $N-1-\beta+2a-2\sigma-4=-1$ and $N-1+\beta-\sigma p=-1$.
Hence, we obtain \eqref{eq:general-EF-mass}. To prove the energy identity, we first take $w\in C_0^\infty\left(\mathbb R\times\mathbb S^{N-1}\right)$. Integrating by parts on $\mathbb S^{N-1}$, we have
\[
\begin{aligned}
 &\int_{\mathbb R\times\mathbb S^{N-1}}
  2w_\tau\left(w_{\tau\tau}+\rho\Delta_\theta w-\kappa_Mw\right)
 \,\mathrm d\tau\,\mathrm d\sigma_N
\\
 &=\int_{\mathbb R}\frac{\mathrm d}{\mathrm d\tau}
 \int_{\mathbb S^{N-1}}\left(\left|w_\tau\right|^2-\rho\left|\nabla_\theta w\right|^2-\kappa_M w^2\right)
 \,\mathrm d\sigma_N\,\mathrm d\tau\\
 &=0.
\end{aligned}
\]
The mixed term involving $w_{\tau\tau}$ and $\Delta_\theta w$ contributes to the energy. In fact, by integration by parts first in $\tau$ and then in $\theta$, we have
\[
 \int_{\mathbb R\times\mathbb S^{N-1}}w_{\tau\tau}\Delta_\theta w\,\mathrm d\tau\,\mathrm d\sigma_N
 =\int_{\mathbb R\times\mathbb S^{N-1}}\left|\nabla_\theta w_\tau\right|^2\,\mathrm d\tau\,\mathrm d\sigma_N.
\]
Thus, expanding the square of $w_{\tau\tau}+2w_\tau+\rho\Delta_\theta w-\kappa_Mw$, we obtain exactly the terms in \eqref{eq:cylinder-energy}. Since the factor $d^2$ in the operator is squared and $\mathrm dr/r=\mathrm d\tau/d$, we obtain \eqref{eq:general-EF-energy}. It follows from $1-2/p=4/M$ that
\[
 \frac{\left|\mathbb S^{N-1}\right|d^3}
 {\left(\left|\mathbb S^{N-1}\right|d^{-1}\right)^{2/p}}
 =\left|\mathbb S^{N-1}\right|^{4/M}d^{4-4/M},
\]
which proves \eqref{eq:general-EF-quotient}. By density, the same identities hold on $D_{a,\beta}\left(\mathbb R^N\right)$ and $\mathcal H_{M,\rho}$.

Applying the bilinear form of the energy identity to the left-hand side of \eqref{EL} and the change of variables to its right-hand side, we obtain
$\mathcal P_{M,\rho}w=d^{-4}\left|w\right|^{p-2}w$, where $\mathcal P_{M,\rho}$ is the operator associated with $\mathcal A_{M,\rho}$. Finally, the assertion on dilations follows from \eqref{eq:phase-common-sigma} and $d\log\left(hr\right)=d\log r+d\log h$.
\end{proof}

By \eqref{eq:phase-common-T}, the cylinder energy is given by
\[
\mathcal A_{M,\rho}\left(w\right)=\left\|\left(\partial_\tau^2+2\partial_\tau+\rho\Delta_\theta-\kappa_M\right)w\right\|_{L^2\left(\mathbb R\times\mathbb S^{N-1}\right)}^2.
\]
On the $j$th spherical harmonic mode, the Fourier multiplier of the operator inside the norm is $-\xi^2+2\mathrm i\xi-\rho\lambda_j-\kappa_M$. Thus, taking its squared modulus, we have
\begin{eqnarray}\label{SYMB}
\left(\xi^2+\rho\lambda_j+\kappa_M\right)^2+4\xi^2
 \asymp \left(1+\xi^2+\lambda_j\right)^2,
\end{eqnarray}
where $\lambda_j$ is as in \eqref{eq:phase-physical-angular-degree-identity}. The constants in this estimate are uniform for $\left(M,\rho\right)$ in any compact subset of $\left\{M>4,\ \rho>0\right\}$. By Plancherel's identity and the Sobolev embedding on the cylinder, we obtain
\[
 \mathcal A_{M,\rho}\left(w\right)\asymp \left\|w\right\|_{H^2\left(\mathbb R\times\mathbb S^{N-1}\right)}^2
 \qquad\text{and}\qquad
 \mathcal A_{M,\rho}\left(w\right)\gtrsim\left\|w\right\|_{L^p\left(\mathbb R\times\mathbb S^{N-1}\right)}^2
\]
since $p=2M/\left(M-4\right)\leq 2N/\left(N-4\right)$ for all $M\geq N$.

\begin{lemma}\label{lem:radial-profile}
Let $M>4$ and $p=2M/\left(M-4\right)$.
The radial infimum $S_M^{\mathrm{rad}}$ in \eqref{VP} is attained,
and its real minimizers are precisely the translates and nonzero scalar
multiples of the normalized profile $V_M$ in \eqref{eq:normalized-radial-profile}.
For each $\Lambda>0$, the positive radial finite-energy solutions of \eqref{ELCL} are exactly
\[
 \left(S_M^{\mathrm{rad}}/\Lambda\right)^{1/\left(p-2\right)}
 V_M\left(\cdot-\tau_0\right)\qquad\text{with}\qquad \tau_0\in\mathbb R.
\]
Moreover, the optimal constant in the radial class is given by
\begin{equation}\label{eq:universal-radial-constant}
 S_M^{\mathrm{rad}}
 =\frac{\left(M-4\right)\left(M-2\right)M\left(M+2\right)}{16}
 \left(\int_{\mathbb R}\left(\cosh\tau\right)^{-M}\,\mathrm d\tau\right)^{4/M}.
\end{equation}
\end{lemma}

\begin{proof}
Since $\gamma_0\left(\rho\right)=0$, the restriction of \eqref{eq:angular-factorization} to radial functions is given by
\[
 \mathcal P_{M,\rho,0}=\left(-\partial_\tau^2+c_M^2\right)
       \left(-\partial_\tau^2+\left(c_M+2\right)^2\right)
 \quad\text{on }L^2\left(\mathbb R\right).
\]
We first prove that $S_M^{\mathrm{rad}}$ is attained. For this purpose, we take a minimizing sequence $\left(v_n\right)$ with $\left\|v_n\right\|_{L^p\left(\mathbb R\right)}=1$. Since the above quadratic form defines an equivalent norm on $H^2\left(\mathbb R\right)$, we have $\sup_n\left\|v_n\right\|_{H^2\left(\mathbb R\right)}<\infty$ and $1\leq\left\|v_n\right\|_\infty^{p-2}\left\|v_n\right\|_2^2$.
In particular, $\inf_n\left\|v_n\right\|_\infty>0$. By the translation invariance of the quotient, we may assume that $\left|v_n\left(0\right)\right|\geq\left\|v_n\right\|_\infty/2$. Up to a subsequence, $v_n$ converges to some $v$ weakly in $H^2\left(\mathbb R\right)$ and uniformly on compact intervals, which implies $v\left(0\right)\ne0$. Setting $m=\left\|v\right\|_{L^p\left(\mathbb R\right)}^p$, we have $\mathcal A_{M,\rho}\left(v_n\right)
=\mathcal A_{M,\rho}\left(v\right)+\mathcal A_{M,\rho}\left(v_n-v\right)+o\left(1\right)$ and $\left\|v_n-v\right\|_{L^p\left(\mathbb R\right)}^p=1-m+o\left(1\right)$ 
by the weak convergence and the Brezis--Lieb lemma~\cite{BrezisLieb1983}, respectively. Applying the radial inequality to $v$ and $v_n-v$ separately, we obtain
\[
 S_M^{\mathrm{rad}}\geq S_M^{\mathrm{rad}}
 \left(m^{2/p}+\left(1-m\right)^{2/p}\right).
\]
Since $0<m\leq1$ and $2/p<1$, we must have $m=1$. Hence, by weak lower semicontinuity, $v$ is a minimizer.

We next prove that every real radial minimizer has one sign. By duality we have
\[
 \left(S_M^{\mathrm{rad}}\right)^{-1}
 =\sup_{0\ne g\in L^{p/\left(p-1\right)}\left(\mathbb R\right)}
 \frac{\left\langle g,\mathcal P_{M,\rho,0}^{-1}g\right\rangle}{\left\|g\right\|_{L^{p/\left(p-1\right)}\left(\mathbb R\right)}^2},
\]
where $\left\langle\cdot,\cdot\right\rangle$ denotes the duality pairing with $L^p\left(\mathbb R\right)$. For any minimizer $v$ with $\left\|v\right\|_{L^p\left(\mathbb R\right)}=1$, we set $g=\left|v\right|^{p-2}v$. By the Euler--Lagrange equation,
$v=S_M^{\mathrm{rad}}\mathcal P_{M,\rho,0}^{-1}g$, which, together with $\left\langle g,v\right\rangle=\left\|g\right\|_{L^{p/\left(p-1\right)}}=1$, implies that $g$ attains the above supremum.
The inverse kernel of $\mathcal P_{M,\rho,0}$ is strictly positive since it is the convolution of the two strictly positive inverse kernels of the second-order factors. Thus, if $g$ changes sign, we have
\[
 \left\langle \left|g\right|,\mathcal P_{M,\rho,0}^{-1}\left|g\right|\right\rangle
 -\left\langle g,\mathcal P_{M,\rho,0}^{-1}g\right\rangle
 =4\left\langle g_+,\mathcal P_{M,\rho,0}^{-1}g_-\right\rangle>0,
\]
a contradiction since $\left|g\right|$ and $g$ have the same norm. After changing the sign if necessary, we obtain $v>0$ from the integral equation for $v$.

It remains to identify the positive solutions. By the one-dimensional Sobolev embedding, every finite-energy solution tends to zero as $\left|\tau\right|\to\infty$. Moreover,
\[
 \left(c_M^2+\left(c_M+2\right)^2\right)^2-4c_M^2\left(c_M+2\right)^2=16\left(c_M+1\right)^2>0,
\]
which is the condition on the coefficients in \cite[Lemma~9]{FrankKoenigCritical2019}. Thus, after fixing the multiplier by a scalar multiplication, the positive homoclinic solution is unique up to translations. To see that $V_M$ gives such a solution, we use
\[
 \left(-\partial_\tau^2+b^2\right)\left(2\cosh\tau\right)^{-b}
 =4b\left(b+1\right)\left(2\cosh\tau\right)^{-b-2}
\]
successively for $b=c_M$ and $b=c_M+2$. Since $c_M+4=c_M\left(p-1\right)$, we have
\[
 \mathcal P_{M,\rho,0}V_M
 =16\Lambda_M\left(0\right)A_M^{2-p}V_M^{p-1}
 \quad\text{with}\quad
 A_M^{2-p}=\frac1{16}
 \left(\int_{\mathbb R}\left(\cosh\tau\right)^{-M}\,\mathrm d\tau\right)^{4/M}
\]
by \eqref{eq:normalized-radial-profile}. The uniqueness just proved and the normalization of $V_M$ imply that every normalized positive minimizer is a translate of $V_M$. Testing the last equation with $V_M$, we obtain
$S_M^{\mathrm{rad}}=16\Lambda_M\left(0\right)A_M^{2-p}$, which gives \eqref{eq:universal-radial-constant}. For an arbitrary $\Lambda>0$, $tV_M$ solves the equation with multiplier $\Lambda$ if and only if $t^{p-2}=S_M^{\mathrm{rad}}/\Lambda$ for $t>0$.
\end{proof}

\begin{remark}
For the original problem, we have $\Lambda=d^{-4}$. In order to return to the original variables, we take $\lambda=e^{2\tau_0}$ and use
\[
 r^{-\sigma}\left(2\cosh\left(d\log r-\tau_0\right)\right)^{-\left(M-4\right)/2}
 =\lambda^{\left(M-4\right)/4}\left(\lambda+r^{2d}\right)^{-\left(M-4\right)/2}
\]
to obtain \eqref{PS}. Here the amplitude is fixed by the unit multiplier in \eqref{EL}, whereas in the definition of $V_M$ we have imposed the $L^p$ normalization.
\end{remark}

\section{The Felli--Schneider curve}
\label{sec:FS-model}

\subsection{The curve in the cylinder}
We denote by $\left\{Y_{j,m}\right\}$ a real orthonormal basis of spherical harmonics in $L^2\left(\mathbb S^{N-1},\mathrm d\sigma_N\right)$, with $j$ denoting the degree. Thus,
\begin{equation}\label{eq:spherical-harmonic-basis}
 -\Delta_\theta Y_{j,m}=\lambda_jY_{j,m}.
\end{equation}
We recall that $\lambda_j$ and $\gamma_j\left(\rho\right)$ are related by \eqref{eq:phase-physical-angular-degree-identity}. Linearizing $\mathcal P_{M,\rho}v=S_M^{\mathrm{rad}}\left|v\right|^{p-2}v$ at $V_M$, we obtain the following equation for the kernel
\begin{equation}\label{LEQU}
 \mathcal P_{M,\rho}\phi=\left(p-1\right)S_M^{\mathrm{rad}}V_M^{p-2}\phi
 =\Lambda_M\left(1\right)\operatorname{sech}^4\tau\,\phi
\end{equation}
with $\Lambda_M$ as in \eqref{eq:phase-spectral-polynomial}. Indeed,
$\left(p-1\right)\Lambda_M\left(0\right)=\Lambda_M\left(1\right)$.

For a fixed $j$, we write $\gamma_j=\gamma_j\left(\rho\right)$ and $b=c_M+\gamma_j$ in the next two lemmas.

\begin{lemma}\label{lem:effective-factorization}
On the spherical harmonic $Y_{j,m}$, the operator $\mathcal P_{M,\rho}$
acts on the axial variable by the factorization \eqref{eq:angular-factorization}.
The form and operator domains in this mode are $H^2\left(\mathbb R\right)$ and $H^4\left(\mathbb R\right)$, respectively. The inverse acts by convolution with a strictly positive kernel. After subtraction of the multiplication operator
$\Lambda_M\left(1\right)\operatorname{sech}^4\tau$, the essential spectrum is
$\left[\left(\kappa_M+\rho\lambda_j\right)^2,\infty\right)$.
\end{lemma}

\begin{proof}
By \eqref{eq:phase-physical-angular-degree-identity}, $b\left(b+2\right)=\kappa_M+\rho\lambda_j$.
Thus, the symbol in \eqref{SYMB} factors as
\[
 \left(\xi^2+\rho\lambda_j+\kappa_M\right)^2+4\xi^2
 =\left(\xi^2+b^2\right)\left(\xi^2+\left(b+2\right)^2\right),
\]
which proves \eqref{eq:angular-factorization}. Since this product is comparable to $\left(1+\xi^2\right)^2$ for fixed $j$, we obtain $H^2\left(\mathbb R\right)$ and $H^4\left(\mathbb R\right)$ as the form and operator domains, respectively. The kernels of $\left(-\partial_\tau^2+b^2\right)^{-1}$ and $\left(-\partial_\tau^2+\left(b+2\right)^2\right)^{-1}$ are given by
\[
 \frac{e^{-b\left|\tau\right|}}{2b}\qquad\text{and}\qquad
 \frac{e^{-\left(b+2\right)\left|\tau\right|}}{2\left(b+2\right)},
\]
respectively. Their convolution is the kernel of $\mathcal P_{M,\rho,j}^{-1}$ and is strictly positive. Moreover, the range of the Fourier symbol is $\left[\left(\kappa_M+\rho\lambda_j\right)^2,\infty\right)$. By the compact embedding on bounded intervals and the decay of $\operatorname{sech}^4\tau$ at both ends, multiplication by $\operatorname{sech}^4\tau$ is compact from $H^4\left(\mathbb R\right)$ to $L^2\left(\mathbb R\right)$. Thus, Weyl's theorem gives the desired assertion on the essential spectrum.
\end{proof}

\begin{lemma}
\label{lem:FS-channel-classification}
For each fixed harmonic $Y_{j,m}$, the generalized eigenvalues $\Lambda$ with weight
$\operatorname{sech}^4\tau$ and the corresponding axial eigenfunctions $\phi$
(up to nonzero multiples) are given, for $n=0,1,\ldots$, by
\[
 \Lambda=\Lambda_M\left(n+\gamma_j\right)\qquad\text{and}\qquad
 \phi\left(\tau\right)=\left(\operatorname{sech}\tau\right)^{c_M+\gamma_j}
 C_n^{\gamma_j+\left(M-1\right)/2}\left(\tanh\tau\right)
\]
with $C_n^\alpha$ the Gegenbauer polynomial of degree $n$ and parameter $\alpha$.
Its generating function and differential equation are given by
\[
\left(1-2yt+t^2\right)^{-\alpha}=\sum_{n=0}^{\infty}C_n^\alpha\left(y\right)t^n\quad\text{for }\left|t\right|<1
\]
and
\[
\left(1-y^2\right)x''-\left(2\alpha+1\right)yx'+n\left(n+2\alpha\right)x=0
\]
with $x\left(y\right)=C_n^\alpha\left(y\right)$ in the differential equation.
In particular, the radial linearized kernel is spanned by $V_M'$, and a nonradial
angular mode has a linearized kernel exactly when
$\rho\lambda_j=M-1$, in which case its axial factor is a multiple
of $\left(\operatorname{sech}\tau\right)^{\left(M-2\right)/2}$.
\end{lemma}

\begin{proof}
To solve the eigenvalue problem on the $j$th mode, we make the change of variables
\[
 y=\tanh\tau\qquad\text{and}\qquad
 \phi\left(\tau\right)=\left(1-y^2\right)^{b/2}h\left(y\right).
\]
We denote the Gegenbauer operator acting on $h$ by
\begin{equation}\label{eq:gegenbauer-operator-Jb}
 J_bh=-\left(1-y^2\right)h''+\left(2b+4\right)yh'.
\end{equation}
Since $\partial_\tau=\left(1-y^2\right)\partial_y$, differentiating the above expression for $\phi$ gives
\[
 \partial_\tau\phi=\left(1-y^2\right)^{b/2}
 \left[\left(1-y^2\right)h'-byh\right].
\]
Applying this formula to the two second-order factors, we obtain
\begin{equation}\label{eq:gegenbauer-cylinder-conjugation}
\begin{aligned}
 &\left(-\partial_\tau^2+b^2\right)\left(-\partial_\tau^2+\left(b+2\right)^2\right)\left[\left(1-y^2\right)^{b/2}h\left(y\right)\right]
\\
 &=\left(1-y^2\right)^{b/2+2}\left[J_b+b\left(b+3\right)\right]\left[J_b+\left(b+1\right)\left(b+2\right)\right]h.
\end{aligned}
\end{equation}
For $h=C_n^{b+3/2}$, the Gegenbauer equation implies $J_bh=n\left(n+2b+3\right)h$. Since $\operatorname{sech}^4\tau=\left(1-y^2\right)^2$, the corresponding eigenvalue is
\[
\left(n+b\right)\left(n+b+3\right)\left(n+b+1\right)\left(n+b+2\right)
=\Lambda_M\left(n+\gamma_j\right)
\]
by \eqref{eq:phase-spectral-polynomial}.
As $b>0$, $\phi$ and its derivatives up to order four decay exponentially at both ends. In particular, $\phi\in H^4\left(\mathbb R\right)$. To see that we have obtained all the eigenvalues, we observe that
\[
 \int_{\mathbb R}\left|\phi\left(\tau\right)\right|^2\operatorname{sech}^4\tau\,\mathrm d\tau
 =\int_{-1}^1\left|h\left(y\right)\right|^2\left(1-y^2\right)^{b+1}\,\mathrm dy.
\]
By the completeness of the Gegenbauer polynomials with respect to the weight $\left(1-y^2\right)^{b+1}$, the above eigenfunctions form a complete system in $L^2\left(\mathbb R,\operatorname{sech}^4\tau\,\mathrm d\tau\right)$. We claim that they also form a complete system in the energy space. Indeed, if $v\in H^2\left(\mathbb R\right)$ is orthogonal to all these eigenfunctions in the energy inner product, then for each such $\phi$ we have
\[
 0=\left\langle v,\mathcal P_{M,\rho,j}\phi\right\rangle_{L^2\left(\mathbb R\right)}
 =\Lambda\int_{\mathbb R}v\phi\operatorname{sech}^4\tau\,\mathrm d\tau.
\]
Since $\Lambda>0$, the completeness in the weighted $L^2$ space implies $v=0$.

By \eqref{LEQU}, we now need only determine when $\Lambda_M\left(n+\gamma_j\right)=\Lambda_M\left(1\right)$. By \eqref{eq:phase-spectral-polynomial}, $\Lambda_M$ is strictly increasing on $\left[0,\infty\right)$. Thus, $n+\gamma_j=1$. For $j=0$ we obtain $n=1$, which gives $V_M'$ up to a constant multiple. For $j\geq1$ we must have $n=0$ and $\gamma_j=1$, which is equivalent to $\rho\lambda_j=M-1$ and gives the desired axial factor.
\end{proof}

\begin{proposition}
\label{lem:effective-threshold}
At the threshold $\rho_{\mathrm{FS}}\left(M\right)$ in \eqref{eq:fs-value}, the nonradial kernel
has dimension $N$ and lies in mode $1$. Moreover, there is no
nonradial kernel and the linearized quadratic form is strictly
positive on the nonradial subspace for $\rho>\rho_{\mathrm{FS}}\left(M\right)$.
\end{proposition}

\begin{proof}
Since $\lambda_1=N-1$ and $\lambda_j>\lambda_1$ for $j\geq2$, we have
\[
 \gamma_1\left(\rho_{\mathrm{FS}}\left(M\right)\right)=1
 \quad\text{and}\quad
 \gamma_j\left(\rho_{\mathrm{FS}}\left(M\right)\right)>1
 \quad\text{for }j\geq2.
\]
Hence, the nonradial kernel at $\rho_{\mathrm{FS}}\left(M\right)$ is spanned by the $N$ functions $\left(\operatorname{sech}\tau\right)^{\left(M-2\right)/2}\theta_i$, $1\leq i\leq N$.

For $\rho>\rho_{\mathrm{FS}}\left(M\right)$, we have $\gamma_j\geq\gamma_1>1$ for every $j\geq1$. By Lemma~\ref{lem:FS-channel-classification}, the least generalized eigenvalue among these modes is $\Lambda_M\left(\gamma_1\right)$. Thus, if $\phi$ has zero mean on $\mathbb S^{N-1}$ for a.e.\ $\tau$, by expanding $\phi$ in the above eigenfunctions we obtain
\[
 \mathcal A_{M,\rho}\left(\phi\right)
 -\Lambda_M\left(1\right)\int_{\mathbb R\times\mathbb S^{N-1}}
  \left|\phi\right|^2\operatorname{sech}^4\tau\,\mathrm d\tau\,\mathrm d\sigma_N
 \geq
 \left(1-\frac{\Lambda_M\left(1\right)}{\Lambda_M\left(\gamma_1\right)}\right)
 \mathcal A_{M,\rho}\left(\phi\right).
\]
Since $\Lambda_M\left(\gamma_1\right)>\Lambda_M\left(1\right)$, we conclude the proof.
\end{proof}

On the other hand, if $\rho<\rho_{\mathrm{FS}}\left(M\right)$, we have $\Lambda_M\left(\gamma_1\right)<\Lambda_M\left(1\right)$. Taking the eigenfunction corresponding to $j=1$ and $n=0$ in Lemma~\ref{lem:FS-channel-classification}, we obtain a negative direction. Hence, in view of Proposition~\ref{lem:effective-threshold}, the linearized quadratic form is nonnegative on the nonradial subspace if and only if
\begin{equation}\label{eq:phase-anisotropic-FS}
 \rho\left(N-1\right)\geq M-1.
\end{equation}

\subsection{The curve in the original parameters}\label{sec:phase-diagram}

\begin{proposition}
\label{prop:FS-equivalence}
Let $\left(a,\beta\right)$ satisfy \eqref{EX}. Then $\rho\geq\rho_{\mathrm{FS}}\left(M\right)$ if and only if
\[
N+\beta\leq\sqrt{\left(N-2+a\right)^2+4\left(N-1\right)}.
\]
For $a>0$, the above condition is equivalent to $\beta\leq\beta_{\mathrm{FS}}\left(a\right)$. For $2-N<a\leq0$, the inequality is strict for all admissible $\beta$ except when $a=\beta=0$, in which case equality holds. Moreover, for every $M>N$, the unique pair $\left(a,\beta\right)$ on the Felli--Schneider curve with effective dimension $M$ is given by
\begin{equation}\label{eq:intro-paired-FS-parametrization}
 a=\left(M-2\right)d-\left(N-2\right)\quad\text{and}\quad \beta=Md-N
 \qquad\text{with}\qquad d=\sqrt{\frac{N-1}{M-1}}.
\end{equation}
On this curve we have $\rho_{\mathrm{FS}}\left(M\right)\lambda_2=2N\left(M-1\right)/\left(N-1\right)>2M$ for the second spherical harmonic mode when $M>N$.
\end{proposition}

\begin{proof}
Using $N+\beta=Md$ and $N-2+a=\left(M-2\right)d$ from \eqref{eq:cylinder-parameters}, we obtain
\[
 \left(N+\beta\right)^2-\left(N-2+a\right)^2=4\left(M-1\right)d^2.
\]
As $N+\beta>0$ and $\rho=d^{-2}$, the equivalence follows. To distinguish the cases according to the sign of $a$, we observe that at $\beta=Na/\left(N-2\right)$ we have
\[
 M=N,\qquad d=\frac{N-2+a}{N-2}.
\]
If $a\leq0$, then $d\leq1$ at this endpoint, with equality only for $a=0$. Since $N+\beta$ is strictly increasing in $\beta$, the inequality is strict for every smaller $\beta$. If $a>0$, then $d>1$ at the upper endpoint, while the inequality is strict at $\beta=a-2$. Thus, in this case equality holds at a unique $\beta$ in the open interval.

For a given $M>N$, we have $\left(M-1\right)d^2=N-1$ on the Felli--Schneider curve, which, together with $N-2+a=\left(M-2\right)d$ and $N+\beta=Md$, gives \eqref{eq:intro-paired-FS-parametrization}. In particular,
\[
 a=\sqrt{N-1}\left(\sqrt{M-1}-\frac1{\sqrt{M-1}}\right)-\left(N-2\right)
\]
is strictly increasing from zero to infinity as $M$ varies from $N$ to infinity. Finally, by $\lambda_2=2N$ and \eqref{eq:fs-value}, we have
\[
 \rho_{\mathrm{FS}}\left(M\right)\lambda_2-2M=\frac{2\left(M-N\right)}{N-1}>0,
\]
as desired.
\end{proof}

For later use in the classification of positive solutions, we also express the curvature condition in terms of $a$ and $\beta$. Since $M-2=\left(N-2+a\right)/d$ and $\rho=d^{-2}$, we have
\begin{eqnarray}\label{CD}
 \rho\geq\frac{M-2}{N-2}
 \quad\Longleftrightarrow\quad
 \left(N-2+a\right)d\leq N-2
 \quad\Longleftrightarrow\quad
 \beta\leq a-2+\frac{2\left(N-2\right)}{N-2+a}.
\end{eqnarray}
Taking into account the upper bound $\beta\leq Na/\left(N-2\right)$, we obtain precisely the condition $\beta\leq\beta_{\mathrm{CD}}\left(a\right)$ in Theorem~\ref{MainThm}.

\section{Positivity of minimizers on the cylinder}\label{sec:step3}
\subsection{The energy on the weighted cone}

Let $M\geq N\geq5$ and $\rho>0$. For the operator $\mathcal L_{M,\rho}$ in \eqref{eq:phase-anisotropic-operator}, we take as the energy space on the cone the completion of $C_0^\infty\left(\left(0,\infty\right)\times\mathbb S^{N-1}\right)$ with respect to the norm $\left\|\mathcal L_{M,\rho}W\right\|_{L^2\left(\mathrm d\mu_M\right)}$.

\begin{proposition}\label{prop:phase-cylinder-cone}
For $w\in C_0^{\infty}\left(\mathbb R\times\mathbb S^{N-1}\right)$, we denote by $W$
its cone representative from \eqref{eq:phase-anisotropic-operator}
and by $w_{j,m}$ its coefficients in the spherical harmonic basis of \eqref{eq:spherical-harmonic-basis}. Then
{\small\begin{empheq}[left=\empheqlbrace]{align}
 &\mathcal L_{M,\rho}W
 =s^{-M/2}\left(\partial_\tau^2+2\partial_\tau
 +\rho\Delta_\theta-\kappa_M\right)w,
 \label{eq:phase-cylinder-cone-operator}\\[3pt]
 &\begin{aligned}
  &\int_{\left(0,\infty\right)\times\mathbb S^{N-1}}\left|\mathcal L_{M,\rho}W\right|^2\,\mathrm d\mu_M
  =\sum_{j,m}\int_{\mathbb R}\left\{\left|w_{j,m}''\right|^2
  +\left[4+2\left(\kappa_M+\rho\lambda_j\right)\right]\left|w_{j,m}'\right|^2\right.\\[-2pt]
  &\qquad\left.{}+\left(\kappa_M+\rho\lambda_j\right)^2\left|w_{j,m}\right|^2\right\}\,\mathrm{d}\tau,
 \end{aligned}
 \label{eq:phase-cylinder-cone-energy}\\[3pt]
 &\int_{\left(0,\infty\right)\times\mathbb S^{N-1}}\left|W\right|^{2M/\left(M-4\right)}s^{M-1}\,\mathrm{d}s\,\mathrm{d}\sigma_N
 =\int_{\mathbb R\times\mathbb S^{N-1}}\left|w\right|^{2M/\left(M-4\right)}\,\mathrm{d}\tau\,\mathrm{d}\sigma_N.
 \label{eq:phase-cylinder-cone-mass}
\end{empheq}}
The energy and mass identities \eqref{eq:phase-cylinder-cone-energy}
and \eqref{eq:phase-cylinder-cone-mass} extend to
$w\in\mathcal H_{M,\rho}$ and its representative $W$ in the cone energy space.
\end{proposition}

\begin{proof}
Since $W\left(s,\theta\right)=s^{-c_M}w\left(\log s,\theta\right)$ with $c_M$ as in \eqref{eq:angular-factorization}, we have
\[
W_s=s^{-c_M-1}\left(w_\tau-c_Mw\right)
\]
and
\[
W_{ss}=s^{-c_M-2}\left[w_{\tau\tau}-\left(2c_M+1\right)w_\tau+c_M\left(c_M+1\right)w\right].
\]
By $M-1-2c_M=3$ and $c_M\left(c_M-M+2\right)=-\kappa_M$, substituting these expressions into \eqref{eq:phase-anisotropic-operator} gives \eqref{eq:phase-cylinder-cone-operator}. In particular, the radial measure in the energy is $s^{-M}s^{M-1}\mathrm ds=\mathrm d\tau$. For each coefficient $g=w_{j,m}$, by integration by parts we obtain
{\small\[
\begin{aligned}
\int_{\mathbb R}\left|g''+2g'-\left(\kappa_M+\rho\lambda_j\right)g\right|^2\mathrm{d}\tau=\int_{\mathbb R}\left\{\left|g''\right|^2+\left[4+2\left(\kappa_M+\rho\lambda_j\right)\right]\left|g'\right|^2
 +\left(\kappa_M+\rho\lambda_j\right)^2g^2\right\}\mathrm{d}\tau,
\end{aligned}
\]}
which, together with the orthogonality of the spherical harmonics, implies \eqref{eq:phase-cylinder-cone-energy}. Similarly, $c_M p=M$ implies \eqref{eq:phase-cylinder-cone-mass}. The conclusion for $w\in\mathcal H_{M,\rho}$ follows by density.
\end{proof}

Thus, by Proposition~\ref{prop:phase-cylinder-cone}, we can rewrite the quotient in \eqref{VP} as
\begin{equation}\label{eq:phase-anisotropic-quotient}
 \mathfrak Q_{M,\rho}\left(w\right)
 =\frac{\displaystyle\int_{\left(0,\infty\right)\times\mathbb S^{N-1}}
 \left|\mathcal L_{M,\rho}W\right|^2\,\mathrm{d}\mu_M}
 {\displaystyle\left(\int_{\left(0,\infty\right)\times\mathbb S^{N-1}}
 \left|W\right|^{2M/\left(M-4\right)}\,\mathrm{d}\mu_M\right)^{\left(M-4\right)/M}}.
\end{equation}

We shall also use the following identity, which follows by integration by parts for smooth compactly supported functions $f$ and $g$,
\begin{equation}\label{eq:phase-anisotropic-ibp}
 \int_{\left(0,\infty\right)\times\mathbb S^{N-1}} f\mathcal L_{M,\rho}g\,\mathrm{d}\mu_M
 =-\int_{\left(0,\infty\right)\times\mathbb S^{N-1}} D_\rho f\cdot D_\rho g\,\mathrm{d}\mu_M
\end{equation}
with $D_\rho f=\left(f_s,\frac{\sqrt{\rho}}{s}\nabla_\theta f\right)$.

\subsection{The kernel on the cylinder}
To study the sign of the minimizers, we use the factorization \eqref{OP} in the following form
\begin{equation}\label{eq:positive-cylinder-factorization}
 \mathcal P_{M,\rho}
 =\left(H_\rho-2\partial_\tau\right)\left(H_\rho+2\partial_\tau\right)
 =H_\rho^2-4\partial_\tau^2
 \quad\text{with}\quad H_\rho=-\partial_\tau^2-\rho\Delta_\theta+\kappa_M.
\end{equation}
\begin{lemma}\label{lem:positive-cylinder-kernel}
We denote by $K_\rho\left(h,\theta,\varphi\right)$ the kernel of $\mathcal P_{M,\rho}^{-1}$, where $h$ is the difference of the axial coordinates. Then
\begin{equation}\label{eq:positive-heat-kernel}
 K_\rho\left(h,\theta,\varphi\right)
 =\frac14\int_0^\infty e^{-\kappa_M\eta}
 h_{\rho\eta}\left(\theta,\varphi\right)
 \int_{-2\eta}^{2\eta}g_\eta\left(h-u\right)\,\mathrm{d}u\,\mathrm{d}\eta
\end{equation}
where $g_\eta\left(v\right)=\left(4\pi\eta\right)^{-1/2}e^{-v^2/\left(4\eta\right)}$ and $h_\eta\left(\theta,\varphi\right)$ is the heat kernel on $\mathbb S^{N-1}$. In particular, $K_\rho>0$ off the diagonal. For any given $\theta$ and $\varphi$, $K_\rho\left(h,\theta,\varphi\right)$ is even in $h$ and strictly decreasing in $h$ for $h>0$. Moreover, for each $\theta\in\mathbb S^{N-1}$, we have
\begin{eqnarray}\label{eqn001}
 \int_{\mathbb R}\!\int_{\mathbb S^{N-1}}K_\rho\left(h,\theta,\varphi\right)
 \,\mathrm{d}\sigma_N\left(\varphi\right)\,\mathrm{d}h
 =\int_0^\infty \eta e^{-\kappa_M\eta}\,\mathrm{d}\eta=\frac{1}{\kappa_M^{2}}.
\end{eqnarray}
\end{lemma}

\begin{proof}
We first observe that $H_\rho$ commutes with $\partial_\tau$ and that the translations in $\tau$ preserve the $L^2$ norm. Hence, both semigroups associated with the second-order factors in \eqref{eq:positive-cylinder-factorization} have norm at most $e^{-\kappa_M t}$ at time $t>0$. Integrating each of them, we obtain
\[
 \mathcal P_{M,\rho}^{-1}
 =\int_0^\infty\!\int_0^\infty
 e^{-a\left(H_\rho+2\partial_\tau\right)}
 e^{-b\left(H_\rho-2\partial_\tau\right)}\,\mathrm{d}a\,\mathrm{d}b,
\]
where the product in the integrand can be written as
\[
 e^{-\left(a+b\right)H_\rho}e^{-2\left(a-b\right)\partial_\tau}.
\]
Thus, the sum $a+b$ determines the time of the heat flow, while the difference $a-b$ determines the translation in $\tau$. Setting $\eta=a+b$ and $u=2\left(a-b\right)$, we obtain the kernel of this product as follows
\[
 e^{-\kappa_M\eta}h_{\rho\eta}\left(\theta,\varphi\right)g_\eta\left(h-u\right)
 \quad\text{for }\eta>0\text{ and }\left|u\right|<2\eta.
\]
Since $\mathrm da\,\mathrm db=\frac14\,\mathrm d\eta\,\mathrm du$, we obtain \eqref{eq:positive-heat-kernel}. In particular, the strict positivity of $K_\rho$ follows from that of the two heat kernels. To prove the monotonicity, we notice that $\left|h+2\eta\right|>\left|h-2\eta\right|$ for $h,\eta>0$. Thus,
\[
 \frac{\mathrm{d}}{\mathrm{d}h}
 \int_{-2\eta}^{2\eta}g_\eta\left(h-u\right)\,\mathrm{d}u
 =g_\eta\left(h+2\eta\right)-g_\eta\left(h-2\eta\right)<0
\]
for every $h>0$. Moreover, replacing $u$ by $-u$ in the integral gives the evenness in $h$. Since the weight $e^{-\kappa_M\eta}h_{\rho\eta}\left(\theta,\varphi\right)$ is positive and independent of $h$ in \eqref{eq:positive-heat-kernel}, the same properties hold for $K_\rho$. Finally, the two heat kernels have integral one in $h$ and $\varphi$, respectively. The integral in $u$ then gives $4\eta$, which proves \eqref{eqn001}.
\end{proof}

\subsection{The sign of minimizers}
We now apply the duality argument in Step~3 to the kernel obtained above. In this argument we only need the attainment of $S_M\left(\rho\right)$, so we can also treat the case $M=N$.

\begin{proposition}
\label{prop:phase-attainment-positivity}
Let $M\geq N\geq5$ and $\rho>0$. If $S_M\left(\rho\right)$ is attained, then every real minimizer has one sign and, up to a change of sign, is smooth and strictly positive.
\end{proposition}

\begin{proof}
We take all the $L^p$ norms and duality pairings on $\mathbb R\times\mathbb S^{N-1}$ with respect to $\mathrm d\tau\,\mathrm d\sigma_N$. To prove \eqref{eq:cylinder-dual}, for $h\in L^{p/\left(p-1\right)}$ we let $v=\mathcal P_{M,\rho}^{-1}h$. Testing $\mathcal P_{M,\rho}v=h$ with $v$, by \eqref{VP} and H\"older's inequality we have
\[
 S_M\left(\rho\right)\left\|v\right\|_{L^p}^2\leq\mathcal A_{M,\rho}\left(v\right)
 =\left\langle h,v\right\rangle\leq\left\|h\right\|_{L^{p/\left(p-1\right)}}\left\|v\right\|_{L^p}.
\]
Consequently,
\[
 \left\langle h,\mathcal P_{M,\rho}^{-1}h\right\rangle
 \leq S_M\left(\rho\right)^{-1}\left\|h\right\|_{L^{p/\left(p-1\right)}}^2.
\]
We claim that equality holds for $h=g=\left|w\right|^{p-2}w$ whenever $w$ is a real minimizer with $\left\|w\right\|_{L^p}=1$. Indeed, by the Euler--Lagrange equation, we have
\[
 \mathcal P_{M,\rho}w=S_M\left(\rho\right)g
 \qquad\text{and}\qquad
 \mathcal P_{M,\rho}^{-1}g=S_M\left(\rho\right)^{-1}w.
\]
It follows that
\[
 \left\langle g,\mathcal P_{M,\rho}^{-1}g\right\rangle
 = S_M\left(\rho\right)^{-1}\left\langle g,w\right\rangle
 = S_M\left(\rho\right)^{-1}
 \quad\text{and}\quad \left\|g\right\|_{L^{p/\left(p-1\right)}}=1.
\]
Thus, $g$ attains the supremum in \eqref{eq:cylinder-dual}.

Suppose now that $w$ changes sign. Then $g_+\ne0$ and $g_-\ne0$. By Lemma~\ref{lem:positive-cylinder-kernel}, we have $\left\langle g_+,\mathcal P_{M,\rho}^{-1}g_-\right\rangle>0$, which, together with \eqref{eq:cylinder-dual-sign}, implies that the dual quotient at $\left|g\right|$ is strictly larger than that at $g$. This is a contradiction. Thus, we may assume $w\geq0$. Applying Lemma~\ref{lem:positive-cylinder-kernel} once more to $w=S_M\left(\rho\right)\mathcal P_{M,\rho}^{-1}g$, we obtain a positive lower bound for $w$ on each compact subset of the cylinder. Indeed, in the heat kernel representation we may restrict $\eta$ to $[1,2]$ and integrate $g$ over a fixed compact set on which its integral is positive. By Lemma~\ref{lem:phase-two-ended-expansion}, $w$ has a continuous representative. Thus, $w>0$ everywhere and the smoothness follows from local elliptic regularity.
\end{proof}

\section{Classification of positive solutions}
\label{sec:step4}
In this section we prove the classification in Theorem~\ref{MainThm}(ii) for $\beta\leq\beta_{\mathrm{CD}}\left(a\right)$. As in Step~4, we work on the weighted cone. For a positive solution $W$ of \eqref{ELCO} with $\Lambda>0$, we set $Z=-\mathcal L_{M,\rho}W$ and rewrite the equation as
\begin{equation}\label{eq:phase-cooperative-system}
 -\mathcal L_{M,\rho}W=Z
 \qquad\text{and}\qquad
 -\mathcal L_{M,\rho}Z=\Lambda W^{\left(M+4\right)/\left(M-4\right)}.
\end{equation}

\subsection{The pressure equation and the weighted Bochner inequality}
We recall the definition of $P$ and $\Gamma$ in \eqref{eq:pressure-quantities}. In terms of $D_\rho$ in \eqref{eq:phase-anisotropic-ibp}, we have $\Gamma\left(f,g\right)=D_\rho f\cdot D_\rho g$. Since $W=P^{-\left(M-4\right)/2}$, by the first equation in \eqref{eq:phase-cooperative-system} we obtain
\[
 Z=\frac{M-4}{2}P^{-M/2}
 \left(P\mathcal L_{M,\rho}P-\frac{M-2}{2}\Gamma\left(P\right)\right)
 =\frac{M-4}{2}P^{-M/2}G.
\]
Thus, $G>0$ by the positivity of $Z$ in Lemma~\ref{lem:phase-two-ended-expansion}. Substituting $Z$ and $W$ into the second equation of \eqref{eq:phase-cooperative-system}, we obtain \eqref{P}.

\begin{lemma}\label{lem:phase-scalar-equation}
If $P$ is a positive $C^4$ solution of the pressure equation \eqref{P}, then
the function $R$ in \eqref{eq:pressure-quantities} satisfies \eqref{R},
with $\mathfrak b\left[P\right]$ and $r_*$ given by \eqref{eq:phase-bochner-density}
and \eqref{eq:phase-kappa-rstar}, respectively.
\end{lemma}

\begin{proof}
Multiplying \eqref{P} by $P^{M/2+2}$ and differentiating the product $P^{-M/2}G$, we obtain
\begin{equation*}
 P^2\mathcal L_{M,\rho}G-MP D_\rho P\cdot D_\rho G
 -\frac M2PG \left(\mathcal L_{M,\rho}P\right)
 +\frac{M\left(M+2\right)}4G \Gamma\left(P\right)+\frac{2\Lambda}{M-4}=0,
\end{equation*}
where $G=R+\Gamma\left(P\right)$. In order to compute $\mathcal L_{M,\rho}\Gamma\left(P\right)$, we first differentiate $P\mathcal L_{M,\rho}P=R+M\Gamma\left(P\right)/2$ in the direction of $D_\rho P$. It follows that
\[
 P\Gamma\left(P,\mathcal L_{M,\rho}P\right)
 =\Gamma\left(P,R\right)+\frac M2\Gamma\left(P,\Gamma\left(P\right)\right)
 -\left(\mathcal L_{M,\rho}P\right)\Gamma\left(P\right).
\]
By this equality and \eqref{eq:phase-bochner-density}, the terms containing $\Gamma\left(P,\Gamma\left(P\right)\right)$ cancel and we obtain
\[
 P^2\mathcal L_{M,\rho}R-\left(M-2\right)P D_\rho P\cdot D_\rho R
 +2P^2\mathfrak b\left[P\right]
 -\frac{M^2-4}{2M}R^2+\frac{2\Lambda}{M-4}=0.
\]
Dividing by $P^2$ and using
$2\Lambda/\left(M-4\right)=\left(M^2-4\right)r_*^2/\left(2M\right)$ gives
\eqref{R}.
\end{proof}

In the proof of the lower bound for $R$, the term $\Gamma_2\left(f\right)$ occurs together with $\Gamma\left(f,\Gamma\left(f\right)\right)$. For this reason we shall use the following form of the Bochner inequality.

\begin{lemma}\label{lem:phase-shifted-CD}
Let $M\geq N\geq5$ and assume \eqref{eq:phase-cd-hypothesis}. For any $\eta\in\mathbb R$ and any smooth function $f$ on the cone, we have
\begin{equation}\label{eq:phase-shifted-Bochner}
 \Gamma_2\left(f\right)-\eta\Gamma\left(f,\Gamma\left(f\right)\right)
 \geq \frac1M\left(\mathcal L_{M,\rho}f-\eta\Gamma\left(f\right)\right)^2
 -\eta^2\Gamma\left(f\right)^2
\end{equation}
where
\[
 \Gamma_2\left(f\right)=\frac12\mathcal L_{M,\rho}\Gamma\left(f\right)
 -\Gamma\left(f,\mathcal L_{M,\rho}f\right).
\]
\end{lemma}

\begin{proof}
As in the case of the first-order CKN inequality, we endow the cone with the metric $g_\rho$ and choose the weight $V$ as follows
\[
 g_\rho=\mathrm{d}s^2+\frac{s^2}{\rho}g_{\mathbb S^{N-1}}
 \qquad\text{and}\qquad V=-\left(M-N\right)\log s.
\]
Since $\mathrm d\operatorname{vol}_{g_\rho}$ is proportional to $s^{N-1}\,\mathrm ds\,\mathrm d\sigma_N$, the measure $e^{-V}\mathrm d\operatorname{vol}_{g_\rho}$ coincides with $\mathrm d\mu_M$ up to a constant. In particular,
\[
 \mathcal L_{M,\rho}=\Delta_{g_\rho}-\nabla V\cdot\nabla.
\]
For $M>N$, we denote the $M$-Bakry--\'Emery Ricci tensor by
\[
 \operatorname{Ric}_{V,M}
 =\operatorname{Ric}_{g_\rho}+\nabla^2V
 -\frac1{M-N}\mathrm{d}V\otimes \mathrm{d}V,
\]
and for $M=N$ we take $\operatorname{Ric}_{V,M}=\operatorname{Ric}_{g_\rho}$ since $V=0$. We recall that the warping function is $s/\sqrt\rho$. Hence, the radial eigenvalue of $\operatorname{Ric}_{g_\rho}$ vanishes and its tangential eigenvalue is $\left(N-2\right)\left(\rho-1\right)/s^2$. For $M>N$, we also have
\[
 V''-\frac{\left(V'\right)^2}{M-N}=0
 \qquad\text{and}\qquad
 \frac{V'}s=-\frac{M-N}{s^2}.
\]
Thus, in both cases, the radial eigenvalue of $\operatorname{Ric}_{V,M}$ is zero and its tangential eigenvalue is
\[
 \frac{\rho\left(N-2\right)-\left(M-2\right)}{s^2}.
\]
Consequently, $\operatorname{Ric}_{V,M}\geq0$ if and only if \eqref{eq:phase-cd-hypothesis} holds.

We now apply the trace inequality to $A=\nabla^2 f-\eta\,\mathrm df\otimes\mathrm df$. For $M>N$ we have
\[
 \left|A\right|^2+\frac{\left(\nabla V\cdot\nabla f\right)^2}{M-N}
 \geq\frac1M\left(\operatorname{tr}A-\nabla V\cdot\nabla f\right)^2
\]
since the difference between the two sides can be written as a sum of squares, namely
\[
 \left|A-\frac{\operatorname{tr}A}{N}g_\rho\right|^2+
 \frac{\left(\left(M-N\right)\operatorname{tr}A+N\nabla V\cdot\nabla f\right)^2}
 {MN\left(M-N\right)}.
\]
Using $\operatorname{tr} A=\Delta_{g_\rho}f-\eta\left|D_\rho f\right|^2$ and expanding $\left|A\right|^2$, we obtain
\begin{align*}
 &\left|\nabla^2f\right|^2-2\eta\nabla^2f\left(\nabla f,\nabla f\right)
 +\frac{\left(\nabla V\cdot\nabla f\right)^2}{M-N}\geq
 \frac1M\left(\mathcal L_{M,\rho}f-\eta\left|D_\rho f\right|^2\right)^2
 -\eta^2\left|D_\rho f\right|^4,
\end{align*}
while for $M=N$ we use $\left|A\right|^2\geq\left(\operatorname{tr}A\right)^2/N$ and obtain the same inequality without the last term on the left. On the other hand, by the weighted Bochner identity, for $M>N$ we have
\[
 \Gamma_2\left(f\right)=\left|\nabla^2f\right|^2+\operatorname{Ric}_{V,M}\left(\nabla f,\nabla f\right)
 +\frac{\left(\nabla V\cdot\nabla f\right)^2}{M-N}.
\]
For $M=N$, the usual Bochner identity gives
\[
 \Gamma_2\left(f\right)=\left|\nabla^2f\right|^2+\operatorname{Ric}_{V,M}\left(\nabla f,\nabla f\right).
\]
Since $\Gamma\left(f,\Gamma\left(f\right)\right)=2\nabla^2f\left(\nabla f,\nabla f\right)$, the nonnegativity of $\operatorname{Ric}_{V,M}$ and the above trace estimates imply \eqref{eq:phase-shifted-Bochner}.
\end{proof}

\subsection{A pointwise lower bound for the curvature}

\begin{theorem}\label{thm:phase-FWX-closure}
Assume $M\ge N\geq5$ and \eqref{eq:phase-cd-hypothesis}, with $\rho>1$ when $M=N$.  Let $W>0$ be a finite-energy solution of
\eqref{ELCO}. Then
\begin{equation}\label{eq:phase-FWX-estimate}
 Z\geq
 \sqrt{\frac{M\left(M-4\right)\Lambda}{\left(M-2\right)\left(M+2\right)}}
 W^{M/\left(M-4\right)}+\frac{2}{M-4}\frac{\left|D_\rho W\right|^2}{W}
\end{equation}
with $Z$ as in \eqref{eq:phase-cooperative-system}. Equivalently,
\begin{equation}\label{eq:phase-FWX-R-bound}
 R\geq r_*
\end{equation}
with $r_*$ as in \eqref{eq:phase-kappa-rstar}.
\end{theorem}

\begin{proof}
By Lemma~\ref{lem:phase-two-ended-expansion}, $Z>0$. As in Step~4, we consider the family $H_\eta$ defined in \eqref{eq:auxiliary-curvature-function}, with $\kappa_M$ as in \eqref{eq:cylinder-energy}. We shall first prove $H_0\leq0$ and then show that $H_\eta\leq0$ as $\eta$ increases from $0$ to $M/\left(2\kappa_M\right)$.

We set $v=\log W$. Since $Z=-\mathcal L_{M,\rho}W$, we have
\[
 \mathcal L_{M,\rho}v=-\frac ZW-\left|D_\rho v\right|^2.
\]
In order to compute $\mathcal L_{M,\rho}H_\eta$, we observe that for any smooth function $f$,
\[
 \frac{\mathcal L_{M,\rho}\left(Wf\right)-f\mathcal L_{M,\rho}W}{W}
 =\mathcal L_{M,\rho}f+2\Gamma\left(v,f\right).
\]
Taking $f=Z/W$ in this identity and using the equation for $Z$, we obtain the first equality below. For the other two equalities, we use the definition of $\Gamma_2$ and the chain rule for $W^{M/\kappa_M}=e^{Mv/\kappa_M}$, respectively. Thus,
{\small\begin{empheq}[left=\empheqlbrace]{align}
 &\mathcal L_{M,\rho}\!\left(\frac ZW\right)+2\Gamma\left(v,\frac ZW\right)=\left(\frac ZW\right)^2-\Lambda W^{2M/\kappa_M},
 \label{eq:phase-FWX-S}\\
 &\mathcal L_{M,\rho}\left(\left|D_\rho v\right|^2\right)+2\Gamma\left(v,\left|D_\rho v\right|^2\right)
 =2\Gamma_2\left(v\right)-2\Gamma\left(v,\frac ZW\right),
 \notag\\
 &\mathcal L_{M,\rho}\left(W^{M/\kappa_M}\right)+2\Gamma\left(v,W^{M/\kappa_M}\right)
 =\frac{M}{\kappa_M}W^{M/\kappa_M}\left(-\frac ZW+\left(1+\frac{M}{\kappa_M}\right)\left|D_\rho v\right|^2\right).
 \label{eq:phase-FWX-Y}
\end{empheq}}
We multiply the first equality by $-1$, the second by $\eta$ and the third by $A_\eta$. Adding them and subtracting $2\eta\Gamma\left(v,H_\eta\right)$ from both sides, we see that the two terms involving $\Gamma\left(v,Z/W\right)$ cancel. The two terms involving the Hessian of $v$ combine to give
\[
 2\eta\left[\Gamma_2\left(v\right)-\eta\Gamma\left(v,\Gamma\left(v\right)\right)\right],
\]
which we estimate by Lemma~\ref{lem:phase-shifted-CD} with $f=v$. Using the identity
$\Gamma\left(v,W^{M/\kappa_M}\right)=\left(M/\kappa_M\right)W^{M/\kappa_M}\left|D_\rho v\right|^2$, we obtain
\begin{align*}
 &\mathcal L_{M,\rho}H_\eta+2\left(1-\eta\right)\Gamma\left(v,H_\eta\right)
\\
 &\geq -\left(\frac ZW\right)^2+\Lambda W^{2M/\kappa_M}
 +\frac{2\eta}{M}\left(\frac ZW+\left(1+\eta\right)\left|D_\rho v\right|^2\right)^2
 -2\eta^3\left|D_\rho v\right|^4\\
 &\qquad
 +\frac{M}{\kappa_M}A_\eta W^{M/\kappa_M}\left(-\frac ZW+\left(1+\frac{M}{\kappa_M}-2\eta\right)\left|D_\rho v\right|^2\right).
\end{align*}
Substituting $Z/W=\eta\left|D_\rho v\right|^2+A_\eta W^{M/\kappa_M}-H_\eta$ into the right-hand side, we see that the coefficient of $W^{2M/\kappa_M}$ vanishes. In fact, by our choice of $A_\eta$ in \eqref{eq:auxiliary-curvature-function}, we have
\[
 \Lambda-\left(1+\frac{M}{\kappa_M}-\frac{2\eta}{M}\right)A_\eta^2=0.
\]
Collecting the terms according to the powers of $H_\eta$, we obtain
\begin{equation}\label{eq:phase-FWX-differential}
 \mathcal L_{M,\rho}H_\eta
 +2\left(1-\eta\right)\Gamma\left(v,H_\eta\right)
 \geq Q_\eta+B_\eta H_\eta-c_\eta H_\eta^2
\end{equation}
with
\[
 Q_\eta=\alpha_\eta \left|D_\rho v\right|^4+\beta_\eta \left|D_\rho v\right|^2W^{M/\kappa_M}
 \quad\text{and}\quad
 B_\eta=b_\eta \left|D_\rho v\right|^2+\widetilde b_\eta W^{M/\kappa_M}.
\]
The coefficients are given by
\begin{subequations}\label{eq:phase-FWX-c}
\begin{empheq}[left=\empheqlbrace]{align}
 &\alpha_\eta=\frac{2\eta\left(1+2\eta\right)}M\left(1-\frac{2\kappa_M\eta}{M}\right),
 \label{eq:phase-FWX-coeff-alpha}\\
 &\beta_\eta=A_\eta\left(\frac M{\kappa_M}-2\eta\right)
 \left(1+\frac M{\kappa_M}-\frac{4\eta}M\right),
 \label{eq:phase-FWX-coeff-beta}\\
 &b_\eta=\frac{2\eta\left(M-2-4\eta\right)}M,
 \label{eq:phase-FWX-coeff-b}\\
 &\widetilde b_\eta=A_\eta\left(2+\frac M{\kappa_M}-\frac{4\eta}M\right),
 \label{eq:phase-FWX-coeff-btilde}\\
 &c_\eta=\frac{M-2\eta}{M}>0.
 \label{eq:phase-FWX-coeff-c}
\end{empheq}
\end{subequations}
By $M\geq5$, we have $c_\eta\geq1-1/\kappa_M>0$. Both $\alpha_\eta$ and $\beta_\eta$ are positive for $0<\eta<M/\left(2\kappa_M\right)$ and vanish at $\eta=M/\left(2\kappa_M\right)$.

We next verify the conditions at the two ends of the cone. For $M>N$, by \eqref{eq:phase-cd-hypothesis}, we have
$\rho\left(N-1\right)-\left(M-1\right)\geq\left(M-N\right)/\left(N-2\right)>0$.
For $M=N$, we also have $\rho\left(N-1\right)>M-1$ since $\rho>1$. Thus, in both cases,
\[
 \gamma_1=
 \sqrt{\frac{\left(M-2\right)^2}{4}+\rho\left(N-1\right)}-\frac{M-2}{2}>1 .
\]
We fix $1<\gamma<\min\left\{2,\gamma_1\right\}$. By the estimates in
Lemma~\ref{lem:phase-pressure-two-ended}, there is a constant $h_{\eta,0}$ such that, as $s\downarrow0$, 
{\small\begin{equation}\label{eq:phase-tip-H-energy}
 H_\eta\left(s,\theta\right)=h_{\eta,0}+O\left(s^\gamma+s^{2\gamma-2}\right)
 \quad\text{and}\quad
 \left|D_\rho H_\eta\left(s,\theta\right)\right|\leq C\left(s^{\gamma-1}+s^{2\gamma-3}+s\right)
\end{equation}}
uniformly for $0\leq\eta\leq M/\left(2\kappa_M\right)$.  Thus,
\[
 \int_{\left(0,1\right)\times\mathbb S^{N-1}}
 \left|D_\rho H_\eta\right|^2\,\mathrm{d}\mu_M<\infty
 \quad\text{and}\quad
 \lim_{s\downarrow0}s^{M-1}\int_{\mathbb S^{N-1}}
 e^{2\left(1-\eta\right)v}\left|\left(H_\eta\right)_s\right|\,\mathrm{d}\sigma_N=0.
\]
On the other hand, as $s\to\infty$, the estimates for $W$ and its first derivatives give $\left|D_\rho v\right|^2=O\left(s^{-2}\right)$ and $W^{M/\kappa_M}=O\left(s^{-4}\right)$. Since $Z/W>0$, it follows that
\begin{equation*}
 \limsup_{s\to\infty}\sup_\theta H_\eta\left(s,\theta\right)\leq0
\end{equation*}
uniformly for
$0\leq\eta\leq M/\left(2\kappa_M\right)$.
Moreover, $v$ is bounded near $s=0$ since $W$ has a positive finite limit there. Thus, in order to apply Lemma~\ref{lem:phase-tip-maximum}, it suffices to prove that the right-hand side of \eqref{eq:phase-FWX-differential} is positive on $\left\{H_\eta>0\right\}$.

For $\eta=0$, this right-hand side reduces to $Q_0+H_0\left(B_0-H_0\right)$ with $Q_0\geq0$ and $B_0=\left(2+M/\kappa_M\right)A_0W^{M/\kappa_M}$. By $Z/W>0$, we have $H_0<A_0W^{M/\kappa_M}$ and hence
\[
 B_0-H_0>\left(1+\frac M{\kappa_M}\right)A_0W^{M/\kappa_M}>0.
\]
Consequently, we have $H_0\leq0$ by Lemma~\ref{lem:phase-tip-maximum} with $a=1$. We now set
\[
 \mathcal J=
 \left\{\tau\in\left[0,\tfrac{M}{2\kappa_M}\right)\mid
 H_\eta\leq0\text{ for every }0\leq\eta\leq\tau\right\}.
\]
By the above argument, $0\in\mathcal J$. Moreover, the continuity of $H_\eta$ with respect to $\eta$ implies that $\mathcal J$ is relatively closed in $\left[0,M/\left(2\kappa_M\right)\right)$. We claim that for any $\bar\eta\in\mathcal J$ we can increase $\bar\eta$ slightly and still have $H_\eta\leq0$.

Indeed, for $\bar\eta<\eta<M/\left(2\kappa_M\right)$ we set $q=\eta-\bar\eta$ and $e=A_\eta-A_{\bar\eta}$. Since $A_\eta$ is strictly increasing, we have $q,e>0$. Subtracting $H_{\bar\eta}$ from $H_\eta$ and using $H_{\bar\eta}\leq0$, we obtain
\begin{equation}\label{eq:phase-FWX-upper-H}
 H_\eta\leq q\left|D_\rho v\right|^2+eW^{M/\kappa_M}=:U_{\eta,\bar\eta}.
\end{equation}
At a given point of the cone, the right-hand side of \eqref{eq:phase-FWX-differential} is a concave quadratic polynomial in $H_\eta$ since $c_\eta>0$. Its value at zero is $Q_\eta\geq0$. Thus, it suffices to show that its value at the upper bound $U_{\eta,\bar\eta}$ is strictly positive. By direct computation, this value is
\begin{align*}
&\left(\alpha_\eta+b_\eta q-c_\eta q^2\right)\left|D_\rho v\right|^4+\left(\beta_\eta+b_\eta e+\widetilde b_\eta q-2c_\eta qe\right)
           \left|D_\rho v\right|^2W^{M/\kappa_M}\\
&+e\left(\widetilde b_\eta-c_\eta e\right)W^{2M/\kappa_M}.
\end{align*}
We first consider the coefficient of $\left|D_\rho v\right|^4$. If $\bar\eta>0$, it tends to $\alpha_{\bar\eta}>0$ as $\eta\downarrow\bar\eta$. If $\bar\eta=0$, using $q=\eta$ and $b_0=0$, we have
\[
 \lim_{\eta\downarrow0}\frac{\alpha_\eta+b_\eta\eta-c_\eta\eta^2}{\eta}=\frac2M>0.
\]
For the second coefficient, we observe that $M/\kappa_M-2\bar\eta>0$ and
$1+M/\kappa_M-4\bar\eta/M>1+\left(M-2\right)/\kappa_M>0$.
Hence, this coefficient tends to $\beta_{\bar\eta}>0$. The latter inequality also implies $\widetilde b_{\bar\eta}>0$, which, together with $e\downarrow0$, gives $e\left(\widetilde b_\eta-c_\eta e\right)>0$ for $\eta$ sufficiently close to $\bar\eta$.

Since the three coefficients are independent of $s$ and $\theta$, we may choose the same right neighborhood of $\bar\eta$ at every point of the cone. In this neighborhood, $W>0$ implies strict positivity at $U_{\eta,\bar\eta}$. Thus, by concavity,
$Q_\eta+B_\eta H_\eta-c_\eta H_\eta^2>0$ for $0<H_\eta\leq U_{\eta,\bar\eta}$.

Applying Lemma~\ref{lem:phase-tip-maximum} with $a=1-\eta$ and using \eqref{eq:phase-tip-H-energy}, we obtain $H_\eta\leq0$, as claimed. If $\sup\mathcal J<M/\left(2\kappa_M\right)$, then $\sup\mathcal J\in\mathcal J$ by relative closedness. Taking $\bar\eta=\sup\mathcal J$ in the above argument, we obtain a contradiction. Hence, $H_\eta\leq0$ for every $0\leq\eta<M/\left(2\kappa_M\right)$.

Finally, letting $\eta\uparrow M/\left(2\kappa_M\right)$ in $WH_\eta\leq0$ and using 
$$
A_{M/\left(2\kappa_M\right)}^2=4\kappa_M\Lambda/\left(M^2-4\right),
$$ 
we obtain
\[
 Z\geq\left(\frac{4\kappa_M\Lambda}{M^2-4}\right)^{1/2}W^{1+M/\kappa_M}
       +\frac{M}{2\kappa_M}\frac{\Gamma\left(W\right)}{W}.
\]
Since $\kappa_M=M\left(M-4\right)/4$, this gives \eqref{eq:phase-FWX-estimate}.
Using
\[
 R=\frac{M}{2\kappa_M}W^{-1-M/\kappa_M}
     \left(Z-\frac{M}{2\kappa_M}\frac{\Gamma\left(W\right)}{W}\right)
\]
and \eqref{eq:phase-kappa-rstar}, we obtain the equivalent bound \eqref{eq:phase-FWX-R-bound}.
\end{proof}

\subsection{The integrated equations and the classification}
\begin{theorem}
\label{thm:positive-critical-CD}
Let $M\ge N\ge5$ and $\Lambda>0$, and assume the curvature condition \eqref{eq:phase-cd-hypothesis}.
If $M>N$, or if $M=N$ and $\rho>1$, then every positive finite-energy
solution of \eqref{ELCL} is of the form
\begin{equation}\label{eq:step4-normalized-radial}
 w\left(\tau,\theta\right)=
 \left(\frac{\left(M-4\right)\left(M-2\right)M\left(M+2\right)}{16\Lambda}\right)^{\!\left(M-4\right)/8}
 \left(\cosh\left(\tau-\tau_0\right)\right)^{-\left(M-4\right)/2}
\end{equation}
with $\tau_0\in\mathbb R$.
\end{theorem}
\begin{proof}
We shall use the logarithmic cutoffs in Lemma~\ref{lem:phase-admissible-bounds} to justify the following tests and integrations by parts on $\left(0,+\infty\right)\times\mathbb S^{N-1}$. Multiplying the identity for $R$ in \eqref{eq:pressure-quantities} by $P^{-M-1}$, integrating by parts in the term $P^{-M}\mathcal L_{M,\rho}P$ and using $G=R+\Gamma\left(P\right)$, we obtain
\begin{equation}\label{eq:phase-closure-mean}
 \left\{\begin{aligned}
 &\int_{\left(0,+\infty\right)\times\mathbb{S}^{N-1}} P^{-M-1}R\,\mathrm d\mu_M
 =\tfrac M2\int_{\left(0,+\infty\right)\times\mathbb{S}^{N-1}} P^{-M-1}\Gamma\left(P\right)\,\mathrm d\mu_M,\\
 &\int_{\left(0,+\infty\right)\times\mathbb{S}^{N-1}} P^{-M-1}G\,\mathrm d\mu_M
 =\tfrac{M+2}{M}\int_{\left(0,+\infty\right)\times\mathbb{S}^{N-1}} P^{-M-1}R\,\mathrm d\mu_M.
 \end{aligned}\right.
\end{equation}
Next, we take $P^{1-M/2}$ as a test function in \eqref{P}. The reason for this choice is that
$\mathcal L_{M,\rho}\left(P^{1-M/2}\right)=\left(1-M/2\right)P^{-M/2-1}R$.
Integrating by parts twice, we obtain
\begin{align*}
 &\frac{2\Lambda}{M-4}\int_{\left(0,+\infty\right)\times\mathbb{S}^{N-1}} P^{-M-1}\,\mathrm d\mu_M\\
 &=\left(1-\frac M2\right)
   \int_{\left(0,+\infty\right)\times\mathbb{S}^{N-1}} P^{-M}\left(\Gamma\left(P,G\right)-\frac{M}{2P}G\Gamma\left(P\right)\right)
   \,\mathrm d\mu_M\\
 &=\left(\frac M2-1\right)\int_{\left(0,+\infty\right)\times\mathbb{S}^{N-1}} P^{-M-1}GR\,\mathrm d\mu_M .
\end{align*}
Thus, 
$$
\int_{\left(0,+\infty\right)\times\mathbb{S}^{N-1}} P^{-M-1}GR\,\mathrm d\mu_M=
\tfrac{M+2}{M}r_*^2\int_{\left(0,+\infty\right)\times\mathbb{S}^{N-1}} P^{-M-1}\,\mathrm d\mu_M.
$$
Expanding $\left(G+\frac{M+2}{M}r_*\right)\left(R-r_*\right)$, we see that the integrals of the terms linear in $G$ and $R$ cancel by \eqref{eq:phase-closure-mean}. Hence, the last equality gives \eqref{eq:phase-scalar-centered-identity}. Since $G>0$ and $R\geq r_*$ by \eqref{eq:phase-FWX-R-bound}, we must have $R=r_*$ everywhere. Thus, multiplying \eqref{R} by $P^{1-M}$ and integrating, we obtain
\[
 \int_{\left(0,+\infty\right)\times\mathbb{S}^{N-1}} \mathfrak b\left[P\right]P^{1-M}\,\mathrm d\mu_M=0.
\]
Taking $\eta=0$ and $f=P$ in \eqref{eq:phase-shifted-Bochner}, we have $\mathfrak b\left[P\right]\geq0$. Hence, $\mathfrak b\left[P\right]=0$ everywhere. We now distinguish the two cases $M>N$ and $M=N$.

For $M>N$, both squares in the proof of the trace inequality in Lemma~\ref{lem:phase-shifted-CD} must vanish. Thus, for some function $h$, we have
\[
 \nabla^2_{g_\rho}P=h g_\rho
 \qquad\text{and}\qquad
 -\left(\nabla V\cdot\nabla P\right)=\left(M-N\right)h,
\]
which, together with $V=-\left(M-N\right)\log s$, gives $h=P_s/s$. On the other hand, taking the trace of the first equation in the tangential directions, we obtain
$$
\left(N-1\right)h=\left(N-1\right)P_s/s+\left(\rho/s^2\right)\Delta_\theta P.
$$
Consequently, $\Delta_\theta P=0$ for each $s>0$. Since the sphere is compact, we have $P=P\left(s\right)$ and $P_{ss}=h=P_s/s$.

For $M=N$, the assumption $\rho>1$ implies that the tangential Ricci eigenvalue $\left(N-2\right)\left(\rho-1\right)/s^2$ is strictly positive. Thus, equality in the Bochner inequality gives both $\nabla_\theta P=0$ and $\nabla^2_{g_\rho}P=\left(\mathcal L_{M,\rho}P/N\right)g_\rho$. Comparing the radial and tangential components of the Hessian, we again have $P_{ss}=P_s/s$.

In either case, integrating $\left(P_s/s\right)'=0$, we obtain $P\left(s\right)=A+Bs^2$ with $A,B>0$ by Lemma~\ref{lem:phase-pressure-two-ended}. In particular,
\[
 r_*=R=2MB\left(A+Bs^2\right)-\frac M2\left(2Bs\right)^2=2MAB.
\]
Recalling that $s=e^\tau$ and $w=s^{\left(M-4\right)/2}P^{-\left(M-4\right)/2}$, we set $\tau_0=\tfrac12\log\left(A/B\right)$ and obtain
\[
 w\left(\tau\right)=\left(2\sqrt{AB}\right)^{-\left(M-4\right)/2}
         \left(\cosh\left(\tau-\tau_0\right)\right)^{-\left(M-4\right)/2},
\]
which, together with $2MAB=r_*$ and \eqref{eq:phase-kappa-rstar}, implies
\eqref{eq:step4-normalized-radial}.
\end{proof}

Returning to $\mathbb R^N$ by the Emden--Fowler transformation with $\Lambda=d^{-4}$, we conclude from \eqref{CD} and Theorem~\ref{thm:positive-critical-CD} that \eqref{PS} gives all positive finite-energy solutions for $\beta\leq\beta_{\mathrm{CD}}\left(a\right)$ in the attainment range, except when $a=\beta=0$. In this last case, $M=N$ and $\rho=1$, so \eqref{EL} reduces to the critical biharmonic equation in $\mathbb R^N$. By Lin's classification \cite{Lin1998}, the positive solutions are precisely the translates of \eqref{PS}.

\section{Classification of minimizers up to the Felli--Schneider curve}
\label{sec:effective-dimension-continuation}

For $M>N$, we first consider $\rho=\rho_{\mathrm{FS}}\left(M\right)$.  In fact, once we prove that every minimizer is radial in this case, the same conclusion for $\rho>\rho_{\mathrm{FS}}\left(M\right)$ follows by comparing $\mathcal A_{M,\rho}$ with $\mathcal A_{M,\rho_{\mathrm{FS}}\left(M\right)}$ on nonradial functions.  The difficulty on the Felli--Schneider curve is that the linearized equation at the radial minimizer has $N$ additional solutions in the first angular mode.  By applying the Jacobi transformation $y=\tanh\tau$, we can take the centered radial minimizer to be a constant.  We shall prove by polarization that, up to a rotation, any nonradial minimizer is strictly increasing in $\theta_N$ for every fixed $y$.  We then use the equation and the second variation at this minimizer to derive a contradiction.

\subsection{The Jacobi compactification}\label{sec:step5-compactification}

We compare the numbers $\gamma_j\left(\rho_{\mathrm{FS}}\left(M\right)\right)$ defined by \eqref{eq:phase-physical-angular-degree-identity} with the degrees $j$ of the corresponding spherical harmonics.
\begin{lemma}
\label{lem:threshold-angular-orders}
Let $M>N\geq5$. Then
\[
 \rho_{\mathrm{FS}}\left(M\right)-1=\frac{M-N}{N-1}>0,\qquad
 \gamma_0\left(\rho_{\mathrm{FS}}\left(M\right)\right)=0\quad\text{and}\quad
 \gamma_1\left(\rho_{\mathrm{FS}}\left(M\right)\right)=1.
\]
For every integer $j\geq2$,
\begin{equation}\label{eq:threshold-order-gap}
 \gamma_j\left(\rho_{\mathrm{FS}}\left(M\right)\right)-j
 =\frac{j\left(j-1\right)\left(M-N\right)}
 {\left(N-1\right)\left(\gamma_j\left(\rho_{\mathrm{FS}}\left(M\right)\right)+j+M-2\right)}>0.
\end{equation}
In particular, $\gamma_2\left(\rho_{\mathrm{FS}}\left(M\right)\right)>2$ and
$\gamma_3\left(\rho_{\mathrm{FS}}\left(M\right)\right)>3$.
\end{lemma}

\begin{proof}
Subtracting $j\left(j+M-2\right)$ from both sides of \eqref{eq:phase-physical-angular-degree-identity} and using \eqref{eq:fs-value}, we have
{\small\begin{align*}
\left(\gamma_j\left(\rho_{\mathrm{FS}}\left(M\right)\right)-j\right)
  \left(\gamma_j\left(\rho_{\mathrm{FS}}\left(M\right)\right)+j+M-2\right)&=\rho_{\mathrm{FS}}\left(M\right)j\left(j+N-2\right)-j\left(j+M-2\right)\\
 &=\frac{j\left(j-1\right)\left(M-N\right)}{N-1}.
\end{align*}}
Since $\gamma_j\left(\rho_{\mathrm{FS}}\left(M\right)\right)+j+M-2>0$, the first factor vanishes for $j=0,1$ and is given by \eqref{eq:threshold-order-gap} for $j\geq2$.
\end{proof}

In the following, we write $r=\left(1-y^2\right)^{1/2}=\operatorname{sech}\tau$ and introduce the probability measure $\mathrm d\nu_{N,M}$ on $\left(-1,1\right)\times\mathbb S^{N-1}$ by
\begin{equation}\label{eq:jacobi-probability-measure}
 \mathrm{d}\nu_{N,M}=\mathrm{d}\varpi_M\left(y\right)\,\mathrm{d}\sigma_N
 \quad\text{with}\quad
 \mathrm{d}\varpi_M\left(y\right)=\mathfrak c_M\left(1-y^2\right)^{\left(M-2\right)/2}\,\mathrm{d}y
\end{equation}
and $\mathfrak c_M^{-1}=\int_{-1}^1\left(1-y^2\right)^{\left(M-2\right)/2}\,\mathrm{d}y$.
We consider the Friedrichs realization of \eqref{eq:phase-physical-suspension-generator} in $L^2\left(\mathrm d\nu_{N,M}\right)$ and define $\mathcal P_{M,\rho}^{\mathrm{Jac}}$ by \eqref{eq:phase-physical-compact-Paneitz} in the sense of the spectral calculus.
\begin{proposition}
\label{prop:phase-physical-compactification}
Let $M>N\geq5$ and $\rho>0$. For $n,j\geq0$ and each spherical harmonic $Y_{j,m}$ in \eqref{eq:spherical-harmonic-basis}, we set
\begin{equation}\label{eq:phase-physical-compact-basis}
 \Phi^{\rho}_{n,j,m}\left(y,\theta\right)
 =\left(1-y^2\right)^{\gamma_j\left(\rho\right)/2}
 C_n^{\gamma_j\left(\rho\right)+\left(M-1\right)/2}\left(y\right)Y_{j,m}\left(\theta\right).
\end{equation}
Here $C_n^{\gamma_j\left(\rho\right)+\left(M-1\right)/2}$ denotes the Gegenbauer polynomial as in Lemma~\ref{lem:FS-channel-classification}.  Then, up to normalization, the functions in \eqref{eq:phase-physical-compact-basis} form an orthonormal basis of $L^2\left(\mathrm d\nu_{N,M}\right)$ and satisfy
\begin{empheq}[left=\empheqlbrace]{align}
 &\mathcal L_{M,\rho}^{\mathrm{Jac}}\Phi^{\rho}_{n,j,m}
 =\left(n+\gamma_j\left(\rho\right)\right)\left(n+\gamma_j\left(\rho\right)+M-1\right)\Phi^{\rho}_{n,j,m},
 \label{eq:phase-physical-compact-spectrum}\\
 &\mathcal P_{M,\rho}^{\mathrm{Jac}}\Phi^{\rho}_{n,j,m}
 =\Lambda_M\left(n+\gamma_j\left(\rho\right)\right)\Phi^{\rho}_{n,j,m}.
 \label{eq:phase-physical-Paneitz-spectrum}
\end{empheq}
Denoting the Fourier coefficients of $F$ with respect to this orthonormal basis by $F_{n,j,m}$, we have
\[
 D\left(\left(\mathcal P_{M,\rho}^{\mathrm{Jac}}\right)^{1/2}\right)
 =\left\{F\in L^2\left(\mathrm d\nu_{N,M}\right)\mid
 \sum_{n,j,m}\Lambda_M\left(n+\gamma_j\left(\rho\right)\right)\left|F_{n,j,m}\right|^2<\infty\right\}.
\]
In particular, this form domain coincides with $D\left(\mathcal L_{M,\rho}^{\mathrm{Jac}}\right)$ and the two graph norms are equivalent.  For either $\mathcal L_{M,\rho}^{\mathrm{Jac}}$ or $\mathcal P_{M,\rho}^{\mathrm{Jac}}$, the finite linear combinations of $\Phi^\rho_{n,j,m}$ are dense in the domain of the operator with respect to its graph norm.

Moreover, by the change of variables $y=\tanh\tau$ and
\begin{equation}\label{eq:phase-physical-conformal-conjugation}
 w\left(\tau,\theta\right)=\left(1-y^2\right)^{\left(M-4\right)/4}F\left(y,\theta\right)
\end{equation}
we obtain a one-to-one correspondence between the above form domain and $\mathcal H_{M,\rho}$ such that
\begin{empheq}[left=\empheqlbrace]{align}
 &\mathcal A_{M,\rho}\left(w\right)
 =\mathfrak c_M^{-1}\left\|\left(\mathcal P_{M,\rho}^{\mathrm{Jac}}\right)^{1/2}F\right\|_{L^2\left(\mathrm d\nu_{N,M}\right)}^2,
 \label{eq:phase-physical-compact-energy}\\
 &\int_{\mathbb R\times\mathbb S^{N-1}}\left|w\right|^{2M/\left(M-4\right)}
 \,\mathrm{d}\tau\,\mathrm{d}\sigma_N
 =\mathfrak c_M^{-1}\int_{\left(-1,1\right)\times\mathbb S^{N-1}}\left|F\right|^{2M/\left(M-4\right)}\,\mathrm{d}\nu_{N,M}.
 \label{eq:phase-physical-compact-mass}
\end{empheq}
Thus, for $\int_{\mathbb R\times\mathbb S^{N-1}}\left|w\right|^p\,\mathrm d\tau\,\mathrm d\sigma_N=1$, we have $\int_{\left(-1,1\right)\times\mathbb S^{N-1}}\left|F\right|^p\,\mathrm d\nu_{N,M}=\mathfrak c_M$, i.e., $\mathfrak c_M^{-1/p}F$ has unit $L^p\left(\mathrm d\nu_{N,M}\right)$ norm.
\end{proposition}

\begin{proof}
For a fixed spherical harmonic $Y_{j,m}$ with $\left\|Y_{j,m}\right\|_{L^2\left(\mathrm d\sigma_N\right)}=1$, we write $F=r^{\gamma_j\left(\rho\right)}f\left(y\right)Y_{j,m}$.  By \eqref{eq:jacobi-probability-measure}, we have
\[
 \left\|r^{\gamma_j\left(\rho\right)}fY_{j,m}\right\|_{L^2\left(\mathrm d\nu_{N,M}\right)}^2
 =\mathfrak c_M\int_{-1}^1\left|f\left(y\right)\right|^2
 \left(1-y^2\right)^{\gamma_j\left(\rho\right)+\left(M-2\right)/2}\,\mathrm dy .
\]
Since $r>0$ for $-1<y<1$, every $L^2\left(\mathrm d\nu_{N,M}\right)$ function in this mode can be written in the above form.  The choice of the power of $r$ follows from the fact that the coefficient of $r^{-2}f$ in the equation for $f$ is
\[
 \rho\lambda_j-\gamma_j\left(\rho\right)\left(\gamma_j\left(\rho\right)+M-2\right)=0
\]
by \eqref{eq:phase-physical-angular-degree-identity}.  Indeed, using $r\partial_y r=-y$, we obtain
{\small\begin{align*}
\mathcal L_{M,\rho}^{\mathrm{Jac}}
       \left(r^{\gamma_j\left(\rho\right)}fY_{j,m}\right)=\frac{Y_{j,m}\left[-\left(1-y^2\right)f''
       +\left(M+2\gamma_j\left(\rho\right)\right)yf'
       +\gamma_j\left(\rho\right)\left(\gamma_j\left(\rho\right)+M-1\right)f\right]}{r^{\gamma_j\left(\rho\right)}}.
\end{align*}}
Thus, taking $f=C_n^{\gamma_j\left(\rho\right)+\left(M-1\right)/2}$ in the above equality and applying the Gegenbauer equation, we obtain the eigenvalue
\[
 n\left(n+2\gamma_j\left(\rho\right)+M-1\right)+\gamma_j\left(\rho\right)\left(\gamma_j\left(\rho\right)+M-1\right)
 =\left(n+\gamma_j\left(\rho\right)\right)\left(n+\gamma_j\left(\rho\right)+M-1\right).
\]
On the other hand, the weight $\left(1-y^2\right)^{\gamma_j\left(\rho\right)+\left(M-2\right)/2}$ in the first integral is exactly the weight for the orthogonality of these Gegenbauer polynomials.  Hence, by their completeness for each fixed $j,m$ and the completeness of the spherical harmonics, we obtain the desired orthonormal basis after normalization.

To justify the eigenvalue equation for the Friedrichs realization, we need only consider $y$ near $\pm1$.  In fact, $\mathrm d\varpi_M\asymp r^{M-1}\,\mathrm dr$ near either pole,
\[
 r^{\gamma_j\left(\rho\right)}f\left(y\right)=O\left(r^{\gamma_j\left(\rho\right)}\right)
 \qquad\text{and}\qquad
 \partial_r\left(r^{\gamma_j\left(\rho\right)}f\left(y\right)\right)
 =O\left(r^{\gamma_j\left(\rho\right)-1}\right).
\]
Since $r^2\left|\partial_y F\right|^2=y^2\left|\partial_r F\right|^2$, both the radial part and the angular part of the Dirichlet integral over $0<r<2\varepsilon$ are bounded by
\[
 C\int_0^{2\varepsilon}r^{M+2\gamma_j\left(\rho\right)-3}\,\mathrm dr
 =O\left(\varepsilon^{M+2\gamma_j\left(\rho\right)-2}\right).
\]
We take a cutoff function which vanishes for $r<\varepsilon$ and is equal to one for $r>2\varepsilon$, with its derivative bounded by $C/\varepsilon$.  The term involving the derivative of the cutoff is bounded by
\[
 C\varepsilon^{-2}\int_\varepsilon^{2\varepsilon}r^{M+2\gamma_j\left(\rho\right)-1}\,\mathrm dr
 \leq C\varepsilon^{M+2\gamma_j\left(\rho\right)-2}\to0.
\]
Thus, $\Phi^\rho_{n,j,m}$ belongs to the form domain.  By density, we may test its equation against any function in this domain, which implies that $\Phi^\rho_{n,j,m}\in D\left(\mathcal L_{M,\rho}^{\mathrm{Jac}}\right)$.  We remark that the other solution, of order $r^{-\gamma_j\left(\rho\right)-\left(M-2\right)}$ near the pole, does not even belong to $L^2\left(\mathrm d\nu_{N,M}\right)$ since
\[
 \int_0^{r_0}r^{-2\gamma_j\left(\rho\right)-2\left(M-2\right)}r^{M-1}\,\mathrm dr
 =\int_0^{r_0}r^{3-M-2\gamma_j\left(\rho\right)}\,\mathrm dr=\infty.
\]
This proves \eqref{eq:phase-physical-compact-spectrum}.  For $t=n+\gamma_j\left(\rho\right)$, we have
\[
\left\{\aligned
&t\left(t+M-1\right)+\frac{M\left(M-2\right)}4
=\left(t+c_M+1\right)\left(t+c_M+2\right),\\
&t\left(t+M-1\right)+\frac{\left(M+2\right)\left(M-4\right)}4=\left(t+c_M\right)\left(t+c_M+3\right).
\endaligned\right.
\]
By \eqref{eq:phase-physical-compact-Paneitz}, the product of the right hand sides is the eigenvalue of $\mathcal P_{M,\rho}^{\mathrm{Jac}}$ on $\Phi^\rho_{n,j,m}$, which gives \eqref{eq:phase-physical-Paneitz-spectrum}.

Now, by expanding $F$ with respect to the normalized eigenfunctions, we obtain
\[
 \left\|F\right\|_{D\left(\mathcal L_{M,\rho}^{\mathrm{Jac}}\right)}^2
 =\sum_{n,j,m}\left(1+\left[\left(n+\gamma_j\left(\rho\right)\right)\left(n+\gamma_j\left(\rho\right)+M-1\right)\right]^2\right)
 \left|F_{n,j,m}\right|^2.
\]
Similarly, for $\mathcal P_{M,\rho}^{\mathrm{Jac}}$ the coefficient of $\left|F_{n,j,m}\right|^2$ is $1+\Lambda_M\left(n+\gamma_j\left(\rho\right)\right)^2$.  Hence, in either case the partial sums over $n+j\leq k$ converge to $F$ in the corresponding graph norm as $k\to\infty$ whenever $F$ belongs to the operator domain.  Moreover, since $M>4$, for all $t\geq0$ we have
\[
 1+\left[t\left(t+M-1\right)\right]^2\asymp \Lambda_M\left(t\right),
\]
which, together with \eqref{eq:phase-physical-Paneitz-spectrum}, gives the characterization of $D\left(\left(\mathcal P_{M,\rho}^{\mathrm{Jac}}\right)^{1/2}\right)$.

It remains to prove the assertions concerning \eqref{eq:phase-physical-conformal-conjugation}.  As in the proof of Lemma~\ref{lem:FS-channel-classification}, we set $b=c_M+\gamma_j\left(\rho\right)$ and use $J_b$ defined by \eqref{eq:gegenbauer-operator-Jb}.  For $F=r^{\gamma_j\left(\rho\right)}f\left(y\right)Y_{j,m}$ as above, we have
\[
 \mathcal L_{M,\rho}^{\mathrm{Jac}}F
 =r^{\gamma_j\left(\rho\right)}Y_{j,m}\left[J_b+\gamma_j\left(\rho\right)\left(\gamma_j\left(\rho\right)+M-1\right)\right]f.
\]
Thus, the two factors in \eqref{eq:phase-physical-compact-Paneitz} acting on $F$ reduce to $J_b+\left(b+1\right)\left(b+2\right)$ and $J_b+b\left(b+3\right)$ acting on $f$, respectively.  Since $r^{c_M}F=r^bfY_{j,m}$, by \eqref{eq:gegenbauer-cylinder-conjugation} we obtain
\[
 \mathcal P_{M,\rho}\left(r^{c_M}F\right)
 =r^{b+4}Y_{j,m}\left[J_b+b\left(b+3\right)\right]\left[J_b+\left(b+1\right)\left(b+2\right)\right]f
 =r^{c_M+4}\mathcal P_{M,\rho}^{\mathrm{Jac}}F.
\]
The above calculation holds for any smooth $f$ in $\left(-1,1\right)$.  Thus, by expanding in spherical harmonics, we obtain the same identity for smooth $F$ supported away from the poles.  If $F$ is a finite linear combination of the functions in \eqref{eq:phase-physical-compact-basis}, the identity still holds and $w=r^{c_M}F$ decays exponentially together with its derivatives as $\left|\tau\right|\to\infty$.  In particular, we may integrate by parts on the cylinder.  Using $\mathrm d\tau=r^{-2}\,\mathrm dy$ and $2c_M+4=c_Mp=M$, we have
\begin{align*}
\int_{\mathbb R\times\mathbb S^{N-1}}w\mathcal P_{M,\rho}w\,\mathrm d\tau\,\mathrm d\sigma_N&=\int_{\left(-1,1\right)\times\mathbb S^{N-1}}F\mathcal P_{M,\rho}^{\mathrm{Jac}}F\,r^{2c_M+2}\,\mathrm dy\,\mathrm d\sigma_N\\
 &=\mathfrak c_M^{-1}\left\langle F,\mathcal P_{M,\rho}^{\mathrm{Jac}}F\right\rangle_{L^2\left(\mathrm d\nu_{N,M}\right)}
\end{align*}
and
\begin{align*}
\int_{\mathbb R\times\mathbb S^{N-1}}\left|w\right|^p\,\mathrm d\tau\,\mathrm d\sigma_N
 &=\int_{\left(-1,1\right)\times\mathbb S^{N-1}}\left|F\right|^p r^{c_Mp-2}\,\mathrm dy\,\mathrm d\sigma_N\\
 &=\mathfrak c_M^{-1}\int_{\left(-1,1\right)\times\mathbb S^{N-1}}\left|F\right|^p\,\mathrm d\nu_{N,M}.
\end{align*}
Hence, both \eqref{eq:phase-physical-compact-energy} and \eqref{eq:phase-physical-compact-mass} hold for such $F$.

By the density proved above and \eqref{eq:phase-physical-compact-energy}, the map $F\mapsto r^{c_M}F$ extends to the whole form domain and its image is closed in $\mathcal H_{M,\rho}$.  Conversely, for any $w\in C_c^\infty\left(\mathbb R\times\mathbb S^{N-1}\right)$, we take $F=r^{-c_M}w$.  Since $F$ is smooth and vanishes near both poles, we have
\[
 F\in D\left(\mathcal L_{M,\rho}^{\mathrm{Jac}}\right)
 =D\left(\left(\mathcal P_{M,\rho}^{\mathrm{Jac}}\right)^{1/2}\right).
\]
For the partial sums $F_k$ of $F$, $r^{c_M}F_k$ converges in $\mathcal H_{M,\rho}$ by the energy identity and converges to $w$ in $L^2_{\mathrm{loc}}$ by the change of variables.  Thus, the image contains $C_c^\infty\left(\mathbb R\times\mathbb S^{N-1}\right)$ and hence coincides with $\mathcal H_{M,\rho}$.  Finally, since $p<2N/\left(N-4\right)$, the embedding of $\mathcal H_{M,\rho}$ into $L^p$ is continuous.  Applying the mass identity to $F_k-F_\ell$ and passing to the limit, we obtain the same identity on the whole form domain.
\end{proof}

As a consequence of Lemma~\ref{lem:radial-profile} and \eqref{eq:phase-physical-conformal-conjugation}, the centered radial minimizer is transformed into a constant.  Moreover, since
\[
 \cosh\left(\tau-\tau_0\right)=\cosh\tau\cosh\tau_0\left(1-y\tanh\tau_0\right),
\]
by taking $\eta=\tanh\tau_0$ we see that the positive multiples of its translates correspond to
\begin{equation}\label{eq:phase-physical-equality-family}
 F\left(y,\theta\right)=C\left(1-\eta y\right)^{-\left(M-4\right)/2}
 \quad\text{with}\quad C>0\quad\text{and}\quad -1<\eta<1.
\end{equation}
Taking $F=1$ in the quotient and using $\mathcal P_{M,\rho}^{\mathrm{Jac}}1=\Lambda_M\left(0\right)$, we obtain 
$$
S_M^{\mathrm{rad}}=\mathfrak c_M^{-1+2/p}\Lambda_M\left(0\right)=\mathfrak c_M^{-4/M}\Lambda_M\left(0\right).
$$

To apply polarization to the dual problem, we need an integral representation of $\left(\mathcal P_{M,\rho}^{\mathrm{Jac}}\right)^{-1}$.  In view of \eqref{eq:phase-physical-compact-spectrum}, we introduce, for $0<t<1$,
\begin{equation}\label{eq:jacobi-poisson-semigroup}
 T_t=t^{\sqrt{\mathcal L_{M,\rho}^{\mathrm{Jac}}+\left(M-1\right)^2/4}-\left(M-1\right)/2}.
\end{equation}
The Dirichlet form associated with $\mathcal L_{M,\rho}^{\mathrm{Jac}}$ is given by
\[
 \int_{\left(-1,1\right)\times\mathbb S^{N-1}}\left(\left(1-y^2\right)\left|\partial_y F\right|^2+
 \frac{\rho}{1-y^2}\left|\nabla_\theta F\right|^2\right)\,\mathrm{d}\nu_{N,M}.
\]
Since $\mathcal L_{M,\rho}^{\mathrm{Jac}}1=0$, the associated heat semigroup preserves both positivity and constants.  By subordination the same holds for $T_t$.  On the other hand, $T_t\Phi_{n,j,m}^{\rho}=t^{n+\gamma_j\left(\rho\right)}\Phi_{n,j,m}^{\rho}$.  Thus, using the beta integral
\[
 \frac16\int_0^1 t^{n+\gamma_j\left(\rho\right)+\left(M-4\right)/2-1}\left(1-t\right)^3\,\mathrm{d}t
 =\Lambda_M\left(n+\gamma_j\left(\rho\right)\right)^{-1},
\]
we obtain by the spectral theorem that
\begin{equation}\label{eq:phase-physical-beta-resolvent}
 \left(\mathcal P_{M,\rho}^{\mathrm{Jac}}\right)^{-1}
 =\frac16\int_0^1t^{\left(M-4\right)/2-1}\left(1-t\right)^3T_t\,\mathrm{d}t.
\end{equation}

In the rest of this section, we fix $M>N\geq5$ and take $\rho=\rho_{\mathrm{FS}}\left(M\right)$ unless otherwise specified.  We denote the constants in the two second-order factors of \eqref{eq:phase-physical-compact-Paneitz} by
\begin{equation}\label{eq:jacobi-factor-shifts}
 c_1=\frac{M\left(M-2\right)}4
 \quad\text{and}\quad
 c_2=\frac{\left(M+2\right)\left(M-4\right)}4.
\end{equation}
For a positive solution $F$ we take $K=\left(\mathcal L_{M,\rho_{\mathrm{FS}}\left(M\right)}^{\mathrm{Jac}}+c_2\right)F$ as in \eqref{eq:jacobi-auxiliary-K}.  To prove that every positive minimizer $F$ with $\int_{\left(-1,1\right)\times\mathbb S^{N-1}}F^p\,\mathrm d\nu_{N,M}=1$ is independent of $\theta$, we shall construct variations tangent to this constraint and determine the angular symmetry of $F$ by polarization.

\subsection{The factored angular commutator}

\begin{proposition}
\label{prop:phase-endpoint-angular-commutator}
Let $M>N\geq5$. For
$1\leq i\leq N$, we set
\begin{equation}\label{eq:jacobi-angular-fields}
 \psi_i\left(y,\theta\right)=r\theta_i,\qquad
 Z_i u=\nabla_\theta\theta_i\cdot\nabla_\theta u
 \quad\text{and}\quad
 X_i u=-yr\theta_i u_y+\frac{\rho_{\mathrm{FS}}\left(M\right)}{r}Z_i u.
\end{equation}
The first-order operators $D_i^\pm$ and the angular operator $E_i$ are given by
\begin{empheq}[left=\empheqlbrace]{align}
 &D_i^-u=X_iu-c_M\psi_i u
 \quad\text{and}\quad D_i^+u=X_iu-\left(c_M+4\right)\psi_i u,
 \label{eq:phase-endpoint-conformal-derivatives}\\
 &E_iu=2\rho_{\mathrm{FS}}\left(M\right)\left(\rho_{\mathrm{FS}}\left(M\right)-1\right)r^{-3}
 \left(Z_iu-\theta_i\left(-\Delta_\theta\right)u\right).
 \label{eq:phase-endpoint-angular-defect}
\end{empheq}
For smooth $u$ supported away from the poles,
\begin{eqnarray}
\left[\mathcal L_{M,\rho_{\mathrm{FS}}\left(M\right)}^{\mathrm{Jac}},X_i\right]u
 =-2\psi_i\mathcal L_{M,\rho_{\mathrm{FS}}\left(M\right)}^{\mathrm{Jac}}u-\left(M-2\right)X_i u+E_i u,
 \label{eq:phase-endpoint-generator-commutator}
\end{eqnarray}
and
{\small\begin{eqnarray}
\mathcal P_{M,\rho_{\mathrm{FS}}\left(M\right)}^{\mathrm{Jac}} D_i^-u-D_i^+\mathcal P_{M,\rho_{\mathrm{FS}}\left(M\right)}^{\mathrm{Jac}}u
 =\mathcal L_{M,\rho_{\mathrm{FS}}\left(M\right)}^{\mathrm{Jac}}E_i u+E_i\mathcal L_{M,\rho_{\mathrm{FS}}\left(M\right)}^{\mathrm{Jac}}u+2c_2E_i u.
 \label{eq:phase-endpoint-Paneitz-intertwining}
\end{eqnarray}}
If $F>0$ is a finite-energy solution of $\mathcal P_{M,\rho_{\mathrm{FS}}\left(M\right)}^{\mathrm{Jac}} F=\Lambda F^{p-1}$ at the threshold, then
\begin{equation}\label{eq:phase-endpoint-conformal-tangency}
 \int_{\left(-1,1\right)\times\mathbb S^{N-1}} F^{p-1}D_i^-F\,\mathrm{d}\nu_{N,M}=0.
\end{equation}
\end{proposition}

\begin{proof}
Since $\psi_i=r\theta_i$ belongs to the first angular mode and $\rho_{\mathrm{FS}}\left(M\right)\left(N-1\right)=M-1$, by \eqref{eq:phase-physical-compact-spectrum} and the product rule we have
\[
 \mathcal L_{M,\rho_{\mathrm{FS}}\left(M\right)}^{\mathrm{Jac}}\psi_i=M\psi_i\quad\text{and}\quad
 \left[\mathcal L_{M,\rho_{\mathrm{FS}}\left(M\right)}^{\mathrm{Jac}},\psi_i\right]u=M\psi_i u-2X_iu.
\]
We first calculate the commutator of $-\Delta_\theta$ with $Z_i$.  In fact, by applying the bilinear Bochner formula on $\mathbb S^{N-1}$ to $\theta_i$ and $u$ and using
\[
 \nabla_\theta^2\theta_i=-\theta_i g_{\mathbb S^{N-1}}\qquad\text{and}\qquad
 \operatorname{Ric}_{\mathbb S^{N-1}}=\left(N-2\right)g_{\mathbb S^{N-1}},
\]
we obtain
\[
 \Delta_\theta\left(Z_i u\right)-Z_i\Delta_\theta u
 =-2\theta_i\Delta_\theta u+\left(2\left(N-2\right)-\left(N-1\right)\right)Z_i u.
\]
Thus, together with $-\Delta_\theta\theta_i=\left(N-1\right)\theta_i$, we have
\[
 \left[-\Delta_\theta,\theta_i\right]u=\left(N-1\right)\theta_i u-2Z_iu
 \quad\text{and}\quad
 \left[-\Delta_\theta,Z_i\right]u=-2\theta_i\left(-\Delta_\theta\right)u-\left(N-3\right)Z_iu.
\]
By inserting the above two identities into $\left[\mathcal L_{M,\rho_{\mathrm{FS}}\left(M\right)}^{\mathrm{Jac}},X_i\right]u$, we see that the mixed derivative $Z_i\partial_y u$ disappears since
\[
 -2r^2\partial_y\left(\frac{\rho_{\mathrm{FS}}\left(M\right)}r\right)
 +\frac{2\rho_{\mathrm{FS}}\left(M\right)y}r=0.
\]
The terms involving $u_{yy}$ and $u_y$ are $2r^3\theta_i u_{yy}-\left(M+2\right)yr\theta_i u_y$.  For the angular part we obtain
\[
\begin{aligned}
 &\frac{2\rho_{\mathrm{FS}}\left(M\right)}{r^3}
 \left(y^2-\rho_{\mathrm{FS}}\left(M\right)\right)\theta_i\left(-\Delta_\theta\right)u
 +\frac{\rho_{\mathrm{FS}}\left(M\right)}{r^3}
 \left[2\left(\rho_{\mathrm{FS}}\left(M\right)-1\right)-\left(M-2\right)r^2\right] Z_i u\\
 &\quad=-\frac{\rho_{\mathrm{FS}}\left(M\right)}r
 \left[2\theta_i\left(-\Delta_\theta\right)u+\left(M-2\right)Z_i u\right]+E_i u,
\end{aligned}
\]
which gives \eqref{eq:phase-endpoint-generator-commutator}.

To prove \eqref{eq:phase-endpoint-Paneitz-intertwining}, we write
\[
 \mathcal P_{M,\rho_{\mathrm{FS}}\left(M\right)}^{\mathrm{Jac}}=\left(\mathcal L_{M,\rho_{\mathrm{FS}}\left(M\right)}^{\mathrm{Jac}}\right)^2+\left(c_1+c_2\right)\mathcal L_{M,\rho_{\mathrm{FS}}\left(M\right)}^{\mathrm{Jac}}+\Lambda_M\left(0\right).
\]
Hence, for $A=X_i$ or $A=\psi_i$ acting by multiplication in the latter case, we have
\begin{align*}
 \left[\mathcal P_{M,\rho_{\mathrm{FS}}\left(M\right)}^{\mathrm{Jac}},A\right] &=\mathcal L_{M,\rho_{\mathrm{FS}}\left(M\right)}^{\mathrm{Jac}}\left[\mathcal L_{M,\rho_{\mathrm{FS}}\left(M\right)}^{\mathrm{Jac}},A\right]+\left[\mathcal L_{M,\rho_{\mathrm{FS}}\left(M\right)}^{\mathrm{Jac}},A\right]\mathcal L_{M,\rho_{\mathrm{FS}}\left(M\right)}^{\mathrm{Jac}}\\
 &\quad{}+\left(c_1+c_2\right)\left[\mathcal L_{M,\rho_{\mathrm{FS}}\left(M\right)}^{\mathrm{Jac}},A\right].
\end{align*}
Applying the above identity to $X_i$ and $\psi_i$, respectively, and using $2\left(c_1+c_2\right)+4=M\left(M-2\right)$, $4\Lambda_M\left(0\right)=c_M M\left(M+c_1+c_2\right)$ and $c_1-c_2=2$, we obtain
\begin{align*}
 \mathcal P_{M,\rho_{\mathrm{FS}}\left(M\right)}^{\mathrm{Jac}}D_i^--D_i^+\mathcal P_{M,\rho_{\mathrm{FS}}\left(M\right)}^{\mathrm{Jac}}&=\left[\mathcal P_{M,\rho_{\mathrm{FS}}\left(M\right)}^{\mathrm{Jac}},X_i\right]-c_M\left[\mathcal P_{M,\rho_{\mathrm{FS}}\left(M\right)}^{\mathrm{Jac}},\psi_i\right]\\ &\quad+4\psi_i\mathcal P_{M,\rho_{\mathrm{FS}}\left(M\right)}^{\mathrm{Jac}}\\
&=\mathcal L_{M,\rho_{\mathrm{FS}}\left(M\right)}^{\mathrm{Jac}}E_i+E_i\mathcal L_{M,\rho_{\mathrm{FS}}\left(M\right)}^{\mathrm{Jac}}+2c_2E_i.
\end{align*}
Finally, by the definition of $X_i$, we have
\[
 \operatorname{div}_{\nu_{N,M}}X_i
 =-\mathcal L_{M,\rho_{\mathrm{FS}}\left(M\right)}^{\mathrm{Jac}}\psi_i
 =-M\psi_i.
\]
We apply this identity to $F^p$ with a cutoff near $y=\pm1$.  Since $F$ is bounded by Lemma~\ref{lem:phase-two-ended-expansion} and $X_i r=y^2\theta_i$, the integral involving the derivative of the cutoff is bounded by
\[
 C\delta^{-1}\int_\delta^{2\delta}r^{M-1}\,\mathrm dr=O\left(\delta^{M-1}\right)\to0.
\]
Thus, by $X_i\left(F^p\right)=pF^{p-1}X_iF$ and $M/p=c_M$, we have
\begin{align*}
 \int_{\left(-1,1\right)\times\mathbb S^{N-1}} F^{p-1}X_iF\,\mathrm{d}\nu_{N,M} &=\frac Mp\int_{\left(-1,1\right)\times\mathbb S^{N-1}}\psi_i F^p\,\mathrm{d}\nu_{N,M}\\
 &=c_M\int_{\left(-1,1\right)\times\mathbb S^{N-1}}\psi_i F^p\,\mathrm{d}\nu_{N,M}.
\end{align*}
This proves \eqref{eq:phase-endpoint-conformal-tangency} by the definition of $D_i^-$.
\end{proof}

\subsection{Angular kernels and polarization}

\begin{lemma}
\label{lem:phase-endpoint-skew-product-foundation}
Let $M>N\geq5$.  At $\rho=\rho_{\mathrm{FS}}\left(M\right)$, we denote by $h_t$, $K_u$ and $\mathcal G_{N,M}$ the integral kernels of
\[
 e^{-t\mathcal L_{M,\rho_{\mathrm{FS}}\left(M\right)}^{\mathrm{Jac}}},\qquad
 T_{e^{-u}}\qquad\text{and}\qquad
 \left(\mathcal P_{M,\rho_{\mathrm{FS}}\left(M\right)}^{\mathrm{Jac}}\right)^{-1},
\]
respectively, with respect to the measure in \eqref{eq:jacobi-probability-measure}, where $T_t$ and the inverse operator are given by \eqref{eq:jacobi-poisson-semigroup} and \eqref{eq:phase-physical-beta-resolvent}.  Then these kernels are positive and jointly continuous for interior points away from the diagonal.  Moreover, denoting $z=\theta\cdot\varphi$, we have
\[
 \partial_z h_t\left(y,\eta,z\right)>0,\qquad
 \partial_z K_u\left(y,\eta,z\right)>0\quad\text{and}\quad
 \partial_z\mathcal G_{N,M}\left(y,\eta,z\right)>0
\]
whenever $t,u>0$ and $-1<y,\eta,z<1$.
\end{lemma}

\begin{proof}
For fixed $y,\eta\in\left(-1,1\right)$ and $t>0$, by Lemma~\ref{lem:angular-bridge-approximation} we have
\[
 h_t\left(y,\eta,z\right)
 =h_t^y\left(y,\eta\right)\,\mathbf E_{y,\eta}^{\,t}\left[q_A\left(z\right)\right]
 \quad\text{with}\quad
 A=\rho_{\mathrm{FS}}\left(M\right)\int_0^t\frac{\mathrm ds}{1-Y_s^2}
\]
as in \eqref{eq:jacobi-bridge-random-times}.  We remark that in comparing two values of $z$ we can take the same Jacobi bridge $Y$ from $y$ to $\eta$.  In particular, on each path the time $A$ is independent of $z$ and $A\geq\rho_{\mathrm{FS}}\left(M\right)t>0$.  Since $\partial_z q_s\left(z\right)>0$ for every $s>0$ and $-1<z<1$, by differentiating with respect to $z$ we obtain
\[
 \partial_z h_t\left(y,\eta,z\right)
 =h_t^y\left(y,\eta\right)\,\mathbf E_{y,\eta}^{\,t}\left[\partial_z q_A\left(z\right)\right]>0.
\]
By the subordination formula for $T_{e^{-u}}$, $\partial_z K_u$ is a positive weighted integral of $\partial_z h_t$ and hence is strictly positive.  Thus, taking $t=e^{-u}$ in \eqref{eq:phase-physical-beta-resolvent}, we have
\[
 \partial_z\mathcal G_{N,M}\left(y,\eta,z\right)
 =\frac16\int_0^\infty e^{-c_Mu}\left(1-e^{-u}\right)^3
 \partial_z K_u\left(y,\eta,z\right)\,\mathrm du>0.
\]
The positivity and continuity of the kernels and the differentiations under the integrals follow from Lemma~\ref{lem:angular-bridge-approximation}.
\end{proof}

\begin{lemma}
\label{lem:phase-endpoint-common-axis-order}
Let $I$ be an interval and $u\in C\left(I\times\mathbb S^{N-1}\right)$.  For $\omega\in\mathbb S^{N-1}$, we denote the hemisphere and the corresponding reflection by
\[
 H_\omega=\left\{\theta\in\mathbb S^{N-1}\mid\theta\cdot\omega>0\right\}
 \quad\text{and}\quad
 \sigma_\omega\theta=\theta-2\left(\theta\cdot\omega\right)\omega,
\]
respectively.  Suppose that for each $\omega\in\mathbb S^{N-1}$ either
\[
 u\left(y,\theta\right)\geq u\left(y,\sigma_\omega\theta\right)
 \quad\hbox{for every }\left(y,\theta\right)\in I\times H_\omega
\]
or the reverse inequality holds for every $\left(y,\theta\right)\in I\times H_\omega$.  If $u$ depends on $\theta$, then there exist $e\in\mathbb S^{N-1}$ and $U\in C\left(I\times\left[-1,1\right]\right)$ such that
\[
 u\left(y,\theta\right)=U\left(y,\theta\cdot e\right)
 \quad\text{with }U\left(y,\cdot\right)\text{ nondecreasing for every }y\in I.
\]
In particular, the direction $e$ is independent of $y$.
\end{lemma}

\begin{proof}
Since $u$ depends on $\theta$, we may fix $y_0\in I$ such that $v\left(\theta\right)=u\left(y_0,\theta\right)$ is nonconstant.  As in \cite[Proposition~2.4]{WethReflection} and \cite{BrockSolynin}, we consider
\[
 m=\int_{\mathbb S^{N-1}}\theta v\left(\theta\right)\,\mathrm d\sigma_N\left(\theta\right).
\]
For any $\omega\in\mathbb S^{N-1}$, by changing $\theta$ into $\sigma_\omega\theta$ on the opposite hemisphere, we have
\[
 m\cdot\omega=\int_{H_\omega}\left(\theta\cdot\omega\right)
 \left(v\left(\theta\right)-v\left(\sigma_\omega\theta\right)\right)\,\mathrm d\sigma_N\left(\theta\right).
\]
To see that $m\ne0$, we choose $\theta_1,\theta_2\in\mathbb S^{N-1}$ such that $v\left(\theta_1\right)>v\left(\theta_2\right)$ and take $\omega=\left(\theta_1-\theta_2\right)/\left|\theta_1-\theta_2\right|$.  Since $\theta_1\cdot\omega=\left|\theta_1-\theta_2\right|/2>0$ and $\sigma_\omega\theta_1=\theta_2$, by our assumption the integrand is nonnegative in $H_\omega$ and strictly positive in a neighborhood of $\theta_1$.  Thus, $m\cdot\omega>0$.

Now, we take $e=m/\left|m\right|$.  For each $\omega$ with $e\cdot\omega>0$, the inequality $v\left(\theta\right)\leq v\left(\sigma_\omega\theta\right)$ on $H_\omega$ would imply $m\cdot\omega\leq0$.  Hence, by the assumption on $u$, we have
\[
 u\left(y,\theta\right)\geq u\left(y,\sigma_\omega\theta\right)
 \quad\text{for all }\left(y,\theta\right)\in I\times H_\omega.
\]
For $e\cdot\omega<0$ we obtain the reverse inequality by taking $-\omega$ instead of $\omega$.  For $e\cdot\omega=0$ both inequalities hold by continuity with respect to $\omega$.

Thus, for any $\theta_1\ne\theta_2$, taking again $\omega=\left(\theta_1-\theta_2\right)/\left|\theta_1-\theta_2\right|$, we obtain for every $y\in I$ that
\begin{empheq}[left=\empheqlbrace]{align}
&\theta_1\cdot e=\theta_2\cdot e\quad\Rightarrow\quad u\left(y,\theta_1\right)=u\left(y,\theta_2\right),\\
&\theta_1\cdot e>\theta_2\cdot e\quad\Rightarrow\quad u\left(y,\theta_1\right)\geq u\left(y,\theta_2\right).
\end{empheq}
This gives the desired representation of $u$, where the continuity of $U$ follows by restricting $u$ to a meridian through $e$.  Moreover, by symmetry and the above integral identity with $\omega=e$, the first moment of every nonconstant $u\left(y,\cdot\right)$ is a positive multiple of $e$, which also implies the uniqueness of $e$.
\end{proof}

\begin{theorem}
\label{thm:phase-endpoint-global-polarization}
Let $M>N\geq5$ and $p'=p/\left(p-1\right)$.  For $\rho=\rho_{\mathrm{FS}}\left(M\right)$, the Green kernel of the Paneitz operator is given by
\begin{equation}\label{eq:phase-endpoint-inverse-angular-kernel}
 \left(\mathcal P_{M,\rho_{\mathrm{FS}}\left(M\right)}^{\mathrm{Jac}}\right)^{-1}
 \left(\left(y,\theta\right),\left(\eta,\varphi\right)\right)
 =\mathcal G_{N,M}\left(y,\eta,\theta\cdot\varphi\right),
\end{equation}
where, away from the diagonal,
\begin{equation}\label{eq:phase-endpoint-inverse-kernel-strict}
 \partial_z\mathcal G_{N,M}\left(y,\eta,z\right)>0
 \quad\text{for }-1<y,\eta,z<1.
\end{equation}

With $H_\omega$ and $\sigma_\omega$ as in
Lemma~\ref{lem:phase-endpoint-common-axis-order}, we define the
polarization of $0\leq g\in L^{p'}\left(\mathrm d\nu_{N,M}\right)$ by
\begin{equation*}
 g^{H_\omega}\left(y,\theta\right)=
 \begin{cases}
  \max\left\{g\left(y,\theta\right),g\left(y,\sigma_\omega\theta\right)\right\},
  &\text{if }\theta\in H_\omega,\\
  \min\left\{g\left(y,\theta\right),g\left(y,\sigma_\omega\theta\right)\right\},
  &\text{if }\theta\notin H_\omega.
 \end{cases}
\end{equation*}
By the Sobolev inequality on the cylinder and the above change of variables, we obtain by duality
\[
 \left(\mathcal P_{M,\rho_{\mathrm{FS}}\left(M\right)}^{\mathrm{Jac}}\right)^{-1}:L^{p'}\left(\mathrm{d}\nu_{N,M}\right)\to
 L^p\left(\mathrm{d}\nu_{N,M}\right).
\]
Thus, the following pairings between $L^{p'}\left(\mathrm d\nu_{N,M}\right)$ and $L^p\left(\mathrm d\nu_{N,M}\right)$ are finite and we have
\begin{center}
\numberedformula{eq:phase-endpoint-polarization-mass}
  {\left\|g^{H_\omega}\right\|_{p'}=\left\|g\right\|_{p'}}
\end{center}
and
\begin{center}
\numberedformula{eq:phase-endpoint-polarization-HLS}
  {\left\langle g^{H_\omega},\left(\mathcal P_{M,\rho_{\mathrm{FS}}\left(M\right)}^{\mathrm{Jac}}\right)^{-1}g^{H_\omega}\right\rangle
   \geq\left\langle g,\left(\mathcal P_{M,\rho_{\mathrm{FS}}\left(M\right)}^{\mathrm{Jac}}\right)^{-1}g\right\rangle.}
\end{center}
Moreover, equality holds in \eqref{eq:phase-endpoint-polarization-HLS} if and only if either
\begin{equation}\label{eq:phase-endpoint-polarization-equality-order}
 g\left(y,\theta\right)\geq g\left(y,\sigma_\omega\theta\right)
 \quad\hbox{for a.e. }\left(y,\theta\right)\in\left(-1,1\right)\times H_\omega,
\end{equation}
or the reverse inequality holds almost everywhere in $\left(-1,1\right)\times H_\omega$.

Let $F>0$ be a global minimizer at $\rho_{\mathrm{FS}}\left(M\right)$, normalized by
\[
 \int_{\left(-1,1\right)\times\mathbb S^{N-1}} F^p\,\mathrm{d}\nu_{N,M}=1,
\]
with
$\mathcal P_{M,\rho_{\mathrm{FS}}\left(M\right)}^{\mathrm{Jac}} F=\Lambda F^{p-1}$ and $\Lambda>0$.
Then exactly one of the following two alternatives holds.
\begin{enumerate}[label=\textup{(\roman*)}]
 \item $F$ is independent of $\theta$ and has the form
 \eqref{eq:phase-physical-equality-family};
 \item there is $e\in\mathbb S^{N-1}$ such that $F$ depends on $\theta$ only through $z=\theta\cdot e$. For each $-1<y<1$, its profile $F\left(y,z\right)$ satisfies
\begin{empheq}[left=\empheqlbrace]{align}\label{eq:phase-endpoint-common-axis-profile}
&F\left(y,z_1\right)>F\left(y,z_2\right)\quad\text{for }-1\leq z_2<z_1\leq1,\\
&\partial_z F\left(y,z\right)\geq0\quad\text{for }-1<z<1.
 \end{empheq}
\end{enumerate}
\end{theorem}

\begin{proof}
By Lemma~\ref{lem:phase-endpoint-skew-product-foundation} and \eqref{eq:phase-physical-beta-resolvent}, we have \eqref{eq:phase-endpoint-inverse-angular-kernel} and \eqref{eq:phase-endpoint-inverse-kernel-strict}.  To compare the two integrals in \eqref{eq:phase-endpoint-polarization-HLS}, we observe that for any $\theta,\varphi\in H_\omega$,
\begin{equation*}
 \theta\cdot\varphi-\theta\cdot\sigma_\omega\varphi
 =2\left(\theta\cdot\omega\right)\left(\varphi\cdot\omega\right)>0.
\end{equation*}
We denote the difference of $g$ at two reflected points by
\[
 \delta_\omega g\left(y,\theta\right)
 =g\left(y,\theta\right)-g\left(y,\sigma_\omega\theta\right).
\]
We first assume that $g\geq0$ is bounded and replace $\mathcal G_{N,M}$ by $\mathcal G_{N,M}^{\left(L\right)}=\min\left\{\mathcal G_{N,M},L\right\}$.  For fixed $y,\eta\in\left(-1,1\right)$ and $\theta,\varphi\in H_\omega$, we denote
\[
 \begin{aligned}
 a&=g\left(y,\theta\right),& b&=g\left(y,\sigma_\omega\theta\right),\\
 c&=g\left(\eta,\varphi\right),& d&=g\left(\eta,\sigma_\omega\varphi\right),\\
 k_1&=\mathcal G_{N,M}^{\left(L\right)}\left(y,\eta,\theta\cdot\varphi\right),&
 k_2&=\mathcal G_{N,M}^{\left(L\right)}\left(y,\eta,\theta\cdot\sigma_\omega\varphi\right).
 \end{aligned}
\]
Then $k_1\geq k_2$ by the above observation.  Since $\sigma_\omega\theta\cdot\sigma_\omega\varphi=\theta\cdot\varphi$ and $\sigma_\omega\theta\cdot\varphi=\theta\cdot\sigma_\omega\varphi$, the four integrands obtained by reflection on $H_\omega\times H_\omega$ have the sum
\[
 k_1\left(ac+bd\right)+k_2\left(ad+bc\right)
 =\frac{k_1+k_2}{2}\left(a+b\right)\left(c+d\right)+\frac{k_1-k_2}{2}\left(a-b\right)\left(c-d\right).
\]
By the definition of $g^{H_\omega}$, $a+b$ and $c+d$ remain unchanged, while $a-b$ and $c-d$ are replaced by $\left|a-b\right|$ and $\left|c-d\right|$, respectively.  Thus, the difference of the two integrands is
\[
 \frac{k_1-k_2}2\left(\left|a-b\right|\left|c-d\right|-\left(a-b\right)\left(c-d\right)\right)\geq0.
\]
As $L\to\infty$, both pairings with the truncated kernel increase to their respective limits.  Moreover, $k_1-k_2$ increases to the difference of the two Green kernels since $\min\{s,L\}-\min\{t,L\}$ is nondecreasing in $L$ for $s\geq t$.  Hence, by the monotone convergence theorem we obtain
\begin{align}
 &\left\langle g^{H_\omega},\left(\mathcal P_{M,\rho_{\mathrm{FS}}\left(M\right)}^{\mathrm{Jac}}\right)^{-1}g^{H_\omega}\right\rangle
 -\left\langle g,\left(\mathcal P_{M,\rho_{\mathrm{FS}}\left(M\right)}^{\mathrm{Jac}}\right)^{-1}g\right\rangle\notag\\
 &=\frac12
 \int_{\left(-1,1\right)\times H_\omega}\int_{\left(-1,1\right)\times H_\omega}\left[
 \mathcal G_{N,M}\left(y,\eta,\theta\cdot\varphi\right)
 -\mathcal G_{N,M}\left(y,\eta,\theta\cdot\sigma_\omega\varphi\right)
 \right]\notag\\
 &\quad{}\times\left[
 \left|\delta_\omega g\left(y,\theta\right)\right|
 \left|\delta_\omega g\left(\eta,\varphi\right)\right|
 -\delta_\omega g\left(y,\theta\right)\delta_\omega g\left(\eta,\varphi\right)
 \right]\,\mathrm d\nu_{N,M}\left(\eta,\varphi\right)\,\mathrm d\nu_{N,M}\left(y,\theta\right)\notag\\
 &\geq0.
 \label{eq:phase-endpoint-exact-polarization-gain}
\end{align}

For any $0\leq g\in L^{p'}\left(\mathrm d\nu_{N,M}\right)$, we take $g_j=\min\left\{g,j\right\}$.  Then
\[
 \left(g_j\right)^{H_\omega}=\min\left\{g^{H_\omega},j\right\},
 \qquad
 \left|\delta_\omega g_j\right|\uparrow\left|\delta_\omega g\right|
 \quad\text{and}\quad
 \delta_\omega g_j\,\delta_\omega g\geq0.
\]
In particular, the second bracket in \eqref{eq:phase-endpoint-exact-polarization-gain} for $g_j$ increases to that for $g$.  On the other hand, $g_j\to g$ and $\left(g_j\right)^{H_\omega}\to g^{H_\omega}$ in $L^{p'}$.  Since $\left(\mathcal P_{M,\rho_{\mathrm{FS}}\left(M\right)}^{\mathrm{Jac}}\right)^{-1}$ is bounded from $L^{p'}$ to $L^p$, we may pass to the limit in both pairings.  Thus, \eqref{eq:phase-endpoint-exact-polarization-gain} holds for $g$, which proves \eqref{eq:phase-endpoint-polarization-HLS}.  We also have \eqref{eq:phase-endpoint-polarization-mass} since the two values of $g$ at reflected points are only interchanged by polarization.
    
We now consider the equality case.  Denoting
\[
 A_\pm=\left\{\left(y,\theta\right)\in\left(-1,1\right)\times H_\omega
 \mid \pm\delta_\omega g\left(y,\theta\right)>0\right\},
\]
we see that on $A_+\times A_-$ the second bracket in \eqref{eq:phase-endpoint-exact-polarization-gain} is strictly positive, since the reflected differences have opposite signs.  By \eqref{eq:phase-endpoint-inverse-kernel-strict}, the first bracket is strictly positive almost everywhere, since the exceptional pairs of coincident or antipodal angular points have measure zero.  Hence, equality implies
\[
 \left(\varpi_M\otimes\sigma_N\right)\left(A_+\right)
 \left(\varpi_M\otimes\sigma_N\right)\left(A_-\right)=0.
\]
Thus, either \eqref{eq:phase-endpoint-polarization-equality-order} or its reverse holds almost everywhere, with the same order for almost every $y$.  Conversely, either inequality implies that the second bracket vanishes almost everywhere.

We next show that for any positive minimizer $F$ as in the statement, $g=F^{p-1}$ gives equality in \eqref{eq:phase-endpoint-polarization-HLS} for every $\omega$.  Since $\left\|F\right\|_p=1$, the best constant in the Sobolev inequality for $\mathcal P_{M,\rho_{\mathrm{FS}}\left(M\right)}^{\mathrm{Jac}}$ is $\Lambda$.  Thus, for any bounded $f$, applying H\"older's inequality and then this Sobolev inequality to $\left(\mathcal P_{M,\rho_{\mathrm{FS}}\left(M\right)}^{\mathrm{Jac}}\right)^{-1}f$, we obtain
\begin{align*}
 \left\|\left(\mathcal P_{M,\rho_{\mathrm{FS}}\left(M\right)}^{\mathrm{Jac}}\right)^{-1/2}f\right\|_2^2&=\left\langle f,\left(\mathcal P_{M,\rho_{\mathrm{FS}}\left(M\right)}^{\mathrm{Jac}}\right)^{-1}f\right\rangle\\
 &\leq \left\|f\right\|_{p'}\left\|\left(\mathcal P_{M,\rho_{\mathrm{FS}}\left(M\right)}^{\mathrm{Jac}}\right)^{-1}f\right\|_p\\
&\leq\Lambda^{-1/2}\left\|f\right\|_{p'}\left\|\left(\mathcal P_{M,\rho_{\mathrm{FS}}\left(M\right)}^{\mathrm{Jac}}\right)^{-1/2}f\right\|_2.
\end{align*}
For $v\in L^{p'}\left(\mathrm d\nu_{N,M}\right)$, we take bounded truncations $v_j\to v$ in $L^{p'}$.  Taking $f=v_j-v_k$ in the above inequality, we see that $\left(\mathcal P_{M,\rho_{\mathrm{FS}}\left(M\right)}^{\mathrm{Jac}}\right)^{-1}v_j$ is a Cauchy sequence in the form norm and hence in $L^p$.  By duality its limit is $\left(\mathcal P_{M,\rho_{\mathrm{FS}}\left(M\right)}^{\mathrm{Jac}}\right)^{-1}v$.  Applying the Sobolev and H\"older inequalities again, we have
\[
 \Lambda\left\|\left(\mathcal P_{M,\rho_{\mathrm{FS}}\left(M\right)}^{\mathrm{Jac}}\right)^{-1}v\right\|_p^2
 \leq\left\langle v,\left(\mathcal P_{M,\rho_{\mathrm{FS}}\left(M\right)}^{\mathrm{Jac}}\right)^{-1}v\right\rangle
 \leq\left\|v\right\|_{p'}\left\|\left(\mathcal P_{M,\rho_{\mathrm{FS}}\left(M\right)}^{\mathrm{Jac}}\right)^{-1}v\right\|_p.
\]
It follows that $\left\langle v,\left(\mathcal P_{M,\rho_{\mathrm{FS}}\left(M\right)}^{\mathrm{Jac}}\right)^{-1}v\right\rangle\leq\Lambda^{-1}\left\|v\right\|_{p'}^2$.
    
By Proposition~\ref{prop:phase-attainment-positivity} and Lemma~\ref{lem:phase-two-ended-expansion}, $F$ is bounded and continuous on the compact suspension and smooth in the interior.  Thus, for $g=F^{p-1}$, we have
\[
 g\in L^\infty\left(\mathrm{d}\nu_{N,M}\right)\subset
 L^2\left(\mathrm{d}\nu_{N,M}\right)\cap L^{p'}\left(\mathrm{d}\nu_{N,M}\right).
\]
Moreover, by the Euler--Lagrange equation of $F$ and $\left(p-1\right)p'=p$, we obtain
\begin{equation*}
 F=\Lambda\left(\mathcal P_{M,\rho_{\mathrm{FS}}\left(M\right)}^{\mathrm{Jac}}\right)^{-1}g,
 \qquad \left\|g\right\|_{p'}=1
 \quad\text{and}\quad \left\langle g,\left(\mathcal P_{M,\rho_{\mathrm{FS}}\left(M\right)}^{\mathrm{Jac}}\right)^{-1}g\right\rangle=\Lambda^{-1}.
\end{equation*}
Hence, $g$ attains the best constant $\Lambda^{-1}$ in the dual inequality.  Since $\left\|g^{H_\omega}\right\|_{p'}=1$ for every $\omega$, strict inequality in \eqref{eq:phase-endpoint-polarization-HLS} would contradict the definition of this best constant.

For each $\omega$, by continuity of $g$ we have either \eqref{eq:phase-endpoint-polarization-equality-order} or its reverse at every point of $\left(-1,1\right)\times H_\omega$.  Thus, we can apply Lemma~\ref{lem:phase-endpoint-common-axis-order} to $g$.  If $g$ is independent of $\theta$, then so is $F$, and \eqref{eq:phase-physical-equality-family} follows from Lemma~\ref{lem:radial-profile} and \eqref{eq:phase-physical-conformal-conjugation}.
    
Suppose now that $g$ is nonradial.  Let $e$ be the direction given by the above lemma.  It remains to prove the strict monotonicity of $F$ in $\theta\cdot e$ for every $y$.  In fact, as shown in the proof of the lemma, the first moment of $g\left(\eta,\cdot\right)$ is zero for a constant slice and is a positive multiple of $e$ otherwise.  By continuity, $g\left(\eta,\cdot\right)$ is nonconstant for $\eta$ in some open interval.  Hence,
\[
 \int_{\left(-1,1\right)\times\mathbb S^{N-1}}\varphi g\left(\eta,\varphi\right)\,\mathrm{d}\nu_{N,M}=b_ge
 \quad\text{with}\quad b_g>0.
\]
For any $\theta_1,\theta_2\in\mathbb S^{N-1}$ satisfying $\theta_1\cdot e>\theta_2\cdot e$, we take
\[
 \omega=\frac{\theta_1-\theta_2}{\left|\theta_1-\theta_2\right|}.
\]
Since $\sigma_\omega\theta_1=\theta_2$, $\theta_1\in H_\omega$ and $e\cdot\omega>0$, we have $\varphi\cdot e>\left(\sigma_\omega\varphi\right)\cdot e$ for $\varphi\in H_\omega$ and hence
\[
 g\left(\eta,\varphi\right)-g\left(\eta,\sigma_\omega\varphi\right)\geq0.
\]
Taking the inner product of $b_ge$ with $\omega$ as in the proof of the lemma, we obtain
\[
 \int_{-1}^1\int_{H_\omega}\left(\varphi\cdot\omega\right)
 \left[g\left(\eta,\varphi\right)-g\left(\eta,\sigma_\omega\varphi\right)\right]
 \,\mathrm{d}\sigma_N\left(\varphi\right)\mathrm{d}\varpi_M\left(\eta\right)
 =b_g\left(e\cdot\omega\right)>0.
\]
Thus, $\delta_\omega g>0$ on a set of positive measure in $\left(-1,1\right)\times H_\omega$.

In order to use this fact for each fixed $y$, we first verify that the integral representation of $F$ holds pointwise.  We denote $x=\left(y,\theta\right)$ and $x'=\left(\eta,\varphi\right)$.  Since both $q_s$ and $h_t^y$ have integral one, by the Jacobi bridge representation and the subordination formula for \eqref{eq:jacobi-poisson-semigroup} we have
\[
 \int_{\left(-1,1\right)\times\mathbb S^{N-1}} K_u\left(x,x'\right)\,\mathrm{d}\nu_{N,M}\left(x'\right)=1
\]
for every interior point $x$ and $u>0$.  Thus, by Tonelli's theorem and the change of variables $t=e^{-u}$, we obtain
\begin{align*}
 \int_{\left(-1,1\right)\times\mathbb S^{N-1}}\mathcal G_{N,M}\left(x,x'\right)\,\mathrm{d}\nu_{N,M}\left(x'\right)
 &=\frac16\int_0^\infty e^{-c_M u}\left(1-e^{-u}\right)^3\,\mathrm{d}u\\
 &=\frac1{c_M\left(c_M+1\right)\left(c_M+2\right)\left(c_M+3\right)}\\
 &=\Lambda_M\left(0\right)^{-1}.
\end{align*}
In particular, the Green integral of $g$ is finite at every interior point since $g$ is bounded.  For $x_n\to x$ in the interior and $u>0$, we have $K_u\left(x_n,x'\right)\to K_u\left(x,x'\right)$ for almost every $x'$.  Using the preceding normalization for $K_u$, we also have
\begin{align*}
 \left\|K_u\left(x_n,\cdot\right)-K_u\left(x,\cdot\right)\right\|_1&=2-2\int_{\left(-1,1\right)\times\mathbb S^{N-1}}\min\left\{K_u\left(x_n,x'\right),K_u\left(x,x'\right)\right\}\,\mathrm d\nu_{N,M}\left(x'\right)\\
 &\to0
\end{align*}
by the dominated convergence theorem, since the minimum is bounded by $K_u\left(x,x'\right)$.  It follows that $T_{e^{-u}}g$ is continuous and $\left|T_{e^{-u}}g\right|\leq\left\|g\right\|_\infty$.  Now, since $c_M>0$, the weight $e^{-c_M u}\left(1-e^{-u}\right)^3$ is integrable over $\left(0,\infty\right)$.  Applying the dominated convergence theorem again in \eqref{eq:phase-physical-beta-resolvent}, we obtain the continuity of the Green integral.  By the spectral representation it coincides with $\Lambda^{-1}F$ almost everywhere and hence everywhere in the interior.  Thus, by reflecting $\varphi$ across $\partial H_\omega$, for each $-1<y<1$ we have
\begin{align*}
 F\left(y,\theta_1\right)-F\left(y,\theta_2\right)
 ={}&\Lambda\int_{-1}^1\int_{H_\omega}
 \left[
 \mathcal G_{N,M}\left(y,\eta,\theta_1\cdot\varphi\right)
 -\mathcal G_{N,M}
  \left(y,\eta,\theta_1\cdot\sigma_\omega\varphi\right)
 \right]\\
 &\quad\times
 \left[
 g\left(\eta,\varphi\right)-g\left(\eta,\sigma_\omega\varphi\right)
 \right]\,
 \mathrm{d}\sigma_N\left(\varphi\right)\mathrm{d}\varpi_M\left(\eta\right)\\
 &>0.
\end{align*}
Indeed, the first difference in the integral is strictly positive almost everywhere by \eqref{eq:phase-endpoint-inverse-kernel-strict}, while $\delta_\omega g\geq0$ and $\delta_\omega g\not\equiv0$ on $\left(-1,1\right)\times H_\omega$.  This proves the strict monotonicity of $F$, and hence of $g$, in $z=\theta\cdot e$.  Since $F$ is smooth in the interior, we also have $\partial_zF\geq0$ for $-1<z<1$, which completes the proof of \eqref{eq:phase-endpoint-common-axis-profile}.
\end{proof}

\subsection{The equations for the angular derivatives}

By Theorem~\ref{thm:phase-endpoint-global-polarization}, up to a rotation, a nonradial minimizer $F$ is strictly increasing in $z=\theta_N$ for each $y\in\left(-1,1\right)$. To make use of \eqref{EQ}, we shall further prove that $F$ and $K$ are both strictly convex in $z$. In fact, by differentiating the equation of $F$ with respect to $z$ twice, we obtain \eqref{eq:phase-endpoint-domain-first-equation} and \eqref{eq:phase-endpoint-domain-second-equation} in the interior. Since $z=\pm1$ are singular points of the resulting equations, we first justify the differentiation in the corresponding operator domains by means of rotations on $\mathbb S^{N-1}$.

\begin{lemma}
\label{lem:phase-endpoint-associated-domains}
Let $M>N\geq5$.
For $\theta\in\mathbb S^{N-1}$, we write $\theta=\left(\sqrt{1-z^2}\,\xi,z\right)$ with $-1<z<1$ and $\xi\in\mathbb S^{N-2}$. Let $Y_k$ be a spherical harmonic of degree $k$ on $\mathbb S^{N-2}$ with $\left\|Y_k\right\|_{L^2\left(\mathbb S^{N-2},\mathrm d\sigma_{N-1}\right)}=1$ for $k=0,1,2$. We define
\[
 \left(U_ku\right)\left(y,\theta\right)=\left(1-z^2\right)^{k/2}Y_k\left(\xi\right)u\left(y,z\right).
\]
Then the restrictions of the operators in \eqref{eq:phase-physical-compact-Paneitz} and \eqref{eq:phase-physical-suspension-generator} to the range of $U_k$ are given, in the variables $y$ and $z$, by
\[
 \left\{\begin{aligned}
 &\mathcal L_{M,\rho_{\mathrm{FS}}\left(M\right),k}^{\mathrm{Jac}}=-\left(1-y^2\right)\partial_y^2+My\partial_y
 +\frac{\rho_{\mathrm{FS}}\left(M\right)}{1-y^2}\mathcal A_k,\\
 &\mathcal P_{M,\rho_{\mathrm{FS}}\left(M\right),k}^{\mathrm{Jac}}=\left(\mathcal L_{M,\rho_{\mathrm{FS}}\left(M\right),k}^{\mathrm{Jac}}+c_1\right)\left(\mathcal L_{M,\rho_{\mathrm{FS}}\left(M\right),k}^{\mathrm{Jac}}+c_2\right)
 \end{aligned}\right.
\]
with $\mathcal A_k=-\left(1-z^2\right)\partial_z^2+\left(N-1+2k\right)z\partial_z+k\left(N+k-2\right)$.
Here $c_1$ and $c_2$ are given in \eqref{eq:jacobi-factor-shifts}. We consider both operators in
\[
 L^2\!\left(\left(-1,1\right)^2,\left(1-z^2\right)^{\left(N-3\right)/2+k}\,\mathrm dz\,\mathrm d\varpi_M\left(y\right)\right)
\]
with $\mathrm d\varpi_M$ given in \eqref{eq:jacobi-probability-measure}. More precisely, we have
\begin{empheq}[left=\empheqlbrace]{align}
&D\left(\mathcal P_{M,\rho_{\mathrm{FS}}\left(M\right),k}^{\mathrm{Jac}}\right)=\left\{u\mid U_ku\in D\left(\mathcal P_{M,\rho_{\mathrm{FS}}\left(M\right)}^{\mathrm{Jac}}\right)\right\}\\
&\mathcal P_{M,\rho_{\mathrm{FS}}\left(M\right),k}^{\mathrm{Jac}}u=U_k^{-1}\mathcal P_{M,\rho_{\mathrm{FS}}\left(M\right)}^{\mathrm{Jac}} U_ku.\label{eq:phase-endpoint-associated-domain-identification}
\end{empheq}
The range of $U_k$ is a reducing subspace of $\mathcal P_{M,\rho_{\mathrm{FS}}\left(M\right)}^{\mathrm{Jac}}$. Both $\mathcal L_{M,\rho_{\mathrm{FS}}\left(M\right),k}^{\mathrm{Jac}}$ and $\mathcal P_{M,\rho_{\mathrm{FS}}\left(M\right),k}^{\mathrm{Jac}}$ are self-adjoint, have compact resolvent and are independent of the choice of $Y_k$. On finite sums of the corresponding eigenfunctions they act by the differential expressions given above. Moreover, the two factors of $\mathcal P_{M,\rho_{\mathrm{FS}}\left(M\right),k}^{\mathrm{Jac}}$ are positive and $\left(\mathcal P_{M,\rho_{\mathrm{FS}}\left(M\right),k}^{\mathrm{Jac}}\right)^{-1}$ is positivity improving.

If $F=F\left(y,z\right)$ is a positive finite-energy weak solution of $\mathcal P_{M,\rho_{\mathrm{FS}}\left(M\right)}^{\mathrm{Jac}} F=\Lambda F^{p-1}$ for some $\Lambda>0$, then $0<\inf F\leq\sup F<\infty$ and we have
\begin{equation*}
 F_z\in D\left(\mathcal P_{M,\rho_{\mathrm{FS}}\left(M\right),1}^{\mathrm{Jac}}\right)\quad\text{and}\quad F_{zz}\in D\left(\mathcal P_{M,\rho_{\mathrm{FS}}\left(M\right),2}^{\mathrm{Jac}}\right),
\end{equation*}
where $F_z$ and $F_{zz}$ satisfy \eqref{eq:phase-endpoint-domain-first-equation} and \eqref{eq:phase-endpoint-domain-second-equation} in the above $L^2$ spaces with $k=1$ and $k=2$, respectively.
\end{lemma}

\begin{proof}
We denote the range of $U_k$ by $\mathcal M_k$. Since $\mathrm d\sigma_N$ is the normalized surface measure on $\mathbb S^{N-1}$, by integrating first with respect to $\xi$ and using
\[
 \int_{\mathbb S^{N-2}}\left|Y_k\right|^2\,\mathrm d\sigma_{N-1}=1
 \quad\text{and}\quad
 \int_{-1}^1\left(1-z^2\right)^{\frac{N-3}{2}}\,\mathrm dz
 =\frac{\sqrt\pi\,\Gamma\left(\frac{N-1}{2}\right)}{\Gamma\left(\frac{N}{2}\right)},
\]
we have
\[
 \left\|U_ku\right\|_{L^2\left(\mathrm{d}\nu_{N,M}\right)}^2
 =\frac{\Gamma\left(N/2\right)}{\sqrt\pi\,\Gamma\left(\left(N-1\right)/2\right)}
 \int_{\left(-1,1\right)^2}\left|u\right|^2\left(1-z^2\right)^{\left(N-3\right)/2+k}\,\mathrm{d}z\,\mathrm{d}\varpi_M\left(y\right).
\]
Thus, up to a positive constant, $U_k$ is an isometry onto $\mathcal M_k$. On the other hand, in terms of $z$ and $\xi$, we have
\[
 \Delta_\theta=\left(1-z^2\right)\partial_z^2-\left(N-1\right)z\partial_z
                +\frac{1}{1-z^2}\Delta_\xi.
\]
Since $-\Delta_\xi Y_k=k\left(k+N-3\right)Y_k$, by a direct calculation, we obtain
\[
\begin{aligned}
 -\Delta_\theta U_ku
 &=\left(1-z^2\right)^{k/2}Y_k\left(\xi\right)
 \left[-\left(1-z^2\right)u_{zz}+\left(N-1+2k\right)zu_z+k\left(N+k-2\right)u\right]\\
 &=U_k\mathcal A_k u .
\end{aligned}
\]
In particular, the terms containing $\left(1-z^2\right)^{-1}u$ cancel. Thus, on finite sums of the Jacobi--spherical eigenfunctions, we have $\mathcal L_{M,\rho_{\mathrm{FS}}\left(M\right)}^{\mathrm{Jac}} U_ku=U_k\mathcal L_{M,\rho_{\mathrm{FS}}\left(M\right),k}^{\mathrm{Jac}}u$.

We denote the orthogonal projection onto $\mathcal M_k$ by $Q_k$ and the linear span of the functions in \eqref{eq:phase-physical-compact-basis} by $\mathcal C$. As $Q_k$ is just the projection in the variable $\xi$ onto $Y_k$, it preserves each eigenspace of $-\Delta_\theta$. Hence, $Q_k$ commutes with the spectral projections of $\mathcal L_{M,\rho_{\mathrm{FS}}\left(M\right)}^{\mathrm{Jac}}$ and $\mathcal P_{M,\rho_{\mathrm{FS}}\left(M\right)}^{\mathrm{Jac}}$, and
\[
 Q_k\mathcal C=\mathcal C\cap\mathcal M_k.
\]
Now, for any $v\in D\left(\mathcal P_{M,\rho_{\mathrm{FS}}\left(M\right)}^{\mathrm{Jac}}\right)\cap\mathcal M_k$, we take
\[
 v_R=\mathbf 1_{\left[0,R\right]}\left(\mathcal P_{M,\rho_{\mathrm{FS}}\left(M\right)}^{\mathrm{Jac}}\right)v.
\]
Since the spectral projection on $\left[0,R\right]$ has finite rank and $Q_kv_R=v_R$, we have $v_R\in\mathcal C\cap\mathcal M_k$. Moreover, as $R\to\infty$,
\[
 v_R\to v
 \quad\text{and}\quad \mathcal P_{M,\rho_{\mathrm{FS}}\left(M\right)}^{\mathrm{Jac}}v_R\to\mathcal P_{M,\rho_{\mathrm{FS}}\left(M\right)}^{\mathrm{Jac}}v
 \quad\hbox{in }L^2\left(\mathrm{d}\nu_{N,M}\right).
\]
It follows that $\mathcal C\cap\mathcal M_k$ is dense in $D\left(\mathcal P_{M,\rho_{\mathrm{FS}}\left(M\right)}^{\mathrm{Jac}}\right)\cap\mathcal M_k$ with respect to the graph norm, which, together with the norm identity for $U_k$, gives \eqref{eq:phase-endpoint-associated-domain-identification}. Similarly, we obtain the domain of $\mathcal L_{M,\rho_{\mathrm{FS}}\left(M\right),k}^{\mathrm{Jac}}$. To see explicitly that the two operators depend only on $k$, we write the basis of $U_k^{-1}\left(\mathcal C\cap\mathcal M_k\right)$ as
\[
 \left(1-y^2\right)^{\gamma_{k+\ell}\left(\rho_{\mathrm{FS}}\left(M\right)\right)/2}
 C_n^{\gamma_{k+\ell}\left(\rho_{\mathrm{FS}}\left(M\right)\right)+\left(M-1\right)/2}\left(y\right)
 C_\ell^{k+\left(N-2\right)/2}\left(z\right)\quad\text{with}\quad n,\ell\in\mathbb N_0.
\]
Indeed, by the Gegenbauer equation, the eigenvalue of $\mathcal A_k$ corresponding to $C_\ell^{k+\left(N-2\right)/2}$ is
\[
 \ell\left(\ell+2k+N-2\right)+k\left(k+N-2\right)
 =\left(k+\ell\right)\left(k+\ell+N-2\right).
\]
Thus, the spherical harmonic of degree $k$ in $\xi$ gives rise to one of degree $k+\ell$ in $\theta$, which explains the occurrence of $\gamma_{k+\ell}\left(\rho_{\mathrm{FS}}\left(M\right)\right)$ in the $y$ variable. By expanding $u$ in the above basis after normalization, we see that $u\in D\left(\mathcal L_{M,\rho_{\mathrm{FS}}\left(M\right),k}^{\mathrm{Jac}}\right)$ if and only if its coefficients multiplied by the corresponding eigenvalues in \eqref{eq:phase-physical-compact-spectrum} with $j=k+\ell$ are square summable. For $D\left(\mathcal P_{M,\rho_{\mathrm{FS}}\left(M\right),k}^{\mathrm{Jac}}\right)$ we have the same characterization with the eigenvalues in \eqref{eq:phase-physical-Paneitz-spectrum}. In both cases the eigenvalues tend to infinity as $n+\ell\to\infty$, which implies the compactness of the resolvents.

We next prove the positivity assertion. For this purpose, we write $\mathcal A_k u-k\left(N+k-2\right)u$ as
\[
 -\left(1-z^2\right)^{-\left(N-3\right)/2-k}\partial_z
 \left(\left(1-z^2\right)^{\left(N-1\right)/2+k}\partial_z u\right).
\]
By integrating by parts in $z$ and $y$ for finite sums of the above eigenfunctions and then taking the closure, we obtain the following quadratic form of $\mathcal L_{M,\rho_{\mathrm{FS}}\left(M\right),k}^{\mathrm{Jac}}$
\begin{align*}
 \int_{\left(-1,1\right)^2}&\left\{\left(1-y^2\right)\left|u_y\right|^2
 +\frac{\rho_{\mathrm{FS}}\left(M\right)}{1-y^2}\left(\left(1-z^2\right)\left|u_z\right|^2
 +k\left(N+k-2\right)u^2\right)\right\}\\
 &\qquad{}\times \left(1-z^2\right)^{\left(N-3\right)/2+k}\,\mathrm{d}z\,\mathrm{d}\varpi_M\left(y\right).
\end{align*}
Let $c>0$ and $f\geq0$ with $f\not\equiv0$. For $u=\left(\mathcal L_{M,\rho_{\mathrm{FS}}\left(M\right),k}^{\mathrm{Jac}}+c\right)^{-1}f$, we can take $u_-=\max\left\{-u,0\right\}$ as a test function by truncation in the above form. Since $\nabla u_-=-\mathbf 1_{\{u<0\}}\nabla u$ almost everywhere, we have
\[
 0\leq\left\langle f,u_-\right\rangle
 =-\left\|\left(\mathcal L_{M,\rho_{\mathrm{FS}}\left(M\right),k}^{\mathrm{Jac}}\right)^{1/2}u_-\right\|_2^2-c\left\|u_-\right\|_2^2\leq0.
\]
Hence, $u_-=0$. As $f\not\equiv0$, we have $u\not\equiv0$. By the strong minimum principle, $u>0$ almost everywhere in $\left(-1,1\right)^2$ since the equation is uniformly elliptic on every compact subrectangle. Applying this argument first with $c=c_2$ and then with $c=c_1$, we see that
\[
 \left(\mathcal P_{M,\rho_{\mathrm{FS}}\left(M\right),k}^{\mathrm{Jac}}\right)^{-1}
 =\left(\mathcal L_{M,\rho_{\mathrm{FS}}\left(M\right),k}^{\mathrm{Jac}}+c_1\right)^{-1}\left(\mathcal L_{M,\rho_{\mathrm{FS}}\left(M\right),k}^{\mathrm{Jac}}+c_2\right)^{-1}
\]
is positivity improving.

It remains to prove the assertions concerning $F_z$ and $F_{zz}$. Formally, they follow from $\partial_z\left(\mathcal A_ku\right)=\mathcal A_{k+1}\left(\partial_zu\right)$. To verify that the two derivatives belong to the required domains, we use the fact that $\mathcal P_{M,\rho_{\mathrm{FS}}\left(M\right)}^{\mathrm{Jac}}$ commutes with rotations in $\theta$. For $1\leq i\leq N-1$, we denote by $R_{i,s}$ the rotation through an angle $s$ in the $\left(\theta_i,\theta_N\right)$ plane and choose the orientation so that its skew-adjoint generator $J_i$ satisfies $J_i\theta_N=\theta_i$.
    
By Lemma~\ref{lem:phase-two-ended-expansion} and the interior estimates, $0<c\leq F\leq C$ and the angular derivatives of $F$ up to order two are bounded. Thus, the same estimates hold for $F^{p-1}$, even if $2<p<3$. In particular, $\Lambda F^{p-1}\in L^2$, which implies $F\in D\left(\mathcal P_{M,\rho_{\mathrm{FS}}\left(M\right)}^{\mathrm{Jac}}\right)$ by the representation theorem for closed forms. Moreover, by dominated convergence we can differentiate $R_{i,s}F$ and $R_{i,s}\left(F^{p-1}\right)$ twice in $L^2$. Since $F$ depends only on $y$ and $z=\theta_N$, we have
\[
 \frac{R_{i,s}F-F}{s}\to J_i F
 \quad\hbox{in }L^2\left(\mathrm{d}\nu_{N,M}\right)
 \quad\text{with}\quad J_i F=\theta_iF_z.
\]
Similarly, by the chain rule, we obtain
\[
 \frac{R_{i,s}\left(F^{p-1}\right)-F^{p-1}}s
 \to\left(p-1\right)F^{p-2}J_i F
 \quad\hbox{in }L^2\left(\mathrm{d}\nu_{N,M}\right).
\]
On the other hand, by rotation invariance, $R_{i,s}F\in D\left(\mathcal P_{M,\rho_{\mathrm{FS}}\left(M\right)}^{\mathrm{Jac}}\right)$ and
\[
 \mathcal P_{M,\rho_{\mathrm{FS}}\left(M\right)}^{\mathrm{Jac}}\frac{R_{i,s}F-F}s
 =\Lambda\frac{R_{i,s}\left(F^{p-1}\right)-F^{p-1}}s,
\]
which, by letting $s\to0$ and using the closedness of $\mathcal P_{M,\rho_{\mathrm{FS}}\left(M\right)}^{\mathrm{Jac}}$, implies
\[
 J_i F\in D\left(\mathcal P_{M,\rho_{\mathrm{FS}}\left(M\right)}^{\mathrm{Jac}}\right)
 \quad\text{and}\quad \mathcal P_{M,\rho_{\mathrm{FS}}\left(M\right)}^{\mathrm{Jac}}J_i F=\Lambda\left(p-1\right)F^{p-2}J_i F.
\]
For the second derivative, we take two distinct indices $1\leq i,j\leq N-1$ so that $J_j\theta_i=0$. We apply to $F$ the difference quotient
\[
 \frac{R_{j,t}R_{i,s}F-R_{j,t}F-R_{i,s}F+F}{st}.
\]
As $s,t\to0$, this quotient converges to $J_jJ_i F=\theta_i\theta_jF_{zz}$ in $L^2$. By applying the same quotient to $F^{p-1}$, we obtain the following limit in $L^2$
\[
 \left(p-1\right)F^{p-2}J_jJ_i F
 +\left(p-1\right)\left(p-2\right)F^{p-3}\left(J_i F\right)\left(J_j F\right).
\]
Thus, by the same argument as for $J_iF$, we have $J_jJ_iF\in D\left(\mathcal P_{M,\rho_{\mathrm{FS}}\left(M\right)}^{\mathrm{Jac}}\right)$ and
\[
 \mathcal P_{M,\rho_{\mathrm{FS}}\left(M\right)}^{\mathrm{Jac}}J_jJ_i F
 =\left(p-1\right)\Lambda F^{p-2}J_jJ_i F
   +\left(p-1\right)\left(p-2\right)\Lambda F^{p-3}\left(J_i F\right)\left(J_j F\right).
\]
We now choose $Y_1$ and $Y_2$ to be the normalizations of $\xi_i$ and $\xi_i\xi_j$, respectively. In fact, $\xi_i\xi_j$ is a spherical harmonic of degree two since $i\ne j$. As
\[
 J_iF=\sqrt{1-z^2}\,\xi_iF_z,\qquad
 J_jJ_iF=\left(1-z^2\right)\xi_i\xi_jF_{zz}
\]
and
\[
 \left(J_iF\right)\left(J_jF\right)=\left(1-z^2\right)\xi_i\xi_jF_z^2
\]
we obtain the required domain inclusions by \eqref{eq:phase-endpoint-associated-domain-identification}. Taking the coefficients of the corresponding spherical harmonics in the above equations gives \eqref{eq:phase-endpoint-domain-first-equation} and \eqref{eq:phase-endpoint-domain-second-equation}, respectively.
\end{proof}

\begin{lemma}
\label{lem:phase-full-axial-minimizer}
Let $M>N\geq5$ and let $F>0$ be a nonradial global minimizer at $\rho_{\mathrm{FS}}\left(M\right)$, normalized as in Theorem~\ref{thm:phase-endpoint-global-polarization}, with $\Lambda=\left\langle F,\mathcal P_{M,\rho_{\mathrm{FS}}\left(M\right)}^{\mathrm{Jac}} F\right\rangle>0$. Up to a rotation, $F=F\left(y,z\right)$ with $z=\theta_N$ and
\begin{equation*}
 F_z>0\quad\text{and}\quad F_{zz}>0\qquad\text{for }-1<y,z<1.
\end{equation*}
Moreover, the first eigenvalue of the linearized operator on the second angular mode is strictly positive, that is,
\begin{equation}\label{eq:phase-associated-strict-bottom}
 \inf\sigma\!\left(\mathcal P_{M,\rho_{\mathrm{FS}}\left(M\right),2}^{\mathrm{Jac}}-\Lambda\left(p-1\right)F^{p-2}\right)>0.
\end{equation}
For $K$ defined in \eqref{eq:jacobi-auxiliary-K}, we have $K=\Lambda\left(\mathcal L_{M,\rho_{\mathrm{FS}}\left(M\right)}^{\mathrm{Jac}}+c_1\right)^{-1}F^{p-1}=K\left(y,z\right)$ and
\begin{equation}\label{eq:phase-full-second-factor-convexity}
 K_z>0\quad\text{and}\quad K_{zz}>0\qquad\text{for }-1<y,z<1.
\end{equation}
\end{lemma}

\begin{proof}
By Lemma~\ref{lem:phase-two-ended-expansion}, $0<\inf F\leq\sup F<\infty$. According to Theorem~\ref{thm:phase-endpoint-global-polarization}, we may assume that $F=F\left(y,z\right)$ is strictly increasing in $z=\theta_N$ for each $y\in\left(-1,1\right)$. Thus, $F_z\geq0$ and $F_z\not\equiv0$, which, together with \eqref{eq:phase-endpoint-domain-first-equation}, implies
\[
 F_z=\Lambda\left(p-1\right)\left(\mathcal P_{M,\rho_{\mathrm{FS}}\left(M\right),1}^{\mathrm{Jac}}\right)^{-1}
 \left(F^{p-2}F_z\right)>0
 \quad\text{in }\left(-1,1\right)^2
\]
by applying the strong minimum principle successively to the two second-order equations.

To determine the sign of $F_{zz}$, we consider the second variation at $F$ along $U_2\phi$. In fact, by the preceding lemma, for any $\phi\in D\left(\left(\mathcal P_{M,\rho_{\mathrm{FS}}\left(M\right),2}^{\mathrm{Jac}}\right)^{1/2}\right)$ we have $U_2\phi\in D\left(\left(\mathcal P_{M,\rho_{\mathrm{FS}}\left(M\right)}^{\mathrm{Jac}}\right)^{1/2}\right)\subset L^p\left(\mathrm d\nu_{N,M}\right)$. Since $F$ and $\phi$ are independent of $\xi$, we have
\[
 \int_{\left(-1,1\right)\times\mathbb S^{N-1}}F^{p-1}U_2\phi\,\mathrm d\nu_{N,M}=0
 \qquad\text{by}\qquad
 \int_{\mathbb S^{N-2}}Y_2\,\mathrm d\sigma_{N-1}=0.
\]
Thus, $U_2\phi$ is tangent to the $L^p$ constraint. Recalling that $\int_{\left(-1,1\right)\times\mathbb S^{N-1}}F^p\,\mathrm d\nu_{N,M}=1$, we obtain
\[
 \left.\frac12\frac{\mathrm d^2}{\mathrm dt^2}
 \left\|F+tU_2\phi\right\|_p^2\right|_{t=0}
 =\left(p-1\right)\int_{\left(-1,1\right)\times\mathbb S^{N-1}} F^{p-2}\left|U_2\phi\right|^2\,\mathrm d\nu_{N,M}.
\]
On the other hand, by the minimality of $F$, we have
\[
 \left\|\left(\mathcal P_{M,\rho_{\mathrm{FS}}\left(M\right)}^{\mathrm{Jac}}\right)^{1/2}\left(F+tU_2\phi\right)\right\|_2^2
 \geq\Lambda\left\|F+tU_2\phi\right\|_p^2
\]
with equality at $t=0$. Hence, by differentiating twice at $t=0$ and cancelling the common factor in the norm identity for $U_2$, we obtain, first for finite sums of eigenfunctions,
\[
 \left\|\left(\mathcal P_{M,\rho_{\mathrm{FS}}\left(M\right),2}^{\mathrm{Jac}}\right)^{1/2}\phi\right\|_2^2
 -\Lambda\left(p-1\right)\int_{\left(-1,1\right)^2}F^{p-2}\phi^2
 \left(1-z^2\right)^{\left(N+1\right)/2}\,\mathrm{d}z\,\mathrm{d}\varpi_M\left(y\right)\geq0.
\]
Since $F$ is bounded and the finite sums are dense in $D\left(\left(\mathcal P_{M,\rho_{\mathrm{FS}}\left(M\right),2}^{\mathrm{Jac}}\right)^{1/2}\right)$ in the form norm, the above inequality holds for every $\phi$ in this space. We denote
\[
 V=\Lambda\left(p-1\right)F^{p-2}\quad\text{and}\quad
 h=\Lambda\left(p-1\right)\left(p-2\right)F^{p-3}F_z^2.
\]
We have $0<\inf V\leq\sup V<\infty$ and $h>0$ by the strict positivity of $F_z$. Thus, by Lemma~\ref{lem:phase-endpoint-associated-domains}, the above inequality and \eqref{eq:phase-endpoint-domain-second-equation} give, respectively,
\[
 \mathcal H_2:=\mathcal P_{M,\rho_{\mathrm{FS}}\left(M\right),2}^{\mathrm{Jac}}-V\geq0\quad\text{and}\quad
 \mathcal H_2F_{zz}=h.
\]

In order to prove \eqref{eq:phase-associated-strict-bottom}, we consider $\mathcal T=\left(\mathcal P_{M,\rho_{\mathrm{FS}}\left(M\right),2}^{\mathrm{Jac}}\right)^{-1}V$ and the self-adjoint operator
\[
 \mathcal S=\left(\mathcal P_{M,\rho_{\mathrm{FS}}\left(M\right),2}^{\mathrm{Jac}}\right)^{-1/2}V\left(\mathcal P_{M,\rho_{\mathrm{FS}}\left(M\right),2}^{\mathrm{Jac}}\right)^{-1/2}.
\]
The two operators have the same nonzero eigenvalues since they are the products of
\[
 \left(\mathcal P_{M,\rho_{\mathrm{FS}}\left(M\right),2}^{\mathrm{Jac}}\right)^{-1/2}
 \quad\text{and}\quad
 \left(\mathcal P_{M,\rho_{\mathrm{FS}}\left(M\right),2}^{\mathrm{Jac}}\right)^{-1/2}V
\]
in opposite orders. For any $u$ in the coefficient $L^2$ space, by taking $\phi=\left(\mathcal P_{M,\rho_{\mathrm{FS}}\left(M\right),2}^{\mathrm{Jac}}\right)^{-1/2}u$ in the second variation inequality, we have
\begin{align*}
 \left\langle\mathcal S u,u\right\rangle &=\left\|V^{1/2}\left(\mathcal P_{M,\rho_{\mathrm{FS}}\left(M\right),2}^{\mathrm{Jac}}\right)^{-1/2}u\right\|_2^2\\
 &\leq\left\|\left(\mathcal P_{M,\rho_{\mathrm{FS}}\left(M\right),2}^{\mathrm{Jac}}\right)^{1/2}\left(\mathcal P_{M,\rho_{\mathrm{FS}}\left(M\right),2}^{\mathrm{Jac}}\right)^{-1/2}u\right\|_2^2\\
 &=\left\|u\right\|_2^2.
\end{align*}
Hence, by compactness,
\[
 0\leq\mathcal S\leq I\quad\text{and}\quad
 \operatorname{spr}\left(\mathcal T\right)=\left\|\mathcal S\right\|\leq1.
\]
We claim that $\operatorname{spr}\left(\mathcal T\right)<1$. Otherwise, since $V>0$ is bounded and $\left(\mathcal P_{M,\rho_{\mathrm{FS}}\left(M\right),2}^{\mathrm{Jac}}\right)^{-1}$ is compact and positivity improving, by Jentzsch's theorem \cite[Chapter~V, Section~6]{SchaeferPositiveOperators}, there exists $\phi>0$ such that
\[
 \phi=\mathcal T\phi=\left(\mathcal P_{M,\rho_{\mathrm{FS}}\left(M\right),2}^{\mathrm{Jac}}\right)^{-1}\left(V\phi\right).
\]
In particular, $\phi\in D\left(\mathcal P_{M,\rho_{\mathrm{FS}}\left(M\right),2}^{\mathrm{Jac}}\right)$ and $\mathcal H_2\phi=0$. As $F_{zz}$ belongs to the same domain, by the self-adjointness of $\mathcal H_2$ we obtain
\begin{align*}
 0&=\left\langle\mathcal H_2\phi,F_{zz}\right\rangle\\
  &=\left\langle\phi,h\right\rangle\\
 &=\Lambda\left(p-1\right)\left(p-2\right)
   \int_{\left(-1,1\right)^2}\phi F^{p-3}F_z^2
   \left(1-z^2\right)^{\left(N+1\right)/2}\,\mathrm{d}z\,\mathrm{d}\varpi_M\left(y\right)\\
   &>0,
\end{align*}
a contradiction. Thus, $\operatorname{spr}\left(\mathcal T\right)=\left\|\mathcal S\right\|<1$. Taking $u=\left(\mathcal P_{M,\rho_{\mathrm{FS}}\left(M\right),2}^{\mathrm{Jac}}\right)^{1/2}\phi$ in the expression of $\left\langle\mathcal S u,u\right\rangle$, we have, for every $\phi\in D\left(\left(\mathcal P_{M,\rho_{\mathrm{FS}}\left(M\right),2}^{\mathrm{Jac}}\right)^{1/2}\right)$,
\begin{align*}
 \left\|\left(\mathcal P_{M,\rho_{\mathrm{FS}}\left(M\right),2}^{\mathrm{Jac}}\right)^{1/2}\phi\right\|_2^2-\left\|V^{1/2}\phi\right\|_2^2
 &\geq\left(1-\left\|\mathcal S\right\|\right)\left\|\left(\mathcal P_{M,\rho_{\mathrm{FS}}\left(M\right),2}^{\mathrm{Jac}}\right)^{1/2}\phi\right\|_2^2\\
 &\geq c_1c_2\left(1-\left\|\mathcal S\right\|\right)\left\|\phi\right\|_2^2.
\end{align*}
This proves the strict lower bound in \eqref{eq:phase-associated-strict-bottom} since $c_1c_2>0$.

Now, applying $\left(\mathcal P_{M,\rho_{\mathrm{FS}}\left(M\right),2}^{\mathrm{Jac}}\right)^{-1}$ to $\mathcal H_2F_{zz}=h$ and using the Neumann series of $\left(I-\mathcal T\right)^{-1}$, which converges in the operator norm, we obtain
\begin{align*}
 F_{zz}&=\left(I-\mathcal T\right)^{-1}\left(\mathcal P_{M,\rho_{\mathrm{FS}}\left(M\right),2}^{\mathrm{Jac}}\right)^{-1}h\\
 &=\sum_{n\geq0}\mathcal T^n\left(\mathcal P_{M,\rho_{\mathrm{FS}}\left(M\right),2}^{\mathrm{Jac}}\right)^{-1}h\\
 &\geq\left(\mathcal P_{M,\rho_{\mathrm{FS}}\left(M\right),2}^{\mathrm{Jac}}\right)^{-1}h\\
 &>0
\end{align*}
almost everywhere, since $\mathcal T$ preserves positivity. As $h$ is smooth and strictly positive in $\left(-1,1\right)^2$, by interior regularity and the strong minimum principle for each of the two second-order factors, $\left(\mathcal P_{M,\rho_{\mathrm{FS}}\left(M\right),2}^{\mathrm{Jac}}\right)^{-1}h$ is continuous and strictly positive there. Thus, $F_{zz}>0$ at every interior point by continuity.

For $K$, we use $\left(\mathcal L_{M,\rho_{\mathrm{FS}}\left(M\right)}^{\mathrm{Jac}}+c_1\right)K=\Lambda F^{p-1}$. Since the constant function $1$ is an eigenfunction of $\mathcal L_{M,\rho_{\mathrm{FS}}\left(M\right)}^{\mathrm{Jac}}$ corresponding to the eigenvalue zero, by the positivity of the inverse of $\mathcal L_{M,\rho_{\mathrm{FS}}\left(M\right)}^{\mathrm{Jac}}+c_1$ we have
\begin{align*}
 0&<K\\
 &=\Lambda\left(\mathcal L_{M,\rho_{\mathrm{FS}}\left(M\right)}^{\mathrm{Jac}}+c_1\right)^{-1}F^{p-1}\\
 &\leq\Lambda\left\|F\right\|_\infty^{p-1}\left(\mathcal L_{M,\rho_{\mathrm{FS}}\left(M\right)}^{\mathrm{Jac}}+c_1\right)^{-1}\\
 &=\frac{\Lambda}{c_1}\left\|F\right\|_\infty^{p-1}.
\end{align*}
Moreover, $K$ is independent of $\xi$ since $F$ is independent of $\xi$ and the inverse commutes with rotations. By taking the same difference quotients as in the preceding lemma, this time in $D\left(\mathcal L_{M,\rho_{\mathrm{FS}}\left(M\right)}^{\mathrm{Jac}}\right)$, we obtain
\begin{empheq}[left=\empheqlbrace]{align*}
 &\left(\mathcal L_{M,\rho_{\mathrm{FS}}\left(M\right),1}^{\mathrm{Jac}}+c_1\right)K_z
  =\Lambda\left(p-1\right)F^{p-2}F_z>0,\\
 &\left(\mathcal L_{M,\rho_{\mathrm{FS}}\left(M\right),2}^{\mathrm{Jac}}+c_1\right)K_{zz}
  =\Lambda\left(p-1\right)F^{p-2}F_{zz}
    +\Lambda\left(p-1\right)\left(p-2\right)F^{p-3}F_z^2>0.
\end{empheq}
Thus, \eqref{eq:phase-full-second-factor-convexity} follows from Lemma~\ref{lem:phase-endpoint-associated-domains} and the strong minimum principle applied to these two equations.
\end{proof}

\subsection{Radial symmetry at and above the Felli--Schneider threshold}

In view of the preceding lemma, it suffices to prove \eqref{EQ} in order to exclude nonradial minimizers at $\rho_{\mathrm{FS}}\left(M\right)$. For this purpose, we would like to multiply the commutator identity by $F$ and integrate by parts. Since the coefficients of $D_N^-$ and $E_N$ are singular at $y=\pm1$, we first give the estimates at these two points.

\begin{lemma}
\label{lem:phase-pole-form-pairing}
Let $M>N\geq5$ and let $F$ be a normalized positive finite-energy weak solution of $\mathcal P_{M,\rho_{\mathrm{FS}}\left(M\right)}^{\mathrm{Jac}} F=\Lambda F^{p-1}$ on the suspension with $\Lambda>0$. Then we have
\begin{equation}\label{eq:jacobi-threshold-form-domain}
 \mathcal V=D\left(\left(\mathcal P_{M,\rho_{\mathrm{FS}}\left(M\right)}^{\mathrm{Jac}}\right)^{1/2}\right)=D\left(\mathcal L_{M,\rho_{\mathrm{FS}}\left(M\right)}^{\mathrm{Jac}}\right),
\end{equation}
where the two norms are equivalent. Moreover, for $D_N^-$ and $E_N$ defined in \eqref{eq:phase-endpoint-conformal-derivatives}--\eqref{eq:phase-endpoint-angular-defect}, we have
\[
 D_N^-F\in\mathcal V\quad\text{and}\quad E_N F,E_N K\in L^2\left(\mathrm{d}\nu_{N,M}\right).
\]
By duality, $\mathcal L_{M,\rho_{\mathrm{FS}}\left(M\right)}^{\mathrm{Jac}}+c_2$, with $c_2$ given in \eqref{eq:jacobi-factor-shifts}, maps $L^2$ continuously into $\mathcal V^*$ and satisfies
\[
 \left\|\left(\mathcal L_{M,\rho_{\mathrm{FS}}\left(M\right)}^{\mathrm{Jac}}+c_2\right)g\right\|_{\mathcal V^*}\leq C\left\|g\right\|_2
 \quad\text{for }g\in L^2.
\]
In particular, \eqref{eq:phase-endpoint-Paneitz-intertwining} holds for $u=F$ in $\mathcal V^*$ and we have
\[
 \left\langle K,E_N F\right\rangle_{L^2\left(\mathrm d\nu_{N,M}\right)}=0.
\]
\end{lemma}
\begin{proof}
Since $c_1,c_2>0$, for every $x\geq0$ we have
\[
 C^{-1}\left(1+x\right)^2\leq\left(x+c_1\right)\left(x+c_2\right)\leq C\left(1+x\right)^2.
\]
Thus, by the spectral theorem for the nonnegative self-adjoint operator $\mathcal L_{M,\rho_{\mathrm{FS}}\left(M\right)}^{\mathrm{Jac}}$ and the factorization of $\mathcal P_{M,\rho_{\mathrm{FS}}\left(M\right)}^{\mathrm{Jac}}$, we obtain
\[
 \left\|\left(\mathcal P_{M,\rho_{\mathrm{FS}}\left(M\right)}^{\mathrm{Jac}}\right)^{1/2}u\right\|_2^2\asymp\left\|\left(I+\mathcal L_{M,\rho_{\mathrm{FS}}\left(M\right)}^{\mathrm{Jac}}\right)u\right\|_2^2
\]
which gives \eqref{eq:jacobi-threshold-form-domain}. We write \eqref{eq:phase-endpoint-Paneitz-intertwining} in the form \eqref{eq:phase-full-factorized-commutator} by adding $c_2E_N$ to each of the two terms $\mathcal L_{M,\rho_{\mathrm{FS}}\left(M\right)}^{\mathrm{Jac}} E_N$ and $E_N\mathcal L_{M,\rho_{\mathrm{FS}}\left(M\right)}^{\mathrm{Jac}}$. In this way, on testing the identity against $F$, we can use the definition of $K$ in both terms.

We first estimate $D_N^-F$, $E_NF$ and $E_NK$ near $y=\pm1$. By \eqref{eq:threshold-order-gap}, we can take $3<\Gamma<\min\left\{4,\gamma_3\left(\rho_{\mathrm{FS}}\left(M\right)\right)\right\}$ different from all the indicial orders in Lemma~\ref{lem:phase-two-ended-expansion}. To apply \eqref{eq:phase-two-ended-conormal-remainder}, we denote the functions corresponding to $F$ on the cylinder and on the cone by $w$ and $W$, respectively. By \eqref{eq:phase-physical-conformal-conjugation} and \eqref{eq:phase-anisotropic-operator}, with $s=e^\tau$, we have
\[
 y=\frac{s^2-1}{s^2+1},\qquad
 r=\frac{2s}{1+s^2}\quad\text{and}\quad
 F\left(y,\theta\right)=\left(\frac{1+s^2}{2}\right)^{c_M}W\left(s,\theta\right).
\]
For $y$ close to $-1$, by solving the second equality for $s$ we obtain
\[
 s=\frac{r}{1+\sqrt{1-r^2}}
 =\frac r2\left(1+\frac{r^2}{4}+O\left(r^4\right)\right).
\]
Hence, for each fixed $\delta\geq0$,
\[
 \left(1+s^2\right)^{c_M}s^\delta
 =2^{-\delta}r^\delta
 \left(1+\frac{c_M+\delta}{4}r^2+O\left(r^4\right)\right).
\]
Moreover, as $r\partial_r=\frac{1+s^2}{1-s^2}s\partial_s$, the estimates in \eqref{eq:phase-two-ended-conormal-remainder} imply
\[
 \partial_r^\ell\nabla_\theta^k R_\Gamma=O\left(r^{\Gamma-\ell}\right)
 \qquad\text{for }\ell+k\leq4.
\]
For $y$ close to $1$, we have the same expansion by replacing $s$ and $W$ by $s^{-1}$ and $W^\#$, respectively. Thus, up to order strictly less than $\Gamma$, the radial part of $F$ contains only the powers $1$ and $r^2$, while the first angular mode contains only $r$ and $r^3$. By our choice of $\Gamma$, the only other possible term is of order $\gamma_2\left(\rho_{\mathrm{FS}}\left(M\right)\right)$ on the second angular mode.

Now, by $y^2=1-r^2$ and $\partial_y r=-y/r$, we can rewrite \eqref{eq:phase-physical-suspension-generator} and \eqref{eq:phase-endpoint-conformal-derivatives} near either pole as follows, with $Z_N$ given in \eqref{eq:jacobi-angular-fields},
\[
 \left\{\begin{aligned}
 &\mathcal L_{M,\rho_{\mathrm{FS}}\left(M\right)}^{\mathrm{Jac}}=-\left(1-r^2\right)\partial_r^2
 -\left(\frac{M-1}{r}-Mr\right)\partial_r
 +\frac{\rho_{\mathrm{FS}}\left(M\right)}{r^2}\left(-\Delta_\theta\right),\\
 &D_N^-=\left(1-r^2\right)z\partial_r+\frac{\rho_{\mathrm{FS}}\left(M\right)}{r}Z_N-c_Mrz.
 \end{aligned}\right.
\]
Applying these operators to $r^\zeta Y_j$ with $\zeta\geq0$ and $-\Delta_\theta Y_j=\lambda_jY_j$, we obtain
\[
 \left\{\begin{aligned}
 &\mathcal L_{M,\rho_{\mathrm{FS}}\left(M\right)}^{\mathrm{Jac}}\left(r^\zeta Y_j\right)
 =\left\{\rho_{\mathrm{FS}}\left(M\right)\lambda_j-\zeta\left(\zeta+M-2\right)\right\}r^{\zeta-2}Y_j
   +\zeta\left(\zeta+M-1\right)r^\zeta Y_j,\\
 &D_N^-\left(r^\zeta Y_j\right)
 =r^{\zeta-1}\left(\zeta zY_j+\rho_{\mathrm{FS}}\left(M\right) Z_NY_j\right)
   -\left(\zeta+c_M\right)r^{\zeta+1}zY_j.
 \end{aligned}\right.
\]
We note that the coefficient of $r^{\zeta-2}Y_j$ vanishes for $\zeta=\gamma_j\left(\rho_{\mathrm{FS}}\left(M\right)\right)$, while that of $r^{\zeta-1}$ in $D_N^-\left(r^\zeta Y_j\right)$ vanishes for $j=\zeta=0$. Thus, by applying the above formulas to the expansion of $F$ and recalling that $\gamma_2\left(\rho_{\mathrm{FS}}\left(M\right)\right)>2$, we have
\[
 \left|D_N^-F\right|+\left|r\partial_rD_N^-F\right|+\left|\nabla_\theta D_N^-F\right|\leq C
\]
and
\[
\left|\mathcal L_{M,\rho_{\mathrm{FS}}\left(M\right)}^{\mathrm{Jac}} D_N^-F\right|+\left|E_N F\right|+\left|E_N\mathcal L_{M,\rho_{\mathrm{FS}}\left(M\right)}^{\mathrm{Jac}} F\right|\leq Cr^{-2}.
\]
Indeed, $E_N$ vanishes on radial functions and $E_N\left(r^\zeta Y_j\right)=O\left(r^{\zeta-3}\right)$. For the terms of orders $1$ and $\gamma_2\left(\rho_{\mathrm{FS}}\left(M\right)\right)$ on the first and second angular modes, respectively, the application of $\mathcal L_{M,\rho_{\mathrm{FS}}\left(M\right)}^{\mathrm{Jac}}$ leaves their orders unchanged by the above cancellation. On the first angular mode $\mathcal L_{M,\rho_{\mathrm{FS}}\left(M\right)}^{\mathrm{Jac}}$ also maps the term of order $3$ to one of order $1$ up to terms of higher order. Hence, the contribution of these three terms to $E_N\mathcal L_{M,\rho_{\mathrm{FS}}\left(M\right)}^{\mathrm{Jac}} F$ is $O\left(r^{-2}\right)$. For the remainder we have $E_N\mathcal L_{M,\rho_{\mathrm{FS}}\left(M\right)}^{\mathrm{Jac}} R_\Gamma=O\left(r^{\Gamma-5}\right)$, which is $o\left(r^{-2}\right)$ since $\Gamma>3$.

As $\mathrm d\nu_{N,M}\asymp r^{M-1}\,\mathrm dr\,\mathrm d\sigma_N$ near $y=\pm1$ by \eqref{eq:jacobi-probability-measure}, we obtain the following estimates on each of the two caps
\[
\begin{array}{c|c|c}
 \text{quantity}&\text{pointwise order}&
       \substack{\text{squared }L^2\text{ tail}\\\text{on }\left\{r<\delta\right\}}\\ \hline
 D_N^-F&O\left(1\right)&O\left(\delta^M\right)\\
 \begin{gathered}\mathcal L_{M,\rho_{\mathrm{FS}}\left(M\right)}^{\mathrm{Jac}}D_N^-F,\ E_N F,\\ E_N\mathcal L_{M,\rho_{\mathrm{FS}}\left(M\right)}^{\mathrm{Jac}} F\end{gathered}
       &O\left(r^{-2}\right)&O\left(\delta^{M-4}\right)\\
 \text{remainder in }E_N\mathcal L_{M,\rho_{\mathrm{FS}}\left(M\right)}^{\mathrm{Jac}} F
       &O\left(r^{\Gamma-5}\right)&O\left(\delta^{M+2\Gamma-10}\right)
\end{array}.
\]
In particular, all the integrals in the last column tend to zero as $\delta\to0$ since
\[
 M-4>0\quad\text{and}\quad M+2\Gamma-10=\left(M-4\right)+2\left(\Gamma-3\right)>0.
\]
Thus, $E_NF,E_N\mathcal L_{M,\rho_{\mathrm{FS}}\left(M\right)}^{\mathrm{Jac}} F\in L^2\left(\mathrm d\nu_{N,M}\right)$, which implies
\[
 E_N K=E_N\mathcal L_{M,\rho_{\mathrm{FS}}\left(M\right)}^{\mathrm{Jac}} F+c_2E_N F\in L^2\left(\mathrm{d}\nu_{N,M}\right).
\]
We also have $K=O\left(1\right)$ and $\nabla_\theta K=O\left(r\right)$ near both poles, since the first nonradial term in $K$ is of order at least one.

To prove that $D_N^-F\in\mathcal V$, we take a smooth function $\chi_\delta$ of $r$ such that
\[
 \chi_\delta=0\quad\text{for }r<\delta,\qquad
 \chi_\delta=1\quad\text{for }r>2\delta\qquad\text{and}\qquad
 \delta\left|\partial_r\chi_\delta\right|+\delta^2\left|\partial_r^2\chi_\delta\right|\leq C .
\]
Since $\chi_\delta$ is independent of $\theta$, by a direct calculation we have
\[
 \left[\mathcal L_{M,\rho_{\mathrm{FS}}\left(M\right)}^{\mathrm{Jac}},\chi_\delta\right]u=\left(\mathcal L_{M,\rho_{\mathrm{FS}}\left(M\right)}^{\mathrm{Jac}}\chi_\delta\right)u
 -2\left(1-r^2\right)\left(\partial_r\chi_\delta\right)\partial_r u.
\]
For $u=D_N^-F$, we have $\left|u\right|+r\left|\partial_r u\right|\leq C$. Thus, both terms on the right-hand side are bounded by $C\delta^{-2}$ on $\left\{\delta<r<2\delta\right\}$ and vanish elsewhere. Since the measure of this set is $O\left(\delta^M\right)$, by the preceding estimates on $\left\{r<2\delta\right\}$ we obtain
\[
 \left\|\left(1-\chi_\delta\right)D_N^-F\right\|_2
 +\left\|\mathcal L_{M,\rho_{\mathrm{FS}}\left(M\right)}^{\mathrm{Jac}}\left(\left(1-\chi_\delta\right)D_N^-F\right)\right\|_2
 =O\left(\delta^{\left(M-4\right)/2}\right).
\]
Here the differential expression on the left is evaluated away from the poles. As $M>4$, both terms tend to zero. Since $\chi_\delta D_N^-F$ is smooth with support away from the poles, by the closedness of $\mathcal L_{M,\rho_{\mathrm{FS}}\left(M\right)}^{\mathrm{Jac}}$ we have $D_N^-F\in D\left(\mathcal L_{M,\rho_{\mathrm{FS}}\left(M\right)}^{\mathrm{Jac}}\right)=\mathcal V$.

It follows that $\mathcal P_{M,\rho_{\mathrm{FS}}\left(M\right)}^{\mathrm{Jac}} D_N^-F\in\mathcal V^*$ in the sense of the associated quadratic form. For any $g\in L^2$, we define $\left(\mathcal L_{M,\rho_{\mathrm{FS}}\left(M\right)}^{\mathrm{Jac}}+c_2\right)g$ by
\[
 \left\langle\left(\mathcal L_{M,\rho_{\mathrm{FS}}\left(M\right)}^{\mathrm{Jac}}+c_2\right)g,u\right\rangle_{\mathcal V^*,\mathcal V}
 =\left\langle g,\left(\mathcal L_{M,\rho_{\mathrm{FS}}\left(M\right)}^{\mathrm{Jac}}+c_2\right)u\right\rangle_2\quad\text{for }u\in\mathcal V.
\]
By \eqref{eq:jacobi-threshold-form-domain}, the right-hand side is bounded in absolute value by $C\left\|g\right\|_2\left\|u\right\|_{\mathcal V}$. Taking $g=E_NF$ and recalling that $E_NK\in L^2$, we see that both terms on the right-hand side of \eqref{eq:phase-full-factorized-commutator} belong to $\mathcal V^*$. On the other hand, by $\mathcal P_{M,\rho_{\mathrm{FS}}\left(M\right)}^{\mathrm{Jac}} F=\Lambda F^{p-1}$, $\left(p-1\right)c_M=c_M+4$ and the boundedness of $F$, we have
\[
 D_N^+\mathcal P_{M,\rho_{\mathrm{FS}}\left(M\right)}^{\mathrm{Jac}} F=\Lambda\left(p-1\right)F^{p-2}D_N^-F\in L^2.
\]
Thus, to establish \eqref{eq:phase-full-factorized-commutator} in $\mathcal V^*$, it suffices to show that the smooth functions supported away from the poles are dense in $\mathcal V$, since the identity holds for all such test functions. We use again the cutoff $\chi_\delta$. In fact, for any eigenfunction $\Phi$ of order $\gamma_j\left(\rho_{\mathrm{FS}}\left(M\right)\right)$ given in \eqref{eq:phase-physical-compact-basis}, we have
\[
 \left|\Phi\right|+\left|r\partial_r\Phi\right|=O\left(r^{\gamma_j\left(\rho_{\mathrm{FS}}\left(M\right)\right)}\right)
\]
and
\[
 \left|\left[\mathcal L_{M,\rho_{\mathrm{FS}}\left(M\right)}^{\mathrm{Jac}},\chi_\delta\right]\Phi\right|
 \leq C\delta^{\gamma_j\left(\rho_{\mathrm{FS}}\left(M\right)\right)-2}\mathbf 1_{\left\{\delta<r<2\delta\right\}}.
\]
It follows that
\[
 \left\|\Phi-\chi_\delta\Phi\right\|_{\mathcal V}
 \leq C\delta^{M/2+\gamma_j\left(\rho_{\mathrm{FS}}\left(M\right)\right)-2}\to0
\]
since $M>4$ and $\gamma_j\left(\rho_{\mathrm{FS}}\left(M\right)\right)\geq0$. As the linear span of these eigenfunctions is dense in $D\left(\mathcal L_{M,\rho_{\mathrm{FS}}\left(M\right)}^{\mathrm{Jac}}\right)$ with respect to the graph norm, we obtain the desired density by \eqref{eq:jacobi-threshold-form-domain}.

We can now take $F$ as a test function in \eqref{eq:phase-full-factorized-commutator}. For fixed $y\in\left(-1,1\right)$, by integration by parts on $\mathbb S^{N-1}$ and $\Delta_\theta z=-\left(N-1\right)z$, we obtain
\[
 Z_N^*=-Z_N+\left(N-1\right)z\quad\text{and}\quad
 \left(z\Delta_\theta\right)^*=z\Delta_\theta-\left(N-1\right)z+2Z_N.
\]
Adding these two identities, we have
\[
 \left(Z_N+z\Delta_\theta\right)^*=Z_N+z\Delta_\theta.
\]
Thus, $E_N$ is symmetric with respect to the angular variables since $r^{-3}$ depends only on $y$. Recalling that $K=\left(\mathcal L_{M,\rho_{\mathrm{FS}}\left(M\right)}^{\mathrm{Jac}}+c_2\right)F$, we obtain
\[
 \left\langle\left(\mathcal L_{M,\rho_{\mathrm{FS}}\left(M\right)}^{\mathrm{Jac}}+c_2\right)E_N F,F\right\rangle_{\mathcal V^*,\mathcal V}
 =\left\langle E_N F,K\right\rangle_{L^2}
\]
and
\[
\left\langle E_N K,F\right\rangle_{\mathcal V^*,\mathcal V}
 =\left\langle K,E_N F\right\rangle_{L^2}.
\]
In the second equality we first integrate by parts with $\chi_\delta F$ in place of $F$. As $\left[E_N,\chi_\delta\right]=0$, we have $E_N\left(\chi_\delta F\right)=\chi_\delta E_N F$. Moreover, by the boundedness of $F$ and $K$ and the estimates of $E_N F$ and $E_N K$ at the two poles, we have
\[
\left\|\left(1-\chi_\delta\right)E_N F\right\|_2+
 \left\|\left(1-\chi_\delta\right)E_N K\right\|_2\leq C\delta^{\left(M-4\right)/2}
\]
and
{\small\[\aligned
\left|\int_{\left(-1,1\right)\times\mathbb S^{N-1}}\left(1-\chi_\delta\right)F E_N K\,\mathrm{d}\nu_{N,M}\right|+\left|\int_{\left(-1,1\right)\times\mathbb S^{N-1}}\left(1-\chi_\delta\right)K E_N F\,\mathrm{d}\nu_{N,M}\right|
 \leq C\delta^{M-2}.
\endaligned
\]}
Hence, the second equality follows by letting $\delta\to0$. For the left-hand side of \eqref{eq:phase-full-factorized-commutator}, by the Euler--Lagrange equation, the above expression of $D_N^+\mathcal P_{M,\rho_{\mathrm{FS}}\left(M\right)}^{\mathrm{Jac}} F$ and \eqref{eq:phase-endpoint-conformal-tangency}, we have
\[
 \begin{aligned}
 &\left\langle\mathcal P_{M,\rho_{\mathrm{FS}}\left(M\right)}^{\mathrm{Jac}}D_N^-F-D_N^+\mathcal P_{M,\rho_{\mathrm{FS}}\left(M\right)}^{\mathrm{Jac}} F,F\right\rangle_{\mathcal V^*,\mathcal V}\\
 &=\Lambda\left(2-p\right)\int_{\left(-1,1\right)\times\mathbb S^{N-1}} F^{p-1}D_N^-F\,\mathrm{d}\nu_{N,M}\\
 &=0.
 \end{aligned}
\]
Combining the last equality with the two pairings on the right-hand side, we obtain
\begin{equation}\label{eq:phase-full-zero-stress}
 0=2\left\langle K,E_N F\right\rangle_{L^2\left(\mathrm{d}\nu_{N,M}\right)}.
\end{equation}

\end{proof}

\begin{lemma}\label{lem:cylinder-minimizing-compactness}
Let $M>N\geq5$, $\rho>0$ and let $\left\{v_n\right\}$ be a minimizing sequence for $S_M\left(\rho\right)$ with $\left\|v_n\right\|_p=1$. Then, up to translations in $\tau$ and the choice of a subsequence, $v_n$ converges strongly in $\mathcal H_{M,\rho}$ to a minimizer of $S_M\left(\rho\right)$.
\end{lemma}
\begin{proof}
We follow the concentration--compactness argument of Lions \cite{LionsCC}. Since $M>N$, we have $2<p=2M/\left(M-4\right)<2N/\left(N-4\right)$. Thus, the embedding of $H^2\left(Q_j\right)$ into $L^p\left(Q_j\right)$ is compact for $Q_j=\left(j,j+1\right)\times\mathbb S^{N-1}$, $j\in\mathbb Z$. Moreover, the embedding constant is independent of $j$ by translation invariance. As $\left\|v_n\right\|_{L^p\left(\mathbb R\times\mathbb S^{N-1}\right)}=1$, we obtain
\[
 \begin{aligned}
 1&=\sum_{j\in\mathbb Z}\left\|v_n\right\|_{L^p\left(Q_j\right)}^p\\
 &\leq C\left(\sup_{j\in\mathbb Z}\left\|v_n\right\|_{L^p\left(Q_j\right)}\right)^{p-2}
          \sum_{j\in\mathbb Z}\left\|v_n\right\|_{H^2\left(Q_j\right)}^2\\
 &\leq C\left(\sup_{j\in\mathbb Z}\left\|v_n\right\|_{L^p\left(Q_j\right)}\right)^{p-2}\mathcal A_{M,\rho}\left(v_n\right) .
 \end{aligned}
\]
Since $\mathcal A_{M,\rho}\left(v_n\right)\to S_M\left(\rho\right)$, we can find $j_n\in\mathbb Z$ such that $\left\|v_n\right\|_{L^p\left(Q_{j_n}\right)}\geq c>0$. Replacing $v_n\left(\tau,\theta\right)$ by $v_n\left(\tau+j_n,\theta\right)$, we may assume that $j_n=0$. Thus, up to a subsequence, we have
\[
 v_n\rightharpoonup v\quad\text{in }\mathcal H_{M,\rho}\qquad\text{and}\qquad
 v_n\to v\quad\text{in }L^p_{\mathrm{loc}}\left(\mathbb R\times\mathbb S^{N-1}\right),
 \quad\text{almost everywhere},
\]
which implies that $\left\|v\right\|_{L^p\left(Q_0\right)}\geq c$.

Denoting $m=\left\|v\right\|_{L^p}^p\in\left(0,1\right]$, by the Br\'ezis--Lieb lemma \cite{BrezisLieb1983}, we have $\left\|v_n-v\right\|_{L^p}^p=1-m+o\left(1\right)$. On the other hand, by the weak convergence of $v_n$ in $\mathcal H_{M,\rho}$, we obtain
\[
 \mathcal A_{M,\rho}\left(v_n\right)
 =\mathcal A_{M,\rho}\left(v\right)+\mathcal A_{M,\rho}\left(v_n-v\right)+o\left(1\right).
\]
Hence, by the definition of $S_M\left(\rho\right)$,
\[
 S_M\left(\rho\right)=\mathcal A_{M,\rho}\left(v\right)+\lim_{n\to\infty}\mathcal A_{M,\rho}\left(v_n-v\right)
 \geq S_M\left(\rho\right)\left(m^{2/p}+\left(1-m\right)^{2/p}\right).
\]
As $m^{2/p}+\left(1-m\right)^{2/p}>1$ for $0<m<1$, we must have $m=1$. Thus, $\mathcal A_{M,\rho}\left(v\right)\geq S_M\left(\rho\right)$, which, together with the above equality, gives $\mathcal A_{M,\rho}\left(v\right)=S_M\left(\rho\right)$ and $\mathcal A_{M,\rho}\left(v_n-v\right)\to0$.
\end{proof}

\begin{proposition}\label{thm:global-main-boundary}
Let $M>N\geq5$. Then $S_M\left(\rho\right)=S_M^{\mathrm{rad}}$ for $\rho\geq\rho_{\mathrm{FS}}\left(M\right)$ and all real minimizers of $S_M\left(\rho\right)$ are given by $V_M$ up to translations in $\tau$ and multiplications by nonzero constants. For $0<\rho<\rho_{\mathrm{FS}}\left(M\right)$, we have $S_M\left(\rho\right)<S_M^{\mathrm{rad}}$ and all minimizers are nonradial.
\end{proposition}

\begin{proof}
By Lemma~\ref{lem:cylinder-minimizing-compactness}, for each $M>N\geq5$ the infimum $S_M\left(\rho\right)$ is achieved for every $\rho>0$. We first consider $\rho=\rho_{\mathrm{FS}}\left(M\right)$. Let $F$ be the function on the suspension corresponding to a real minimizer of $S_M\left(\rho_{\mathrm{FS}}\left(M\right)\right)$. By Proposition~\ref{prop:phase-attainment-positivity}, up to a scalar multiplication, we may assume that $F>0$ and $\int_{\left(-1,1\right)\times\mathbb S^{N-1}}F^p\,\mathrm d\nu_{N,M}=1$.

Arguing by contradiction, we assume that $F$ is nonradial. By Lemma~\ref{lem:phase-full-axial-minimizer}, after a rotation we have $F=F\left(y,z\right)$ and $K=K\left(y,z\right)$ with $z=\theta_N$, where $K$ is given by \eqref{eq:jacobi-auxiliary-K}. Moreover, $F_z,F_{zz},K_z,K_{zz}>0$. Since $Z_Nu=\nabla_\theta z\cdot\nabla_\theta u$, by \eqref{eq:phase-endpoint-angular-defect} we have
\[
 E_Nu=2\rho_{\mathrm{FS}}\left(M\right)\left(\rho_{\mathrm{FS}}\left(M\right)-1\right)r^{-3}
 \operatorname{div}_{\theta}\left(z\nabla_{\theta}u\right),
\]
which, together with $\left|\nabla_\theta z\right|^2=1-z^2$, $\rho_{FS}(M)>1$ and integration by parts in \eqref{eq:phase-full-zero-stress}, gives
\begin{equation}\label{eq:phase-full-angular-stress-sign}
 \begin{aligned}
 0=\int_{\left(-1,1\right)\times\mathbb S^{N-1}} r^{-3}z\left(1-z^2\right)F_z\left(y,z\right)K_z\left(y,z\right)
 \,\mathrm{d}\nu_{N,M}\left(y,\theta\right).
 \end{aligned}
\end{equation}
Indeed, since $\nabla_\theta F=O\left(r\right)$ and $\nabla_\theta K=O\left(r\right)$ at $y=\pm1$, the integral of the absolute value of the integrand over each cap $\left\{r<\delta\right\}$ is bounded by
\[
 C\int_0^\delta r^{M-1}r^{-3}r^2\,\mathrm{d}r
 =\frac{C}{M-1}\delta^{M-1}.
\]
Hence, the integral in \eqref{eq:phase-full-angular-stress-sign} is absolutely convergent. For each fixed $-1<y<1$, we have
\[
 \partial_z\left(F_z K_z\right)=F_{zz}K_z+F_z K_{zz}>0.
\]
Thus, by the oddness of $z\left(1-z^2\right)$ and the evenness of the density $\left(1-z^2\right)^{\left(N-3\right)/2}$ of the angular measure up to a positive constant, we obtain
\[
 \begin{aligned}
\int_{-1}^{1}z\left(1-z^2\right)^{\left(N-1\right)/2}F_z\left(y,z\right)K_z\left(y,z\right)\,\mathrm dz&=\int_0^1 z\left(1-z^2\right)^{\left(N-1\right)/2}
 \left[F_z\left(y,z\right)K_z\left(y,z\right)\right.\\
 &\quad\left.{}-F_z\left(y,-z\right)K_z\left(y,-z\right)\right]\,\mathrm dz\\
 &>0.
 \end{aligned}
\]
Integrating with respect to $y$ and recalling that $\rho_{\mathrm{FS}}\left(M\right)-1=\left(M-N\right)/\left(N-1\right)>0$, we obtain a contradiction to \eqref{eq:phase-full-angular-stress-sign}. This proves that every real minimizer at $\rho_{\mathrm{FS}}\left(M\right)$ is radial and $S_M\left(\rho_{\mathrm{FS}}\left(M\right)\right)=S_M^{\mathrm{rad}}$.

For $\rho>\rho_{\mathrm{FS}}\left(M\right)$, by \eqref{eq:cylinder-energy}, $\mathcal A_{M,\rho}\left(w\right)$ is nondecreasing in $\rho$ for every $w$ and is independent of $\rho$ for radial $w$. Thus,
\[
 S_M^{\mathrm{rad}}=S_M\left(\rho_{\mathrm{FS}}\left(M\right)\right)\leq S_M\left(\rho\right)
 \leq S_M^{\mathrm{rad}}.
\]
Let $w$ be any minimizer of $S_M\left(\rho\right)$ with $\left\|w\right\|_p=1$. By comparing its energies at $\rho$ and $\rho_{\mathrm{FS}}\left(M\right)$, we have
\begin{align*}
 S_M^{\mathrm{rad}}&=\mathcal A_{M,\rho}\left(w\right)\\
 &=\mathcal A_{M,\rho_{\mathrm{FS}}\left(M\right)}\left(w\right)+2\left(\rho-\rho_{\mathrm{FS}}\left(M\right)\right)
 \int_{\mathbb R\times\mathbb S^{N-1}}\left(\left|\nabla_\theta w_\tau\right|^2+\kappa_M\left|\nabla_\theta w\right|^2\right)\,\mathrm d\tau\,\mathrm d\sigma_N\\
 &\qquad{}+\left(\rho^2-\rho_{\mathrm{FS}}\left(M\right)^2\right)\int_{\mathbb R\times\mathbb S^{N-1}}\left|\Delta_\theta w\right|^2\,\mathrm d\tau\,\mathrm d\sigma_N\\
 &\geq S_M^{\mathrm{rad}}.
\end{align*}
Since $\mathcal A_{M,\rho_{\mathrm{FS}}\left(M\right)}\left(w\right)\geq S_M^{\mathrm{rad}}$, both angular integrals must vanish. In particular, $\nabla_\theta w=0$ and $w$ is radial.

We finally consider $0<\rho<\rho_{\mathrm{FS}}\left(M\right)$. Let $\phi$ be the eigenfunction in Lemma~\ref{lem:FS-channel-classification} corresponding to $n=0$ and $j=1$. As $V_M$ is radial and $\phi$ has zero spherical mean, we have
\[
 \int_{\mathbb R\times\mathbb S^{N-1}}V_M^{p-1}\phi\,\mathrm d\tau\,\mathrm d\sigma_N=0.
\]
Moreover, $\gamma_1\left(\rho\right)<\gamma_1\left(\rho_{\mathrm{FS}}\left(M\right)\right)=1$. Thus, by $\left\|V_M\right\|_p=1$, \eqref{LEQU} and the strict monotonicity of $\Lambda_M$ in \eqref{eq:phase-spectral-polynomial}, we obtain
\[
 \left.\frac12\frac{\mathrm d^2}{\mathrm dt^2}
 \mathfrak Q_{M,\rho}\left(V_M+t\phi\right)\right|_{t=0}
 =\left(\Lambda_M\left(\gamma_1\left(\rho\right)\right)-\Lambda_M\left(1\right)\right)
 \int_{\mathbb R\times\mathbb S^{N-1}}\left|\phi\right|^2\operatorname{sech}^4\tau\,\mathrm d\tau\,\mathrm d\sigma_N<0.
\]
Hence, for $\left|t\right|>0$ sufficiently small, we have
\[
 S_M\left(\rho\right)\leq\mathfrak Q_{M,\rho}\left(V_M+t\phi\right)
 <\mathfrak Q_{M,\rho}\left(V_M\right)=S_M^{\mathrm{rad}},
\]
which implies that every minimizer is nonradial.

For $\rho\geq\rho_{\mathrm{FS}}\left(M\right)$, by the radial symmetry proved above and Lemma~\ref{lem:radial-profile}, all real minimizers are given by
\begin{equation}\label{eq:phase-complete-radial-equality-family}
 w\left(\tau,\theta\right)=c\,\left(\cosh\left(\tau-\tau_0\right)\right)^{-\left(M-4\right)/2}
 \quad\text{with}\quad c\in\mathbb R\setminus\left\{0\right\}\quad\text{and}\quad \tau_0\in\mathbb R.
\end{equation}

\end{proof}

\begin{corollary}
\label{cor:phase-original-parameter-boundary}
Under the attainment condition \eqref{EX}, the functions $u_{a,\beta,\lambda}$ given by \eqref{PS} are the only minimizers in the region \eqref{SM} up to scalar multiplications and, for $a=\beta=0$, up to translations. Moreover, in this region we have
\begin{equation}\label{eq:original-stable-sharp-constant}
 \mathcal S_{a,\beta}
 =\left|\mathbb S^{N-1}\right|^{4/M}d^{4-4/M}
 \frac{\left(M-4\right)\left(M-2\right)M\left(M+2\right)}{16}
 \left(\frac{\sqrt\pi\,\Gamma\left(M/2\right)}{\Gamma\left(\left(M+1\right)/2\right)}\right)^{4/M}.
\end{equation}
For $a>0$ and $\beta_{\mathrm{FS}}\left(a\right)<\beta<Na/\left(N-2\right)$, all minimizers are nonradial.
\end{corollary}

\begin{proof}
For $a-2<\beta<Na/\left(N-2\right)$, we have $M>N$. To apply the preceding proposition, we compare $\rho$ with $\rho_{\mathrm{FS}}\left(M\right)=\left(M-1\right)/\left(N-1\right)$. By substituting $\rho=d^{-2}$ and $M=\left(N+\beta\right)/d$ given in \eqref{eq:cylinder-parameters}, we obtain
\[
 4d^2\left\{\rho\left(N-1\right)-\left(M-1\right)\right\}
 =N^2+a^2+2\left(N-2\right)a-\left(N+\beta\right)^2 .
\]
If $a>0$, the right-hand side is equal to
\[
 \left(\beta_{\mathrm{FS}}\left(a\right)-\beta\right)\left(2N+\beta+\beta_{\mathrm{FS}}\left(a\right)\right).
\]
Since $N+\beta>0$ and $N+\beta_{\mathrm{FS}}\left(a\right)>0$, we have $\rho\geq\rho_{\mathrm{FS}}\left(M\right)$ if and only if $\beta\leq\beta_{\mathrm{FS}}\left(a\right)$. For $2-N<a\leq0$, by $d=\left(N-2+a\right)/\left(M-2\right)\leq\left(N-2\right)/\left(M-2\right)$, we have
\[
 \rho\geq\frac{\left(M-2\right)^2}{\left(N-2\right)^2}>\frac{M-1}{N-1};
\]
here we have used the strict monotonicity of $\left(x-2\right)^2/\left(x-1\right)$ for $x>2$. Thus, by Proposition~\ref{thm:global-main-boundary}, we obtain the desired symmetry and symmetry breaking for $M>N$.

To identify the minimizers in the original variables, we take $\lambda=e^{2\tau_0}$. Since $\sigma=d\left(M-4\right)/2$ and $2d=2+\beta-a$, we have
\[
 r^{-\sigma}\left(\cosh\left(d\log r-\tau_0\right)\right)^{-\left(M-4\right)/2}
 =\left(\frac{2\sqrt{\lambda}}{\lambda+r^{2+\beta-a}}\right)^{\frac{N-4+2a-\beta}{2+\beta-a}}.
\]
Hence, \eqref{eq:phase-complete-radial-equality-family} gives precisely the nonzero multiples of \eqref{PS}. Moreover, by \eqref{eq:general-EF-quotient} and $S_M^{\mathrm{rad}}=\mathfrak c_M^{-4/M}\Lambda_M\left(0\right)$, it suffices to calculate $\mathfrak c_M$. From \eqref{eq:jacobi-probability-measure}, we obtain
\[
 \mathfrak c_M^{-1}=\int_{-1}^1\left(1-y^2\right)^{\left(M-2\right)/2}\,\mathrm dy
 =\frac{\sqrt\pi\,\Gamma\left(M/2\right)}{\Gamma\left(\left(M+1\right)/2\right)},
\]
which gives \eqref{eq:original-stable-sharp-constant}.

For $\beta=Na/\left(N-2\right)$, by the attainable condition we have $2-N<a\leq0$. In this case $M=N$ and $d=\left(N-2+a\right)/\left(N-2\right)\leq1$. When $\rho=d^{-2}=1$, the inequality on the cylinder is equivalent to the sharp second-order Sobolev inequality on $\mathbb R^N$. Thus, by \cite{Lin1998,DengTianSymmetry}, up to scalar multiplications, all minimizers in $\mathbb R^N$ are the bubbles with arbitrary centers and scales. In particular, $S_N\left(1\right)=S_N^{\mathrm{rad}}$. When $\rho>1$, comparing the two energies as in the proof of the preceding proposition, we obtain
\[
 S_N^{\mathrm{rad}}=S_N\left(1\right)\leq S_N\left(\rho\right)\leq S_N^{\mathrm{rad}}.
\]
Thus, for every normalized minimizer $w$ at $\rho>1$, we have
\[
 0\leq 2\left(\rho-1\right)\kappa_N\int_{\mathbb R\times\mathbb S^{N-1}}\left|\nabla_\theta w\right|^2\,\mathrm d\tau\,\mathrm d\sigma_N
 \leq S_N\left(\rho\right)-S_N\left(1\right)=0,
\]
which implies that $w$ is radial. For all $\rho\geq1$, the radial function $V_N$ attains $S_N\left(\rho\right)$, and the same calculation as above with $M=N$ gives \eqref{eq:original-stable-sharp-constant}. Since $\rho=1$ on $\beta=Na/\left(N-2\right)$ if and only if $a=\beta=0$, translations are allowed only in this case. This completes the proof of Theorem~\ref{MainThm}$(i)$.
\end{proof}

\section{Axial reflection and the Kelvin radius}\label{sec:step6}
In this section we use the monotonicity of the Green kernel in the axial variable to determine the Kelvin radius.
For $M\geq N\geq5$, $\rho>0$ and $\Lambda>0$, we consider a positive solution
$w\in\mathcal H_{M,\rho}$ of \eqref{ELCL}. By the Sobolev embedding on the cylinder and
Lemma~\ref{lem:phase-two-ended-expansion}, $w\in L^p\left(\mathbb R\times\mathbb S^{N-1}\right)$
and $w$ is continuous, also in the case $M=N$. Since the two factors of
$\mathcal P_{M,\rho}$ in \eqref{eq:positive-cylinder-factorization} commute, we can rewrite the equation as
\begin{equation}\label{eq:positive-cylinder-system}
 z=\left(H_\rho-2\partial_\tau\right)w
 \qquad\text{and}\qquad \left(H_\rho+2\partial_\tau\right)z=\Lambda w^{p-1}.
\end{equation}
By the heat kernel representation in Lemma~\ref{lem:positive-cylinder-kernel}, the inverse of
$H_\rho+2\partial_\tau$ has a strictly positive kernel, which implies $z>0$.
We shall use this system again in Appendix~\ref{sec:rigidity of positive solutions}.

\begin{theorem}\label{thm:positive-axial-reflection}
Every positive finite-energy solution $w$ of \eqref{ELCL} has a unique
$\tau_0\in\mathbb R$ such that
\[
 w\left(\tau_0+\tau,\theta\right)=w\left(\tau_0-\tau,\theta\right)
 \qquad\text{for all }\left(\tau,\theta\right)\in\mathbb R\times\mathbb S^{N-1}.
\]
For each $\theta\in\mathbb S^{N-1}$, $w\left(\cdot,\theta\right)$ is strictly
increasing on $\left(-\infty,\tau_0\right)$ and strictly decreasing on $\left(\tau_0,\infty\right)$.
\end{theorem}
\begin{proof}
We apply the method of moving planes in its integral form. For $\lambda\in\mathbb R$, we denote
\[
 \Sigma_\lambda=\left(-\infty,\lambda\right)\times\mathbb S^{N-1}
 \qquad\text{and}\qquad
 w_\lambda\left(\tau,\theta\right)=w\left(2\lambda-\tau,\theta\right).
\]
Since we seek a common center for all $\theta\in\mathbb S^{N-1}$, we compare $w$ with
$w_\lambda$ on the whole of $\Sigma_\lambda$. In fact, by making the change of variable
$s\mapsto 2\lambda-s$ in the integral over $s>\lambda$ in
$w=\Lambda\mathcal P_{M,\rho}^{-1}\left(w^{p-1}\right)$ and using the evenness of
$K_\rho$ in \eqref{eq:positive-heat-kernel} with respect to the first variable, we obtain,
for $\left(\tau,\theta\right)\in\Sigma_\lambda$,
\begin{align*}
 w\left(\tau,\theta\right)-w_\lambda\left(\tau,\theta\right)
 =\Lambda\int_{\Sigma_\lambda}
 &\left[K_\rho\left(\tau-s,\theta,\varphi\right)
 -K_\rho\left(2\lambda-\tau-s,\theta,\varphi\right)\right]\\
 &\times\left[w\left(s,\varphi\right)^{p-1}-w_\lambda\left(s,\varphi\right)^{p-1}\right]
 \,\mathrm ds\,\mathrm d\sigma_N\left(\varphi\right).
\end{align*}
For $\tau,s<\lambda$, we have
\[
 \left(2\lambda-\tau-s\right)^2-\left(\tau-s\right)^2=4\left(\lambda-\tau\right)\left(\lambda-s\right)>0.
\]
Thus, by the strict monotonicity in Lemma~\ref{lem:positive-cylinder-kernel}, the difference of
the two kernels in the above integral is strictly positive off the diagonal.

We denote by $E_\lambda$ the set of $\left(\tau,\theta\right)\in\Sigma_\lambda$ such that
$w\left(\tau,\theta\right)>w_\lambda\left(\tau,\theta\right)$ and set
$v_\lambda=\mathbf 1_{\Sigma_\lambda}\left(w-w_\lambda\right)_+$.
Since the integrand is nonpositive on $\Sigma_\lambda\setminus E_\lambda$ and
\[
 0<w^{p-1}-w_\lambda^{p-1}\leq \left(p-1\right)w^{p-2}v_\lambda
 \qquad\text{on } E_\lambda,
\]
we obtain
\[
 0\leq v_\lambda\leq \left(p-1\right)\Lambda\mathcal P_{M,\rho}^{-1}
       \left(\mathbf 1_{E_\lambda} w^{p-2}v_\lambda\right).
\]
By H\"older's inequality, we have
\[
 \left\|\mathbf 1_{E_\lambda}w^{p-2}v_\lambda\right\|_{L^{p/\left(p-1\right)}}
 \leq \left\|w^{p-2}\right\|_{L^{p/\left(p-2\right)}\left(E_\lambda\right)}\left\|v_\lambda\right\|_{L^p\left(\Sigma_\lambda\right)}
 =\left\|w\right\|_{L^p\left(E_\lambda\right)}^{p-2}\left\|v_\lambda\right\|_{L^p\left(\Sigma_\lambda\right)}.
\]
which, together with the estimate for $\mathcal P_{M,\rho}^{-1}$ in the proof of
Proposition~\ref{prop:phase-attainment-positivity}, implies
\begin{equation}\label{eq:positive-moving-contraction}
 \left\|v_\lambda\right\|_{L^p\left(\Sigma_\lambda\right)}
 \leq C\left(p-1\right)\Lambda\left\|w\right\|_{L^p\left(E_\lambda\right)}^{p-2}
       \left\|v_\lambda\right\|_{L^p\left(\Sigma_\lambda\right)} .
\end{equation}
Here we can take $C=S_M\left(\rho\right)^{-1}$ independently of $\lambda$.
Since $E_\lambda\subset\Sigma_\lambda$ and $w\in L^p\left(\mathbb R\times\mathbb S^{N-1}\right)$,
we have
\[
 C\left(p-1\right)\Lambda\left\|w\right\|_{L^p\left(E_\lambda\right)}^{p-2}
 \leq C\left(p-1\right)\Lambda\left\|w\right\|_{L^p\left(\Sigma_\lambda\right)}^{p-2}\to0
 \qquad\text{as }\lambda\to-\infty.
\]
Thus, by \eqref{eq:positive-moving-contraction}, $w\leq w_\lambda$ on $\Sigma_\lambda$
for $-\lambda$ sufficiently large. We can now define
\[
 \lambda_0=\sup\left\{\ell\in\mathbb R\mid w\leq w_\lambda
              \text{ on }\Sigma_\lambda\text{ for every }\lambda\leq\ell\right\}.
\]
We first claim that $\lambda_0<+\infty$. Otherwise, for any $\tau_1<\tau_2$, by taking
$\lambda=\left(\tau_1+\tau_2\right)/2$, we have
\[
 w\left(\tau_1,\theta\right)\leq w_\lambda\left(\tau_1,\theta\right)
 =w\left(\tau_2,\theta\right)\qquad\text{for every }\theta\in\mathbb S^{N-1},
\]
which contradicts $w>0$ and $w\in L^p\left(\mathbb R\times\mathbb S^{N-1}\right)$.

Next we prove that $w=w_{\lambda_0}$. By continuity, $w\leq w_{\lambda_0}$ on
$\Sigma_{\lambda_0}$. If $w\not\equiv w_{\lambda_0}$, then $w<w_{\lambda_0}$ on a
nonempty open subset of $\Sigma_{\lambda_0}$. Since the difference of the two kernels
is strictly positive off the diagonal, the integral identity for $w-w_{\lambda_0}$
implies $w<w_{\lambda_0}$ everywhere in $\Sigma_{\lambda_0}$. In particular, for any
$T>0$ large and $\delta>0$ small, we have
\[
 \min_{\left[-T,\lambda_0-\delta\right]\times\mathbb S^{N-1}}\left(w_{\lambda_0}-w\right)>0.
\]
Hence, for $0<\lambda-\lambda_0<\delta$ sufficiently small,
$E_\lambda\cap\left(\left[-T,\lambda_0-\delta\right]\times\mathbb S^{N-1}\right)=\emptyset$
by uniform continuity, which implies
\[
 \int_{E_\lambda}w^p\,\mathrm d\tau\,\mathrm d\sigma_N\leq
 \int_{\left(-\infty,-T\right)\times\mathbb S^{N-1}}w^p\,\mathrm d\tau\,\mathrm d\sigma_N
 +\int_{\left(\lambda_0-\delta,\lambda_0+\delta\right)\times\mathbb S^{N-1}}w^p\,\mathrm d\tau\,\mathrm d\sigma_N.
\]
By the integrability of $w^p$, we can first choose $T$ large and $\delta$ small so that
$C\left(p-1\right)\Lambda\left\|w\right\|_{L^p\left(E_\lambda\right)}^{p-2}<1$
whenever the above estimate holds. Keeping $T$ and $\delta$ fixed, we obtain from
\eqref{eq:positive-moving-contraction} that $w\leq w_\lambda$ on $\Sigma_\lambda$ for
every $\lambda$ in some interval $\left(\lambda_0,\lambda_0+\varepsilon\right)$,
contrary to the definition of $\lambda_0$. Thus, $w=w_{\lambda_0}$.

Finally, if $w$ were symmetric with respect to both $\tau=\lambda_1$ and $\tau=\lambda_2$
with $\lambda_1<\lambda_2$, we would have
\[
 w\left(\tau,\theta\right)=w\left(2\lambda_1-\tau,\theta\right)
 =w\left(\tau+2\left(\lambda_2-\lambda_1\right),\theta\right).
\]
The periodicity of $w$ in $\tau$ contradicts again $w>0$ and $w\in L^p$.
Consequently, $\tau_0=\lambda_0$ is unique and, by the same integral identity,
$w<w_\lambda$ on $\Sigma_\lambda$ for every $\lambda<\lambda_0$. For any
$\tau_1<\tau_2\leq\lambda_0$, the comparison at $\lambda=\left(\tau_1+\tau_2\right)/2$
is now strict. This proves the strict increase of $w\left(\cdot,\theta\right)$
on $\left(-\infty,\tau_0\right)$ for every $\theta$. The strict decrease on
$\left(\tau_0,\infty\right)$ follows by symmetry.
\end{proof}

\begin{proof}[Completion of the proof of Theorem~\ref{MainThm}]
By Corollary~\ref{cor:phase-original-parameter-boundary} and the classification of positive
solutions in Section~\ref{sec:step4} under the curvature condition, including the
unweighted case, it suffices to prove the assertions in part~$(ii)$ concerning the Kelvin radius.
Let $\tau_0$ be given by Theorem~\ref{thm:positive-axial-reflection}. By the Emden--Fowler
transformation \eqref{eq:phase-common-sigma}, we have
\[
 r^\sigma u\left(r,\theta\right)=w\left(d\log r,\theta\right)
 \qquad\text{with}\qquad 2\sigma=N-4+2a-\beta.
\]
Since $d>0$, $r^\sigma u\left(r,\theta\right)$ is strictly increasing in $r$ for $0<r<R$
and strictly decreasing for $r>R$, where $R=\exp\left(\tau_0/d\right)$ is independent of $\theta$.
Moreover, by $2\tau_0-d\log r=d\log\left(R^2/r\right)$ and the symmetry of $w$, we obtain
\[
r^\sigma u\left(r,\theta\right)=\left(R^2/r\right)^\sigma u\left(R^2/r,\theta\right)
\]
and
\[
\quad u\left(r,\theta\right)=\left(\frac Rr\right)^{N-4+2a-\beta}u\left(R^2/r,\theta\right).
\]
Conversely, each such $R$ gives a plane of symmetry $\tau=d\log R$ of $w$.
Thus, the uniqueness of $\tau_0$ implies that of $R$.
\end{proof}

\section{Stability of the second-order CKN inequality}\label{sec:corollaries}

In order to prove Corollary~\ref{cor:intro-global-quadratic}, we fix $M>N\geq5$ and
$\rho\geq\rho_{\mathrm{FS}}\left(M\right)$. We denote by $\left\langle\cdot,\cdot\right\rangle_\rho$
the inner product associated with \eqref{eq:cylinder-energy} and by $\left\|\cdot\right\|_\rho$
the corresponding norm, i.e., $\left\|w\right\|_\rho^2=\mathcal A_{M,\rho}\left(w\right)$.
For every real $w\in\mathcal H_{M,\rho}$, we set
\begin{equation}\label{eq:stability-cylinder-deficit}
 \mathcal D_\rho\left(w\right)=\left\|w\right\|_\rho^2-S_M^{\mathrm{rad}}
       \left\|w\right\|_{L^p\left(\mathbb R\times\mathbb S^{N-1}\right)}^2.
\end{equation}
By Proposition~\ref{thm:global-main-boundary}, $\mathcal D_\rho\left(w\right)=0$
if and only if $w\in\mathcal M$, where $\mathcal M$ is given by \eqref{eq:distance-to-extremals}.
In particular, since $\left\|V_M\right\|_p=1$ by \eqref{eq:normalized-radial-profile},
we have $\left\|V_M\right\|_\rho^2=S_M^{\mathrm{rad}}$.

\subsection{Compactness and projection onto the extremal family}

\begin{lemma}\label{lem:stable-away-gap}
For each $\varepsilon>0$, the deficit has a positive lower bound on
the set of $w$ such that $\left\|w\right\|_\rho=1$ and $d_\rho\left(w\right)\geq\varepsilon$,
provided this set is nonempty.
\end{lemma}
\begin{proof}
If the conclusion is false, there exist $\varepsilon>0$ and a sequence
$\left\{w_n\right\}\subset\mathcal H_{M,\rho}$ such that
\[
 \left\|w_n\right\|_\rho=1,\qquad d_\rho\left(w_n\right)\geq\varepsilon
 \qquad\text{and}\qquad
 1-S_M^{\mathrm{rad}}\left\|w_n\right\|_p^2\to0.
\]
Thus, $v_n=w_n/\left\|w_n\right\|_p$ is a minimizing sequence for $S_M\left(\rho\right)$,
since $\left\|v_n\right\|_p=1$ and $\left\|v_n\right\|_\rho^2\to S_M^{\mathrm{rad}}=S_M\left(\rho\right)$.
By Lemma~\ref{lem:cylinder-minimizing-compactness} and Proposition~\ref{thm:global-main-boundary},
there exist $s_n\in\mathbb R$ and $v\in\mathcal M$ such that, up to a subsequence,
$v_n\left(\cdot+s_n\right)\to v$ in $\mathcal H_{M,\rho}$. It follows from the definition of $\mathcal M$ that
\[
 \varepsilon\leq d_\rho\left(w_n\right)
 =\left\|w_n\right\|_p\,d_\rho\left(v_n\left(\cdot+s_n\right)\right)
 \leq\left\|w_n\right\|_p\left\|v_n\left(\cdot+s_n\right)-v\right\|_\rho\to0,
\]
a contradiction.
\end{proof}

We next determine the closest element of $\mathcal M$ to $w$ when
$d_\rho\left(w\right)<\left\|w\right\|_\rho$. For every $c,s\in\mathbb R$, we have
\[
 \left\|w-cV_M\left(\cdot-s\right)\right\|_\rho^2
 =\left\|w\right\|_\rho^2-\frac{\left|\left\langle w,V_M\left(\cdot-s\right)\right\rangle_\rho\right|^2}{S_M^{\mathrm{rad}}}
 + S_M^{\mathrm{rad}}\left(c-\frac{\left\langle w,V_M\left(\cdot-s\right)\right\rangle_\rho}
 {S_M^{\mathrm{rad}}}\right)^2 .
\]
Thus, by taking the infimum first with respect to $c$ and then with respect to $s$, we obtain
\begin{equation}\label{eq:strict-stable-orbit-projection}
 d_\rho\left(w\right)^2=\left\|w\right\|_\rho^2
   -\frac{1}{S_M^{\mathrm{rad}}}
       \sup_{s\in\mathbb R}\left|\left\langle w,V_M\left(\cdot-s\right)\right\rangle_\rho\right|^2 .
\end{equation}
By approximating $w$ and $V_M$ in $\mathcal H_{M,\rho}$ by smooth functions with compact support,
we see that $s\mapsto\left\langle w,V_M\left(\cdot-s\right)\right\rangle_\rho$ is continuous
and tends to zero as $\left|s\right|\to\infty$. Hence, if $\left\|w\right\|_\rho=1$ and
$d_\rho\left(w\right)<1$, the above supremum
is positive and is attained at some $s\in\mathbb R$. For such an $s$, we write
\[
 w\left(\cdot+s\right)=k\left(V_M+v\right)
 \qquad\text{with}\qquad
 k=\frac{\left\langle w,V_M\left(\cdot-s\right)\right\rangle_\rho}{S_M^{\mathrm{rad}}}\ne0.
\]
Differentiating $\left|\left\langle w,V_M\left(\cdot-s\right)\right\rangle_\rho\right|^2$
with respect to $s$, we have at this maximum
\[
 0=-2\left\langle w,V_M\left(\cdot-s\right)\right\rangle_\rho\,
          \left\langle w,V_M'\left(\cdot-s\right)\right\rangle_\rho .
\]
Since $\left\langle V_M,V_M'\right\rangle_\rho=0$ by translation invariance,
the above equality, together with the choice of $k$, implies
\begin{equation}\label{eq:stability-normal-projection}
 \left\langle v,V_M\right\rangle_\rho=\left\langle v,V_M'\right\rangle_\rho=0,\qquad
 \left|k\right|\left\|v\right\|_\rho=d_\rho\left(w\right)\qquad\text{and}\qquad
 k^2 S_M^{\mathrm{rad}}=1-d_\rho\left(w\right)^2.
\end{equation}
In particular, as $d_\rho\left(w\right)\to0$, we have
$\left|k\right|\to\left(S_M^{\mathrm{rad}}\right)^{-1/2}$ and $\left\|v\right\|_\rho\to0$.

\subsection{The quadratic estimate above the Felli--Schneider threshold}

We first consider the case $\rho>\rho_{\mathrm{FS}}\left(M\right)$.
For $v$ satisfying the two orthogonality conditions in \eqref{eq:stability-normal-projection}, by testing the
Euler--Lagrange equation of $V_M$ with $v$, we have
\[
 S_M^{\mathrm{rad}}\int_{\mathbb R\times\mathbb S^{N-1}}V_M^{p-1}v\,\mathrm d\tau\,\mathrm d\sigma_N=\left\langle v,V_M\right\rangle_\rho=0.
\]
Since $p>2$, we can expand the square of the $L^p$ norm at $V_M$ up to order two.
By $\left\|V_M\right\|_p=1$ and the above equality, the first variation vanishes and we obtain
\[
 \left\|V_M+v\right\|_p^2=1+\left(p-1\right)\int_{\mathbb R\times\mathbb S^{N-1}}V_M^{p-2}v^2\,\mathrm d\tau\,\mathrm d\sigma_N+o\left(\left\|v\right\|_\rho^2\right).
\]
On the other hand, $\left\|V_M+v\right\|_\rho^2=S_M^{\mathrm{rad}}+\left\|v\right\|_\rho^2$.
Thus,
\[
 \mathcal D_\rho\left(V_M+v\right)=
 \left\|v\right\|_\rho^2-\left(p-1\right)S_M^{\mathrm{rad}}\int_{\mathbb R\times\mathbb S^{N-1}}V_M^{p-2}v^2\,\mathrm d\tau\,\mathrm d\sigma_N
       +o\left(\left\|v\right\|_\rho^2\right).
\]
To see the role of the second orthogonality condition, we apply the Jacobi transformation
\eqref{eq:phase-physical-conformal-conjugation} to $v$. We denote by $F_{n,j,m}$ the coefficients
of the resulting function $F$ with respect to the orthonormal basis in
\eqref{eq:phase-physical-compact-basis}. With $\mathfrak c_M$ and $\Lambda_M$ as in
\eqref{eq:jacobi-probability-measure} and \eqref{eq:phase-spectral-polynomial}, respectively, we have
\[
 \left\{\begin{aligned}
 &\left\|v\right\|_\rho^2
 =\mathfrak c_M^{-1}\sum_{n,j,m}\Lambda_M\left(n+\gamma_j\left(\rho\right)\right)\left|F_{n,j,m}\right|^2,\\[3pt]
 &\left(p-1\right)S_M^{\mathrm{rad}}\int_{\mathbb R\times\mathbb S^{N-1}}V_M^{p-2}v^2\,\mathrm d\tau\,\mathrm d\sigma_N
 =\mathfrak c_M^{-1}\Lambda_M\left(1\right)\sum_{n,j,m}\left|F_{n,j,m}\right|^2.
 \end{aligned}\right.
\]
Here the first equality follows from \eqref{eq:phase-physical-Paneitz-spectrum} and
\eqref{eq:phase-physical-compact-energy}. For the second one we use \eqref{LEQU} and
$\operatorname{sech}^4\tau=\left(1-y^2\right)^2$.

Since $V_M'/V_M=-\frac{M-4}{2}\tanh\tau$, the Jacobi transformation maps $V_M$ and $V_M'$
to nonzero multiples of $1$ and $y$, respectively. Thus, the coefficients corresponding to
$\left(n,j\right)=\left(0,0\right)$ and $\left(1,0\right)$ vanish. Among the remaining
modes, we have $n\geq2$ if $j=0$, while $n+\gamma_j\left(\rho\right)\geq\gamma_1\left(\rho\right)>1$
if $j\geq1$. Hence, by the strict increase of $\Lambda_M$, we obtain
\begin{equation}\label{eq:strict-stable-normal-coercivity}
 \left\|v\right\|_\rho^2-\left(p-1\right)S_M^{\mathrm{rad}}\int_{\mathbb R\times\mathbb S^{N-1}}V_M^{p-2}v^2\,\mathrm d\tau\,\mathrm d\sigma_N
 \geq \left(1-\frac{\Lambda_M\left(1\right)}
 {\Lambda_M\left(\min\left\{2,\gamma_1\left(\rho\right)\right\}\right)}\right)\left\|v\right\|_\rho^2.
\end{equation}
Equality holds for $\left(n,j\right)=\left(2,0\right)$ if $2\leq\gamma_1\left(\rho\right)$
and for $\left(n,j\right)=\left(0,1\right)$ if $\gamma_1\left(\rho\right)\leq2$.

Now for $\left\|w\right\|_\rho=1$ and $d_\rho\left(w\right)$ sufficiently small, by
\eqref{eq:stability-normal-projection} and the above expansion, we have
\[
 \mathcal D_\rho\left(w\right)=k^2\mathcal D_\rho\left(V_M+v\right)
 \geq c k^2\left\|v\right\|_\rho^2=c\,d_\rho\left(w\right)^2.
\]
Since $0\in\mathcal M$, we have $d_\rho\left(w\right)\leq1$. Hence, up to decreasing $c$,
the same estimate holds on the whole unit sphere by Lemma~\ref{lem:stable-away-gap}.
The first assertion of Corollary~\ref{cor:intro-global-quadratic} follows by homogeneity.

To prove that the exponent $2$ is optimal, we take
$v\left(\tau,\theta\right)=\phi\left(\tau\right)\theta_N$ for some
$0\ne\phi\in C_c^\infty\left(\mathbb R\right)$. Since $v$ is orthogonal to
$V_M\left(\cdot-t\right)$ for every $t\in\mathbb R$, by \eqref{eq:strict-stable-orbit-projection}
and the expansion at $V_M$, we obtain
\[
 d_\rho\left(V_M+sv\right)=\left|s\right|\left\|v\right\|_\rho
 \qquad\text{and}\qquad
 \mathcal D_\rho\left(V_M+sv\right)=O\left(s^2\right)\qquad\text{as }s\to0.
\]
As $\left\|V_M+sv\right\|_\rho\to\left\|V_M\right\|_\rho>0$, these estimates also
exclude any exponent smaller than $2$ after normalization on the unit sphere.

\subsection{The quartic estimate on the Felli--Schneider curve}
\label{endpoint-quartic-section}

For $\rho=\rho_{\mathrm{FS}}\left(M\right)$, we have $\gamma_1\left(\rho\right)=1$.
Thus, even under the two orthogonality conditions in \eqref{eq:stability-normal-projection},
the second variation vanishes on the first angular mode, i.e., on the space spanned by
$\psi_1,\ldots,\psi_N$ in \eqref{eq:jacobi-angular-fields} after the Jacobi transformation.
By a rotation we may take the perturbation in this space to be $s\psi_N$.
Since reflection in $\theta_N$ changes $\psi_N$ into $-\psi_N$, the cubic term in $s$
vanishes. However, for a variation $z$ in the orthogonal complement, the mixed term
in $s^2z$ and the quadratic term in $z$ are both of order $s^4$ when $z$ is of order
$s^2$. Thus, to determine the coefficient of $s^4$, we also have to minimize with
respect to $z$.

In the Jacobi variables, we take $\mathrm d\nu_{N,M}$ as the underlying probability measure.
For $F$ in the form domain $\mathcal V$ given by \eqref{eq:jacobi-threshold-form-domain}, we denote
\begin{equation}\label{eq:stability-jacobi-deficit}
 D\left(F\right)=\left\|F\right\|_{\mathcal V}^2-\Lambda_M\left(0\right)\left\|F\right\|_p^2
 \qquad\text{with}\qquad \left\|F\right\|_{\mathcal V}^2
 =\left\| \left(\mathcal P_{M,\rho_{\mathrm{FS}}\left(M\right)}^{\mathrm{Jac}}\right)^{1/2}F\right\|_2^2.
\end{equation}
We set $q=p-1$ and
$L=\mathcal P_{M,\rho_{\mathrm{FS}}\left(M\right)}^{\mathrm{Jac}}-\Lambda_M\left(1\right)$
with $\Lambda_M\left(1\right)=q\Lambda_M\left(0\right)$.
Since $\gamma_1\left(\rho_{\mathrm{FS}}\left(M\right)\right)=1$ and
$\gamma_j\left(\rho_{\mathrm{FS}}\left(M\right)\right)>j$ for $j\geq2$,
the first eigenvalue of $\mathcal P_{M,\rho_{\mathrm{FS}}\left(M\right)}^{\mathrm{Jac}}$
on the $L^2$-orthogonal complement of $1,y,\psi_1,\ldots,\psi_N$ is $\Lambda_M\left(2\right)$.
Thus, for every $z\in\mathcal V$ in this complement, we have
\begin{equation}\label{endpoint-quartic-gap}
 \left\langle Lz,z\right\rangle\geq
 \left(1-\frac{\Lambda_M\left(1\right)}{\Lambda_M\left(2\right)}\right)\left\|z\right\|_{\mathcal V}^2
 =\frac{8}{M+6}\left\|z\right\|_{\mathcal V}^2 .
\end{equation}
Here and below, we understand $\left\langle Lz,z\right\rangle$ in the sense of quadratic forms
and denote by $L^{-1}$ the inverse of $L$ on this orthogonal complement.

\begin{lemma}\label{endpoint-quartic-expansion-lemma}
There are $c,\varepsilon>0$ such that, for $h=\psi_N$, every
$s\in\mathbb R$ and every $z\in\mathcal V$ orthogonal in $L^2\left(\mathrm d\nu_{N,M}\right)$
to $1,y,\psi_1,\ldots,\psi_N$, we have
\begin{equation}\label{endpoint-quartic-local}
 D\left(1+sh+z\right)\geq c\left(s^4+\left\|z\right\|_{\mathcal V}^2\right)
\qquad\text{whenever}\qquad \left|s\right|+\left\|z\right\|_{\mathcal V}<\varepsilon.
\end{equation}
Rotating the angular variable gives the same estimate with the same
constants for $h\left(y,\theta\right)=\sqrt{1-y^2}\,\theta\cdot e$ for every $e\in\mathbb S^{N-1}$.
\end{lemma}
\begin{proof}
For $h=\psi_N=\sqrt{1-y^2}\,\theta_N$, we denote
\[
 H=\int_{\left(-1,1\right)\times\mathbb S^{N-1}}h^2\,\mathrm d\nu_{N,M}\qquad\text{and}\qquad
 T=\int_{\left(-1,1\right)\times\mathbb S^{N-1}}h^4\,\mathrm d\nu_{N,M}.
\]
We set $g=h^2-H$ and $A=\Lambda_M\left(0\right)q\left(q-1\right)$.
Since $\mathrm d\nu_{N,M}$ is a probability measure, we have
$\int_{\left(-1,1\right)\times\mathbb S^{N-1}}g\,\mathrm d\nu_{N,M}=0$.
Moreover, by the evenness of $g$ in $y$ and in each $\theta_i$, we have $g\perp y,\psi_1,\ldots,\psi_N$.
Thus, $L^{-1}g$ is well defined.

We first expand $D$ along $F_s=1+sh$. Since $F_s\geq1/2$ for $\left|s\right|<1/2$
and all the odd moments of $h$ vanish, by Taylor's formula we have
\[
 \int_{\left(-1,1\right)\times\mathbb S^{N-1}}F_s^p\,\mathrm d\nu_{N,M}
 =1+\frac{pq}{2}Hs^2+
       \frac{pq\left(q-1\right)\left(q-2\right)}{24}Ts^4+O\left(s^6\right).
\]
By the eigenvalue equations for $1$ and $h$, we have
$\left\|F_s\right\|_{\mathcal V}^2=\Lambda_M\left(0\right)+\Lambda_M\left(1\right)Hs^2$.
On the other hand, taking the power $2/p$ in the above expansion, we obtain
\[
 \begin{aligned}
\left(\int_{\left(-1,1\right)\times\mathbb S^{N-1}}F_s^p\,\mathrm d\nu_{N,M}\right)^{2/p}&=1+qHs^2+\left(\frac{q\left(q-1\right)\left(q-2\right)}{12}T-\frac{q^2\left(q-1\right)}4H^2\right)s^4\\
 &\quad{}
 +O\left(s^6\right).
 \end{aligned}
\]
It follows from $\Lambda_M\left(1\right)=q\Lambda_M\left(0\right)$ that
\begin{equation}\label{endpoint-quartic-pure}
 D\left(F_s\right)=C_0s^4+O\left(s^6\right)\qquad\text{with}\qquad
 C_0=\frac{Aq}{4}H^2-\frac{A\left(q-2\right)}{12}T .
\end{equation}
We next consider the variation in $z$. Since $z\perp1,h$ and $1,h$ are eigenfunctions,
$\left\langle\mathcal P_{M,\rho_{\mathrm{FS}}\left(M\right)}^{\mathrm{Jac}}F_s,z\right\rangle=0$.
For the nonlinear term, by expanding $F_s^q$ at $s=0$ and using again $z\perp1,h$, we have
\[
 \begin{aligned}
\int_{\left(-1,1\right)\times\mathbb S^{N-1}}F_s^q z\,\mathrm d\nu_{N,M}&=\frac{q\left(q-1\right)}{2}s^2\int_{\left(-1,1\right)\times\mathbb S^{N-1}}\left(g+H\right)z\,\mathrm d\nu_{N,M}\\
 &\qquad{}+O\left(\left|s\right|^3\right)\int_{\left(-1,1\right)\times\mathbb S^{N-1}}\left|z\right|\,\mathrm d\nu_{N,M}\\
 &\quad{}=\frac{q\left(q-1\right)}{2}s^2\left\langle g,z\right\rangle+O\left(\left|s\right|^3\right)\left\|z\right\|_{\mathcal V}.
 \end{aligned}
\]
Here we used $\int_{\left(-1,1\right)\times\mathbb S^{N-1}} z\,\mathrm d\nu_{N,M}=0$ and
\[
 \int_{\left(-1,1\right)\times\mathbb S^{N-1}}\left|z\right|\,\mathrm d\nu_{N,M}\leq\left\|z\right\|_2\leq C\left\|z\right\|_{\mathcal V}.
\]
Since $\left\|F_s\right\|_p^{2-p}=1+O\left(s^2\right)$, we obtain
\[
 \begin{aligned}
 D'\left(F_s\right)\left[z\right]&=-2\Lambda_M\left(0\right)\left(\int_{\left(-1,1\right)\times\mathbb S^{N-1}}F_s^p\,\mathrm d\nu_{N,M}\right)^{2/p-1}\int_{\left(-1,1\right)\times\mathbb S^{N-1}}F_s^qz\,\mathrm d\nu_{N,M}\\
 &=-A s^2\left\langle g,z\right\rangle+O\left(\left|s\right|^3\right)\left\|z\right\|_{\mathcal V}.
 \end{aligned}
\]

We emphasize that no pointwise bound on $z$ is needed, even for $2<p<4$.
Indeed, by the continuous embedding $\mathcal V\hookrightarrow L^p\left(\mathrm d\nu_{N,M}\right)$,
the second derivative of $F\mapsto\int_{\left(-1,1\right)\times\mathbb S^{N-1}}\left|F\right|^p\,\mathrm d\nu_{N,M}$
in the directions $z_1,z_2\in\mathcal V$ is given by
\[
 p\left(p-1\right)\int_{\left(-1,1\right)\times\mathbb S^{N-1}}\left|F\right|^{p-2}z_1z_2\,\mathrm d\nu_{N,M}.
\]
By H\"older's inequality, the difference of these bilinear forms at $F$ and $1$, evaluated at
$z_1,z_2$, is bounded in absolute value by
\[
 C\left\|\left|F\right|^{p-2}-1\right\|_{L^{p/\left(p-2\right)}}\,
 \left\|z_1\right\|_{\mathcal V}\left\|z_2\right\|_{\mathcal V}.
\]
Since $F\mapsto\left|F\right|^{p-2}$ is continuous from $L^p$ to $L^{p/\left(p-2\right)}$,
we have $D\in C^2$ in a neighborhood of $1$ in $\mathcal V$.
Thus, by the orthogonality of $z$ to $1$, we obtain
\[
 \begin{aligned}
 \tfrac12 D''\left(1\right)\left[z,z\right]
 &=\left\|z\right\|_{\mathcal V}^2-\Lambda_M\left(0\right)\left(\left(p-1\right)\int_{\left(-1,1\right)\times\mathbb S^{N-1}}z^2\,\mathrm d\nu_{N,M}\right.\\
 &\qquad\left.{}+\left(2-p\right)\left(\int_{\left(-1,1\right)\times\mathbb S^{N-1}}z\,\mathrm d\nu_{N,M}\right)^2\right)\\
 &=\left\langle Lz,z\right\rangle .
 \end{aligned}
\]
Now $\left\|F_s+tz-1\right\|_{\mathcal V}\leq\left|s\right|\left\|h\right\|_{\mathcal V}+\left\|z\right\|_{\mathcal V}$
for all $0\leq t\leq1$. Hence, $D''\left(F_s+tz\right)\to D''\left(1\right)$
in operator norm uniformly in $t$, which, together with Taylor's formula, gives
\[
 D\left(F_s+z\right)=D\left(F_s\right)+D'\left(F_s\right)\left[z\right]+\left\langle Lz,z\right\rangle
             +o\left(\left\|z\right\|_{\mathcal V}^2\right)
\qquad\text{as } \left|s\right|+\left\|z\right\|_{\mathcal V}\to0 .
\]
In particular, $F_s+z$ may change sign. In \eqref{endpoint-quartic-pure} we have used the
higher order expansion only for $1+sh\geq1/2$.

To minimize $\left\langle Lz,z\right\rangle-As^2\left\langle g,z\right\rangle$ with respect to $z$,
we take $z_*=\frac{A}{2}L^{-1}g$. Indeed, by $2Lz_*=Ag$, we have
\[
 \left\langle L\left(z-s^2z_*\right),z-s^2z_*\right\rangle
 =\left\langle Lz,z\right\rangle-As^2\left\langle g,z\right\rangle
   +\frac{A^2}{4}s^4\left\langle g,L^{-1}g\right\rangle .
\]
Thus, the minimum is attained at $z=s^2z_*$. Since
$2\left|s\right|^3\left\|z\right\|_{\mathcal V}\leq\left|s\right|\left(s^4+\left\|z\right\|_{\mathcal V}^2\right)$,
by combining the above expansions we obtain
\begin{align}
 D\left(1+sh+z\right)
 &=\left(C_0-\frac{A^2}{4}\left\langle g,L^{-1}g\right\rangle\right)s^4+\left\langle L\left(z-s^2z_*\right),z-s^2z_*\right\rangle\notag\\
 &\quad{}
  +o\left(s^4+\left\|z\right\|_{\mathcal V}^2\right).
 \label{endpoint-quartic-expansion}
\end{align}
It remains to prove that the coefficient of $s^4$ in \eqref{endpoint-quartic-expansion}
is strictly positive. By $\left\|g\right\|_2^2=T-H^2$ and the lower bound
$\Lambda_M\left(2\right)-\Lambda_M\left(1\right)$ for the spectrum of $L$ on the orthogonal complement, we have
\[
 \left\langle g,L^{-1}g\right\rangle
 \leq\frac{T-H^2}{\Lambda_M\left(2\right)-\Lambda_M\left(1\right)}\qquad\text{with}\qquad
 \Lambda_M\left(2\right)-\Lambda_M\left(1\right)=\frac{M\left(M+2\right)\left(M+4\right)}2 .
\]
Since $h=\sqrt{1-y^2}\,\theta_N$ and $\mathrm d\nu_{N,M}=\mathrm d\varpi_M\left(y\right)\,\mathrm d\sigma_N$,
for $k=1,2$ we have
\[
 \int_{\left(-1,1\right)\times\mathbb S^{N-1}} h^{2k}\,\mathrm d\nu_{N,M}
 =\frac{\displaystyle\int_{-1}^1\left(1-y^2\right)^{k+\left(M-2\right)/2}\,\mathrm dy}
 {\displaystyle\int_{-1}^1\left(1-y^2\right)^{\left(M-2\right)/2}\,\mathrm dy}
 \int_{\mathbb S^{N-1}}\theta_N^{2k}\,\mathrm d\sigma_N.
\]
By evaluating the beta integrals, we obtain
\[
 H=\frac{M}{M+1}\frac1N
 \qquad\text{and}\qquad
 T=\frac{M\left(M+2\right)}{\left(M+1\right)\left(M+3\right)}\frac{3}{N\left(N+2\right)},
\]
which, together with the expression of $C_0$ and
$A/\left[\Lambda_M\left(2\right)-\Lambda_M\left(1\right)\right]=\left(M-2\right)/\left(M-4\right)$,
implies
\begin{align*}
 C_0-\frac{A^2}{4}\left\langle g,L^{-1}g\right\rangle
 &\geq \frac{A}{2\left(M-4\right)}
        \left(\left(M+1\right)H^2-\frac{M+3}{3}T\right)\\
 &=\frac{A M\left(M-N\right)}{N^2\left(N+2\right)\left(M+1\right)\left(M-4\right)}>0.
\end{align*}
Here we have used $M>N$. By \eqref{endpoint-quartic-gap} and
\[
 s^4+\left\|z\right\|_{\mathcal V}^2
 \leq\left(1+2\left\|z_*\right\|_{\mathcal V}^2\right)s^4+2\left\|z-s^2z_*\right\|_{\mathcal V}^2,
\]
we can absorb the remainder in \eqref{endpoint-quartic-expansion} into the first two terms
for $\left|s\right|+\left\|z\right\|_{\mathcal V}$ sufficiently small.
This proves the assertion for $h=\psi_N$.
Since both $\mathrm d\nu_{N,M}$ and the quadratic form are invariant under rotations in $\theta$,
the constants are independent of $e\in\mathbb S^{N-1}$.
\end{proof}

\begin{proof}[Completion of the proof of Corollary~\ref{cor:intro-global-quadratic}]
We now assume $\rho=\rho_{\mathrm{FS}}\left(M\right)$ and
$\left\|w\right\|_{\rho_{\mathrm{FS}}\left(M\right)}=1$.
For $d_{\rho_{\mathrm{FS}}\left(M\right)}\left(w\right)$ sufficiently small, we write
$w\left(\cdot+t\right)=k\left(V_M+v\right)$ as in \eqref{eq:stability-normal-projection},
where we use $t$ for the translation parameter. Since
$V_M\left(\tau\right)=V_M\left(0\right)\left(1-y^2\right)^{\left(M-4\right)/4}$ with
$y=\tanh\tau$, by taking
$\xi\left(y,\theta\right)=v\left(\tau,\theta\right)/V_M\left(\tau\right)$ in
\eqref{eq:phase-physical-compact-energy} and \eqref{eq:phase-physical-compact-mass},
we obtain from \eqref{eq:stability-cylinder-deficit} and \eqref{eq:stability-jacobi-deficit}
\[
 \left\|v\right\|_{\rho_{\mathrm{FS}}\left(M\right)}^2=\frac{V_M\left(0\right)^2}{\mathfrak c_M}\left\|\xi\right\|_{\mathcal V}^2
 \qquad\text{and}\qquad
 \mathcal D_{\rho_{\mathrm{FS}}\left(M\right)}\left(V_M+v\right)=\frac{V_M\left(0\right)^2}{\mathfrak c_M}D\left(1+\xi\right).
\]
Indeed, for the $L^p$ term we have
\[
 \begin{aligned}
 S_M^{\mathrm{rad}}\left\|V_M\left(1+\xi\right)\right\|_p^2
 &=\mathfrak c_M^{2/p-1}\Lambda_M\left(0\right)
 V_M\left(0\right)^2\mathfrak c_M^{-2/p}\left\|1+\xi\right\|_p^2\\
 &=\frac{V_M\left(0\right)^2}{\mathfrak c_M}\Lambda_M\left(0\right)\left\|1+\xi\right\|_p^2.
 \end{aligned}
\]

Since the Jacobi transforms of $V_M$ and $V_M'$ are nonzero multiples of the
eigenfunctions $1$ and $y$, respectively, the two orthogonality conditions on $v$
imply $\xi\perp1,y$ in $L^2\left(\mathrm d\nu_{N,M}\right)$. By projecting $\xi$ onto
the span of $\psi_1,\ldots,\psi_N$ and making a rotation in $\theta$, we can write
\[
 \xi=s\psi_N+z\qquad\text{with}\qquad z\perp1,y,\psi_1,\ldots,\psi_N.
\]
As $\psi_N$ is an eigenfunction, we also have
\[
 \left\|\xi\right\|_{\mathcal V}^2=s^2\left\|\psi_N\right\|_{\mathcal V}^2+\left\|z\right\|_{\mathcal V}^2.
\]
By \eqref{eq:stability-normal-projection}, $\left\|\xi\right\|_{\mathcal V}\to0$ as
$d_{\rho_{\mathrm{FS}}\left(M\right)}\left(w\right)\to0$. Thus, for $\left\|\xi\right\|_{\mathcal V}$
sufficiently small, by \eqref{endpoint-quartic-local} we obtain
\[
 D\left(1+\xi\right)\geq c\left(s^4+\left\|z\right\|_{\mathcal V}^2\right)
 \geq c'\left\|\xi\right\|_{\mathcal V}^4.
\]
Returning to the cylinder and using
$d_{\rho_{\mathrm{FS}}\left(M\right)}\left(w\right)=\left|k\right|\left\|v\right\|_{\rho_{\mathrm{FS}}\left(M\right)}$,
we have
\[
 \mathcal D_{\rho_{\mathrm{FS}}\left(M\right)}\left(w\right)=k^2\mathcal D_{\rho_{\mathrm{FS}}\left(M\right)}\left(V_M+v\right)
 \geq c k^2\left\|v\right\|_{\rho_{\mathrm{FS}}\left(M\right)}^4
 =\frac{c}{k^2}\,d_{\rho_{\mathrm{FS}}\left(M\right)}\left(w\right)^4 .
\]
Since $k^2\leq1/S_M^{\mathrm{rad}}$ by \eqref{eq:stability-normal-projection}, this proves the
quartic estimate near $\mathcal M$ on the unit sphere. For
$d_{\rho_{\mathrm{FS}}\left(M\right)}\left(w\right)$ bounded away from zero, we apply
Lemma~\ref{lem:stable-away-gap} as in the proof of the quadratic estimate, since
$d_{\rho_{\mathrm{FS}}\left(M\right)}\left(w\right)\leq1$.
Hence, by replacing $w$ with $w/\left\|w\right\|_{\rho_{\mathrm{FS}}\left(M\right)}$ in the
estimate on the unit sphere, we obtain
\begin{equation}\label{endpoint-quartic-ineq}
 \mathcal D_{\rho_{\mathrm{FS}}\left(M\right)}\left(w\right)\geq c_{N,M,\rho_{\mathrm{FS}}\left(M\right)}\,
       \frac{d_{\rho_{\mathrm{FS}}\left(M\right)}\left(w\right)^4}{\mathcal A_{M,\rho_{\mathrm{FS}}\left(M\right)}\left(w\right)}
 \qquad\text{for every }w\ne0 .
\end{equation}

Finally, we prove the optimality of the exponent $4$. For this purpose, we take
$Z\left(\tau,\theta\right)=V_M\left(\tau\right)\psi_N\left(\tanh\tau,\theta\right)$.
Since $Z$ is in the first angular mode, it is orthogonal to every translate of $V_M$.
Thus, by \eqref{eq:strict-stable-orbit-projection} and \eqref{endpoint-quartic-pure}, we have
\[
 d_{\rho_{\mathrm{FS}}\left(M\right)}\left(V_M+sZ\right)=\left|s\right|\left\|Z\right\|_{\rho_{\mathrm{FS}}\left(M\right)}
\]
and
\[
 \mathcal D_{\rho_{\mathrm{FS}}\left(M\right)}\left(V_M+sZ\right)=\frac{V_M\left(0\right)^2}{\mathfrak c_M}D\left(1+s\psi_N\right)=O\left(s^4\right).
\]
Since $\left\|V_M+sZ\right\|_{\rho_{\mathrm{FS}}\left(M\right)}\to\left\|V_M\right\|_{\rho_{\mathrm{FS}}\left(M\right)}>0$,
it follows that for any $0<\alpha<4$,
\[
 \frac{\mathcal D_{\rho_{\mathrm{FS}}\left(M\right)}\left(V_M+sZ\right)\left\|V_M+sZ\right\|_{\rho_{\mathrm{FS}}\left(M\right)}^{\alpha-2}}
      {d_{\rho_{\mathrm{FS}}\left(M\right)}\left(V_M+sZ\right)^\alpha}\to 0
 \qquad\text{as }s\to0,
\]
which completes the proof.
\end{proof}

By Lemma~\ref{lem:EF-identities}, when we return to $\mathbb R^N$ by the Emden--Fowler
transformation, the energy, the deficit and the square of the distance to the set of
extremals all acquire the same factor $\left|\mathbb S^{N-1}\right|d^3$.
Thus, both the constants in the two stability estimates and the optimal powers of the
distance remain unchanged. By the isometry in Remark~\ref{rmk02}(3), we also obtain
the corresponding estimates on the singular branch.

\appendix

\section{Estimates at the ends of the weighted cone}
\label{sec:pressure-auxiliary}

In proving the classification in Section~\ref{sec:step4}, we have used
the pressure equation on the whole cone $\left(0,\infty\right)\times\mathbb S^{N-1}$.
Since the pressure is a negative power of $W$, the decay of $W$ alone does
not justify the integrations by parts at $s=\infty$.  We shall determine the
leading terms of $W$ at $s=0$ and $s=\infty$ and estimate the derivatives
of the remainders by means of the spherical harmonic decomposition.  We also
use these estimates at the two poles in the proof of symmetry on the
Felli--Schneider curve.  As in \eqref{eq:phase-anisotropic-operator} and
\eqref{eq:phase-anisotropic-ibp}, we denote the operator and the gradient
on the cone by $\mathcal L_{M,\rho}$ and $D_\rho$, respectively.  All the
estimates below are uniform in $\theta\in\mathbb S^{N-1}$.

We first give a sufficient condition for the positivity of
$Z=-\mathcal L_{M,\rho}W$.

\begin{lemma}\label{lem:phase-Z-positive}
Let $W$ be a positive finite-energy weak solution of \eqref{ELCO}
with $\Lambda>0$.  Suppose that $Z$ in \eqref{eq:phase-cooperative-system}
belongs locally to the energy space on the punctured cone.  If there
exists a sequence of smooth functions $0\leq\zeta_k\leq1$ with compact
support in the cone such that $\zeta_k\to1$ pointwise and
\[
 \int_{\left(0,\infty\right)\times\mathbb S^{N-1}}
 Z_-^2\left|D_\rho\zeta_k\right|^2\,\mathrm d\mu_M\to0
 \qquad\text{with}\qquad Z_-=\max\left\{-Z,0\right\},
\]
then $Z$ is strictly positive on the punctured cone.
\end{lemma}

\begin{proof}
Since $\zeta_k$ vanishes near both ends of the cone, we may take
$\zeta_k^2 Z_-$ as a test function in the second equation of
\eqref{eq:phase-cooperative-system}.  Noting that $D_\rho Z=-D_\rho Z_-$
on $\left\{Z<0\right\}$, we obtain
\[
\begin{aligned}
 \Lambda\int_{\left(0,\infty\right)\times\mathbb S^{N-1}} W^{p-1}\zeta_k^2Z_-\,\mathrm d\mu_M&=-\int_{\left(0,\infty\right)\times\mathbb S^{N-1}}\zeta_k^2\left|D_\rho Z_-\right|^2\,\mathrm d\mu_M\\
 &\quad-2\int_{\left(0,\infty\right)\times\mathbb S^{N-1}}\zeta_k Z_-D_\rho Z_-\cdot D_\rho\zeta_k\,\mathrm d\mu_M.
\end{aligned}
\]
Thus, by $2ab\leq a^2/2+2b^2$ with $a=\zeta_k\left|D_\rho Z_-\right|$
and $b=Z_-\left|D_\rho\zeta_k\right|$, we have
\[
\begin{aligned}
 &\frac12\int_{\left(0,\infty\right)\times\mathbb S^{N-1}}\zeta_k^2\left|D_\rho Z_-\right|^2\,\mathrm d\mu_M
 +\Lambda\int_{\left(0,\infty\right)\times\mathbb S^{N-1}}W^{p-1}\zeta_k^2 Z_-\,\mathrm d\mu_M\\
 &\le 2\int_{\left(0,\infty\right)\times\mathbb S^{N-1}}Z_-^2\left|D_\rho\zeta_k\right|^2\,\mathrm d\mu_M.
\end{aligned}
\]
Letting $k\to\infty$ and applying Fatou's lemma, we obtain
$W^{p-1}Z_-=0$ almost everywhere, which implies that $Z\geq0$ since $W>0$.
Moreover, $-\mathcal L_{M,\rho}Z=\Lambda W^{\left(M+4\right)/\left(M-4\right)}>0$.
Hence, by the strong maximum principle on each annulus, we have $Z>0$.
\end{proof}

\begin{lemma}
\label{lem:phase-weighted-channel-residues}
Let $M>4$ and $\rho>0$.  We choose the orthonormal basis of spherical
harmonics in \eqref{eq:spherical-harmonic-basis} with $Y_{0,1}=1$, since
$\mathrm d\sigma_N$ is a probability measure.  On the mode of degree $j$,
we denote the two positive roots associated with the second-order factors
in \eqref{eq:angular-factorization} by
\begin{equation}\label{eq:cylinder-indicial-exponents}
 \varrho_{j,\pm}=c_M+\gamma_j+1\pm1=\sqrt{\kappa_M+\rho\lambda_j+1}\pm1.
\end{equation}
For $u\in H^2\left(\mathbb R\right)$, we define
\[
 \left\|u\right\|_{H_j^2}^2
 =\left\|u''\right\|_2^2+\left(1+\lambda_j\right)\left\|u'\right\|_2^2
                    +\left(1+\lambda_j\right)^2\left\|u\right\|_2^2
\]
where $\|\cdot\|_2$ denotes the norm in $L^2\left(\mathbb R\right)$.
We denote by $H_j^{-2}$ the dual of $H^2\left(\mathbb R\right)$ endowed with
this norm and by $F_{j,m}\left(\tau\right)$ the coefficient of $Y_{j,m}$ in
the expansion of $F\left(\tau,\cdot\right)$.  For $\omega\geq0$ with
$\omega\ne\varrho_{j,\pm}$ for all $j$, we define $T_\omega F$ by
\[
 e^{-\omega \tau}\left(T_\omega F\right)_{j,m}
 =\mathcal F^{-1}\!\left[
 \frac{\mathcal F\left(e^{-\omega\cdot}F_{j,m}\right)\left(\xi\right)}
 {\left(\xi^2+\varrho_{j,-}^2-\omega^2-2i\omega\xi\right)
  \left(\xi^2+\varrho_{j,+}^2-\omega^2-2i\omega\xi\right)}
 \right]\left(\tau\right).
\]
Then we have
\begin{equation}\label{eq:phase-channel-weighted-inverse}
 \sum_{j,m}\left\|e^{-\omega \tau}\left(T_\omega F\right)_{j,m}\right\|_{H_j^2}^2
 \leq C_\omega^2
 \sum_{j,m}\left\|e^{-\omega \tau}F_{j,m}\right\|_{H_j^{-2}}^2.
\end{equation}
We may take the same $C_\omega$ on each compact subset of
$\left[0,\infty\right)\setminus\left\{\varrho_{j,-},\varrho_{j,+}\mid j\ge0\right\}$.
For $\omega=0$, we have $T_0=\mathcal P_{M,\rho}^{-1}$ and
\[
 \left(\mathcal P_{M,\rho}^{-1}F\right)_{j,m}=K_j*F_{j,m}
 \quad\text{with}\quad
 K_j\left(\tau\right)=\frac1{\varrho_{j,+}^2-\varrho_{j,-}^2}
 \left(\frac{e^{-\varrho_{j,-}\left|\tau\right|}}{2\varrho_{j,-}}
       -\frac{e^{-\varrho_{j,+}\left|\tau\right|}}{2\varrho_{j,+}}\right).
\]
If $0\leq\omega<c_M$, then $T_\omega F=\mathcal P_{M,\rho}^{-1}F$
whenever $F$ belongs to both the weighted and the unweighted source spaces.
More generally, for $\omega_1>0$ distinct from all $\varrho_{j,\pm}$ and
$F,e^{-\omega_1\tau}F\in L^2$, we have
\begin{equation}\label{eq:phase-channel-residue-identity}
 \left(\mathcal P_{M,\rho}^{-1}F-T_{\omega_1} F\right)_{j,m}\left(\tau\right)
 =\sum_{\substack{\nu\in\left\{\varrho_{j,-},\varrho_{j,+}\right\}\\\nu<\omega_{1}}}
              c_{\nu,j,m}e^{\nu \tau}
\end{equation}
with
\[
 c_{\varrho_{j,-},j,m}
 =\frac{\displaystyle\int_{\mathbb R}e^{-\varrho_{j,-}r}F_{j,m}\left(r\right)\,\mathrm{d}r}
 {2\varrho_{j,-}\left(\varrho_{j,+}^2-\varrho_{j,-}^2\right)}
 \quad\text{and}\quad
 c_{\varrho_{j,+},j,m}
 =-\frac{\displaystyle\int_{\mathbb R}e^{-\varrho_{j,+}r}F_{j,m}\left(r\right)\,\mathrm{d}r}
 {2\varrho_{j,+}\left(\varrho_{j,+}^2-\varrho_{j,-}^2\right)}.
\]
For each $\omega_1$, only finitely many spherical harmonics contribute
to \eqref{eq:phase-channel-residue-identity}.
\end{lemma}

\begin{proof}
For each of the two factors we have
$e^{-\omega\tau}\left(-\partial_\tau^2+a^2\right)e^{\omega\tau}
=-\left(\partial_\tau+\omega\right)^2+a^2$.
Taking the Fourier transform in $\tau$, we observe that
\[
 \left|\xi^2+a^2-\omega^2-2i\omega\xi\right|^2
 =\left(\xi^2+\left(a-\omega\right)^2\right)\left(\xi^2+\left(a+\omega\right)^2\right).
\]
Let $K\subset\left[0,\infty\right)$ be compact with
$\varrho_{j,\pm}\notin K$ for all $j$.  Since
$\varrho_{j,\pm}\asymp\left(1+\lambda_j\right)^{1/2}$ as $j\to\infty$,
we have $a-\omega\geq a/2$ for $a=\varrho_{j,\pm}$, $j$ large and
$\omega\in K$.  For the remaining finitely many $j$, the distance
from $\varrho_{j,\pm}$ to $K$ is positive.  Thus, taking
$a=\varrho_{j,-}$ and $a=\varrho_{j,+}$ in the above identity, we obtain
\[
 \sup_{\omega\in K}\sup_{\xi\in\mathbb R,\,j\geq0}
 \frac{\left(1+\xi^2+\lambda_j\right)^2}
 {\left|\left(\xi^2+\varrho_{j,-}^2-\omega^2-2i\omega\xi\right)
   \left(\xi^2+\varrho_{j,+}^2-\omega^2-2i\omega\xi\right)\right|}<\infty.
\]
By Plancherel's identity, the weight in the square of the $H_j^2$ norm is
\[
 \xi^4+\left(1+\lambda_j\right)\xi^2+\left(1+\lambda_j\right)^2
 \asymp\left(1+\xi^2+\lambda_j\right)^2,
\]
whereas that in the square of the $H_j^{-2}$ norm is its reciprocal.
Hence, by summing over $j,m$ and using Parseval's identity on
$\mathbb S^{N-1}$, we obtain \eqref{eq:phase-channel-weighted-inverse}.

To see how the inverse depends on $\omega_1$, we first assume that $F$ is
smooth with compact support.  By partial fractions, it suffices to consider
$-\partial_\tau^2+a^2$ with $a>0$.  For this operator the kernels giving
the solution with $e^{-\omega_1\tau}u\in H^2\left(\mathbb R\right)$ are
\[
 \frac{e^{-a\left|\tau\right|}}{2a}\quad\text{for }\omega_{1}<a\qquad\text{and}\qquad
 \mathbf1_{\left\{\tau>0\right\}}\frac{e^{-a\tau}-e^{a\tau}}{2a}\quad\text{for }\omega_{1}>a.
\]
Indeed, both functions are continuous at $\tau=0$, with the jump of the
first derivative equal to $-1$.  In either case the product of the
corresponding function with $e^{-\omega_1\tau}$ belongs to $L^1\left(\mathbb R\right)$.
In particular, taking $\omega_1=0$ and subtracting the two resolvents
for $a=\varrho_{j,-}$ and $a=\varrho_{j,+}$, we obtain the expression
for $K_j$ after division by $\varrho_{j,+}^2-\varrho_{j,-}^2$.

Now, if $\omega_1>a$, the first kernel minus the second one is
$e^{a\tau}/\left(2a\right)$ for both $\tau>0$ and $\tau<0$.
Thus, the difference of the corresponding solutions on the mode $Y_{j,m}$ is
\[
 \int_{\mathbb R}\frac{e^{a\left(\tau-r\right)}}{2a}F_{j,m}\left(r\right)\,\mathrm dr
 =\frac{e^{a\tau}}{2a}\int_{\mathbb R}e^{-ar}F_{j,m}\left(r\right)\,\mathrm dr.
\]
Applying this identity to each factor for which $a<\omega_1$, we obtain
\eqref{eq:phase-channel-residue-identity}, where the two signs in the
coefficients come from the difference of the resolvents.

For general $F$ with $F,e^{-\omega_1\tau}F\in L^2$, we only need to check
the convergence of the above integrals under approximation.  In fact,
for $0<\nu<\omega_1$, by the Cauchy--Schwarz inequality we have
\[
 \left\{\begin{aligned}
 &\int_{-\infty}^0 e^{-\nu r}\left|F_{j,m}\left(r\right)\right|\,\mathrm{d}r
 \leq \left(\int_{-\infty}^0e^{2\left(\omega_{1}-\nu\right)r}\,\mathrm{d}r\right)^{1/2}
       \left\|e^{-\omega_{1} r}F_{j,m}\right\|_2,\\
 &\int_0^\infty e^{-\nu r}\left|F_{j,m}\left(r\right)\right|\,\mathrm{d}r
 \leq \left(2\nu\right)^{-1/2}\left\|F_{j,m}\right\|_2.
 \end{aligned}\right.
\]
By cutting off $F$ in $\tau$ and then smoothing it, we can approximate
$F$ by the same sequence in both $L^2$ norms.  The above inequalities
imply convergence of the coefficients, while
\eqref{eq:phase-channel-weighted-inverse} gives convergence of the two
inverses in their respective norms.  Since $\varrho_{j,\pm}\to\infty$ as
$j\to\infty$, we have only finitely many terms in
\eqref{eq:phase-channel-residue-identity} for each $\omega_1$.

Finally, the smallest positive root is $\varrho_{0,-}=c_M$.  Thus, for
$0\leq\omega<c_M$ the two inverses agree on smooth functions with
compact support.  To extend the equality to the intersection of the
two source spaces, we truncate the expansion in spherical harmonics and
multiply by cutoffs in $\tau$ with uniformly bounded derivatives up to order two.
These multiplications commute with $e^{-\omega\tau}$ and are uniformly
bounded on $H_j^2$, hence also on $H_j^{-2}$ by duality.  By density, the
cutoffs converge strongly to the identity in both norms.  On each fixed
compact interval, we may then smooth the finitely many coefficients, since
the weighted and unweighted norms there are equivalent.
\end{proof}
\begin{lemma}\label{lem:phase-two-ended-expansion}
Let $M\geq N\geq5$, $\rho>0$ and $\Lambda>0$.  For a positive finite-energy weak
solution $W$ of \eqref{ELCO}, we denote by $w$ the corresponding solution
on the cylinder as in Proposition~\ref{prop:phase-cylinder-cone}.  Then
there exist $A_-,A_+>0$, $\delta>0$ and $C>0$ such that, for $j+k\leq4$,
\begin{empheq}[left=\empheqlbrace]{align}
 &\left|\partial_\tau^j\nabla_\theta^k
 \left(w\left(\tau,\theta\right)-A_-e^{c_M\tau}\right)\right|
 \leq Ce^{\left(c_M+\delta\right)\tau}
 \quad\text{for }\tau\leq-1,\label{eq:phase-left-expansion}\\
 &\left|\partial_\tau^j\nabla_\theta^k
 \left(w\left(\tau,\theta\right)-A_+e^{-c_M\tau}\right)\right|
 \leq Ce^{-\left(c_M+\delta\right)\tau}
 \quad\text{for }\tau\geq1.\label{eq:phase-right-expansion}
\end{empheq}
In particular, returning to the cone, we have
\begin{center}
\numberedformula{eq:phase-W-zero}
  {W\left(s,\theta\right)=A_-+O\left(s^\delta\right)\quad\text{as }s\downarrow0}
\end{center}
and
\begin{center}
\numberedformula{eq:phase-W-infinity}
  {s^{M-4}W\left(s,\theta\right)=A_++O\left(s^{-\delta}\right)\quad\text{as }s\to\infty}
\end{center}
with the corresponding estimates for the derivatives up to order four.
More precisely, with $\gamma_j$ given by \eqref{eq:phase-physical-angular-degree-identity},
for every $0<\Gamma<4$ such that $\Gamma\notin\left\{\gamma_j,\gamma_j+2\mid j\geq0\right\}$,
we have
\begin{equation}\label{eq:phase-two-ended-conormal-remainder}
\begin{aligned}
W\left(s,\theta\right)=A_-
 +\sum_{\substack{j\geq1,\ m\\\gamma_j<\Gamma}}
 a_{j,m}s^{\gamma_j}Y_{j,m}\left(\theta\right)
 +\sum_{\substack{j\geq0,\ m\\\gamma_j+2<\Gamma}}
 b_{j,m}s^{\gamma_j+2}Y_{j,m}\left(\theta\right)
 +R_\Gamma\left(s,\theta\right) 
\end{aligned}
\end{equation}
with
\begin{equation*}
\left|\partial_s^\ell\nabla_\theta^k R_\Gamma\left(s,\theta\right)\right|
 \leq C_{\Gamma,\ell,k}s^{\Gamma-\ell}
 \quad\text{for }\ell+k\leq4
\end{equation*}
as $s\downarrow0$.  The same expansion holds at $s=0$ for the Kelvin transform
$W^\#$ defined in \eqref{eq:phase-Kelvin-W}, with $A_-$ replaced by $A_+>0$
and possibly different coefficients.  In both expansions only powers of
$s$ occur up to any order less than four.  Moreover, for $Z$ in
\eqref{eq:phase-cooperative-system}, we have
\[
 Z>0\qquad\text{and}\qquad
 Z,D_\rho Z\in L^2\left(d\mu_M\right).
\]
\end{lemma}

\begin{proof}
By Proposition~\ref{prop:phase-cylinder-cone}, we have
$w\in H^2\left(\mathbb R\times\mathbb S^{N-1}\right)$ and $w$ solves
\eqref{ELCL}.  In order to apply the preceding lemma to
$\Lambda w^{p-1}$, we first estimate $w$ on the cylinders
$\left(\tau_0-2,\tau_0+2\right)\times\mathbb S^{N-1}$ as
$\left|\tau_0\right|\to\infty$.  We denote
$q=p-1=\left(M+4\right)/\left(M-4\right)$.

For $M>N$, we define the exponents $s_\ell$ successively by
\[
 \frac1{s_{\ell+1}}
 =\max\left\{\frac q{s_\ell}-\frac4N,0\right\}
 \qquad\text{with}\qquad s_0=\frac{2N}{N-4}.
\]
Since $q<\left(N+4\right)/\left(N-4\right)$, we have
$s_0/q>2N/\left(N+4\right)>1$.  For two concentric cylinders $Q'\Subset Q$,
by the interior $L^{s_\ell/q}$ estimate applied to the equation
$\mathcal P_{M,\rho}w=\Lambda w^q$, we obtain
\[
 \left\|w\right\|_{W^{4,s_\ell/q}\left(Q'\right)}
 \leq C\left(\left\|w\right\|_{L^{s_\ell}\left(Q\right)}^q
 +\left\|w\right\|_{L^{s_\ell}\left(Q\right)}\right).
\]
Thus, if $s_\ell/q<N/4$, then $w\in L^{s_{\ell+1}}\left(Q'\right)$
by the Sobolev embedding.  Noting that
$\left(q-1\right)\left(M-4\right)/\left(2N\right)=4/N$, we have
\[
 \frac{1}{s_{\ell+1}}-\frac{M-4}{2N}
 =q^{\ell+1}\left(\frac1{s_0}-\frac{M-4}{2N}\right)
 =-\frac{M-N}{2N}q^{\ell+1}.
\]
Since $M>N$ and $q>1$, we must have $s_\ell/q\geq N/4$ for some finite
$\ell$, otherwise $1/s_{\ell+1}$ would become negative.  In case
$s_\ell/q=N/4$, we can take any finite exponent in the Sobolev
embedding and then apply the interior estimate once more with an
exponent larger than $N/4$.  Hence, $w$ is locally bounded by Morrey's
embedding.  Applying the interior estimates to $\Lambda w^q$, we obtain
$w\in W^{4,r}_{\rm loc}$ for every $1<r<\infty$, which implies that
$w^q$ is locally H\"older continuous.  By the Schauder estimate we have
$w\in C^{4,\alpha}_{\rm loc}$ for some $0<\alpha<1$.

For $M=N$, the above iteration gives $s_\ell=s_0=p$ for every $\ell$.
To improve the integrability in this case, we write
$\mathcal P_{N,\rho}w=Vw$ with $V=\Lambda w^{p-2}\in L^{N/4}$.
We claim that for $1<b<N/4$,
\[
 \left\|\mathcal P_{N,\rho}^{-1}f\right\|_{L^{Nb/\left(N-4b\right)}}\le C_b\left\|f\right\|_{L^b}.
\]
In fact, by Lemma~\ref{lem:positive-cylinder-kernel}, the kernel of
$\mathcal P_{N,\rho}^{-1}$ is positive with integral $\kappa_N^{-2}$ in
either variable.  Thus, we have
$\|\mathcal P_{N,\rho}^{-1}f\|_b\leq\kappa_N^{-2}\|f\|_b$.
On the other hand, by covering $\mathbb R\times\mathbb S^{N-1}$ with
unit cylinders whose doubles have bounded overlap, we obtain from
the Sobolev embedding and the sum of the interior estimates that
\[
 \left\|\mathcal P_{N,\rho}^{-1}f\right\|_{Nb/\left(N-4b\right)}
 \le C_b\left\|\mathcal P_{N,\rho}^{-1}f\right\|_{W^{4,b}}
 \le C_b\left(\left\|f\right\|_b+\left\|\mathcal P_{N,\rho}^{-1}f\right\|_b\right).
\]
This proves the claim.  Now, for any fixed $p<r<\infty$, we choose
$b_j$ such that $1/b_j=1/j+4/N$ for $j=p,r$.  Since
$1<b_p<b_r<N/4$ and $Nb_j/\left(N-4b_j\right)=j$, by the above
estimate and H\"older's inequality we have
\[
 \left\|\mathcal P_{N,\rho}^{-1}\left(V\mathbf1_{\left\{w>K\right\}}h\right)\right\|_{L^j}
 \le C_{b_j}\left\|V\mathbf1_{\left\{w>K\right\}}\right\|_{L^{N/4}}\left\|h\right\|_{L^j}.
\]
We may use the same $K$ for $j=p$ and $j=r$.  Indeed, since
$\left(p-2\right)N/4=p$ and $w\in L^p$, we have, as $K\to\infty$,
\[
 \left\|V\mathbf1_{\left\{w>K\right\}}\right\|_{N/4}
 =\Lambda\left(\int_{\mathbb R\times\mathbb S^{N-1}}w^p\mathbf1_{\left\{w>K\right\}}\,
 \mathrm d\tau\,\mathrm d\sigma_N\right)^{4/N}\to0.
\]
Thus, for $K$ sufficiently large, the linear operator
$h\mapsto\mathcal P_{N,\rho}^{-1}\left(V\mathbf1_{\left\{w>K\right\}}h\right)$
is a contraction on both $L^p$ and $L^r$.  Moreover,
\[
 0\leq Vw\mathbf1_{\left\{w\leq K\right\}}\leq\Lambda K^{p-1}
 \qquad\text{and}\qquad Vw\mathbf1_{\left\{w\leq K\right\}}\in L^{p/\left(p-1\right)}.
\]
Since $b_p=p/\left(p-1\right)<b_r$, by interpolation and the above estimate we obtain
\[
 \mathcal P_{N,\rho}^{-1}\left(Vw\mathbf1_{\left\{w\leq K\right\}}\right)\in L^p\cap L^r.
\]
Applying the above contraction successively to this last function, we
obtain the same Neumann series in the two spaces.  Its sum in $L^p$ is
$w$, since $w=\mathcal P_{N,\rho}^{-1}\left(Vw\right)$, and the two sums
coincide as distributions.  Hence, $w\in L^r$ for every finite $r>p$.
Choosing $r$ such that $r/\left(p-1\right)>N/4$, we can apply the interior
$W^{4,r/\left(p-1\right)}$ estimate and then the Schauder estimate as
in the case $M>N$.

We point out that the constants in these interior estimates are
independent of $\tau_0$.  On $\left(\tau_0-2,\tau_0+2\right)\times\mathbb S^{N-1}$,
the $H^2$ norm of $w$ tends to zero as $\left|\tau_0\right|\to\infty$,
and so does its $L^r$ norm for the above choice of $r$ when $M=N$.
Thus, applying the estimates on successively smaller cylinders, we obtain
\begin{equation}\label{eq:phase-two-ended-local-decay}
 \sup_{\substack{\left|\tau-\tau_0\right|\leq1\\\theta\in\mathbb S^{N-1}}}
 \sum_{a+\left|\alpha\right|\leq4}
 \left|\partial_\tau^a\nabla_\theta^\alpha w\left(\tau,\theta\right)\right|
 \to0\qquad\text{as }\left|\tau_0\right|\to\infty.
\end{equation}

We next prove that $e^{-\omega\tau}w\in H^2$ for every $0<\omega<c_M$.
We denote $f=\Lambda w^q$.  Since $w\in H^2\cap L^\infty$, we have
\[
 \left\|f\right\|_2\leq\Lambda\left\|w\right\|_\infty^{q-1}\left\|w\right\|_2<\infty.
\]
By \eqref{eq:angular-factorization}, the only solution of
$\mathcal P_{M,\rho,j}u=0$ in $H^2\left(\mathbb R\right)$ is $u=0$ for
each $j$.  Thus, $w=\mathcal P_{M,\rho}^{-1}f$.  To use the smallness
of $V=\Lambda w^{q-1}$ as $\tau\to-\infty$, we choose
$0\leq\chi_T\leq1$ with $\chi_T=1$ for $\tau<-T-1$ and
$\chi_T=0$ for $\tau>-T$ and write
\[
 w=\mathcal P_{M,\rho}^{-1}\left(\chi_TVw\right)+h_T
 \qquad\text{with}\qquad h_T=\mathcal P_{M,\rho}^{-1}\left(\left(1-\chi_T\right)Vw\right).
\]
For $\sigma=0,\omega$, we have
\[
 \left\|e^{-\sigma\tau}\chi_TVu\right\|_{H^{-2}}
 \le\left\|e^{-\sigma\tau}\chi_TVu\right\|_2
 \le\sup_{\tau<-T,\theta}\left|V\left(\tau,\theta\right)\right|\,\left\|e^{-\sigma\tau}u\right\|_{H^2}.
\]
By the spherical harmonic decomposition, the squares of the $H^2$ and
$H^{-2}$ norms on the cylinder are equivalent to the sums of the squares
of the $H_j^2$ and $H_j^{-2}$ norms of the coefficients, respectively.
Since $0<\omega<c_M$, we have $T_\omega=\mathcal P_{M,\rho}^{-1}$
on the intersection of the two source spaces.  Thus, by
\eqref{eq:phase-two-ended-local-decay} and
\eqref{eq:phase-channel-weighted-inverse}, for $T$ large enough we have
\[
 \left\|e^{-\sigma\tau}\mathcal P_{M,\rho}^{-1}\left(\chi_TVu\right)\right\|_{H^2}
 \leq\tfrac12\left\|e^{-\sigma\tau}u\right\|_{H^2}
\]
for $\sigma=0,\omega$ and $u,e^{-\omega\tau}u\in H^2$.  Moreover, $e^{-\omega\tau}$ is bounded
on the support of $\left(1-\chi_T\right)Vw$, which implies that
$h_T,e^{-\omega\tau}h_T\in H^2$.  Hence, the Neumann series starting
with $h_T$ converges in both norms.  By uniqueness in $H^2$ its sum
is $w$, which proves $e^{-\omega\tau}w\in H^2\left(\mathbb R\times\mathbb S^{N-1}\right)$.
Applying the same argument to $w\left(-\tau,\theta\right)$, we also obtain
$e^{\omega\tau}w\in H^2\left(\mathbb R\times\mathbb S^{N-1}\right)$.

For $\tau_0\leq-2$, it follows from the Sobolev embedding that
\[
 \left\|w\right\|_{L^{s_0}\left(\left(\tau_0-2,\tau_0+2\right)\times\mathbb S^{N-1}\right)}\leq Ce^{\omega \tau_0}.
\]
Here we can regard $V$ as a bounded coefficient in
$\mathcal P_{M,\rho}w=Vw$.  In particular, the interior $W^{4,s_0}$
norm of $w$ on a smaller cylinder is also bounded by $Ce^{\omega\tau_0}$.
Thus, in applying the Sobolev embedding successively, we now take
\[
 \frac1{s_{\ell+1}}=\frac1{s_\ell}-\frac4N
 \quad\hbox{if }4s_\ell<N.
\]
In case $4s_\ell=N$, we can take any finite $s_{\ell+1}>N/4$.
After finitely many iterations, by Morrey's embedding we obtain
\[
 \left\|w\right\|_{C^{0,\alpha}}\leq C_\omega e^{\omega \tau_0}\qquad\text{and}\qquad
 \left\|w^q\right\|_{C^{0,\alpha}}\leq C_\omega e^{q\omega \tau_0}
\]
on a smaller cylinder, for some $0<\alpha<1$.  In the second estimate
we have used
$\left[w^q\right]_{C^{0,\alpha}}\leq q\|w\|_\infty^{q-1}\left[w\right]_{C^{0,\alpha}}$.
Hence, by the Schauder estimate,
\[
 \left\|w\right\|_{C^{4,\alpha}\left(\left(\tau_0-1,\tau_0+1\right)\times\mathbb S^{N-1}\right)}
 \leq C_\omega e^{\omega \tau_0}\qquad\text{for }\tau_0\leq-2.
\]
Similarly, for $\tau_0\geq2$ we obtain the upper bound
$C_\omega e^{-\omega\tau_0}$.  In particular, for the right hand side
of the equation we have
\[
 \left\|\Lambda w^q\right\|_{C^{0,\alpha}\left(\left(\tau_0-1,\tau_0+1\right)
   \times\mathbb S^{N-1}\right)}
 \leq C_\omega e^{q\omega \tau_0}\qquad\text{for }\tau_0\leq-2.
\]

We can now apply the weighted estimate with an exponent larger than
$c_M$ to obtain \eqref{eq:phase-two-ended-conormal-remainder}.
Indeed, the powers of $s$ corresponding to $\varrho_{j,-}$ and
$\varrho_{j,+}$ in \eqref{eq:cylinder-indicial-exponents} are
$\varrho_{j,-}-c_M=\gamma_j$ and $\varrho_{j,+}-c_M=\gamma_j+2$.
For $0<\Gamma<4$ as in the statement, we choose $\varepsilon>0$ such that
$\Gamma+\varepsilon<4$ and
$\left[\Gamma,\Gamma+\varepsilon\right]\cap
\left\{\gamma_j,\gamma_j+2\mid j\geq0\right\}=\varnothing$.
Since $qc_M=c_M+4$, by taking $\omega<c_M$ sufficiently close to $c_M$ we have
\[
 q\omega>c_M+\Gamma+\varepsilon.
\]
Thus, with $\omega_1=c_M+\Gamma+\varepsilon$, by the preceding estimate
for $f=\Lambda w^q$ we obtain
\[
 \int_{-\infty}^{-2}\!\!\int_{\mathbb S^{N-1}}e^{-2\omega_1\tau}\left|f\right|^2\,
 \mathrm d\sigma_N\,\mathrm d\tau
 \le C\int_{-\infty}^{-2}e^{2\left(q\omega-\omega_1\right)\tau}\,\mathrm d\tau<\infty.
\]
Since $f\in L^2$ and $e^{-\omega_1\tau}$ is bounded for $\tau\geq-2$,
we have $e^{-\omega_1\tau}f\in L^2$ on the whole cylinder.  Hence,
by \eqref{eq:phase-channel-weighted-inverse},
\[
 \sum_{j,m}\left\|e^{-\omega_{1} \tau}\left(T_{\omega_1} f\right)_{j,m}\right\|_{H_j^2}^2
 \leq C_{\omega_1}^2
 \sum_{j,m}\left\|e^{-\omega_{1} \tau}f_{j,m}\right\|_{H_j^{-2}}^2<\infty.
\]

As $w=\mathcal P_{M,\rho}^{-1}f$, by \eqref{eq:phase-channel-residue-identity}
we need only retain the terms $c_{\nu,j,m}e^{\nu\tau}Y_{j,m}$ for
$\nu<\omega_1$.  By our choice of $\varepsilon$, this is equivalent to
$\nu-c_M<\Gamma$.  Multiplying by $s^{-c_M}$ and taking $\tau=\log s$,
we obtain the two sums in \eqref{eq:phase-two-ended-conormal-remainder} with
\[
 A_-=c_{\varrho_{0,-},0,1},\qquad a_{j,m}=c_{\varrho_{j,-},j,m}
 \quad\text{and}\quad b_{j,m}=c_{\varrho_{j,+},j,m}.
\]
In particular, the term corresponding to $\varrho_{0,+}$ is a multiple of $s^2$.

It remains to estimate the derivatives of $T_{\omega_1}f$.  For a cylinder
$Q$ of fixed length centered at $\tau_0\leq-2$,
\eqref{eq:phase-channel-weighted-inverse} gives
$\|T_{\omega_1}f\|_{H^2\left(Q\right)}\leq Ce^{\omega_1\tau_0}$.
Moreover, each of the terms subtracted from $w$ solves the homogeneous
equation, which implies that $\mathcal P_{M,\rho}\left(T_{\omega_1}f\right)=f$.
Since $q\omega>\omega_1$, we have
$\|f\|_{C^{0,\alpha}\left(Q\right)}\leq Ce^{\omega_1\tau_0}$.
Thus, starting with $b=2$, we can apply successively the interior estimate
\[
 \left\|T_{\omega_1} f\right\|_{W^{4,b}\left(Q'\right)}
 \leq C_b\left(\left\|T_{\omega_1} f\right\|_{L^b\left(Q\right)}+\left\|f\right\|_{L^b\left(Q\right)}\right).
\]
and the Sobolev embedding on smaller concentric cylinders $Q'\Subset Q$.
In fact, we can replace $b$ by $Nb/\left(N-4b\right)$ for $4b<N$ and
by any finite exponent for $4b=N$.  Hence, in finitely many steps we
obtain a $C^0$ bound of order $e^{\omega_1\tau_0}$ and then, by the
Schauder estimate, a $C^{4,\alpha}$ bound of the same order.  All these
constants are independent of $\tau_0$.  Since
$R_\Gamma\left(s,\theta\right)=s^{-c_M}\left(T_{\omega_1}f\right)\left(\log s,\theta\right)$,
by $s\partial_s=\partial_\tau$ and
$s^\ell\partial_s^\ell=\prod_{i=0}^{\ell-1}\left(s\partial_s-i\right)$ we get
\[
 \partial_s^\ell\nabla_\theta^k R_\Gamma
 =O\left(s^{\Gamma+\varepsilon-\ell}\right)
 =O\left(s^{\Gamma-\ell}\right)\qquad\text{for }\ell+k\leq4.
\]

For each fixed $j$ the two positive roots differ by $2$ and are simple.
Thus, even if two different modes give the same power of $s$, no logarithmic
term occurs in these sums.

To determine the sign of $A_-$, we recall that $Y_{0,1}=1$ and
$\varrho_{0,-}=c_M$.  By the formula for $c_{\varrho_{0,-},0,1}$, we have
\[
\begin{aligned}
 f_{0,1}\left(r\right)&=\Lambda\int_{\mathbb S^{N-1}}
 w\left(r,\theta\right)^q\,\mathrm{d}\sigma_N
\end{aligned}
\]
and
\[
\begin{aligned}
 A_-=
 \frac{\Lambda}{2c_M\left[\left(c_M+2\right)^2-c_M^2\right]}
 \int_{\mathbb R}e^{-c_Mr}
 \int_{\mathbb S^{N-1}}w\left(r,\theta\right)^q\,\mathrm{d}\sigma_N\,\mathrm{d}r>0.
\end{aligned}
\]
The integral is finite since $q\omega>c_M$.  All the nonconstant powers
of $s$ in the two sums have exponents at least $\min\left\{\gamma_1,2\right\}$.
Hence, we have \eqref{eq:phase-left-expansion} for every
$0<\delta<\min\left\{\gamma_1,2\right\}$.

To obtain the expansion at infinity, we consider the Kelvin transform
\begin{equation}\label{eq:phase-Kelvin-W}
 W^\#\left(s,\theta\right)=s^{4-M}W\left(s^{-1},\theta\right).
\end{equation}
Since $M-4=2c_M$, we have
$s^{c_M}W^\#\left(s,\theta\right)=w\left(-\log s,\theta\right)$.
Under the reflection $\tau\mapsto-\tau$, the two second-order factors
in \eqref{OP} are interchanged.  As they commute, by
Proposition~\ref{prop:phase-cylinder-cone} we obtain
\[
 \mathcal L_{M,\rho}^2W^\#\left(s,\theta\right)
 =s^{-c_M-4}\left(\mathcal P_{M,\rho}w\right)\left(-\log s,\theta\right)
 =s^{-M-4}
 \left(\mathcal L_{M,\rho}^2W\right)\left(s^{-1},\theta\right).
\]
On the other hand,
$\left(W^\#\right)^q\left(s,\theta\right)=s^{-M-4}W^q\left(s^{-1},\theta\right)$,
since $\left(4-M\right)q=-M-4$.  Thus, $W^\#$ is also a positive
solution by \eqref{eq:phase-Kelvin-W}, with the same finite energy as
$W$ since the reflection preserves the energy on the cylinder.
Applying the expansion at zero to $W^\#$, we obtain
\eqref{eq:phase-right-expansion} with $A_+>0$.  Hence,
\eqref{eq:phase-W-zero}--\eqref{eq:phase-W-infinity} follow from
$W\left(s,\theta\right)=s^{-c_M}w\left(\log s,\theta\right)$.

Finally, to apply the criterion for $Z>0$, we choose $2<\Gamma<4$
distinct from all $\gamma_j$ and $\gamma_j+2$.  We observe that
\[
 \mathcal L_{M,\rho}\left(s^{\gamma_j}Y_{j,m}\right)=0
 \qquad\text{and}\qquad
 \mathcal L_{M,\rho}\left(s^{\gamma_j+2}Y_{j,m}\right)
 =2\left(M+2\gamma_j\right)s^{\gamma_j}Y_{j,m}
\]
by the defining equation for $\gamma_j$.  Thus, applying
$-\mathcal L_{M,\rho}$ to the expansion of $W$, we have
\[
 Z=-\sum_{\substack{j,m\\ \gamma_j+2<\Gamma}}
 2\left(M+2\gamma_j\right)b_{j,m}s^{\gamma_j}Y_{j,m}
 +O\left(s^{\Gamma-2}\right)
 \qquad\text{as }s\downarrow0,
\]
where the remainder is still of order $s^{\Gamma-2}$ after applying
$s\partial_s$ or $\nabla_\theta$.  Since $\gamma_j\geq0$ and
$\Gamma>2$, we have $\left|Z\right|+s\left|D_\rho Z\right|\leq C$
as $s\downarrow0$.  Similarly, differentiating
$W=s^{4-M}\left(A_++O\left(s^{-\delta}\right)\right)$ at infinity gives
\[
 \left|Z\right|+s\left|D_\rho Z\right|\leq Cs^{2-M}
 \qquad\text{as }s\to\infty.
\]
It follows that
\[
 s^{M-1}\left(\left|Z\right|^2+\left|D_\rho Z\right|^2\right)
 \leq C\begin{cases}
 s^{M-1}+s^{M-3},&0<s\leq1,\\
 s^{3-M}+s^{1-M},&s\geq1.
 \end{cases}
\]
Hence, $Z,D_\rho Z\in L^2\left(\mathrm d\mu_M\right)$ since $M>4$.
We now take a smooth radial cutoff $0\leq\zeta_k\leq1$ such that
$\zeta_k=1$ on $\left[e^{-k},e^k\right]$, $\zeta_k=0$ outside
$\left[e^{-2k},e^{2k}\right]$ and $\left|\zeta_k'\left(s\right)\right|\leq C/\left(ks\right)$.
By the estimates for $Z$ we obtain
\begin{align*}
 \int_{\left(0,\infty\right)\times\mathbb S^{N-1}}\left|D_\rho\zeta_k\right|^2Z_-^2\,\mathrm{d}\mu_M
 \leq\frac C{k^2}\left(
 \int_{e^{-2k}}^{e^{-k}}s^{M-3}\,\mathrm{d}s
 +\int_{e^k}^{e^{2k}}s^{1-M}\,\mathrm{d}s\right)
 \to0.
\end{align*}
Thus, $Z>0$ by Lemma~\ref{lem:phase-Z-positive}.

\end{proof}

\subsection{Pressure bounds and cutoff terms}
\begin{lemma}
\label{lem:phase-pressure-two-ended}
Let $M\geq N\geq5$ and $\rho\left(N-1\right)\geq M-1$.  For a positive
finite-energy solution $W$ of \eqref{ELCO}, we define $P$, $G$ and $R$
as in \eqref{eq:pressure-quantities}.  Then, for $\gamma=1$ and $j+k\leq4$,
\begin{eqnarray}
 &C^{-1}\le P\le C\quad\text{and}\quad
 \left|\partial_s^j\nabla_\theta^k\left(P-P\left(0\right)\right)\right|
 \le C\left(s^{\gamma-j}+s^{2-j}\right)\label{eq:phase-admissible-left}
\end{eqnarray}
for $0<s\le1$ and
\begin{eqnarray}
 &C^{-1}s^2\le P\le Cs^2\quad\text{and}\quad
 \left|\partial_s^j\nabla_\theta^k P\right|
 \le Cs^{2-j}\label{eq:phase-admissible-right}
\end{eqnarray}
for $s\ge1$.
Moreover, for $j+k\leq2$, we have
\begin{empheq}[left=\empheqlbrace]{align}
 &\left|\partial_s^j\nabla_\theta^k G\right|+
 \left|\partial_s^j\nabla_\theta^k R\right|
 \le C\left(s^{-j}+s^{\gamma-j}+s^{2\gamma-2-j}\right)\quad\text{for }0<s\le1,
 \label{eq:phase-admissible-left-factors}\\
 &\left|\partial_s^j\nabla_\theta^k G\right|+
 \left|\partial_s^j\nabla_\theta^k R\right|
 \le Cs^{2-j}\quad\text{for }s\ge1.\label{eq:phase-admissible-right-factors}
\end{empheq}
If $\rho\left(N-1\right)>M-1$, the above estimates also hold for each
$1<\gamma<\min\left\{2,\gamma_1\right\}$.  For $v=\log W$ as in
Section~\ref{sec:step4} and for each such choice of $\gamma$, including
$\gamma=1$, we have, as $s\downarrow0$,
\begin{equation}\label{eq:phase-tip-weighted-bounds}
\left\{\begin{aligned}
 &\left|D_\rho v\right|+\left|D_\rho\!\left(\frac ZW\right)\right|
 +\left|D_\rho\!\left(W^{4/\left(M-4\right)}\right)\right|
 \le C\left(s^{\gamma-1}+s\right),\\
 &\left|D_\rho v\right|^2\le C\left(s^{2\gamma-2}+s^2\right),\\
 &\left|D_\rho \left(\left|D_\rho v\right|^2\right)\right|\le C\left(s^{2\gamma-3}+s\right).
\end{aligned}\right.
\end{equation}
\end{lemma}
\begin{proof}
By $\gamma_1\left(\gamma_1+M-2\right)=\rho\left(N-1\right)\geq M-1$,
we have $\gamma_1\geq1$, with strict inequality if $\rho\left(N-1\right)>M-1$.
Thus, we may take $\gamma=1$ in both cases and also
$1<\gamma<\min\left\{2,\gamma_1\right\}$ in the latter case.
For any of these choices, we take $\Gamma$ such that
$\gamma+2<\Gamma<4$
and $\Gamma\ne\gamma_j,\gamma_j+2$ for all $j$.  By
Lemma~\ref{lem:phase-two-ended-expansion}, the leading term in the
expansion of $W$ at $s=0$ is $A_->0$.  Hence, expanding
$W^{-2/\left(M-4\right)}$ about $A_-$ and using
\eqref{eq:phase-two-ended-conormal-remainder}, for $j+k\leq4$ we obtain
\[
 \left|\partial_s^j\nabla_\theta^k\left(P-P\left(0\right)\right)\right|
 \leq C\left(s^{\gamma-j}+s^{2-j}\right)
 \qquad\text{with}\qquad P\left(0\right)=A_-^{-2/\left(M-4\right)}.
\]
In estimating $R$ and $G$, it is important that the terms of order
$s^{\gamma_j-2}$ from the linear part of the Taylor expansion vanish.
Indeed, we have
\[
 \mathcal L_{M,\rho}\left(s^{\gamma_j}Y_{j,m}\right)
 =\left[\gamma_j\left(\gamma_j+M-2\right)-\rho\lambda_j\right]
 s^{\gamma_j-2}Y_{j,m}=0.
\]
For the other family of powers, we have
$\mathcal L_{M,\rho}\left(s^{\gamma_j+2}Y_{j,m}\right)
=2\left(M+2\gamma_j\right)s^{\gamma_j}Y_{j,m}$, which reduces to
$2M$ for $j=0$.  Moreover, the nonlinear terms in the Taylor expansion
are of order $O\left(s^{2\gamma}\right)$, and applying
$\mathcal L_{M,\rho}$ to them gives $O\left(s^{2\gamma-2}\right)$.
Since $\Gamma\left(P\right)=\left|D_\rho P\right|^2$ is also of order
$O\left(s^{2\gamma-2}\right)$ near zero, differentiating the expressions
for $R$ and $G$ gives, for $j+k\leq2$,
\[
 \left|\partial_s^j\nabla_\theta^k R\right|
 +\left|\partial_s^j\nabla_\theta^k G\right|
 \leq C\left(s^{-j}+s^{\gamma-j}+s^{2\gamma-2-j}\right).
\]
This proves \eqref{eq:phase-admissible-left} and
\eqref{eq:phase-admissible-left-factors}.

Since $W$ is bounded away from zero near $s=0$, by
$D_\rho\log W=D_\rho W/W$ and the chain rule we have
\[
 \left|D_\rho\log W\right|+\left|D_\rho W^{4/\left(M-4\right)}\right|
 \leq C\left(s^{\gamma-1}+s\right).
\]
As we have seen in the proof of the preceding lemma, the only constant
term in $Z=-\mathcal L_{M,\rho}W$ is $-2Mb_{0,1}$.  Since
$\gamma_1\geq\gamma$ and $\Gamma-2>\gamma$, we obtain
\[
 \left|Z+2Mb_{0,1}\right|+s\left|D_\rho Z\right|\leq Cs^\gamma.
\]
Thus,
\[
 \left|D_\rho\!\left(\frac ZW\right)\right|
 \le \frac{\left|D_\rho Z\right|}{W}+\frac{\left|Z\right|}{W^2}\left|D_\rho W\right|
 \leq C\left(s^{\gamma-1}+s\right).
\]
Furthermore, differentiating $v=\log W$ twice with respect to the cone
metric gives $\left|\nabla^2_{g_\rho}v\right|\leq C\left(s^{\gamma-2}+1\right)$.
This, together with
$\left|D_\rho\left(\left|D_\rho v\right|^2\right)\right|
\leq2\left|\nabla^2_{g_\rho}v\right|\left|D_\rho v\right|$, implies that
\[
 \left|D_\rho v\right|^2\leq C\left(s^{2\gamma-2}+s^2\right)
 \qquad\text{and}\qquad
 \left|D_\rho\left(\left|D_\rho v\right|^2\right)\right|\leq C\left(s^{2\gamma-3}+s\right),
\]
which proves \eqref{eq:phase-tip-weighted-bounds}.

To estimate $P$ at infinity, we use the pressure associated with $W^\#$, namely,
\[
 P^\#\left(s,\theta\right)=\left(W^\#\left(s,\theta\right)\right)^{-2/\left(M-4\right)}
 =s^2P\left(s^{-1},\theta\right).
\]
By the estimates at zero for $P^\#$, its derivatives with respect to
$s\partial_s$ and $\nabla_\theta$ up to order four are bounded there.
Since, for $t=s^{-1}$,
\[
 \left(s\partial_s\right)^j P\left(s,\theta\right)
 =s^2\left(2-t\partial_t\right)^jP^\#\left(t,\theta\right),
\]
we obtain \eqref{eq:phase-admissible-right}.  In particular,
$P=O\left(s^2\right)$, $D_\rho P=O\left(s\right)$ and
$\mathcal L_{M,\rho}P=O\left(1\right)$.  Hence, substituting these bounds
in \eqref{eq:pressure-quantities} and observing that each differentiation
in $s$ lowers the power by one, we obtain \eqref{eq:phase-admissible-right-factors}.
\end{proof}

\begin{lemma}
\label{lem:phase-admissible-bounds}
Under the assumptions of Lemma~\ref{lem:phase-pressure-two-ended},
all integrals in the proof of Theorem~\ref{thm:positive-critical-CD}
are absolutely convergent.  In particular, by approximation with smooth
cutoffs we can take $P^{1-M/2}$ and $P^{1-M}$ as test functions in
\eqref{P} and \eqref{R}, respectively.
\end{lemma}
\begin{proof}
We use the same cutoff at the two ends of the cone.  For
$\chi\in C_c^\infty\left(\mathbb R\right)$ with $0\leq\chi\leq1$,
$\chi=1$ on $\left[-1,1\right]$ and $\chi=0$ outside $\left[-2,2\right]$,
we define
\[
 \chi_k\left(s\right)=\chi\left(\frac{\log s}{k}\right).
\]
Then $\chi_k=1$ on $\left[e^{-k},e^k\right]$ and $\chi_k=0$ outside
$\left[e^{-2k},e^{2k}\right]$.  By direct differentiation we have
\[
 \left|\left(s\partial_s\right)^j\chi_k\left(s\right)\right|=k^{-j}\left|\chi^{\left(j\right)}\left(\log s/k\right)\right|\leq C_jk^{-1}
 \qquad\text{for }1\leq j\leq4.
\]

We first consider the term containing $\mathfrak b\left[P\right]$.
Since $\Gamma\left(P\right)=G-R$, by \eqref{eq:phase-admissible-left}
and \eqref{eq:phase-admissible-left-factors} we have
$\mathcal L_{M,\rho}\Gamma\left(P\right)=O\left(s^{-2}\right)$ near $s=0$.
Moreover, $D_\rho P$ is bounded and
\[
 \mathcal L_{M,\rho}P=\frac{R+M\Gamma\left(P\right)/2}{P}=O\left(1\right)
 \qquad\text{and}\qquad D_\rho\left(\mathcal L_{M,\rho}P\right)=O\left(s^{-1}\right).
\]
Thus, by the definition of $\mathfrak b\left[P\right]$ we have
\[
 \left|\mathfrak b\left[P\right]\right|P^{1-M}
 \leq C\left(1+s^{-2}+s^{2\gamma-4}\right).
\]
Since $\gamma\geq1$ and $M>4$, it follows that
\[
 \int_0^1\left(1+s^{-2}+s^{2\gamma-4}\right)s^{M-1}\,\mathrm{d}s<\infty.
\]
Similarly, as $s\to\infty$, by \eqref{eq:phase-admissible-right} and
\eqref{eq:phase-admissible-right-factors} we have
$\mathcal L_{M,\rho}\left(G-R\right)=O\left(1\right)$ and
$D_\rho P=O\left(s\right)$, while the estimates for $\mathcal L_{M,\rho}P$
and its gradient are the same as at zero.  Hence,
\[
 \left|\mathfrak b\left[P\right]\right|P^{1-M}\leq Cs^{2-2M}.
\]
which is integrable at infinity with respect to $\mathrm d\mu_M$ since
$s^{2-2M}s^{M-1}=s^{1-M}$.

We next estimate the terms involving the derivatives of $\chi_k$.
From the bounds on $\left(s\partial_s\right)^j\chi_k$ we have, for $1\leq j\leq4$,
\[
 \left|\partial_s^j\chi_k\left(s\right)\right|\leq\frac{C_j}{k}s^{-j}.
\]

Using again $\Gamma\left(P\right)=G-R$ and
$P\mathcal L_{M,\rho}P=R+M\Gamma\left(P\right)/2$, we obtain,
for $0<s\leq1$,
\[
 \left|\Gamma\left(P\right)\right|+\left|\mathcal L_{M,\rho}P\right|+\left|R\right|\leq C\quad\text{and}\quad
 \left|D_\rho\Gamma\left(P\right)\right|+\left|D_\rho\left(\mathcal L_{M,\rho}P\right)\right|+\left|D_\rho R\right|\leq Cs^{-1}.
\]
whereas for $s\geq1$ we obtain
\[
\begin{gathered}
 \left|\Gamma\left(P\right)\right|+\left|R\right|\leq Cs^2,\quad \left|\mathcal L_{M,\rho}P\right|\leq C,\quad
 \left|D_\rho\Gamma\left(P\right)\right|+\left|D_\rho R\right|\leq Cs
\end{gathered}
\]
and $\left|D_\rho\left(\mathcal L_{M,\rho}P\right)\right|\leq Cs^{-1}$.
In particular, $P^{-M-1}\left(R^2+1\right)s^{M-1}$ is bounded by
$Cs^{M-1}$ for $0<s\leq1$ and by $Cs^{1-M}$ for $s\geq1$.

Taking $\chi_k P^{1-M}$ as a test function in the equation for $R$
and integrating by parts, we have to estimate
\[
 P^{1-M}D_\rho\chi_k\cdot D_\rho R
 \qquad\text{and}\qquad
 P^{-M}R D_\rho\chi_k\cdot D_\rho P.
\]
By $\left|D_\rho\chi_k\right|\leq C/\left(ks\right)$, both terms are
$O\left(k^{-1}s^{-2}\right)$ near zero and
$O\left(k^{-1}s^{2-2M}\right)$ at infinity.  Similarly, in integrating
$\chi_k P^{-M}\mathcal L_{M,\rho}P$ by parts, the term
$P^{-M}D_\rho\chi_k\cdot D_\rho P$ is $O\left(k^{-1}s^{-2}\right)$ near
zero and $O\left(k^{-1}s^{-2M}\right)$ at infinity.

For the pressure equation, we take $\chi_kP^{1-M/2}$ as a test
function.  Integrating by parts twice, we obtain the two terms
\[
 P^{1-M/2}D_\rho\chi_k\cdot D_\rho\left(P^{-M/2}G\right)
 \qquad\text{and}\qquad P^{-M/2}G D_\rho\chi_k\cdot D_\rho\left(P^{1-M/2}\right).
\]
Near zero, $P^{1-M/2}$ and $P^{-M/2}G$ are bounded and their gradients
are $O\left(s^{-1}\right)$.  At infinity, these functions are of order
$O\left(s^{2-M}\right)$ and their gradients are $O\left(s^{1-M}\right)$.
Thus, the above two terms are also $O\left(k^{-1}s^{-2}\right)$ near
zero and $O\left(k^{-1}s^{2-2M}\right)$ at infinity.  Hence, integrating
with respect to $\mathrm d\mu_M$, we can bound the sum of the absolute
values of all the error integrals by
\[
 \frac{C}{k}\left(\int_0^1 s^{M-3}\,\mathrm ds+
                    \int_1^\infty s^{1-M}\,\mathrm ds\right)\to0.
\]
Finally, since $G$ satisfies the same bounds as $R$ at both ends,
$P^{-M-1}\left(1+G^2+R^2\right)$ is integrable.  This justifies passage
to the limit in the remaining integrals.
\end{proof}

\begin{lemma}
\label{lem:phase-tip-maximum}
Let $M>2$, $a\in\mathbb R$ and $v\in C^1$ on the punctured cone with
$v$ bounded near $s=0$.  Suppose that
$H\in C^2\left(\left(0,\infty\right)\times\mathbb S^{N-1}\right)$ is also
bounded near $s=0$ and satisfies
\[
 \int_{\left(0,1\right)\times\mathbb S^{N-1}}\left|D_\rho H\right|^2\,\mathrm{d}\mu_M<\infty
 \qquad\text{and}\qquad
 \limsup_{s\to\infty}\sup_\theta H\left(s,\theta\right)\leq0.
\]
If, in addition,
\begin{equation}\label{eq:phase-tip-differential}
 \left(\mathcal L_{M,\rho}+2a\Gamma\left(v,\cdot\right)\right)H\geq F
\end{equation}
on the punctured cone for some locally integrable $F$ with $F>0$ on
$\left\{H>0\right\}$, then $H\leq0$.
\end{lemma}

\begin{proof}
Multiplying by $e^{2av}$, we can write the operator on the left hand side
in divergence form.  In fact, we have
\begin{align*}
 e^{2av}\left(\mathcal L_{M,\rho}H
 +2a\Gamma\left(v,H\right)\right)=\frac1{s^{M-1}}\partial_s
 \left(s^{M-1}e^{2av}H_s\right)
 +\frac{\rho}{s^2}\mathop{\rm div}\nolimits_\theta
 \left(e^{2av}\nabla_\theta H\right).
\end{align*}
For any $\varepsilon>0$, by the assumption at infinity there exists
$s_\varepsilon>0$ such that $\left(H-\varepsilon\right)_+=0$ for
$s\geq s_\varepsilon$.  Thus, we only need to cut off this function near
$s=0$.  We choose a smooth radial function $0\leq\eta_r\leq1$ such that
$\eta_r=0$ for $s\leq r$, $\eta_r=1$ for $s\geq2r$ and
$\left|\eta_r'\right|\leq C/r$.  Taking
$\eta_r^2\left(H-\varepsilon\right)_+$ as a test function in the
divergence form of \eqref{eq:phase-tip-differential} and applying
Young's inequality to the term containing $D_\rho\eta_r$, we obtain
\begin{align*}
 &\int_{\left(r,\infty\right)\times\mathbb S^{N-1}}e^{2av}F\eta_r^2\left(H-\varepsilon\right)_+\,\mathrm{d}\mu_M
 +\frac12\int_{\left(r,\infty\right)\times\mathbb S^{N-1}}e^{2av}\eta_r^2
 \left|D_\rho\left(H-\varepsilon\right)_+\right|^2\,\mathrm{d}\mu_M\\
 &\leq 2\int_{\left(r,2r\right)\times\mathbb S^{N-1}}e^{2av}\left(H-\varepsilon\right)_+^2
 \left|D_\rho\eta_r\right|^2\,\mathrm{d}\mu_M.
\end{align*}
Since $v$ and $H$ are bounded near zero, the right hand side tends to
zero as $r\downarrow0$.  Indeed, by $M>2$ we have
\[
 \int_{\left(r,2r\right)\times\mathbb S^{N-1}}
 \left|D_\rho\eta_r\right|^2\,\mathrm{d}\mu_M
 \leq \frac{C}{r^2}\int_r^{2r} s^{M-1}\,\mathrm ds
 \le Cr^{M-2}\to0.
\]
As $F\left(H-\varepsilon\right)_+\geq0$, letting $r\downarrow0$ and
applying Fatou's lemma, we obtain
\[
 \int_{\left(0,\infty\right)\times\mathbb S^{N-1}}e^{2av}F\left(H-\varepsilon\right)_+\,\mathrm{d}\mu_M
 +\frac12\int_{\left(0,\infty\right)\times\mathbb S^{N-1}}e^{2av}
 \left|D_\rho\left(H-\varepsilon\right)_+\right|^2\,\mathrm{d}\mu_M\leq0.
\]
If $H>\varepsilon$ at some point, then by continuity
$\left\{H>\varepsilon\right\}$ contains a nonempty open set on which
$F>0$, a contradiction.  Thus, $H\leq\varepsilon$ for every
$\varepsilon>0$, which proves the lemma.
\end{proof}

\section{Angular kernels on the weighted suspension}
\label{sec:angular-kernel-construction}

For $M>N\geq5$ and $\rho=\rho_{\mathrm{FS}}\left(M\right)$, we prove the strict angular monotonicity of the Green kernel in \eqref{eq:phase-endpoint-inverse-angular-kernel} used in the polarization argument.
We fix the two radial variables $y$ and $\eta$ and vary $z=\theta\cdot\varphi$.
As observed in the introduction, we can use the same Jacobi bridge from $y$ to $\eta$ for every $z$. Thus, we need only compare the values of the spherical heat kernel at the same random time along each path.
The difficulty in justifying this argument is that the coefficient of $-\Delta_\theta$ in $\mathcal L_{M,\rho_{\mathrm{FS}}\left(M\right)}^{\mathrm{Jac}}$ is unbounded at both poles.
We first truncate this coefficient and then pass to the limit in the heat kernel and in the integral representation \eqref{eq:phase-physical-beta-resolvent}, also after angular differentiation.
Throughout this appendix we use the measures in \eqref{eq:jacobi-probability-measure} and the Friedrichs realization of \eqref{eq:phase-physical-suspension-generator}.

\begin{lemma}
\label{lem:angular-bridge-approximation}
We denote the radial part of \eqref{eq:phase-physical-suspension-generator} by
$\mathcal L_y=-\left(1-y^2\right)\partial_y^2+My\partial_y$ and, for $R\geq1$, we define
\begin{equation}\label{eq:jacobi-truncated-generator}
 \mathcal L^{\left(R\right)}=\mathcal L_y+a_R\left(y\right)\left(-\Delta_\theta\right)
 \quad\text{with}\quad
 a_R\left(y\right)=\rho_{\mathrm{FS}}\left(M\right)\min\left\{\frac1{1-y^2},R\right\}.
\end{equation}
As $R\to\infty$, the closed quadratic forms associated with $\mathcal L^{\left(R\right)}$ increase to that of $\mathcal L_{M,\rho_{\mathrm{FS}}\left(M\right)}^{\mathrm{Jac}}$.
Moreover, for each $t>0$, $e^{-t\mathcal L^{\left(R\right)}}$ converges strongly to $e^{-t\mathcal L_{M,\rho_{\mathrm{FS}}\left(M\right)}^{\mathrm{Jac}}}$ in $L^2\left(\mathrm{d}\nu_{N,M}\right)$.

We denote the heat kernels of $\mathcal L^{\left(R\right)}$, $\mathcal L_y$ and $-\Delta_\theta$ by $h_t^{\left(R\right)}$, $h_t^y$ and $q_s$ with respect to $\mathrm{d}\nu_{N,M}$, $\mathrm{d}\varpi_M$ and $\mathrm{d}\sigma_N$, respectively.
For $-1<y,\eta<1$, we denote by $\mathbf E_{y,\eta}^{\,t}$ the expectation with respect to the Jacobi bridge $Y$ from $y$ to $\eta$ in time $t$. Then
\begin{equation}\label{eq:phase-endpoint-truncated-bridge}
 h_t^{\left(R\right)}\left(\left(y,\theta\right),\left(\eta,\varphi\right)\right)
 =h_t^y\left(y,\eta\right)\,\mathbf E_{y,\eta}^{\,t}
 \left[q_{A_R}\left(\theta\cdot\varphi\right)\right]
\end{equation}
with
\begin{equation}\label{eq:jacobi-bridge-random-times}
 A_R=\int_0^t a_R\left(Y_\zeta\right)\,\mathrm{d}\zeta
 \qquad\text{and}\qquad
 A=\rho_{\mathrm{FS}}\left(M\right)\int_0^t\frac{\mathrm{d}\zeta}{1-Y_\zeta^2}.
\end{equation}
For these endpoints, we have
\[
 A_R\uparrow A
 \quad\text{and}\quad
 0<\rho_{\mathrm{FS}}\left(M\right) t\leq A<\infty
 \quad\hbox{almost surely}.
\]

We denote the heat kernel of $\mathcal L_{M,\rho_{\mathrm{FS}}\left(M\right)}^{\mathrm{Jac}}$ by $h_t\left(y,\eta,\theta\cdot\varphi\right)$. Then $h_t^{\left(R\right)}\to h_t$ as $R\to\infty$, uniformly together with all derivatives in $\theta$ and $\varphi$ on compact subsets of
\[
 \left(0,\infty\right)\times\left(-1,1\right)^2\times\mathbb S^{N-1}\times\mathbb S^{N-1}.
\]
If we further assume that $\left(y,\theta\right)\ne\left(\eta,\varphi\right)$, the same conclusion holds locally uniformly up to $t=0$, where we extend the kernels and their angular derivatives continuously by zero.
Both conclusions hold for the corresponding Poisson kernels.
For the fourth-order inverses given by \eqref{eq:phase-physical-beta-resolvent}, the kernels and all their angular derivatives converge locally uniformly away from the diagonal.
In each case the limiting kernel is strictly increasing in $\theta\cdot\varphi$ as stated in Lemma~\ref{lem:phase-endpoint-skew-product-foundation}.
\end{lemma}

\begin{proof}
For $f\in C_c^\infty\left(\left(-1,1\right)\times\mathbb S^{N-1}\right)$, the quadratic form of $\mathcal L^{\left(R\right)}$ is given by
\[
 \mathfrak l_R\left[f\right]
 =\int_{-1}^1\!\int_{\mathbb S^{N-1}}\left(\left(1-y^2\right)\left|\partial_yf\right|^2
 +a_R\left(y\right)\left|\nabla_\theta f\right|^2\right)\mathrm{d}\sigma_N\left(\theta\right)\,\mathrm{d}\varpi_M\left(y\right).
\]
We still denote by $\mathfrak l_R$ its closure in $L^2\left(\mathrm{d}\nu_{N,M}\right)$.
Since $a_R\left(y\right)\uparrow\rho_{\mathrm{FS}}\left(M\right)/\left(1-y^2\right)$, by monotone convergence every $f$ in the common form domain satisfying $\sup_{R\geq1}\mathfrak l_R\left[f\right]<\infty$ belongs to
\[
 \left\{f\mid\int_{\left(-1,1\right)\times\mathbb S^{N-1}}\left(\left(1-y^2\right)\left|\partial_yf\right|^2
 +\frac{\rho_{\mathrm{FS}}\left(M\right)}{1-y^2}\left|\nabla_\theta f\right|^2+\left|f\right|^2\right)
 \,\mathrm{d}\nu_{N,M}\left(y,\theta\right)<\infty\right\}.
\]
Here we take the derivatives in the weak sense and denote the integral of the first two terms by $\mathfrak l\left[f\right]$.
Conversely, for $f$ in the above space we need to approximate $f$ in the norm $\left(\mathfrak l\left[f\right]+\left\|f\right\|_2^2\right)^{1/2}$ by smooth functions vanishing near $y=\pm1$.
For this purpose, we use the change of variable $r=\left(1-y^2\right)^{1/2}$ on each of the two caps $0<r<r_0$, with $r_0>0$ sufficiently small. Since $r\,\mathrm dr=-y\,\mathrm dy$, we have
\[
 \mathrm d\nu_{N,M}=\frac{\mathfrak c_M r^{M-1}}{\left|y\right|}\,\mathrm dr\,\mathrm d\sigma_N
 \quad\text{and}\quad
 \left(1-y^2\right)\left|f_y\right|^2=y^2\left|f_r\right|^2
\]
with $\left|y\right|$ bounded away from zero.
Applying the one-dimensional Hardy inequality for $M>2$ to the product of $v$ and a smooth cutoff supported in $\left[0,r_0\right)$ and equal to one on $\left[0,r_0/2\right]$, we obtain
\[
 \int_0^{r_0}r^{M-3}\left|v\right|^2\,\mathrm{d}r
 \leq C\int_0^{r_0}r^{M-1}\left|v'\right|^2\,\mathrm{d}r
 +C\int_{r_0/2}^{r_0}r^{M-1}\left|v\right|^2\,\mathrm{d}r.
\]
Thus, taking $v\left(r\right)=f\left(\pm\sqrt{1-r^2},\theta\right)$ for almost every $\theta$ and integrating over $\mathbb S^{N-1}$, we have
\[
 \int_{\substack{-1<y<1\\1-y^2<r_0^2}}\!\int_{\mathbb S^{N-1}}
 r^{-2}\left|f\right|^2\,\mathrm d\sigma_N\left(\theta\right)\,\mathrm d\varpi_M\left(y\right)
 \leq C\left(\mathfrak l\left[f\right]+\left\|f\right\|_2^2\right).
\]
We now take $0\leq\chi_\varepsilon\leq1$ with $\chi_\varepsilon\left(r\right)=0$ for $r<\varepsilon$, $\chi_\varepsilon\left(r\right)=1$ for $r>2\varepsilon$ and $\left|\partial_r\chi_\varepsilon\right|\leq C\varepsilon^{-1}$.
The only term involving the derivative of $\chi_\varepsilon$ is estimated by
$\left|f\partial_r\chi_\varepsilon\right|^2\leq C\varepsilon^{-2}\left|f\right|^2\leq 4Cr^{-2}\left|f\right|^2$
on $\varepsilon\leq r\leq2\varepsilon$. Hence, by the above Hardy inequality,
\[
 \begin{aligned}
 &\mathfrak l\left[\left(1-\chi_\varepsilon\right)f\right]
 +\left\|\left(1-\chi_\varepsilon\right)f\right\|_2^2\\
 &\leq C\!\int_{\substack{-1<y<1\\1-y^2<4\varepsilon^2}}\!\int_{\mathbb S^{N-1}}
 \left(\left|\partial_r f\right|^2+r^{-2}\left|\nabla_\theta f\right|^2
 +\left(1+r^{-2}\right)\left|f\right|^2\right)\mathrm d\sigma_N\left(\theta\right)\,\mathrm d\varpi_M\left(y\right)\\
 &\to0.
 \end{aligned}
\]
For each fixed $\varepsilon>0$, the form norm on the support of $\chi_\varepsilon f$ is equivalent to the usual $H^1$ norm.
Thus, by smoothing $\chi_\varepsilon f$ and expanding in spherical harmonics, we may approximate it by finite sums of spherical harmonics with coefficients in $C_c^\infty\left(-1,1\right)$.
This proves the converse inclusion and shows that the limit of $\mathfrak l_R$ is precisely the Friedrichs form of $\mathcal L_{M,\rho_{\mathrm{FS}}\left(M\right)}^{\mathrm{Jac}}$.
Since the closed forms $\mathfrak l_R$ are nonnegative and increasing and their limit is densely defined, we obtain strong resolvent convergence by \cite[Chapter~VIII, Section~3]{KatoPerturbation}. In particular,
\[
 e^{-t\mathcal L^{\left(R\right)}}\to e^{-t\mathcal L_{M,\rho_{\mathrm{FS}}\left(M\right)}^{\mathrm{Jac}}}
 \quad\text{strongly in }L^2\left(\mathrm{d}\nu_{N,M}\right)\quad\text{for }t>0.
\]

We next prove \eqref{eq:phase-endpoint-truncated-bridge}.
With the notation of Section~\ref{sec:FS-model}, we denote the kernel of the orthogonal projection onto the spherical harmonics of degree $j$ by
\begin{equation}\label{eq:jacobi-angular-projection-kernel}
 Z_j\left(\theta,\varphi\right)=\sum_mY_{j,m}\left(\theta\right)Y_{j,m}\left(\varphi\right).
\end{equation}
For a function of the form $f\left(y\right)Y_{j,m}\left(\theta\right)$, we have
\[
 \mathcal L^{\left(R\right)}\left(fY_{j,m}\right)
 =\left(\mathcal L_y f+\lambda_j a_R f\right)Y_{j,m}.
\]
Thus, the second-order part in $y$ is the same for all $j$ and only the potential $\lambda_j a_R$ depends on $j$.
For each fixed $j$ and $R$, this potential is bounded and nonnegative.
By the Feynman--Kac formula \cite[(33)]{FitzsimmonsPitman1999}, the weight along a path of the diffusion generated by $-\mathcal L_y$ is
$\exp\left(-\int_0^t\lambda_j a_R\left(Y_s\right)\,\mathrm ds\right)=e^{-\lambda_j A_R}$.
Conditioning this diffusion on $Y_0=y$ and $Y_t=\eta$ as in \cite[Proposition~1, (2.8)]{FitzsimmonsPitmanYor}, we obtain
\[
 e^{-t\left(\mathcal L_y+\lambda_ja_R\right)}\left(y,\eta\right)
 =h_t^y\left(y,\eta\right)\mathbf E_{y,\eta}^{\,t}
 \left[e^{-\lambda_jA_R}\right].
\]
We remark that $A_R$ is the same for all spherical harmonic modes along each path of the bridge.
Moreover, $A_R\geq\rho_{\mathrm{FS}}\left(M\right)t$ and the expansion
\[
 q_s\left(\theta\cdot\varphi\right)
 =\sum_{j\geq0}e^{-\lambda_j s}Z_j\left(\theta,\varphi\right)
\]
converges absolutely and uniformly for $s\geq\rho_{\mathrm{FS}}\left(M\right)t>0$, also after any number of angular differentiations.
Hence, we can interchange the summation and the expectation to obtain
\[
 \begin{aligned}
 h_t^{\left(R\right)}\left(\left(y,\theta\right),\left(\eta,\varphi\right)\right)
 &=\sum_{j\geq0}e^{-t\left(\mathcal L_y+\lambda_j a_R\right)}\left(y,\eta\right)Z_j\left(\theta,\varphi\right)\\
 &=h_t^y\left(y,\eta\right)\,\mathbf E_{y,\eta}^{\,t}
   \left[\sum_{j\geq0}e^{-\lambda_jA_R}Z_j\left(\theta,\varphi\right)\right],
 \end{aligned}
\]
which gives \eqref{eq:phase-endpoint-truncated-bridge} by taking $s=A_R$ in the expansion of $q_s$.

As $R\to\infty$, $A_R\uparrow A$ by monotone convergence. To see why $A$ is finite, we first compute the scale density of the Jacobi diffusion with generator $-\mathcal L_y$. It is given by
\[
 \exp\left(-\int^y_0\frac{-Ms}{1-s^2}\,\mathrm{d}s\right)
 =\left(1-y^2\right)^{-M/2}.
\]
Since the integral of the scale density diverges at both $-1$ and $1$, the diffusion starting from $y\in\left(-1,1\right)$ reaches neither endpoint.
We denote by $\mathbf E_y$ the expectation for this diffusion.
For $s<t$ and any bounded functional $F$ of the path up to time $s$, we have by the Markov property
\[
 \mathbf E_{y,\eta}^{\,t}\left[F\right]
 =\frac{\mathbf E_y\left[F h_{t-s}^y\left(Y_s,\eta\right)\right]}{h_t^y\left(y,\eta\right)}.
\]
In particular, taking $F$ to be the indicator of the event that the path reaches either pole by time $s$, we have $\mathbf E_{y,\eta}^{\,t}\left[F\right]=0$.
Letting $s\uparrow t$ along a sequence and recalling that $Y_t=\eta\in\left(-1,1\right)$, we obtain $\left|Y_s\right|<1$ for all $s\in\left[0,t\right]$ almost surely under the bridge law.
Thus, by continuity of the paths,
\[
 \rho_{\mathrm{FS}}\left(M\right)t\leq A_R\uparrow A
 \leq\frac{\rho_{\mathrm{FS}}\left(M\right)t}{\min_{0\leq s\leq t}\left(1-Y_s^2\right)}<\infty.
\]

We fix $0<t_0<t_1<\infty$ and a compact set $K_0\subset\left(-1,1\right)^2$.
The lower bound for $1-Y_s^2$ just obtained depends on the path.
To pass to the limit uniformly for $t_0\leq t\leq t_1$ and $\left(y,\eta\right)\in K_0$, we estimate the probability that a bridge comes close to either pole.
For $0<s_1<\cdots<s_k<t$, the joint distribution of $\left(Y_{s_1},\ldots,Y_{s_k}\right)$ under $\mathbf P_{y,\eta}^{\,t}$ is given by
\[
 \frac{h_{s_1}^y\left(y,z_1\right)h_{s_2-s_1}^y\left(z_1,z_2\right)\cdots
 h_{t-s_k}^y\left(z_k,\eta\right)}{h_t^y\left(y,\eta\right)}
 \prod_{\ell=1}^k\mathrm{d}\varpi_M\left(z_\ell\right).
\]
Since the normalized Jacobi eigenfunction $\phi_n$ with eigenvalue $n\left(n+M-1\right)$ satisfies
$\left\|\phi_n\right\|_\infty\leq C_M\left(1+n\right)^{\left(M-1\right)/2}$, by the eigenfunction expansion we have, for $s>0$,
\[
 \sup_{z,\eta\in\left[-1,1\right]}h_s^y\left(z,\eta\right)
 \leq C_M\sum_{n\geq0}\left(1+n\right)^{M-1}e^{-n\left(n+M-1\right)s}
 \leq C_M\left(1+s^{-M/2}\right).
\]
On $\left[t_0,t_1\right]\times K_0$, the denominator $h_t^y\left(y,\eta\right)$ in the joint distribution is bounded away from zero.
For fixed $0<v_1<\cdots<v_k<1$, we take $s_i=tv_i$.
All the time intervals occurring in the numerator are then bounded away from zero. Thus, by the above estimate and dominated convergence, the joint distribution of $\left(Y_{tv_1},\ldots,Y_{tv_k}\right)$ depends continuously on $\left(t,y,\eta\right)$.

To prove tightness, we first consider the bridge on $\left[0,t/2\right]$. For $s\leq t/2$, the density of its law up to time $s$ with respect to that of the Jacobi diffusion satisfies
\[
 \frac{h_{t-s}^y\left(Y_s,\eta\right)}{h_t^y\left(y,\eta\right)}\leq
 \frac{C_M\left(1+\left(t_0/2\right)^{-M/2}\right)}{\inf_{t_0\leq t\leq t_1,\,\left(y,\eta\right)\in K_0}h_t^y\left(y,\eta\right)}.
\]
As $h_s^y\left(y,\eta\right)=h_s^y\left(\eta,y\right)$, the joint distribution above also shows that $Y_{t-s}$ is a bridge from $\eta$ to $y$. Hence, we can use the same estimate on the second half by reversing time.
For the unconditioned diffusion we have
\[
 \mathrm{d}Y_s=\sqrt{2\left(1-Y_s^2\right)}\,\mathrm{d}B_s
 -MY_s\,\mathrm{d}s.
\]
Thus, for $0\leq r\leq s\leq t_1$, by the Burkholder--Davis--Gundy inequality,
\[
 \mathbf E_y\left|Y_s-Y_r\right|^4
 \leq C\,\mathbf E_y\!\left[\left(\int_r^s 2\left(1-Y_\zeta^2\right)\,\mathrm d\zeta\right)^2\right]
       +CM^4\left(s-r\right)^4
 \leq C_{M,t_1}\left(s-r\right)^2.
\]
By the density estimate and time reversal, we obtain the same bound for $\mathbf E_{y,\eta}^{\,t}\left|Y_s-Y_r\right|^4$ if $r,s$ belong to the same half of $\left[0,t\right]$.
If $r<t/2<s$, we use
\[
 \left|Y_s-Y_r\right|^4\leq 8\left(\left|Y_s-Y_{t/2}\right|^4+\left|Y_{t/2}-Y_r\right|^4\right).
\]
Hence, for $\widetilde Y_v=Y_{tv}$, we have
\[
 \mathbf E_{y,\eta}^{\,t}\left|\widetilde Y_v-\widetilde Y_u\right|^4
 \leq C t^2\left(v-u\right)^2\leq C t_1^2\left(v-u\right)^2\qquad\text{for }0\leq u\leq v\leq1.
\]
Since $\widetilde Y_0=y\in\left(-1,1\right)$, this estimate implies tightness of the laws of $\widetilde Y$ in $C\left(\left[0,1\right]\right)$.
If $\left(t_k,y_k,\eta_k\right)\to\left(t,y,\eta\right)$, then every weak limit along a subsequence has the finite-dimensional distributions of the rescaled bridge from $y$ to $\eta$ of duration $t$.
Thus, the rescaled bridge laws depend weakly continuously on $\left(t,y,\eta\right)$, and the family corresponding to $\left[t_0,t_1\right]\times K_0$ is compact.
We also refer to \cite[Theorem~1 and Corollary~1]{ChaumontUribeBravo} for related results.

For $\delta>0$, we now consider the event
\[
 \Gamma_\delta=
 \left\{\min_{0\leq s\leq1}\left(1-\widetilde Y_s^2\right)\leq\delta\right\}.
\]
We claim that $\mathbf P_{y,\eta}^{\,t}\left(\Gamma_\delta\right)\to0$ uniformly on $\left[t_0,t_1\right]\times K_0$ as $\delta\downarrow0$.
Otherwise, there exist $c>0$, $\delta_k\downarrow0$ and rescaled bridge laws $\mathbf P_k$ in this family such that $\mathbf P_k\left(\Gamma_{\delta_k}\right)\geq c$.
By compactness, up to a subsequence we may assume that $\mathbf P_k$ converges weakly to a bridge law $\mathbf P_*$ in the same family.
For each fixed $j$, $\Gamma_{\delta_j}$ is closed in $C\left(\left[0,1\right]\right)$ and $\Gamma_{\delta_k}\subset\Gamma_{\delta_j}$ for all $k\geq j$.
Thus, by the portmanteau theorem,
\[
 c\leq\limsup_{k\to\infty}\mathbf P_k\left(\Gamma_{\delta_k}\right)
 \leq\limsup_{k\to\infty}\mathbf P_k\left(\Gamma_{\delta_j}\right)
 \leq\mathbf P_*\left(\Gamma_{\delta_j}\right).
\]
Letting $j\to\infty$, we obtain a contradiction since under $\mathbf P_*$ the bridge reaches neither pole. Hence,
\[
 \lim_{\delta\downarrow0}
 \sup_{\substack{t_0\leq t\leq t_1\\\left(y,\eta\right)\in K_0}}
 \mathbf P_{y,\eta}^{\,t}\left(\Gamma_\delta\right)=0.
\]
On $\Gamma_\delta^c$, we have $\left(1-Y_s^2\right)^{-1}<\delta^{-1}$ for every $0\leq s\leq t$.
Thus, $A_R=A$ in \eqref{eq:jacobi-bridge-random-times} whenever $R\geq\delta^{-1}$.
On $\Gamma_\delta$ we still have $A\geq A_R\geq\rho_{\mathrm{FS}}\left(M\right)t_0$. It follows from the bridge representation that
\[
 \begin{aligned}
 &\left|\nabla_{\theta,\varphi}^{\alpha}h_t^{\left(R\right)}
  -h_t^y\left(y,\eta\right)\,\mathbf E_{y,\eta}^{\,t}
      \left[\nabla_{\theta,\varphi}^{\alpha}q_A\left(\theta\cdot\varphi\right)\right]\right|\\
 &\leq 2h_t^y\left(y,\eta\right)
   \sup_{s\geq\rho_{\mathrm{FS}}\left(M\right)t_0}\left\|\nabla_{\theta,\varphi}^{\alpha}q_s\right\|_\infty
       \,\mathbf P_{y,\eta}^{\,t}\left(\Gamma_\delta\right).
 \end{aligned}
\]
Since $h_t^y\left(y,\eta\right)$ and $\sup_{s\geq\rho_{\mathrm{FS}}\left(M\right)t_0}\left\|\nabla_{\theta,\varphi}^{\alpha}q_s\right\|_\infty$ are uniformly bounded, we obtain the desired uniform convergence by taking $\delta=1/R$ and letting $R\to\infty$.
For fixed $R$, the function $a_R$ extends continuously to $\left[-1,1\right]$. Hence,
\[
 A_R=t\int_0^1 a_R\left(\widetilde Y_s\right)\,\mathrm ds
\]
depends continuously on $t$ and the rescaled path.
By the weak continuity of the bridge laws, $h_t^{\left(R\right)}$ and its angular derivatives are jointly continuous for $t>0$ and interior endpoints. The same holds for their locally uniform limits.
Testing against smooth functions in both variables supported away from the poles and using the strong convergence of the semigroups, we see that the limit of $h_t^{\left(R\right)}$ is the heat kernel of the Friedrichs realization of $\mathcal L_{M,\rho_{\mathrm{FS}}\left(M\right)}^{\mathrm{Jac}}$.

We next consider $t\downarrow0$ away from the spatial diagonal.
Even for $y$ and $\eta$ in a fixed compact subinterval of $\left(-1,1\right)$, $A/t$ need not be bounded uniformly in the paths. Thus, we first estimate the probability that the bridge leaves a slightly larger interval.
For this purpose, we write $y=\sin\xi$, $\eta=\sin\zeta$ and set
\[
 \phi\left(\xi\right)=\left(\cos\xi\right)^\gamma\quad\text{with}\quad \gamma=\frac{M-1}{2}.
\]
Under this change of variable, $\mathcal L_y=-\partial_\xi^2+\left(M-1\right)\tan\xi\,\partial_\xi$. Since $2\phi'/\phi=-\left(M-1\right)\tan\xi$, we obtain
\[
 \phi\mathcal L_y\phi^{-1}=-\partial_\xi^2+\mathcal W_M\left(\xi\right)
 \quad\text{with}\quad
 \mathcal W_M\left(\xi\right)=\frac{\phi''\left(\xi\right)}{\phi\left(\xi\right)}
 =\gamma\left(\gamma-1\right)\tan^2\xi-\gamma\geq-\gamma.
\]
We denote by $W$ the bridge from $\xi$ to $\zeta$ in time $t$ associated with Brownian motion of generator $\partial_\xi^2$.
By the Feynman--Kac formula \cite[Section~6]{SimonFunctionalIntegration} for the conjugated operator with Dirichlet boundary conditions, the factors depending only on $\xi$ and $\zeta$ cancel upon conditioning on the endpoints. Thus, for any event $E$ of the path $\arcsin Y$, we have
\[
 \mathbf P_{y,\eta}^{\,t}\left(E\right)
 =\frac{\mathbf E_{\xi,\zeta}^{\,t}
 \left[\mathbf 1_E\mathbf 1_{\left\{\mathsf T_\partial>t\right\}}
 \exp\left(-\int_0^t\mathcal W_M\left(W_s\right)\,\mathrm{d}s\right)\right]}
 {\mathbf E_{\xi,\zeta}^{\,t}
 \left[\mathbf 1_{\left\{\mathsf T_\partial>t\right\}}
 \exp\left(-\int_0^t\mathcal W_M\left(W_s\right)\,\mathrm{d}s\right)\right]}.
\]
Here $\mathbf E_{\xi,\zeta}^{\,t}$ denotes the expectation with respect to $W$ and $\mathsf T_\partial$ is its first exit time from $\left(-\pi/2,\pi/2\right)$.

We take two intervals $J\Subset J_1\Subset\left(-\pi/2,\pi/2\right)$ with $\xi,\zeta\in J$ and denote $\delta=\operatorname{dist}\left(J,\partial J_1\right)>0$.
Since $\ell_s=\left(1-s/t\right)\xi+\left(s/t\right)\zeta$ belongs to $J$, the bridge $W$ can leave $J_1$ only if its distance from $\ell_s$ is at least $\delta$ at some time $s$.
By the reflection principle for the centered bridge $W_s-\ell_s$, we have
\[
 \mathbf P\left\{\sup_{0\leq s\leq t}\left|W_s-\ell_s\right|\geq \delta/2\right\}
 \leq C\exp\left(-\frac{c\delta^2}{t}\right).
\]
On the complementary event, $W_s\in J_1$ for all $0\leq s\leq t$.
Since $\mathcal W_M$ is bounded on $J_1$, the denominator in the formula for the Jacobi bridge is bounded from below by $e^{-Ct}\left(1-Ce^{-c\delta^2/t}\right)$.
Taking $E$ to be the event that the path leaves $J_1$ and using $\mathcal W_M\geq-\gamma$ in the numerator, we obtain
\[
 \sup_{\xi,\zeta\in J}
 \mathbf P_{\sin\xi,\sin\zeta}^{\,t}
 \left\{\arcsin Y_s\notin J_1\text{ for some }s\leq t\right\}
 \leq \frac{Ce^{\gamma t}e^{-c\delta^2/t}}{e^{-Ct}\left(1-Ce^{-c\delta^2/t}\right)}
 \leq Ce^{-c/t}
\]
for all sufficiently small $t>0$.
Moreover, since $\mathrm d\varpi_M=\mathfrak c_M\phi\left(\xi\right)^2\,\mathrm d\xi$, dividing the heat kernel of the conjugated operator by $\mathfrak c_M\phi\left(\xi\right)\phi\left(\zeta\right)$ and applying the same Feynman--Kac formula, we have
\[
 h_t^y\left(\sin\xi,\sin\zeta\right)
 \leq\frac{e^{\gamma t}}{\mathfrak c_M\phi\left(\xi\right)\phi\left(\zeta\right)\sqrt{4\pi t}}
       \exp\left(-\frac{\left(\xi-\zeta\right)^2}{4t}\right).
\]
On any compact set of interior pairs away from the diagonal, we can choose $J$ as above and $d_0>0$ such that at each pair we have either $\left|\xi-\zeta\right|\geq d_0$ or $\mathrm d_{\mathbb S^{N-1}}\left(\theta,\varphi\right)\geq d_0$.
In the former case we have $h_t^y\left(y,\eta\right)\leq Ct^{-1/2}e^{-c/t}$.
In the latter case we use $h_t^y\left(y,\eta\right)\leq Ct^{-1/2}$ and estimate the expectation in the bridge formula separately on $E$ and $E^c$.
On $E^c$, $1-Y_s^2=\cos^2\left(\arcsin Y_s\right)$ is bounded away from zero. Hence,
\[
 \rho_{\mathrm{FS}}\left(M\right) t\leq A_R\leq A\leq
 \rho_{\mathrm{FS}}\left(M\right) t\sup_{\xi'\in J_1}\left(\cos\xi'\right)^{-2}\leq Ct.
\]
On $E$ we use only $A\geq A_R\geq\rho_{\mathrm{FS}}\left(M\right)t$ and $\mathbf P_{y,\eta}^{\,t}\left(E\right)\leq Ce^{-c/t}$.
In fact, for $0<s\leq1$ we have the following estimates for the spherical heat kernel
\[
 \left\{\begin{aligned}
 &\sup_z\left|\nabla_{\theta,\varphi}^{\alpha}q_s\left(z\right)\right|
   \leq C_\alpha s^{-m_\alpha},\\
 &\left|\nabla_{\theta,\varphi}^{\alpha}q_s\left(\theta\cdot\varphi\right)\right|
   \leq C_\alpha s^{-m_\alpha}
   \exp\left(-\frac{\mathrm d_{\mathbb S^{N-1}}\left(\theta,\varphi\right)^2}{C_\alpha s}\right)
   \quad\text{off the angular diagonal}.
 \end{aligned}\right.
\]
For $s\geq1$ all these derivatives are uniformly bounded.
Thus, for $\mathrm d_{\mathbb S^{N-1}}\left(\theta,\varphi\right)\geq d_0$, by taking $s=A_R$ in the second estimate on $E^c$ we obtain the bound $C_\alpha t^{-m_\alpha}e^{-d_0^2/\left(Ct\right)}$ there.
On $E$, the first estimate and the bound for $s\geq1$ give $C_\alpha t^{-m_\alpha}$, which we multiply by the probability of $E$. It follows that
\[
 \mathbf E_{y,\eta}^{\,t}
 \left[\left|\nabla_{\theta,\varphi}^{\alpha}q_{A_R}\left(\theta\cdot\varphi\right)\right|\right]
 \leq C_\alpha t^{-m_\alpha}\left(e^{-d_0^2/\left(Ct\right)}+e^{-c/t}\right).
\]
If $\left|\xi-\zeta\right|\geq d_0$, we need only the bound $C_\alpha t^{-m_\alpha}$ for this expectation since $h_t^y$ already contains the factor $e^{-c/t}$.
The same estimates hold with $A$ in place of $A_R$. Thus, by \eqref{eq:phase-endpoint-truncated-bridge} and its limit, in both cases we obtain
\[
 \sup_{R\geq1}\left|
 \nabla_{\theta,\varphi}^{\alpha}h_t^{\left(R\right)}
 \left(\left(y,\theta\right),\left(\eta,\varphi\right)\right)\right|
 +\left|\nabla_{\theta,\varphi}^{\alpha}
 h_t\left(y,\eta,\theta\cdot\varphi\right)\right|
 \leq C_\alpha t^{-1/2-m_\alpha}e^{-c/t}.
\]
Since the right hand side tends to zero as $t\downarrow0$ independently of $R$, the extension by zero at $t=0$ is continuous away from the spatial diagonal.
Together with the uniform convergence for $t_0\leq t\leq t_1$ proved above, this gives the convergence on compact sets of distinct interior pairs for $0\leq t\leq t_1$.

We now apply the subordination formula to the truncated operator in \eqref{eq:jacobi-truncated-generator}.
We denote by $K_u^{\left(R\right)}$ the kernel of $e^{-u\mathcal B^{\left(R\right)}}$ with $\mathcal B^{\left(R\right)}=\sqrt{\mathcal L^{\left(R\right)}+\gamma^2}-\gamma$.
Then for $u>0$ we have
\[
 K_u^{\left(R\right)}\left(x,x'\right)
 =\frac{ue^{\gamma u}}{2\sqrt\pi}
 \int_0^\infty s^{-3/2}
 \exp\left(-\frac{u^2}{4s}-\gamma^2s\right)
 h_s^{\left(R\right)}\left(x,x'\right)\,\mathrm{d}s
\]
with $x=\left(y,\theta\right)$ and $x'=\left(\eta,\varphi\right)$.
For $u$ in a compact interval $J\Subset\left(0,\infty\right)$, we first allow $x=x'$.
Since $A_R\geq\rho_{\mathrm{FS}}\left(M\right)s$ for a bridge of duration $s$, the estimates for $h_s^y$ and $q_{A_R}$ yield
$\left|\nabla_{\theta,\varphi}^{\alpha}h_s^{\left(R\right)}\right|\leq Cs^{-1/2-m_\alpha}$
for $0<s\leq1$ on compact sets of interior pairs, uniformly in $R$.
For $s\geq1$ we obtain a uniform bound for all spatial pairs by the Jacobi eigenfunction expansion.
Thus, after differentiating in the angular variables, the integrals over $0<s<\varepsilon$ and $s>\varepsilon^{-1}$ are bounded in absolute value by
\[
 C_{\alpha,J}\left(\int_0^\varepsilon s^{-2-m_\alpha}
 e^{-\left(\inf J\right)^2/\left(4s\right)}\,\mathrm ds
 +\int_{\varepsilon^{-1}}^\infty s^{-3/2}e^{-\gamma^2s}\,\mathrm ds\right)
 \to0\quad\text{as }\varepsilon\downarrow0.
\]
For $\varepsilon\leq s\leq\varepsilon^{-1}$, we have already proved the locally uniform convergence of $h_s^{\left(R\right)}$ and its angular derivatives. Taking $R\to\infty$ first and then $\varepsilon\downarrow0$, we obtain $K_u^{\left(R\right)}\to K_u$ locally uniformly together with all angular derivatives, where $K_u$ is the kernel of $T_{e^{-u}}$ in \eqref{eq:jacobi-poisson-semigroup}.

For $0<u\leq1$, we cannot use the factor $e^{-u^2/\left(4s\right)}$ to obtain an integrable majorant near $s=0$ independent of $u$.
However, if $\left(x,x'\right)$ belongs to a compact set $\mathcal K$ of distinct interior pairs, we can use the factor $e^{-c/s}$ in the preceding estimate for the heat kernel. Hence,
\[
 \sup_{\left(x,x'\right)\in\mathcal K}\left|\nabla_{\theta,\varphi}^{\alpha}K_u^{\left(R\right)}\left(x,x'\right)\right|
 \leq C_{\alpha,\mathcal K}u\left(
 \int_0^1 s^{-2-m_\alpha}e^{-c/s}\,\mathrm ds
 +\int_1^\infty s^{-3/2}e^{-\gamma^2s}\,\mathrm ds\right).
\]
In particular, $K_u^{\left(R\right)}$ and its angular derivatives are $O\left(u\right)$ on $\mathcal K$ as $u\downarrow0$, uniformly in $R$. This also proves the assertion at $u=0$ for the Poisson kernels.

For $u\geq1$ we estimate $K_u^{\left(R\right)}$ on the whole space. Indeed, by the bridge formula and the estimates for the Jacobi and spherical heat kernels, we have
\[
 \left|\nabla_{\theta,\varphi}^{\alpha}h_s^{\left(R\right)}\left(x,x'\right)\right|
 \leq C_\alpha\left(1+s^{-m_\alpha}\right)\left(1+s^{-M/2}\right)
\]
for all $s>0$ and $R\geq1$, since $A_R\geq\rho_{\mathrm{FS}}\left(M\right)s$.
For $1\leq u\leq2$, multiplying the right hand side by $s^{-3/2}\exp\left(-1/\left(4s\right)-\gamma^2s\right)$ and integrating in $s$, we obtain a uniform bound for $\nabla_{\theta,\varphi}^{\alpha}K_u^{\left(R\right)}$.
For $u>2$, by the semigroup property,
\[
 K_u^{\left(R\right)}=K_1^{\left(R\right)}*K_{u-2}^{\left(R\right)}*K_1^{\left(R\right)}
\]
with integration over $\left(-1,1\right)\times\mathbb S^{N-1}$ with respect to $\mathrm d\nu_{N,M}$.
Writing $\alpha=\left(\alpha_1,\alpha_2\right)$, we differentiate the first factor in $\theta$ and the last one in $\varphi$. By subordination the middle kernel is nonnegative, and it has integral one in either variable since $\mathcal L^{\left(R\right)}1=0$. Thus, by the bounds at $u=1$,
\[
\begin{aligned}
 &\left|\nabla_\theta^{\alpha_1}\nabla_\varphi^{\alpha_2}K_u^{\left(R\right)}\left(x,x'\right)\right|\\
 &\leq C_\alpha\int_{\left(-1,1\right)\times\mathbb S^{N-1}}\!\int_{\left(-1,1\right)\times\mathbb S^{N-1}}
 K_{u-2}^{\left(R\right)}\left(a,b\right)\,\mathrm d\nu_{N,M}\left(b\right)\,\mathrm d\nu_{N,M}\left(a\right)\\
 &= C_\alpha.
\end{aligned}
\]
Consequently, for the above compact set $\mathcal K$ we have
\[
 \sup_{\left(x,x'\right)\in\mathcal K}
 \left|\nabla_{\theta,\varphi}^{\alpha}K_u^{\left(R\right)}\left(x,x'\right)\right|
 \leq C_{\alpha,\mathcal K}\min\left\{u,1\right\}
 \quad\text{for }u>0\text{ and }R\geq1.
\]
Finally, for a spectral value $b$ of $\mathcal B^{\left(R\right)}$, we have
\[
 \frac16\int_0^1 r^{b+c_M-1}\left(1-r\right)^3\,\mathrm dr
 =\frac{1}{\prod_{\ell=0}^3\left(b+c_M+\ell\right)}.
\]
Since $\mathcal L^{\left(R\right)}=\mathcal B^{\left(R\right)}\left(\mathcal B^{\left(R\right)}+M-1\right)$, by the spectral theorem the inverse of the fourth-order operator in \eqref{eq:phase-physical-compact-Paneitz} with $\mathcal L_{M,\rho_{\mathrm{FS}}\left(M\right)}^{\mathrm{Jac}}$ replaced by $\mathcal L^{\left(R\right)}$ has kernel
\[
 \frac16\int_0^1
 r^{c_M-1}\left(1-r\right)^3K_{-\log r}^{\left(R\right)}\left(x,x'\right)\,\mathrm{d}r.
\]
Taking $u=-\log r$ in the preceding estimate for $K_u^{\left(R\right)}$, we bound the integrand and its angular derivatives on $\mathcal K$ by
\[
 C_{\alpha,\mathcal K}r^{c_M-1}\left(1-r\right)^3\min\left\{-\log r,1\right\}.
\]
Since $c_M=\left(M-4\right)/2>0$ and $-\log r\sim 1-r$ as $r\uparrow1$, this bound is integrable at $r=0$ and is of order $\left(1-r\right)^4$ at $r=1$.
Thus, by dominated convergence and \eqref{eq:phase-physical-beta-resolvent}, the inverse kernels converge to $\mathcal G_{N,M}$ uniformly on $\mathcal K$, also after angular differentiation.

It remains to prove the strict monotonicity in $z=\theta\cdot\varphi$.
We first consider $q_s\left(z\right)$, which satisfies
\[
 \partial_sq_s
 =\left(1-z^2\right)\partial_z^2q_s
 -\left(N-1\right)z\partial_z q_s.
\]
To differentiate this equation in $z$ with smooth initial data, we approximate the point mass at $\varphi$ by the Poisson kernel on the sphere. More precisely, for $0<\varepsilon<1$ we set
\[
 q_{s,\varepsilon}=e^{s\Delta_\theta}p_\varepsilon
 \quad\text{with}\quad
 p_\varepsilon\left(z\right)=\frac{1-\varepsilon^2}
 {\left(1-2\varepsilon z+\varepsilon^2\right)^{N/2}}.
\]
We have
\[
 \partial_z p_\varepsilon\left(z\right)
 =\frac{N\varepsilon\left(1-\varepsilon^2\right)}
 {\left(1-2\varepsilon z+\varepsilon^2\right)^{N/2+1}}>0.
\]
On differentiating the equation for $q_{s,\varepsilon}$ with respect to $z$, we obtain an additional term $-2z\partial_z^2 q_{s,\varepsilon}$ from the second-order part and a term $-\left(N-1\right)\partial_z q_{s,\varepsilon}$ from the first-order part.
Thus, multiplying by $e^{\left(N-1\right)s}$, we have
\[
 \partial_sv_{s,\varepsilon}
 =\left(1-z^2\right)\partial_z^2v_{s,\varepsilon}
 -\left(N+1\right)z\partial_z v_{s,\varepsilon}
 \quad\text{with}\quad
 v_{s,\varepsilon}=e^{\left(N-1\right)s}\partial_z q_{s,\varepsilon}.
\]
This is precisely the zonal heat equation on $\mathbb S^{N+1}$ with initial datum $\partial_z p_\varepsilon>0$.
Hence, $v_{s,\varepsilon}>0$ by the strong maximum principle.
Since $p_\varepsilon\left(\theta\cdot\varphi\right)\,\mathrm{d}\sigma_N\left(\theta\right)$ converges weakly to the Dirac measure at $\varphi$ as $\varepsilon\uparrow1$, we have $q_{s,\varepsilon}\to q_s$ in $C^\infty$ uniformly for $s\geq s_0>0$.
Thus, $\partial_z q_s\geq0$.

To prove the strict inequality for a given $s>0$, we observe that the projection of $q_{s/2}$ onto the spherical harmonics of degree one is $e^{-\left(N-1\right)s/2}Z_1\ne0$, with $Z_1$ given by \eqref{eq:jacobi-angular-projection-kernel}.
Hence, $q_{s/2}$ is nonconstant and $\partial_z q_{s/2}\not\equiv0$.
Applying the strong maximum principle on $\mathbb S^{N+1}$ to $e^{\left(N-1\right)\tau}\partial_z q_\tau$ for $s/2\leq\tau\leq s$, we obtain
\begin{equation*}
 \partial_z q_s\left(z\right)>0\quad\text{for }s>0\text{ and }-1<z<1.
\end{equation*}

We now return to \eqref{eq:phase-endpoint-truncated-bridge}. Letting $R\to\infty$ and using \eqref{eq:jacobi-bridge-random-times}, we obtain
\[
 h_t\left(y,\eta,z\right)
 =h_t^y\left(y,\eta\right)\,
 \mathbf E_{y,\eta}^{\,t}\left[q_A\left(z\right)\right].
\]
For fixed $y,\eta\in\left(-1,1\right)$ and $t>0$, neither the law of the bridge nor the value of $A$ along a given path depends on $z$.
Since $A\geq\rho_{\mathrm{FS}}\left(M\right)t>0$, we may differentiate under the expectation.
The strict positivity of $h_t^y\left(y,\eta\right)$ and that of $\partial_z q_A$ along almost every path then give
\[
 \partial_z h_t\left(y,\eta,z\right)
 =h_t^y\left(y,\eta\right)\,
 \mathbf E_{y,\eta}^{\,t}
 \left[\partial_z q_A\left(z\right)\right]>0
\]
for $t>0$ and $-1<y,\eta,z<1$.
To differentiate the two integral representations in $z$, we observe that for fixed $\varphi$, $\left|\nabla_\theta z\right|^2=1-z^2$. Thus, for a smooth zonal function $q$,
\[
 \partial_z q\left(z\right)=\frac{\nabla_\theta z\cdot\nabla_\theta q\left(z\right)}{1-z^2}.
\]
On compact subintervals of $\left(-1,1\right)$ the two angular points stay apart and $1-z^2$ is bounded away from zero.
Hence, by the above estimates for the angular derivatives, we have for $u>0$
\[
 \partial_z K_u\left(y,\eta,z\right)
 =\frac{ue^{\gamma u}}{2\sqrt\pi}\int_0^\infty s^{-3/2}
 e^{-u^2/\left(4s\right)-\gamma^2s}\partial_z h_s\left(y,\eta,z\right)\,\mathrm{d}s>0.
\]
Integrating once more with the positive weight $r^{c_M-1}\left(1-r\right)^3/6$, we obtain
\[
 \partial_z\mathcal G_{N,M}\left(y,\eta,z\right)
 =\frac16\int_0^1r^{c_M-1}\left(1-r\right)^3
 \partial_z K_{-\log r}\left(y,\eta,z\right)\,\mathrm{d}r>0.
\]
This proves the desired strict monotonicity of the Green kernel.
\end{proof}

\section{Rigidity of positive solutions beyond \texorpdfstring{$\beta_{\mathrm{CD}}\left(a\right)$}{the curvature threshold}}
\label{sec:rigidity of positive solutions}

We have proved in Theorem~\ref{MainThm}(ii) that every positive finite-energy solution of \eqref{EL} is of the form \eqref{PS} for $a>0$ and $a-2<\beta\leq\beta_{\mathrm{CD}}\left(a\right)$. We now fix $a>0$ and consider $\beta$ slightly larger than $\beta_{\mathrm{CD}}\left(a\right)$ in \eqref{eq:curvature-threshold-beta}. In view of \eqref{eq:cylinder-parameters}, a variation of $\beta$ changes both $M$ and $\rho$. Thus, in order to use the nondegeneracy of the radial solution at $\beta=\beta_{\mathrm{CD}}\left(a\right)$, we need a compactness result for positive solutions of the cylinder equation with both parameters varying.

Throughout this appendix we assume $M>N\geq5$ and denote by $p_j$ and $p_*$ the values of $p=2M/\left(M-4\right)$ at $M=M_j$ and $M=M_*$, respectively. For a positive finite-energy solution $w$ of \eqref{ELCL}, we denote by $\tau_0$ its unique center of reflection given by Theorem~\ref{thm:positive-axial-reflection}. Since
\[
 \mathcal P_{M,\rho}\left(\Lambda^{1/\left(p-2\right)}w\right)
 =\Lambda^{1+1/\left(p-2\right)}w^{p-1}
 =\left(\Lambda^{1/\left(p-2\right)}w\right)^{p-1},
\]
by replacing $w\left(\tau,\theta\right)$ with $\Lambda^{1/\left(p-2\right)}w\left(\tau+\tau_0,\theta\right)$, we may assume that $\Lambda=1$ and $\tau_0=0$. We say that $w$ is centered if $\tau_0=0$.

\subsection{Compactness of centered positive solutions}

\begin{lemma}\label{lem:positive-uniform-maximum}
Let $\left(M,\rho\right)$ vary in a compact subset of $\left(N,\infty\right)\times\left(0,\infty\right)$. Then, for some $C>0$ and $\alpha\in\left(0,1\right)$ depending only on this subset and $N$, any centered positive finite-energy solution $w$ of \eqref{ELCL} with $\Lambda=1$ satisfies
\begin{equation}\label{eq:positive-maximum-bounds}
 \kappa_M^{2/\left(p-2\right)}\leq\left\|w\right\|_{L^\infty\left(\mathbb R\times\mathbb S^{N-1}\right)}\leq C
 \qquad\text{and}\qquad \left\|w\right\|_{C^{4,\alpha}\left(\mathbb R\times\mathbb S^{N-1}\right)}\leq C
\end{equation}
with $\kappa_M$ as in \eqref{eq:cylinder-energy}.
\end{lemma}
\begin{proof}
By Lemma~\ref{lem:phase-two-ended-expansion}, $w$ tends to zero as $|\tau|\to\infty$, together with its derivatives up to order four. Since the integral of the positive kernel in Lemma~\ref{lem:positive-cylinder-kernel} is $\kappa_M^{-2}$, we have
\[
 0<\left\|w\right\|_\infty
 =\left\|\mathcal P_{M,\rho}^{-1}\left(w^{p-1}\right)\right\|_\infty
 \leq \kappa_M^{-2}\left\|w\right\|_\infty^{p-1},
\]
which gives the first inequality in \eqref{eq:positive-maximum-bounds}.

To prove the upper bound, we argue by contradiction. Suppose that for a sequence of centered solutions $w_j$ with $\left(M_j,\rho_j\right)\to\left(M_*,\rho_*\right)$ in the given compact set,
\[
 B_j:=\left\|w_j\right\|_\infty=\max_{\theta\in\mathbb S^{N-1}}w_j\left(0,\theta\right)
 =w_j\left(0,\theta_j\right)\to\infty,
\]
where we have used Theorem~\ref{thm:positive-axial-reflection}. We take normal coordinates at $x_j=\left(0,\theta_j\right)$ with respect to the metric $\mathrm d\tau^2+\rho_j^{-1}g_{\mathbb S^{N-1}}$ and set
\[
 u_j\left(\xi\right)=B_j^{-1}w_j\left(\exp_{x_j}\left(r_j\xi\right)\right)
 \qquad\text{with}\qquad r_j=B_j^{-\left(p_j-2\right)/4}.
\]
Since $M_*>N$, we have $2<p_j\to p_*<2N/\left(N-4\right)$. Thus, $r_j\to0$ and $0<u_j\leq u_j\left(0\right)=1$ on any fixed ball in $\mathbb R^N$ for $j$ large. The choice of $r_j$ gives
\[
 \frac{r_j^4}{B_j}w_j\left(\exp_{x_j}\left(r_j\xi\right)\right)^{p_j-1}
 =r_j^4B_j^{p_j-2}u_j^{p_j-1}=u_j^{p_j-1}.
\]
On the other hand, by \eqref{OP}, the fourth-order part of $\mathcal P_{M_j,\rho_j}$ is $\left(\partial_\tau^2+\rho_j\Delta_\theta\right)^2$. In the above coordinates the inverse metric coefficients at $r_j\xi$ converge to $\delta^{kl}$ in $C^\infty$ on every fixed ball, while the coefficient of each derivative of order $m<4$ is multiplied by $r_j^{4-m}$. Hence, the limiting operator is $\Delta^2$.

As $u_j^{p_j-1}\leq1$, by the interior $W^{4,s}$ estimate with $s>N$ we obtain a uniform local bound for $\nabla u_j$. Moreover, $\left|\nabla\left(u_j^{p_j-1}\right)\right|\leq\left(p_j-1\right)\left|\nabla u_j\right|$. By the interior Schauder estimate, up to a subsequence, $u_j\to u$ in $C^4_{\mathrm{loc}}\left(\mathbb R^N\right)$ and
\[
 \Delta^2u=u^{p_*-1}\quad\text{in }\mathbb R^N
 \qquad\text{and}\qquad 0\leq u\leq1=u\left(0\right).
\]
We also need the sign of $-\Delta u$. For this purpose we use $z_j>0$ in \eqref{eq:positive-cylinder-system}. Taking the first coordinate in the $\tau$-direction, we have, uniformly on compact subsets of $\mathbb R^N$,
\[
 0\leq\frac{r_j^2}{B_j}z_j\left(\exp_{x_j}\left(r_j\xi\right)\right)
 =-\Delta u_j-2r_j\partial_{\xi_1}u_j
    +r_j^2\kappa_{M_j}u_j+o\left(1\right)\to-\Delta u .
\]
Thus, $-\Delta u\geq0$ and $u\left(0\right)=1$, which imply $u>0$ by the strong maximum principle. However,
\[
 1<p_*-1=\frac{M_*+4}{M_*-4}<\frac{N+4}{N-4}.
\]
This contradicts \cite[Theorem~1.1]{MaWuWu2025} applied in $\mathbb R^N$. Having obtained the uniform bound for $\left\|w\right\|_\infty$, we apply the above interior estimates on $\left(\tau-2,\tau+2\right)\times\mathbb S^{N-1}$ for each $\tau\in\mathbb R$. Since $\rho$ is bounded from above and away from zero, the constants are independent of $\tau$ and of $\left(M,\rho\right)$. This proves \eqref{eq:positive-maximum-bounds}.
\end{proof}

\begin{lemma}\label{lem:positive-zero-Hamiltonian}
For $w$ as in Lemma~\ref{lem:positive-uniform-maximum}, we denote by $B=-\rho\Delta_\theta+\kappa_M$ the operator on $\mathbb S^{N-1}$. Then, for every $\tau\in\mathbb R$,
\begin{equation}\label{eq:positive-hamiltonian}
 0=\left\langle w_\tau,w_{\tau\tau\tau}\right\rangle
 -\tfrac12\left\|w_{\tau\tau}\right\|_2^2-\left\langle w_\tau,\left(B+2\right)w_\tau\right\rangle
 +\tfrac12\left\|Bw\right\|_2^2-\tfrac1p\int_{\mathbb S^{N-1}}w^p\,\mathrm d\sigma_N .
\end{equation}
All the inner products and norms are in $L^2\left(\mathbb S^{N-1}\right)$ at
the fixed value of $\tau$.
\end{lemma}
\begin{proof}
By \eqref{OP}, we have
$\mathcal P_{M,\rho}=\partial_\tau^4-2\left(B+2\right)\partial_\tau^2+B^2$.
We multiply \eqref{ELCL} by $w_\tau$ and integrate over $\mathbb S^{N-1}$.
The fourth-order term satisfies
\[
 \left\langle w_\tau,\partial_\tau^4w\right\rangle
 =\frac{\mathrm d}{\mathrm d\tau}
 \left(\left\langle w_\tau,w_{\tau\tau\tau}\right\rangle-\tfrac12\left\|w_{\tau\tau}\right\|_2^2\right).
\]
Since $B$ is self-adjoint, the last three terms in \eqref{eq:positive-hamiltonian} have derivative
\[
 \left\langle w_\tau,-2\left(B+2\right)w_{\tau\tau}+B^2w-w^{p-1}\right\rangle.
\]
Adding the two identities, we obtain $\left\langle w_\tau,\mathcal P_{M,\rho}w-w^{p-1}\right\rangle=0$ by \eqref{ELCL}. Hence, the right-hand side of \eqref{eq:positive-hamiltonian} is independent of $\tau$. Letting $\tau\to\infty$ and using Lemma~\ref{lem:phase-two-ended-expansion}, we see that it vanishes.
\end{proof}

\begin{theorem}\label{thm:positive-compactness}
Suppose that $\left(M_j,\rho_j\right)\to\left(M_*,\rho_*\right)$, where $M_*>N$ and $\rho_*>0$. For each $j$, let $w_j$ be a centered positive finite-energy solution of \eqref{ELCL} with $\left(M,\rho,\Lambda\right)=\left(M_j,\rho_j,1\right)$. Then, up to a subsequence,
\[
 w_j\to w_*\quad\text{in }H^2\left(\mathbb R\times\mathbb S^{N-1}\right)
 \quad\text{and in } C^4_{\mathrm{loc}}\left(\mathbb R\times\mathbb S^{N-1}\right),
\]
where $w_*$ is a centered positive finite-energy solution of the same equation with $\left(M,\rho,\Lambda\right)=\left(M_*,\rho_*,1\right)$.
\end{theorem}
\begin{proof}
By Lemma~\ref{lem:positive-uniform-maximum}, we may assume that $w_j\to w_*$ in $C^4$ on compact subsets of the cylinder. Since $w_j$ is centered, by \eqref{eq:positive-maximum-bounds} we have
\[
 \max_{\theta\in\mathbb S^{N-1}} w_*\left(0,\theta\right)
 =\lim_{j\to\infty}\left\|w_j\right\|_\infty
 \geq \kappa_{M_*}^{2/\left(p_*-2\right)}>0.
\]
Passing to the limit in \eqref{eq:positive-cylinder-system}, we obtain $w_*\geq0$ and $z_*\geq0$. Thus, $w_*>0$ by the strong maximum principle applied to the first equation.

We first show that $w_*\left(\tau,\theta\right)\to0$ uniformly in $\theta$ as $\tau\to\infty$. At this stage we do not know whether $w_*$ has finite energy. However, applying Theorem~\ref{thm:positive-axial-reflection} to $w_j$ and passing to the limit, we see that $w_*\left(\cdot,\theta\right)$ is even and nonincreasing for $\tau>0$. Hence, for every $\theta\in\mathbb S^{N-1}$ there exists
\[
 f\left(\theta\right)=\lim_{\tau\to\infty}w_*\left(\tau,\theta\right).
\]
It follows from \eqref{eq:positive-maximum-bounds} that $w_*\left(\cdot+T,\cdot\right)\to f$ in $C^4$ on compact cylinders as $T\to\infty$, since every convergent subsequence has the same limit. In particular, by \eqref{ELCL},
\[
 \left(-\rho_*\Delta_\theta+\kappa_{M_*}\right)^2f=f^{p_*-1}
 \quad\text{on }\mathbb S^{N-1}.
\]
On the other hand, \eqref{eq:positive-hamiltonian} holds for $w_j$ and hence also for $w_*$ by the local $C^4$ convergence. Letting $\tau\to\infty$ in this identity and testing the above equation with $f$, we obtain
\[
\begin{aligned}
 0&=\tfrac12\left\|\left(-\rho_*\Delta_\theta+\kappa_{M_*}\right)f\right\|_{L^2\left(\mathbb S^{N-1}\right)}^2
     -\tfrac1{p_*}\int_{\mathbb S^{N-1}} f^{p_*}\,\mathrm d\sigma_N\\
  &=\left(\tfrac12-\tfrac1{p_*}\right)
       \int_{\mathbb S^{N-1}} f^{p_*}\,\mathrm d\sigma_N .
\end{aligned}
\]
Since $p_*>2$, we have $f\equiv0$, as claimed.

We next estimate $w_j$ at both ends of the cylinder. For any fixed $0<b<\left(M_*-4\right)/2$, by neglecting finitely many $j$ we may assume that $b<\inf_j\left(M_j-4\right)/2$. Thus, the constants
\[
 k_{j,-}=\kappa_{M_j}-b^2+2b\qquad\text{and}\qquad
 k_{j,+}=\kappa_{M_j}-b^2-2b
\]
are bounded away from zero, since
$k_{j,-}>k_{j,+}=\left(\frac{M_j-4}{2}-b\right)\left(M_j/2+b\right)$.
We take $0<\varepsilon<1$ so small that
\[
 \delta=\sup_j\varepsilon^{p_j-2}<
 \inf_j\min\left\{k_{j,-}k_{j,+},\kappa_{M_j}^2\right\}.
\]
We then choose $R>0$ such that $\sup_\theta w_*\left(R,\theta\right)<\varepsilon/2$.
Local uniform convergence, evenness and monotonicity in $\tau$ imply that
\begin{equation}\label{eq:positive-small-tails}
 \sup_{\left|\tau\right|\geq R,\,\theta\in\mathbb S^{N-1}}w_j\left(\tau,\theta\right)<\varepsilon
 \quad\text{for all sufficiently large }j.
\end{equation}
For $\tau\geq R$, we compare $\left(w_j,z_j\right)$ with
\[
 \overline w=Ce^{-b\left(\tau-R\right)}\qquad\text{and}\qquad
 \overline z=k_{j,-}\overline w .
\]
By \eqref{eq:positive-maximum-bounds} and $\inf_j k_{j,-}>0$, we may choose $C$ independently of $j$ such that $w_j\leq\overline w$ and $z_j\leq\overline z$ at $\tau=R$. Since $\overline w$ is independent of $\theta$ and $\partial_\tau\overline w=-b\overline w$, a direct computation gives
\[
 \left(H_{\rho_j}-2\partial_\tau\right)\overline w=k_{j,-}\overline w=\overline z
 \quad\text{and}\quad
 \left(H_{\rho_j}+2\partial_\tau\right)\overline z=k_{j,+}k_{j,-}\overline w,
\]
where $H_{\rho_j}$ is taken at $M=M_j$. By \eqref{eq:positive-small-tails}, $w_j^{p_j-1}\leq\varepsilon^{p_j-2}w_j\leq\delta w_j$. Since $\delta<k_{j,+}k_{j,-}$, it follows from \eqref{eq:positive-cylinder-system} that $u=w_j-\overline w$ and $v=z_j-\overline z$ satisfy
\[
 \left(-\partial_\tau^2-\rho_j\Delta_\theta+\kappa_{M_j}-2\partial_\tau\right)u=v
 \quad\text{and}\quad
 \left(-\partial_\tau^2-\rho_j\Delta_\theta+\kappa_{M_j}+2\partial_\tau\right)v\leq\delta u .
\]
We claim that $u\leq0$. Indeed, if $\sup u>0$, then $u$ attains its maximum at an interior point, since $u\leq0$ at $\tau=R$ and $u\to0$ as $\tau\to\infty$ by Lemma~\ref{lem:phase-two-ended-expansion}. At this point we have $v\geq\kappa_{M_j}\sup u>0$. For the same reason, $v$ also attains its positive maximum in the interior. Thus, by the second inequality,
\[
 \kappa_{M_j}^2\sup u\leq\kappa_{M_j}\sup v\leq\delta\sup u,
\]
which contradicts $\delta<\kappa_{M_j}^2$. Hence, $u\leq0$ and consequently $v\leq0$. For $\tau\leq-R$, we use $\overline w=Ce^{b\left(\tau+R\right)}$ and $\overline z=k_{j,+}\overline w$. In this case the two factors give $k_{j,+}$ and $k_{j,-}$, respectively, and their product is unchanged.

Thus, $w_j+z_j\leq C e^{-b\left|\tau\right|}$ for $\left|\tau\right|\geq R$, with $C$ independent of $j$. Applying the interior $H^2$ estimate to the first equation of \eqref{eq:positive-cylinder-system} on $\left(k-1,k+2\right)\times\mathbb S^{N-1}$, we obtain
\[
 \left\|w_j\right\|_{H^2\left(\left(k,k+1\right)\times\mathbb S^{N-1}\right)}\leq C e^{-b\left|k\right|}
 \qquad\text{for } k\in\mathbb Z \text{ with } \left|k\right|\geq R+2.
\]
The same bound holds for $w_*$ by local convergence. For integers $L>R+2$,
\[
 \sum_{\left|k\right|\geq L}\left\|w_j-w_*\right\|_{H^2\left(\left(k,k+1\right)\times\mathbb S^{N-1}\right)}^2
 \leq C\sum_{\left|k\right|\geq L}e^{-2b\left|k\right|}
 =\frac{2C e^{-2bL}}{1-e^{-2b}}.
\]
For each fixed $L$ the sum over $|k|<L$ tends to zero as $j\to\infty$ by the local $C^4$ convergence. Thus, letting first $j\to\infty$ and then $L\to\infty$, we obtain $w_j\to w_*$ strongly in $H^2\left(\mathbb R\times\mathbb S^{N-1}\right)$. In particular, $w_*$ has finite energy and, by its evenness and Theorem~\ref{thm:positive-axial-reflection}, its unique center of reflection is $\tau=0$.
\end{proof}

\begin{corollary}\label{lem:positive-uniform-tails}
Let $\left(M,\rho\right)$ vary in a compact subset of $\left(N,\infty\right)\times\left(0,\infty\right)$ and $0<b<\inf\left(M-4\right)/2$, where the infimum is taken over this subset. Then, for every centered positive finite-energy solution $w$ of \eqref{ELCL} with $\Lambda=1$ and $z$ given by \eqref{eq:positive-cylinder-system}, we have, for some $C>0$ depending only on $N$, $b$ and the given compact subset,
\begin{equation}\label{eq:positive-uniform-exponential-tail}
 \sup_{\tau,\theta} e^{b\left|\tau\right|}\left(w+z\right)
 +\sup_{k\in\mathbb Z} e^{b\left|k\right|}
   \left\|w\right\|_{H^2\left(\left(k,k+1\right)\times\mathbb S^{N-1}\right)}\leq C .
\end{equation}
\end{corollary}
\begin{proof}
Otherwise, we can choose a sequence $\left(w_j,z_j\right)$ for which the left-hand side of \eqref{eq:positive-uniform-exponential-tail} tends to infinity. Passing to a subsequence, we may assume that $\left(M_j,\rho_j\right)\to\left(M_*,\rho_*\right)$. Since $b<\left(M_*-4\right)/2$, we can take this $b$ in the proof of Theorem~\ref{thm:positive-compactness}. Thus, by \eqref{eq:positive-small-tails} and the comparison on $|\tau|\geq R$, both terms in \eqref{eq:positive-uniform-exponential-tail} are bounded there independently of $j$. On the remaining bounded cylinder the same conclusion follows from \eqref{eq:positive-maximum-bounds}, a contradiction.
\end{proof}

\subsection{Local uniqueness and the extension at fixed \texorpdfstring{$a$}{a}}

\begin{proposition}
\label{prop:positive-rigidity-open}
Suppose that $M_*>N$, $\rho_*>\rho_{\mathrm{FS}}\left(M_*\right)$ and that all positive finite-energy solutions of \eqref{ELCL} are radial at $\left(M_*,\rho_*\right)$. Then there exists a neighborhood of $\left(M_*,\rho_*\right)$ in which every positive finite-energy solution of \eqref{ELCL} is radial.
\end{proposition}
\begin{proof}
Suppose to the contrary that for some $\left(M_j,\rho_j\right)\to\left(M_*,\rho_*\right)$, \eqref{ELCL} admits a nonradial positive finite-energy solution $w_j$. As above, we may assume that $w_j$ is centered and $\Lambda=1$. By Lemma~\ref{lem:radial-profile}, for the same normalization the radial solutions at $\left(M_j,\rho_j\right)$ and $\left(M_*,\rho_*\right)$ are respectively
\[
 v_j=\left(S_{M_j}^{\mathrm{rad}}\right)^{1/\left(p_j-2\right)}V_{M_j}
 \quad\text{and}\quad v_*=\left(S_{M_*}^{\mathrm{rad}}\right)^{1/\left(p_*-2\right)}V_{M_*}.
\]
By \eqref{eq:normalized-radial-profile}, $v_j\to v_*$ locally uniformly and in $H^2\left(\mathbb R\times\mathbb S^{N-1}\right)$, and the $v_j$ decay exponentially at a rate independent of $j$. On the other hand, by Theorem~\ref{thm:positive-compactness} a subsequence of $w_j$ converges to a centered positive finite-energy solution at $\left(M_*,\rho_*\right)$. This solution is radial by assumption. Hence, $w_j$ and $v_j$ have the same limit $v_*$.

Since both $w_j$ and $v_j$ are even in $\tau$, we only need the nondegeneracy of $v_*$ in the even subspace of $H^2\left(\mathbb R\times\mathbb S^{N-1}\right)$. More precisely, on this subspace the operator
\[
 \mathcal P_{M_*,\rho_*}-\left(p_*-1\right)v_*^{p_*-2}
\]
is an isomorphism onto the dual of the subspace. Indeed, by \eqref{SYMB}, $\mathcal P_{M_*,\rho_*}$ is an isomorphism, while multiplication by $v_*^{p_*-2}$ is compact from $H^2$ to $H^{-2}$ by the local compact embedding and the decay of $v_*$. Thus, it suffices to check that the kernel in the even subspace is trivial. Since $\rho_*>\rho_{\mathrm{FS}}\left(M_*\right)$, by Lemma~\ref{lem:FS-channel-classification} the kernel in the whole space is spanned by $\partial_\tau v_*$, which is odd.

Subtracting the equations satisfied by $w_j$ and $v_j$, we have
\[
 \left(\mathcal P_{M_j,\rho_j}-h_j\right)\left(w_j-v_j\right)=0\qquad\text{with}\qquad
 h_j=\left(p_j-1\right)\int_0^1\left(\left(1-s\right)v_j+s w_j\right)^{p_j-2}\,\mathrm ds .
\]
The convergence $h_j\to\left(p_*-1\right)v_*^{p_*-2}$ is uniform on compact cylinders. Moreover, by \eqref{eq:positive-uniform-exponential-tail} we can choose $b>0$ such that $w_j+v_j\leq Ce^{-b|\tau|}$. Since $\inf_j\left(p_j-2\right)>0$, we have
\[
 0\leq h_j\leq \left(p_j-1\right)\left(w_j+v_j\right)^{p_j-2}
 \leq C e^{-b|\tau|\inf_j\left(p_j-2\right)}.
\]
Hence, the convergence of $h_j$ is uniform on the whole cylinder. This, together with \eqref{OP}, gives
\[
 \mathcal P_{M_j,\rho_j}-h_j\to
 \mathcal P_{M_*,\rho_*}-\left(p_*-1\right)v_*^{p_*-2}
 \quad\text{in operator norm from } H^2\text{ to } H^{-2}.
\]
Thus, for $j$ large, $\mathcal P_{M_j,\rho_j}-h_j$ is invertible on the even subspace, which implies $w_j=v_j$, a contradiction.
\end{proof}

\begin{corollary}\label{cor:positive-CD-extension}
For each $a>0$, there exists
$0<\varepsilon<\beta_{\mathrm{FS}}\left(a\right)-\beta_{\mathrm{CD}}\left(a\right)$ such that
every positive finite-energy solution of \eqref{EL} with
\[
 a-2<\beta\leq\beta_{\mathrm{CD}}\left(a\right)+\varepsilon
\]
has the form \eqref{PS}.
\end{corollary}
\begin{proof}
For fixed $a>0$, by taking $\beta=\beta_{\mathrm{CD}}\left(a\right)$ in \eqref{eq:cylinder-parameters}, we obtain
\[
 M=2+\frac{\left(N-2+a\right)^2}{N-2}>N\qquad\text{and}\qquad
 \rho=\frac{\left(N-2+a\right)^2}{\left(N-2\right)^2}=\frac{M-2}{N-2}.
\]
Hence, we have equality in \eqref{eq:phase-cd-hypothesis}, which implies the radial symmetry of all positive finite-energy solutions by Theorem~\ref{thm:positive-critical-CD}. At the same point we have
\[
 \rho-\rho_{\mathrm{FS}}\left(M\right)
 =\frac{M-2}{N-2}-\frac{M-1}{N-1}
 =\frac{M-N}{\left(N-2\right)\left(N-1\right)}>0 .
\]
Thus, we can apply Proposition~\ref{prop:positive-rigidity-open} at this pair $\left(M,\rho\right)$. Since both $M$ and $\rho$ in \eqref{eq:cylinder-parameters} depend continuously on $\beta$ for $\beta>a-2$, the conclusion holds for $\beta_{\mathrm{CD}}\left(a\right)\leq\beta\leq\beta_{\mathrm{CD}}\left(a\right)+\varepsilon$ with $\varepsilon>0$ sufficiently small. We may further require that $\varepsilon<\beta_{\mathrm{FS}}\left(a\right)-\beta_{\mathrm{CD}}\left(a\right)$. Combining this with Theorem~\ref{MainThm}(ii) for $a-2<\beta\leq\beta_{\mathrm{CD}}\left(a\right)$ and using the Emden--Fowler transformation, we obtain \eqref{PS}.
\end{proof}

\medskip

\noindent\textbf{Acknowledgements.}
Shengbing Deng was supported by National Natural Science Foundation of China (No.~12371121) and the Fundamental
Research Funds for the Central Universities (No.~SWU-KF26002).
Xingliang Tian was supported by National Natural Science Foundation of China (No. 12601186) and the Scientific Research Startup Fund of Chengdu University of Technology (No.~10912-KYQD2026-11811).
Juncheng Wei was supported by the China National Key R\&D Program of China (No. 2022YFA1005602), National Natural Science Foundation of China (No.~12631008) and the Hong Kong General Research Fund (projects ``New frontier
in singular limits of nonlinear partial differential equations" and ``On Fujita equations in the critical or supercritical regime").
Yuanze Wu was supported by National Natural Science Foundation of China (No.~12631008, No.~12671144), Yunnan Provincial Innovation Team on the Interdisciplinary Integration of Modern Applied Mathematics and Life Sciences (No.~202405AS350003), Yunnan Fundamental Research Projects (No.~202601CJ070001) and Yunnan Revitalization Talent Support Program.  Shengbing Deng and Yuanze Wu thanks Professor Xinan Ma for fruitful discussions in the 1st Yunnan Summer School on Nonlinear Elliptic Equations from July 28 to August 3, 2026.
The authors also thank the Tianyuan Mathematics Research Center in Kunming for its hospitality at the workshop ``Functional inequalities, their stability and related PDEs" in October 2026.

\medskip

\noindent\textbf{AI declaration.} The human authors proposed the initial proof strategy and the main ideas behind it. We then discussed these ideas with AI models and used the models to gather the necessary mathematical background as suggested by them, including material from geometry and probability, to carry out calculations, to develop and write proofs, and to draft the manuscript.  We got the first version of this manuscript in September 30, 2026.  Then we review it in full and complete it in December 20, 2026.  The human authors take responsibility for its correctness.

\medskip

\noindent\textbf{Data availability.} No datasets were generated or analyzed in this study.

\medskip
\noindent\textbf{Conflict of interest.} The authors declare no conflict of interest.

\end{document}